\documentclass{amsart}
\usepackage{lineno}
\usepackage[mathscr]{eucal}
\usepackage{graphicx}
\usepackage{amscd}
\usepackage{amsmath}
\usepackage{amsthm}
\usepackage{amsxtra}
\usepackage{mathtools}
\usepackage{array}
\usepackage{tabularx}
\usepackage{lscape} % rotates the table on a portrait page; prints correctly
\usepackage{afterpage}
\usepackage{calc} 
\usepackage{amsfonts}
\usepackage{amssymb}
\usepackage{latexsym}
\usepackage{mdwlist}
\usepackage{xcolor}
\definecolor{uablue}{HTML}{0057B7}
\definecolor{uayellow}{HTML}{FFD700}
\usepackage{soul}

\usepackage{tikz-cd}
\usepackage[all]{xy}

\usepackage[colorlinks, linkcolor=blue, bookmarks=true, backref=page]{hyperref}
\renewcommand*{\backrefalt}[4]{%
  \ifcase #1 %
  \else {\footnotesize #2}%
  \fi}

\numberwithin{equation}{section}

\newtheorem{theorem}[equation]{Theorem}
\newtheorem*{theoremA}{Theorem A}
\newtheorem*{theoremB}{Theorem B}
\newtheorem*{theoremC}{Theorem C}
\newtheorem*{theoremD}{Theorem D}
\theoremstyle{plain}

\newtheorem{corollary}[equation]{Corollary}
\newtheorem{corollary-definition}[equation]{Corollary-Definition}

\newtheorem{lemma}[equation]{Lemma}

\newtheorem{proposition}[equation]{Proposition}

\theoremstyle{definition}
\newtheorem{example}[equation]{Example}
\newtheorem{remark}[equation]{Remark}
\newtheorem{question}[equation]{Question}

\newcommand{\blank}{\hspace{0.04cm} \rule{2.4mm}{.4pt} \hspace{0.04cm} }
\newcommand{\blankd}{\hspace{0.04cm} \rule{1.5mm}{.4pt} \hspace{0.04cm} }

\newcommand\lcontradj{
    \mathrel{
        \mathrlap{\vcenter{\hbox{$\vdash$}}}
        \relbar\mkern-4mu
        \mathrlap{<}\mkern-10mu
        \relbar\mkern-4mu
        \relbar\mkern-8mu
        \vcenter{\hbox{$\dashv$}}}
    }

\newcommand\rcontradj{
    \mathrel{
        \mathrlap{\vcenter{\hbox{$\vdash$}}}
        \relbar\mkern-4mu
        \mathrlap{>}\mkern-10mu
        \relbar\mkern-4mu
        \relbar\mkern-8mu
        \vcenter{\hbox{$\dashv$}}}
    }

\DeclareMathOperator{\Ker}{\mathrm{Ker}}
\DeclareMathOperator{\Cok}{\mathrm{Coker}}

\DeclareMathOperator{\End}{\mathrm{End}}

\DeclareMathOperator{\Hom}{\mathrm{Hom}}
\DeclareMathOperator{\Ext}{\mathrm{Ext}}
\DeclareMathOperator{\Tor}{\mathrm{Tor}}
\DeclareMathOperator{\Imr}{\mathrm{Im}}
\DeclareMathOperator{\idim}{inj.dim}

\DeclareMathOperator{\rad}{\mathrm{rad}\,}
\DeclareMathOperator{\soc}{soc}

\DeclareMathOperator{\Tr}{\mathrm{Tr}}

\newcommand{\ot}{\mathbin{\overset{\rightharpoondown}{\otimes}}}

\mathchardef\mhyphen="2D

\newcommand{\Z}{\mathbb{Z}}

\newcommand{\cat}[1] {\ensuremath{\mathbf{#1}}}

\newcommand{\LMod}{\Lambda\mhyphen\mathrm{Mod}}

\newcommand{\Vect}{\mathrm{Vect}_{\Bbbk}}

\newcommand{\lComod}[1]{\ensuremath{{#1}\mhyphen\mathrm{Comod}}}

\newcommand{\lcomod}[1]{\ensuremath{{#1}\mhyphen\mathrm{comod}}}

\newcommand{\rComod}[1]{\ensuremath{\mathrm{Comod} \mhyphen {#1}}}

\newcommand{\rcomod}[1]{\ensuremath{\mathrm{comod} \mhyphen {#1}}}

\newcommand{\Modk}{\mathrm{Mod}\mhyphen\Bbbk}

\newcommand{\set}{\mathbf{Set}}
\newcommand{\ab}{\mathbf{Ab}}

\newcommand\lra{\longrightarrow}

\definecolor{myred}{RGB}{231,148,147}
\sethlcolor{myred}

\newcommand{\revised}[1]{\textcolor{purple}{#1}}
\newcommand{\revisedcolor}{\color{purple}}

\newcommand{\filestamp}{2026-12-20 07:41 EST}
\AddToHook{shipout/foreground}{\put(\paperwidth-0.6in,-\paperheight+0.35in){\makebox[0pt][r]{\tiny\color{gray}\filestamp}}}

\newcounter{hours}
\newcounter{minutes}

\begin{document}
%\linenumbers
\title[Stabilized adjunctions, Hilton--Rees completion, and AR duality]{Stabilized adjunctions, Hilton--Rees completion, and Auslander--Reiten duality}

%\author{}
%\address{}
%\email{}
%\urladdr{}
\author{Alex Martsinkovsky}
\address{Mathematics Department\\
Northeastern University\\
Boston, MA 02115, USA}
\email{a.martsinkovsky@northeastern.edu}

\author{Blas Torrecillas Jover}
\address{Department of Mathematics, University of Almer\'{\i}a\\
Almer\'{\i}a, SPAIN}
\email{btorreci@ual.es}
%\urladdr{}
\thanks{The first author was supported in part by the Shota Rustaveli National Science Foundation of Georgia Grants NFR-18-10849 and FR-24-8249, and by the University of Almer\'{\i}a.}

\date{\today, \setcounter{hours}{\time/60} \setcounter{minutes}{\time-\value
{hours}*60} \thehours\,h\ \theminutes\,min}
\subjclass[2020]{Primary 18A40, 18G25; Secondary \revised{16D90,} 16E30, 16G70, 16T15, 18A25, 18E10}
\keywords{Adjoint functors, stable category, sub-stabilization, quot-stabilization, injective stabilization, projective stabilization, von Neumann regular morphism, defect of a functor, relative homological algebra, \revised{projectively trivial morphism, Hilton--Rees theorem, continuous dual, Grothendieck category, copresentation of a representable functor,} Auslander--Reiten formula, Auslander--Reiten translate, almost split sequence, Nakayama functor, \revised{pure-injective object,} comodules, bicomodules, semiperfect coalgebras, \revised{connected coalgebra, path coalgebra, cofree comodule,} cohom functor, cotensor product}
%\dedicatory{}

\begin{abstract}
\revised{We study adjunctions between abelian categories under stabilization, comparing stabilization of the inputs of a functor, by passage to a stable category, with stabilization of the functor itself. For each of the four types of adjunctions, we show that a natural comparison is an isomorphism exactly when a certain morphism is von Neumann regular, and identify this comparison with the canonical map to the zeroth right-derived functor when there are enough injectives or projectives; this recovers the classical Auslander--Reiten formula. In any abelian category whose extension groups are sets, natural transformations between extension functors form a completion of morphisms modulo projectively trivial ones, a Hilton--Rees theorem without projectives. In a $\Bbbk$-linear Grothendieck category, a copresentation of a representable functor by exact functors preserving colimits yields an Auslander--Reiten translate satisfying both Auslander--Reiten formulas, the second with the continuous dual of this completion. We give an example in which the continuous dual is strictly smaller than the full dual, answering a question of Krause. We also show that Krause's translate, computed from a minimal presentation, is zero or has a local endomorphism ring whenever the injective coefficient module has a local endomorphism ring, which answers a question of Liu and Niu. For comodules over an arbitrary coalgebra, possibly without nonzero projective objects, cofree comodules yield an explicit translate of every finite-dimensional comodule, answering another question of Krause for comodule categories. Consequently, for every finite-dimensional indecomposable non-projective comodule, its translate, with injective direct summands split off, is the left end term of an almost split sequence ending at it in the category of all comodules, and, by a theorem of \v{S}aroch, every almost split sequence in that category arises in this way. We also identify our translate with that of Chin, Kleiner, and Quinn.}
\end{abstract}
\maketitle
\tableofcontents
%\linenumbers

\section{Introduction}\label{S:intro}

The Auslander--Reiten formula, which relates stable Hom functors to Ext functors by means of the Auslander--Reiten translate, is a cornerstone of the representation theory of finite-dimensional algebras. The motivation for this paper came from the desire to develop a foundational formalism from which Auslander--Reiten-type formulas can be derived in a variety of settings. To this end, we describe what happens to adjunctions between abelian categories once the categories and functors involved have been stabilized. This is done in Sections~\ref{S:cov-left}--\ref{S:contra-left}, which serve as a springboard for the rest of the paper: Sections~\ref{S:general}--\ref{S:AR-sequences} derive general consequences, and, in Part~II, the techniques developed in Part~I allow us to build an Auslander--Reiten theory for comodules over an arbitrary coalgebra, even when the category of comodules has no nonzero projective objects; this is our main application. \revised{We highlight four results; here $D := \Hom_{\Bbbk}(\blank, \Bbbk)$, overlines denote morphisms modulo those factoring through injective objects, and underlines denote morphisms modulo projectively trivial ones.}

\begin{theoremA}[Theorem~\ref{T:HR} and Proposition~\ref{P:HR-categorical}]
\revised{Let $\cat{A}$ be an abelian category whose Yoneda extension groups are sets, and let $A$ and~$B$ be objects of~$\cat{A}$. For an epimorphism~$p$ onto~$A$, let $I_{p}(B, A)$ be the group of morphisms $B \to A$ of the form~$pg$, put $\mathcal{P}(B, A) := \bigcap_{p} I_{p}(B, A)$, and put $\underline{\Hom}_{\cat{A}}(B, A) := \Hom_{\cat{A}}(B, A)/\mathcal{P}(B, A)$. Then
\[
\mathrm{Nat}\big(\Ext^{1}_{\cat{A}}(A, \blank), \Ext^{1}_{\cat{A}}(B, \blank)\big) \cong \widehat{\underline{\Hom}}_{\cat{A}}(B, A) := \varprojlim_{p} \Hom_{\cat{A}}(B, A)/I_{p}(B, A),
\]
the completion of $\underline{\Hom}_{\cat{A}}(B, A)$ for the topology defined by the images of the subgroups $I_{p}(B, A)$, compatibly with composition. The completion may be proper, even in a $\Bbbk$-linear Grothendieck category satisfying the hypotheses of Theorem~B (Example~\ref{E:HR-DVR}).}
\end{theoremA}

\begin{theoremB}[Theorems~\ref{T:AR-copresentation} and~\ref{T:fully-faithful}]
\revised{Let $\cat{A}$ be a $\Bbbk$-linear Grothendieck category, and let $M$ be an object with an exact sequence $0 \to \cat{A}(M, \blank) \to H_{0} \overset{d}{\to} H_{1}$ of $\Bbbk$-linear functors $\cat{A} \to \Vect$, where $H_{0}$ and~$H_{1}$ are exact and preserve colimits. Let $R_{0}$ and~$R_{1}$ be their right adjoints, and let $\tau_{H}M$ be the kernel of the morphism $R_{1}(\Bbbk) \to R_{0}(\Bbbk)$ induced by~$d$. Then, naturally in~$B$,
\[
\overline{\Hom}_{\cat{A}}(B, \tau_{H}M) \cong D\Ext^{1}_{\cat{A}}(M, B) \quad\text{and}\quad \Ext^{1}_{\cat{A}}(B, \tau_{H}M) \cong D_{\mathrm{cont}}\underline{\Hom}_{\cat{A}}(M, B),
\]
where $D_{\mathrm{cont}}$ is the continuous dual for the topology of Theorem~A. It is the full dual if the Hilton--Rees limit is attained at $(M, B)$, that is, if the subgroups $I_{p}(M, B)$ have a smallest member, but not in general (Example~\ref{E:HR-DVR}). On every class of such objects, $M \mapsto \tau_{H}M$ induces a faithful functor between stable categories, which is full at a pair of objects exactly when its stable Hom space is linearly compact, that is, complete with open subspaces of finite codimension, for instance, finite-dimensional.}
\end{theoremB}

\begin{theoremC}[Theorem~\ref{T:AR-cofree} and Corollaries~\ref{C:AR-cofree} and~\ref{C:all-AR-comod}]
\revised{Let $\Gamma$ be an arbitrary coalgebra over a field~$\Bbbk$, and let $M$ be a finite-dimensional right $\Gamma$-comodule with a basis $m_{1}, \ldots, m_{n}$ and dual basis $m_{1}^{*}, \ldots, m_{n}^{*}$. Put
\[
\tau_{\mathrm{cf}}M := \Ker\big(\Hom_{\Bbbk}(\Gamma, M) \otimes \Gamma \lra M \otimes \Gamma\big), \qquad a \otimes c \longmapsto \sum a(c_{1}) \otimes c_{2} - \mu_{M}(a) \otimes c,
\]
where $\mu_{M}(a) := \sum_{j} \sum (m_{j})_{0}\, m_{j}^{*}\big(a((m_{j})_{1})\big)$. Then, naturally in~$B$,
\[
\overline{\Hom}_{\Gamma}(B, \tau_{\mathrm{cf}}M) \cong D\Ext^{1}_{\Gamma}(M, B) \quad\text{and}\quad \Ext^{1}_{\Gamma}(B, \tau_{\mathrm{cf}}M) \cong D\underline{\Hom}_{\Gamma}(M, B).
\]
If $M$ is indecomposable and not projective, and $N$ is obtained from $\tau_{\mathrm{cf}}M$ by splitting off its injective direct summands, then $\End_{\Gamma}(N)$ is local and there is an almost split sequence $0 \to N \to E \to M \to 0$ in $\rComod{\Gamma}$. Every almost split sequence in $\rComod{\Gamma}$ arises in this way, and $N$ need not be finite-dimensional (Proposition~\ref{P:Kronecker}).}
\end{theoremC}

\revised{The existence of an almost split sequence ending at such a comodule also follows from Krause's theorem on morphisms determined by objects~\cite[Theorem~1.1]{Kr2}. Our construction avoids flat covers and identifies the left end term, up to isomorphism, as the reduced part of the explicit cofree translate; together with \v{S}aroch's theorem, this describes the end terms of all almost split sequences in the category of all comodules.}

\begin{theoremD}[Theorem~\ref{T:Krause-minimal-translate} and Corollary~\ref{C:Krause-minimal-almost-split}]
\revised{Let $\cat{A}$ be a locally finitely presented Grothendieck category, let $M$ be a finitely presented object, put $\Lambda := \End_{\cat{A}}(M)$, let $J$ be an injective right $\Lambda$-module, and let $T := \tau_{M}(J)$ be Krause's translate~\cite{Kr}, computed from a minimal projective presentation. Then $T$ has no nonzero injective direct summands, the image of Krause's comparison monomorphism~\cite[Theorem~2.15]{Kr} consists of the continuous coefficient homomorphisms, so that there are isomorphisms
\[
\Ext^{1}_{\cat{A}}(B, T) \cong \Hom_{\Lambda}^{\mathrm{cont}}\big(\underline{\Hom}_{\cat{A}}(M, B), J\big),
\]
natural in~$B$, and $\End_{\cat{A}}(T)$ is local whenever $T \neq 0$ and $\End_{\Lambda}(J)$ is local. If, moreover, $M$ is not projective, $\Lambda$ is local, and $J$ is the injective envelope of $\Lambda/\rad\Lambda$, then there is an almost split sequence $0 \to T \to E \to M \to 0$.}
\end{theoremD}

\revised{Theorem~D answers a question of Liu and Niu, who noted that it was not known whether Krause's translate is strongly indecomposable, even for this choice of~$J$~\cite[Remark~(2) following Theorem~3.8]{LN}. Unlike Theorems~B and~C, it relies on flat covers, through Krause's minimal presentations; on the other hand, it requires no linearity over a field, no exact copresentation, and no condition on direct sums of injective objects.}
 Three ideas organize the paper: the stabilization of adjunctions (Sections~\ref{S:cov-left}--\ref{S:contra-left}), the Hilton--Rees completion (Section~\ref{SS:HR}), and the construction of Auslander--Reiten translates from copresentations (Section~\ref{SS:AR-Grothendieck}); most of the remaining results are applications of these.

Two kinds of stabilization are compared throughout the paper: stabilization of the inputs of a functor, i.e., passage to a stable category, and stabilization of the functor itself, i.e., passage to its sub- or quot-stabilization. For adjoint functors, the comparison maps constructed in Sections~\ref{S:cov-left}--\ref{S:contra-left} relate the two: their sources are Hom functors into or out of one of the adjoint functors, computed in stable categories, such as the functor $\big(\overline{B, G(\blank)}\big)$ of morphisms into $G(\blank)$ in Theorem~\ref{T:rho}, and their targets are Hom functors from or into stabilizations, such as $\big(\overline{F}(B), \blank\big)$. The extension functor $\Ext^{1}(M, \blank)$ is the sub-stabilization of the cokernel of the natural transformation between representable functors induced by a projective presentation of~$M$ (Lemma~\ref{L:sub-stab-Ext}), and the Hilton--Rees theorem of Section~\ref{SS:HR} shows that morphisms in the stable category and natural transformations between extension functors agree up to a completion. Finally, the Auslander--Reiten formulas relate, by duality, Hom functors of stable categories and stabilized functors.

The guiding principle is functorial. Rather than constructing transposes or dualities adapted to a particular category, we derive Auslander--Reiten formulas from a single property of adjoint pairs under stabilization, and we characterize the objects involved, such as the Auslander--Reiten translate, by universal properties of functors. For each of the four types of adjunctions, we construct a comparison map between a stable Hom functor and a Hom functor involving a stabilized functor (Theorems~\ref{T:rho}, \ref{T:lambda}, \ref{T:contra-right}, and~\ref{T:contra-left}; see Table~\ref{Tab:four}); in the absolute case, the first assertions of Theorems~\ref{T:rho} and~\ref{T:lambda} appear in~\cite[Propositions~11.1 and~11.2]{Dec}. The stable Hom functors involved are finitely presented, and the comparison map is their universal transformation to a left-exact functor, whose target is the functor represented by the defect (Lemma~\ref{L:defect-reflection} and Propositions~\ref{P:rho-universal} and~\ref{P:rho-universal-dual}). In other words, stabilization is a defect construction: the sub-stabilization $\overline{F}(B)$ is the defect of the stable Hom functor $\big(\overline{B, G(\blank)}\big)$, and dually the quot-stabilization $\underline{G}(C)$ is the contravariant defect of $\big(\underline{F(\blank), C}\big)$ (Remarks~\ref{R:defect} and~\ref{R:defect-v}). This connection between stabilization and Auslander's defect seems to us to deserve further exploration. The comparison map is an isomorphism exactly when the morphism whose kernel or cokernel defines the stabilized functor, such as $F(\iota)$ for an $\mathcal{F}$-injective container $\iota : B \to I$ in Section~\ref{S:cov-left}, is von Neumann regular (Propositions~\ref{P:rho-iso-criterion} and~\ref{P:rho-iso-criterion-dual}, and Remark~\ref{R:dual-forms}), and its kernel and cokernel are described by extension groups (Remarks~\ref{R:obstructions} and~\ref{R:obstructions-dual}). These results hold in relative contexts given by a sub-bifunctor of $\Ext^{1}(\blank, \blank)$ with enough relative injectives or projectives, and, more generally, for covariantly or contravariantly finite subcategories (Remark~\ref{R:approximations}); applied to the tensor--hom adjunction, one of them recovers the original Auslander--Reiten formula.

Sections~\ref{S:general}--\ref{S:AR-sequences} develop consequences of these results. The second Auslander--Reiten formula is governed by a version of the Hilton--Rees theorem~\cite{HR} that holds in every abelian category whose Yoneda extension groups are sets (Theorem~\ref{T:HR}): for objects $A$ and~$B$,
\[
\mathrm{Nat}\big(\Ext^{1}(A, \blank), \Ext^{1}(B, \blank)\big) \cong \varprojlim_{p} \Hom(B, A)/I_{p}(B, A),
\]
where $p$ runs through the epimorphisms onto~$A$, ordered by refinement, and $I_{p}(B, A)$ consists of the morphisms \revised{lifting against}~$p$\revised{, i.e., of the form~$pg$}. \revised{No projective objects are needed, so the theorem applies equally to categories with too few projectives, such as comodules over a coalgebra that is not right semiperfect, and to categories with none, such as finite abelian groups (Example~\ref{E:finite-groups}).} Thus natural transformations between extension functors form a completion of the group of morphisms modulo projectively trivial ones; the completion is compatible with composition, so that the extension functors form the morphismwise completion of the opposite of the category of objects modulo projectively trivial morphisms (Proposition~\ref{P:HR-categorical}). An example of Oort~\cite{O} shows that the completion can be proper, and the limit is attained whenever $B$ is small and has finite-dimensional spaces of morphisms to the objects of a set of generators (Proposition~\ref{P:smallest-element}). \revised{Hilton and Rees proved the isomorphism between natural transformations and morphisms modulo projectives for modules~\cite{HR}, that is, in the presence of enough projectives, where the limit is attained, and Oort's example shows that this assumption cannot be dropped. Salch extended these results of Hilton and Rees and of Oort to relative homological algebra, for an allowable class of short exact sequences with enough relative projectives, and used them to study homotopy colimits in stable representation theory~\cite[Lemmas~3.6 and~3.7, Proposition~4.1]{Salch}. To our knowledge, the description of all natural transformations as a completion, its compatibility with composition, and its connection with the second Auslander--Reiten formula, in which the same topology produces the continuous dual (Example~\ref{E:HR-DVR}), are new.} Our central general result produces Auslander--Reiten translates from copresentations: if the representable functor of an object~$M$ of a $\Bbbk$-linear Grothendieck category admits a copresentation by exact functors preserving colimits, then the kernel of the induced morphism between injective objects satisfies the first Auslander--Reiten formula and the second one, the latter with the continuous dual for the Hilton--Rees topology, which becomes the ordinary dual when the Hilton--Rees limit is attained (Theorem~\ref{T:AR-copresentation}); thus the Hilton--Rees theorem describes the completion, and the second formula its continuous dual (Remark~\ref{R:HR-continuous-dual}). Such copresentations exist only for finitely presented objects (Remark~\ref{R:copresentation-necessary}); which categories admit them for all finitely presented objects is a basic open question, as it asks for the natural domain of the construction of translates (Question~\ref{Q:copresentations})\revised{; every locally coherent $\Bbbk$-linear Grothendieck category does (Proposition~\ref{P:locally-coherent})}. The theorem admits injective coefficient modules over the endomorphism ring of~$M$, which is the setting of Krause's duality (Theorem~\ref{T:AR-coefficients}), and the translates are functorial: on any class~$\mathcal{M}$ of objects whose representable functors admit such copresentations, they induce a faithful functor between stable categories, which is full at a pair \revised{exactly when its stable Hom space $\underline{\Hom}(M, M')$ is linearly compact in the Hilton--Rees topology, for instance, finite-dimensional (Theorem~\ref{T:fully-faithful}); in the attained case, linear compactness means finite-dimensionality (Remark~\ref{R:fully-faithful-sharp})}. \revised{By Corollary~\ref{C:Krause-stable-translate}, the same holds, without exact copresentations, for Krause's translate $\tau(M, \Bbbk)$ of every finitely presented object~$M$ of a locally finitely presented $\Bbbk$-linear Grothendieck category.} For objects presented by small projective objects, this yields an analogue of the Nakayama functor and both formulas, which for modules are the classical ones (Theorem~\ref{T:AR-Grothendieck}), and, under natural finiteness conditions, almost split sequences (Theorem~\ref{T:AR-seq-Groth}); in Grothendieck categories in which direct sums of injective objects are injective, almost split sequences ending at non-projective objects with \revised{local endomorphism rings and stable endomorphism rings in which every open subspace has finite codimension, for instance, finite-dimensional ones,} are also obtained from arbitrary copresentations, \revised{without assuming that the Hilton--Rees limit is attained}, once injective direct summands are split off from the translate (Theorem~\ref{T:AR-seq-copres}). The resulting reduced translates do not depend on the copresentation (Remark~\ref{R:copresentation-independence} and Proposition~\ref{P:stable-iso-reduced}), and, for injective coefficient modules with local endomorphism rings, they have local endomorphism rings whenever they are nonzero (Theorem~\ref{T:loc-coefficients}). These two results are closely related to recent work of Lin and Liu~\cite{LL}, who derive Auslander--Reiten dualities and almost split sequences in abelian categories from a Nakayama functor in the sense of Liu and Niu~\cite{LN}; our approach differs in that the first formula comes from a stabilized adjunction, the Nakayama functor is constructed rather than assumed, and Theorem~\ref{T:AR-copresentation} requires no projective objects at all (Remark~\ref{R:AR-seq-Groth}).

Sections~\ref{S:comodules}--\ref{S:bicomodules} are devoted to comodules over a coalgebra~$\Gamma$ over a field~$\Bbbk$. Almost split sequences of comodules were first studied by Donkin, who determined the group schemes whose finite-dimensional modules admit almost split sequences and obtained, for virtually linearly reductive group schemes, Auslander--Reiten-type isomorphisms~\cite{D1}, \cite{D2}. Simson proposed developing the representation theory of coalgebras along the lines of that of finite-dimensional algebras~\cite[Section~10]{S}, and several of his open problems concern the Auslander--Reiten quiver of the category of finite-dimensional comodules\revised{~\cite[Problems~(10.2)--(10.4)]{S}}. Almost split sequences need not exist in that category, although they do for left pure semisimple coalgebras~\cite[Proposition~7.3]{S}, and Simson characterized the path coalgebras whose finite-dimensional comodules have enough almost split sequences~\cite[Theorem~8.20]{S}. Chin, Kleiner, and Quinn constructed almost split sequences by means of a transpose built from Takeuchi's cohom functor~\cite{CKQ}. Using the same method, Chin and Simson obtained general existence results for coalgebras with locally bounded Gabriel quivers~\cite[Theorem~1.20 and Corollary~1.23]{ChS}, worked out examples~\cite[Section~4]{ChS}, and related almost split sequences to Coxeter transformations. More recently, Krause established Auslander--Reiten duality for locally finitely presented Grothendieck categories~\cite{Kr}, which include all comodule categories; in general, his translate is constructed by means of flat covers, and he asks for a construction not based on them~\cite[Question~(1)]{Kr}. \revised{Compared with~\cite{Kr}, our results add the following: an explicit construction of translates from copresentations (Theorem~\ref{T:AR-copresentation}), including an explicit cofree translate of every finite-dimensional comodule, which answers Question~(1) of~\cite{Kr} for comodule categories (Theorem~\ref{T:AR-cofree} and Corollary~\ref{C:cofree-coefficients}); the second formula with the continuous dual for the Hilton--Rees topology, together with a completion-theoretic description of the obstruction to the ordinary dual (Theorem~\ref{T:HR} and Remark~\ref{R:HR-continuous-dual}); an example in which the ordinary dual is not obtained, which answers Question~(2) of~\cite{Kr} affirmatively (Example~\ref{E:HR-DVR}); local endomorphism rings of reduced translates (Theorems~\ref{T:AR-seq-copres} and~\ref{T:loc-coefficients}); and, for comodules over an arbitrary coalgebra, an explicit description of the left end terms of all almost split sequences (Corollaries~\ref{C:AR-cofree} and~\ref{C:all-AR-comod}).} Our results provide an explicit Auslander--Reiten theory for comodules over an arbitrary coalgebra.

The category $\rComod{\Gamma}$ of right comodules has enough injectives, but it may have no nonzero projectives; it has enough projectives if and only if $\Gamma$ is right semiperfect~\cite[Theorem~3.2.3]{dnr}. Let $M$ be a finite-dimensional comodule with a presentation $P_{1} \overset{d}{\lra} P_{0} \lra M \lra 0$ by finite-dimensional projective comodules, and put $\tau M := \Ker(\nu P_{1} \overset{\nu d}{\lra} \nu P_{0})$, where $\nu$ is characterized by $D\Hom_{\Gamma}(P, \blank) \simeq \Hom_{\Gamma}(\blank, \nu P)$. Then
\[
\big(\overline{B, \tau M}\big) \simeq D\Ext^{1}_{\Gamma}(M, B)
\]
for every comodule~$B$ (Theorem~\ref{T:AR-comodules}), and, if $\Gamma$ is right semiperfect, $\Ext^{1}_{\Gamma}(B, \tau M) \simeq D\big(\underline{M, B}\big)$ (Theorem~\ref{T:AR-comodules-dual}). In contrast to the finite-length setting, where biduality applies, the duality~$D$ cannot, in general, be moved to the other side of either isomorphism (Remarks~\ref{R:AR-dual-form} and~\ref{R:Fu-Yao}): identifications of a vector space with its double dual are valid only in finite dimension, and their unjustified use is one of the sources of the errors in the literature discussed below. Our definitions of $\nu$ and~$\tau M$ involve neither the cohom functor, nor the transpose, nor the duality with pseudocompact modules over the dual algebra~$\Gamma^{*}$; they parallel the description of the Auslander--Reiten translate of an artin algebra~$\Lambda$ by means of the Nakayama functor $D\Hom_{\Lambda}(\blank, \Lambda)$. Our main results on comodules are as follows.
\begin{itemize}
\item \emph{Right semiperfect coalgebras} (Section~\ref{S:comod-AR}). For every indecomposable non-projective finite-dimensional comodule~$M$, there is an almost split sequence $0 \to \tau M \to E \to M \to 0$ (Theorem~\ref{T:AR-sequences}); dually, every indecomposable non-injective comodule with a minimal injective copresentation by injectives with finite-dimensional socles is the left end term of an almost split sequence (Corollary~\ref{C:AR-start}). By a theorem of \v{S}aroch~\cite{Sa}, every almost split sequence in $\rComod{\Gamma}$ ends at a finite-dimensional comodule, so these comodules are precisely the left end terms of almost split sequences in $\rComod{\Gamma}$; if $\Gamma$ is also left semiperfect, they are precisely the indecomposable non-injective finite-dimensional comodules, as for artin algebras (Corollaries~\ref{C:AR-left-ends} and~\ref{C:AR-left-ends-fd}). The mutually inverse bijections induced by~$\tau$ and an intrinsically defined~$\tau^{-1}$ (Corollary~\ref{C:tau-bijection}) come from an equivalence of stable categories (Corollary~\ref{C:stable-equivalence}). Moreover, $\nu$ induces an equivalence between finite-dimensional projective comodules and injective comodules with finite-dimensional socles, $\tau M$ agrees with the translate defined by means of the transpose of Chin, Kleiner, and Quinn~\cite{CKQ}, and $\nu$ agrees with the right-exact Nakayama functor of Shibata and Shimizu~\cite{SS} (Subsection~\ref{SS:comparison}); this yields new proofs of~\cite[Theorem~5.1 and Corollary~5.4]{CKQ} (see also~\cite[Theorem~1.20]{ChS}). Once $\nu$ has been constructed, these results can also be deduced from the general theory of Lin and Liu~\cite{LL} (Remark~\ref{R:Lin-Liu}).
\item \emph{Arbitrary coalgebras} (Section~\ref{S:no-projectives}). The first formula holds, in terms of Cotor, for every quasi-finitely copresented comodule (Theorem~\ref{T:AR-general-first}), and cohom functors yield the second (Theorem~\ref{T:AR-general-second}). Cofree comodules provide an explicit translate of every finite-dimensional comodule (Theorem~\ref{T:AR-cofree}), also with injective coefficient modules over its endomorphism ring, which answers Krause's question for comodule categories (Corollary~\ref{C:cofree-coefficients}); comodule categories satisfy Krause's criterion for the second formula~\cite[Theorem~2.15]{Kr} (Lemma~\ref{L:proj-trivial-epi} and Remark~\ref{R:Krause-criterion}). The translate induces a fully faithful functor between stable categories (Corollary~\ref{C:fully-faithful-comod}), and, after injective direct summands are split off, it is the left end term of an almost split sequence in the category of all comodules ending at any finite-dimensional indecomposable non-projective comodule (Corollary~\ref{C:AR-cofree}); its left end term need not be finite-dimensional. By \v{S}aroch's theorem, every almost split sequence in $\rComod{\Gamma}$ arises in this way, and its left end term is pure-injective (Lemma~\ref{L:AR-end-terms} and Corollary~\ref{C:all-AR-comod}). For modules over an arbitrary ring, it remains open \revised{whether the domain of every left almost split map is pure-injective}; see~\cite[Section~5]{Sa}. We also recover the almost split sequences starting at quasi-finitely copresented comodules of~\cite[Corollary~4.3]{CKQ} (Corollary~\ref{C:AR-sequences-general}).
\item \emph{Explicit computations} (Subsections~\ref{SS:cofree} and~\ref{SS:Kronecker}). For coalgebras with topologically finitely generated dual algebras, such as path coalgebras of finite quivers, a smaller copresentation makes the translate computable (Proposition~\ref{P:cofree-small} and Example~\ref{E:divided-power}). For the path coalgebra of the Kronecker quiver with countably many arrows, the left end term of an almost split sequence has uncountable dimension, and no almost split sequence ends at the same comodule among finite-dimensional comodules (Proposition~\ref{P:Kronecker}); for cyclic quivers, the translate rotates a tube (Example~\ref{E:cyclic}); and for the cocommutative coalgebra whose comodules are the modules over $\Bbbk[t_{1}, t_{2}]$ with locally nilpotent action of $(t_{1}, t_{2})$, the translate of the simple comodule is its infinite-dimensional first cosyzygy (Example~\ref{E:two-variables}). For a connected coalgebra with nonzero primitive elements, the translate of the trivial comodule is the kernel of an explicit contraction map, \revised{this kernel has no nonzero injective direct summands, and an almost split sequence ending at the trivial comodule exists among finite-dimensional comodules if and only if the coalgebra is finite-dimensional or its space of primitive elements is one-dimensional} (Lemma~\ref{L:fd-dichotomy} and Proposition~\ref{P:connected}). \revised{This explains the difference between the divided power coalgebras in one and in two variables.}
\item \emph{Fu and Yao}. We obtain both Auslander--Reiten formulas stated by Fu and Yao~\cite[Theorem~2.11]{FY} on the domains where they are meaningful, the second one with an arbitrary comodule in place of one of the two finitely copresented comodules required there (Corollary~\ref{C:FY-form}); their arguments contain errors, which we describe in Appendix~\ref{S:appendix-FY}, and our proofs are independent of~\cite{FY}. We prove and strengthen their result on partial tilting comodules~\cite[Theorem~2.15]{FY}\revised{, which would be called partial cotilting in module-theoretic terminology} (Corollary~\ref{C:partial-tilting}) and, by means of the cotensor product, extend the sufficient condition to arbitrary coalgebras (Theorem~\ref{T:partial-tilting-general}).
\item \emph{Bicomodules} (Section~\ref{S:bicomodules}). Sections~\ref{S:cov-left} and~\ref{S:cov-right} apply to the cohom functors of bicomodules; in particular, the quot-stabilization of the cotensor product yields a stable socle functor (Proposition~\ref{P:stable-socle}).
\end{itemize}
Table~\ref{Tab:comparison} in Subsection~\ref{SS:comparison} compares these results with those of Krause, Lin and Liu, Chin, Kleiner, and Quinn, Chin and Simson, and Fu and Yao.

The paper is organized in two parts: Part~I (Sections~\ref{S:cov-left}--\ref{S:AR-sequences}) develops the general theory, and Part~II (Sections~\ref{S:comodules}--\ref{S:bicomodules}) is devoted to comodules. The logical dependencies are as follows.
\begin{itemize}
\item Corollary~\ref{C:C consists of injectives} yields the first Auslander--Reiten formula in each of its forms (Theorems~\ref{T:AR-copresentation}, \ref{T:AR-Grothendieck}, \ref{T:AR-comodules}, \ref{T:AR-general-first}, and~\ref{T:AR-cofree}), and Theorems~\ref{T:rho} and~\ref{T:lambda} yield the results on bicomodules.
\item The second formula rests on the copresentations of Theorem~\ref{T:AR-copresentation} and on the Hilton--Rees theory of Section~\ref{SS:HR}. In it, zeroth left-derived functors enter through the stable Hom functors, which are quot-stabilizations (Lemma~\ref{L:duality-stab} and Remark~\ref{R:left-derived}).
\item The existence of almost split sequences is derived from the second formula (Theorems~\ref{T:AR-seq-Groth}, \ref{T:AR-seq-copres}, and~\ref{T:AR-sequences}, and Corollaries~\ref{C:AR-cofree} and~\ref{C:AR-sequences-general}), the fact that they exhaust the almost split sequences of comodules from \v{S}aroch's theorem (Lemma~\ref{L:AR-end-terms} and Corollaries~\ref{C:AR-left-ends} and~\ref{C:all-AR-comod}), and the functoriality of the translate from the second formula and the dual Hilton--Rees theorem (Theorem~\ref{T:fully-faithful} and Corollaries~\ref{C:stable-equivalence} and~\ref{C:fully-faithful-comod}).
\item Sections~\ref{S:contra-right} and~\ref{S:contra-left} complete the general picture but are not used in Part~II.
\end{itemize}

Table~\ref{Tab:four} (page~\pageref{Tab:four}) summarizes the four stabilization theorems of Sections~\ref{S:cov-left}--\ref{S:contra-left}, Table~\ref{Tab:comparison} (page~\pageref{Tab:comparison}) compares our results with those of other authors, and Figure~\ref{Fig:dependencies} (page~\pageref{Fig:dependencies}) shows the main dependencies in Sections~\ref{S:general}--\ref{S:AR-sequences}. The general results are illustrated by worked examples, including explicit computations of translates and almost split sequences (Proposition~\ref{P:Kronecker} and Examples~\ref{E:divided-power}, \ref{E:cyclic}, and~\ref{E:two-variables}), and our analysis of the arguments of Fu and Yao is collected in Appendix~\ref{S:appendix-FY}.

\textbf{Blanket assumption}: all functors between additive categories considered in this paper are assumed to be additive.

\revised{\textbf{Terminology}: a morphism~$f$ \emph{lifts against} a morphism~$p$ if $f = pg$ for some~$g$, and a morphism~$g$ \emph{extends along} a morphism~$j$ if $g = hj$ for some~$h$. We reserve ``factors through'' for objects: a morphism factors through an object~$X$ if it is a composite of morphisms to and from~$X$.}

\part{Stabilized adjunctions}

\section{The sub-stabilization of a covariant left adjoint}\label{S:cov-left}

Since a left adjoint functor is right-exact, its quot-stabilization is zero. Thus we are led to examine the sub-stabilization (see the definition below) of such a functor.

Let $\cat{B}$ and $\cat{C}$ be abelian categories and $\mathcal{F}$ a sub-bifunctor of $\Ext^{1}_{\cat{B}}(\blank, \blank)$ having enough relative injectives.\footnote{For generalities on relative homological algebra, see~\cite{BH}.} Let $\overline{\cat{B}}$ denote $\cat{B}$ modulo $\mathcal{F}$-injectives and  $\pi^{\cat{B}} : \cat{B} \lra \overline{\cat{B}}$ be the quotient functor. The categories $\cat{B}$ and $\overline{\cat{B}}$ have the same objects, but if $B \in \cat{B}$ is to be viewed as an object of $\overline{\cat{B}}$, we may sometimes use the notation~$\overline{B}$. Throughout this section, $\mathcal{F}$ is considered fixed and any mention of injectives in $\cat{B}$ is meant relative to~$\mathcal{F}$. On the other hand, injectives, derived functors, and stabilizations of functors defined on~$\cat{C}$ are the absolute ones.

Suppose that $F \dashv G$, where $F : \cat{B} \lra \cat{C}$ and $G : \cat{C} \lra \cat{B}$, is an adjoint pair of covariant functors. Recall~\cite[Definition (1.6)]{AB} that the sub-stabilization (formerly known as the injective stabilization) $\overline{F}$ of~$F$ is defined by the left-exact sequence
\[
0 \lra \overline{F} \lra F \lra R^{0}_{\mathcal{F}}F,
\]
where $R^{0}_{\mathcal{F}}F$ is the zeroth right $\mathcal{F}$-derived functor of~$F$, computed from coresolutions by $\mathcal{F}$-injective objects that are spliced together from short exact sequences in~$\mathcal{F}$.\footnote{This definition applies to any additive functor on an abelian category whenever $R^{0}_{\mathcal{F}}F$ exists, regardless of whether the category has enough $\mathcal{F}$-injectives.} When $\mathcal{F}$ has enough relative injectives, as assumed here, $\overline{F}$ is, equivalently, the largest subfunctor of $F$ vanishing on $\mathcal{F}$-injectives. For $\mathcal{F} = \Ext^{1}_{\cat{B}}(\blank, \blank)$, this is the ordinary zeroth right-derived functor $R^{0}F$. In general the two differ: if $\mathcal{F} = 0$, for instance, then every object is $\mathcal{F}$-injective and every $\mathcal{F}$-sub-stabilization is zero, whereas the ordinary sub-stabilization of $\Z/2 \otimes_{\Z} \blank$ on abelian groups is not. Since $\cat{B}$ is assumed to have enough 
$\mathcal{F}$-injectives, the value $\overline{F}(B)$ for $B \in \cat{B}$ can also be computed, similarly to the absolute case, by the left-exact sequence 
\begin{equation}\label{D:comp-inj-stab}
0 \lra \overline{F}(B) \lra F(B) \overset{F(\iota)}\lra F(I) 
\end{equation}
obtained by applying $F$ to an admissible monomorphism $\iota : B \lra I$, where $I \in \cat{B}$ is $\mathcal{F}$-injective.\footnote{The monomorphism $\iota$ being admissible means that it is part of a short exact sequence from~$\mathcal{F}$.} The following diagram of solid arrows encodes our assumptions:
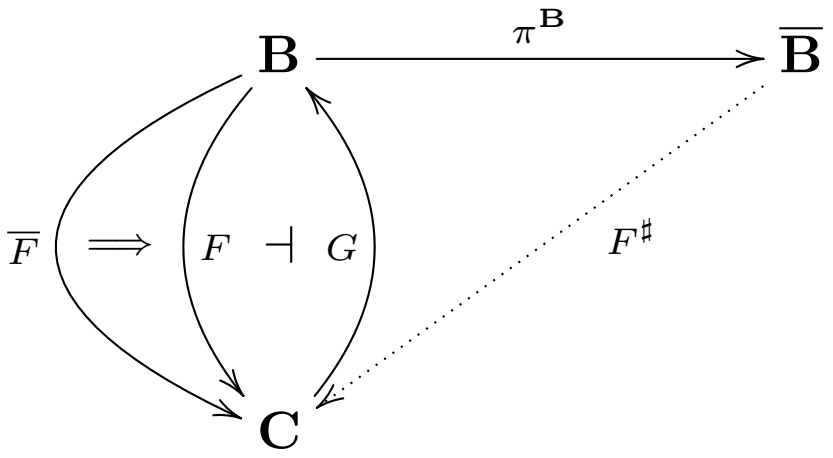
\[
\xymatrix@R-2pt
	{
	\cat{B} \ar[rrr]^{\pi^{\cat{B}}}  \ar@/_1.5pc/[dd]^{F} 
	\ar@/_3.5pc/[dd]_{\overline{F} }^{\,\, \Longrightarrow } 
	&
	&
	& \overline{\cat{B}} 
	\ar@{.>}[ddlll]^>>>>>>>>>>>>>>>>>>>>>>>{F^\sharp}
\\
	 \dashv 
\\
	\cat{C}  \ar@/_1.5pc/[uu]^{G} 
	}
\] 
Since $\overline{F}$ vanishes on $\mathcal{F}$-injectives, it extends in a unique way along $\pi^{\cat{B}}$ to a functor, denoted by 
$F^\sharp$, making the peripheral triangle commute. The resulting  functors $F^\sharp \colon \overline{\cat{B}} \lra \cat{C}$ and $\pi^{\cat{B}}G \colon \cat{C} \lra \overline{\cat{B}}$ are not necessarily adjoint, but for each $\overline{B} \in \overline{\cat{B}}$ and $C \in \cat{C}$, we shall construct a homomorphism of abelian groups 
\begin{equation}
\overline{\cat{B}}\big(\overline{B}, \pi^{\cat{B}}G(C)\big) \lra 
\cat{C}\big(F^\sharp(\overline{B}), C\big)
\end{equation}
natural in $\overline{B}$ and $C$. As $\overline{B} = \pi^{\cat{B}}(B)$, we need to construct a homomorphism 
\[
\overline{\cat{B}}\big(\pi^{\cat{B}}(B), \pi^{\cat{B}}G(C)\big) \lra 
\cat{C} \big(F^\sharp\pi^{\cat{B}}(B), C\big).
\]
Morphisms in $\overline{\cat{B}}$ are just morphisms in $\cat{B}$ modulo injectives, and $F^\sharp\pi^{\cat{B}} = \overline{F}$. Thus, in shortened notation, we need to construct a binatural homomorphism 
\[
\big(\overline{B, G(C)}\big) \lra \big(\overline{F}(B), C\big).
\]
The reader should be cautioned that the two overline symbols used here have different meanings: the one on the left denotes $\Hom$ modulo injectives, whereas the one on the right stands for the sub-stabilization of $F$. For instance, the sub-stabilization of the left-exact functor $(B, \blank)$ is zero, but  
$(\overline{B, \blank})$ need not be.

 Applying $\big(\blank, G(C)\big)$ to the $\mathcal{F}$-injective container $\iota : B \lra  I$ and applying $(\blank, C)$ to~\eqref{D:comp-inj-stab}, we have a commutative diagram of solid arrows
\begin{equation}\label{D:d-d-Adj}
\begin{gathered}
 \xymatrix
	{
	\big(I, G(C)\big) \ar[r] \ar[d]^{\simeq}
	& \big(B, G(C)\big) \ar[r] \ar[d]^{\simeq}
	& \big(\overline{B, G(C)}\big) \ar[r] \ar@{.>}[d]^{\rho_{B}C}
	& 0
\\
	\big(F(I), C\big) \ar[r]
	& \big(F(B), C\big) \ar[r]
	& \big(\overline{F}(B), C\big) \ar[r]
	&0
	}
\end{gathered}
\end{equation}
where the top row is exact (since maps from $B$ to $\mathcal{F}$-injectives extend along $\iota$), and the bottom row is, in general, just a complex. The universal property of cokernels yields a unique homomorphism $\rho_{B}C : \big(\overline{B, G(C)}\big) \lra \big(\overline{F}(B), C\big)$ making the right-hand square commute. Explicitly, if $\tilde{f} : F(B) \to C$ denotes the morphism adjoint to $f : B \to G(C)$ and $s_{B} : \overline{F}(B) \to F(B)$ the inclusion, then $\rho_{B}C$ sends the class of~$f$ to $\tilde{f}s_{B}$. This description shows that $\rho_{B}C$ does not depend on the choice of~$\iota$ and that it is natural in $B$ and~$C$; in particular, we have a natural transformation 
\begin{equation}
\rho_{B} : \big(\overline{B, G(\blank)}\big) \lra \big(\overline{F}(B), \blank\big)
\end{equation}
between covariant functors $\cat{C} \to \ab$.
   
\begin{theorem}\label{T:rho}
For any $B \in \cat{B}$, 
\[
\rho_{B} : \big(\overline{B, G(\blank)}\big) \lra \big(\overline{F}(B), \blank\big)
\]
evaluates to an isomorphism on any injective object of $\cat{C}$. In particular, if $\cat{C}$ has enough injectives, then $\rho_{B}$ is the canonical natural transformation from $\big(\overline{B, G(\blank)}\big)$ to its zeroth right-derived functor. In that case,
\[
R^{0} \big(\overline{B, G(\blank)}\big) \simeq \big(\overline{F}(B), \blank\big)
\]
and $\Ker \rho_{B}$ is the sub-stabilization of the functor 
$\big(\overline{B, G(\blank)}\big) : \cat{C} \to \ab$.
\end{theorem}

\begin{proof}
If $C$ is an injective object of $\cat{C}$, then the bottom row 
of~\eqref{D:d-d-Adj} becomes an exact sequence,
%\[
%\big(F(I), C\big) \lra\big(F(B), C\big) \lra \big(\overline{F}(B), C\big) \lra 0,
%\]
which makes $\rho_{B}C$ an isomorphism. Together with the fact that 
$\big(\overline{F}(B), \blank\big)$ is left-exact, this yields the remaining assertions.
\end{proof}

In the absolute case, the first assertion of Theorem~\ref{T:rho} is~\cite[Proposition~11.1]{Dec}, where a general result in this direction is attributed to~\cite[Remark~9.8]{MR-1}.

\begin{corollary}\label{C:C consists of injectives}
 If every object of $\cat{C}$ is injective, then $\rho_{B}$ is an isomorphism for any 
 $ B \in \cat{B}$ and  $F^\sharp : \overline{\cat{B}} \lra \cat{C}$ is left adjoint to  
 $\pi^{\cat{B}}G : \cat{C} \lra \overline{\cat{B}}$. \qed
\end{corollary}

\begin{remark}\label{R:approximations}
Relative homological algebra is used in this section only through the fact that every morphism from~$B$ to an $\mathcal{F}$-injective object \revised{extends along} the admissible monomorphism~$\iota$. Consequently, Theorem~\ref{T:rho}, Corollary~\ref{C:C consists of injectives}, Remark~\ref{R:defect}, and Propositions~\ref{P:rho-universal} and~\ref{P:rho-iso-criterion} remain valid if the $\mathcal{F}$-injectives are replaced by any full additive subcategory~$\mathcal{I}$ of~$\cat{B}$ such that every object~$B$ admits a left $\mathcal{I}$-approximation, i.e., a morphism $\iota : B \to I$ with $I \in \mathcal{I}$ \revised{along which every morphism from~$B$ to an object of~$\mathcal{I}$ extends}; that is, $\mathcal{I}$ is covariantly finite. The approximations need not be monomorphisms. In this setting, $\overline{\cat{B}}$ is the quotient of~$\cat{B}$ modulo the morphisms factoring through objects of~$\mathcal{I}$, and $\overline{F}(B) := \Ker F(\iota)$; this subobject of $F(B)$ does not depend on~$\iota$, and $\overline{F}$ is the largest subfunctor of~$F$ vanishing on~$\mathcal{I}$. Dually, the results of Section~\ref{S:cov-right} hold for any contravariantly finite full additive subcategory of~$\cat{C}$.
\end{remark}

\begin{remark}\label{R:defect}
 The diagram~\eqref{D:d-d-Adj} shows that the functor $\big(\overline{B, G(\blank)}\big)$ is finitely presented, with presentation $\big(F(I), \blank\big) \to \big(F(B), \blank\big)$. The kernel of the corresponding homomorphism $F(B) \to F(I)$  is, 
 by~\eqref{D:comp-inj-stab}, $\overline{F}(B)$. Recall that, for any finitely presented covariant functor $H$, the kernel of the map between the representing objects is known as the defect $w(H)$ of~$H$. Thus, we have shown that  $w \big(\overline{B, G(\blank)}\big) \simeq \overline{F}(B)$. Notice that this argument does not require $\cat{C}$ to have enough injectives. The invariant~$w$ and its contravariant counterpart~$v$ were introduced, without a name, by Auslander~\cite[pp.~202 and~209]{A}. The term \emph{defect}, suggested by the first-named author, first appeared in~\cite{R}, which also contains the first systematic study of~$w$. We use the same term for~$v$. 
\end{remark}

The defect has the following universal property, which holds for all finitely presented functors.

\begin{lemma}\label{L:defect-reflection}
Let $\cat{C}$ be an abelian category.
\begin{enumerate}
\item[\textup{(1)}] Let $H : \cat{C} \to \ab$ be a covariant functor with a presentation
\[
(Y, \blank) \overset{(u, \revised{\blankd})}{\lra} (X, \blank) \lra H \lra 0,
\] and let $s : w(H) \to X$ be a kernel of $u : X \to Y$. Then the natural transformation $H \to \big(w(H), \blank\big)$ induced by $(s, \blank)$ is universal among natural transformations from~$H$ to left-exact functors: every natural transformation from~$H$ to a left-exact functor $L : \cat{C} \to \ab$ \revised{extends uniquely along} it.
\item[\textup{(2)}] Let $H : \cat{C} \to \ab$ be a contravariant functor with a presentation
\[
(\blank, X) \overset{(\revised{\blankd}, u)}{\lra} (\blank, Y) \lra H \lra 0,
\] and let $q : Y \to v(H)$ be a cokernel of $u : X \to Y$. Then the natural transformation $H \to \big(\blank, v(H)\big)$ induced by $(\blank, q)$ is universal among natural transformations from~$H$ to left-exact contravariant functors.
\end{enumerate}
In particular, the defects do not depend, up to isomorphism, on the chosen presentations. Moreover, if $\cat{C}$ has enough injectives, then $R^{0}H \cong \big(w(H), \blank\big)$ in~\textup{(1)}, and if $\cat{C}$ has enough projectives, then $R^{0}H \cong \big(\blank, v(H)\big)$ in~\textup{(2)}.
\end{lemma}

\begin{proof}
(1) As $(s, \blank) \circ (u, \blank) = (us, \blank) = 0$, the transformation $(s, \blank)$ induces a natural transformation $\theta : H \to \big(w(H), \blank\big)$. Let $L$ be left-exact. By the Yoneda lemma, composition with the projection $(X, \blank) \to H$ identifies $\mathrm{Nat}(H, L)$ with the kernel of $L(u) : L(X) \to L(Y)$, and $\mathrm{Nat}\big((w(H), \blank), L\big)$ is identified with $L\big(w(H)\big)$; under these identifications, composition with~$\theta$ corresponds to $L(s)$. As $L$ is left-exact and $0 \to w(H) \to X \to Y$ is exact, $L(s)$ maps $L\big(w(H)\big)$ isomorphically onto the kernel of $L(u)$.

(2) As $(\blank, q) \circ (\blank, u) = 0$, the transformation $(\blank, q)$ induces a natural transformation $\theta : H \to \big(\blank, v(H)\big)$. For a left-exact contravariant functor~$L$, the Yoneda lemma identifies $\mathrm{Nat}(H, L)$ with the kernel of $L(u) : L(Y) \to L(X)$, and composition with~$\theta$ corresponds to $L(q) : L\big(v(H)\big) \to L(Y)$, which maps $L\big(v(H)\big)$ isomorphically onto that kernel, as $L$ takes the right-exact sequence $X \to Y \to v(H) \to 0$ to a left-exact one.

Universal transformations to left-exact functors are unique up to isomorphism, and representing objects are unique up to isomorphism by the Yoneda lemma; hence the defects do not depend on the presentations. If $\cat{C}$ has enough injectives, then the transformation $H \to \big(w(H), \blank\big)$ of~(1) is an isomorphism at every injective object~$I$, as $(\blank, I)$ is exact. Given an injective copresentation $0 \to C \to I^{0} \to I^{1}$, the value $R^{0}H(C)$ is the kernel of $H(I^{0}) \to H(I^{1})$, and $\big(w(H), C\big)$ is the kernel of $\big(w(H), I^{0}\big) \to \big(w(H), I^{1}\big)$. Taking kernels, we obtain $R^{0}H \cong \big(w(H), \blank\big)$, under which the canonical transformation $H \to R^{0}H$ corresponds to the transformation of~(1); the dual statement for $L_{0}H \to H$ is~\cite[(1.1)(d), p.~14]{AB}. The contravariant case is dual.
\end{proof}

In particular, a finitely presented functor is left-exact if and only if it is representable, and $H \mapsto \big(w(H), \blank\big)$ is a reflection of the category of finitely presented covariant functors onto its full subcategory of representable functors; dually for~$v$. If $\cat{C}$ has enough injectives, the last assertion of Lemma~\ref{L:defect-reflection} is in~\cite[Section~3.2]{Dec}, where it is shown, moreover, that $R^{i}H \cong \Ext^{i}_{\cat{C}}\big(w(H), \blank\big)$ for all~$i$~\cite[Proposition~3.9]{Dec}, as $H \to R^{0}H$ is an isomorphism on injectives. Dually, $R^{i}H \cong \Ext^{i}_{\cat{C}}\big(\blank, v(H)\big)$ in~(2) if $\cat{C}$ has enough projectives. Applied to the stable Hom functors of Sections~\ref{S:cov-left}--\ref{S:contra-left}, whose defects are computed in Remarks~\ref{R:defect}, \ref{R:defect-v}, \ref{R:defect-contra-right}, and~\ref{R:defect-contra-left}, this yields isomorphisms such as $R^{i}\big(\overline{B, G(\blank)}\big) \cong \Ext^{i}_{\cat{C}}\big(\overline{F}(B), \blank\big)$ in the situation of Theorem~\ref{T:rho} when $\cat{C}$ has enough injectives, and $R^{i}\big(\underline{F(\blank), C}\big) \cong \Ext^{i}_{\cat{B}}\big(\blank, \underline{G}(C)\big)$ in the situation of Theorem~\ref{T:lambda} when $\cat{B}$ has enough projectives; the contravariant cases are similar.

For the functors arising from stabilized adjunctions, Lemma~\ref{L:defect-reflection} yields a universal property of~$\rho_{B}$ that does not require enough injectives in~$\cat{C}$.

\begin{proposition}\label{P:rho-universal}
Let $B \in \cat{B}$. Every natural transformation from $\big(\overline{B, G(\blank)}\big)$ to a left-exact functor $L : \cat{C} \to \ab$ \revised{extends uniquely along}~$\rho_{B}$. Thus $\rho_{B}$ is the universal natural transformation from $\big(\overline{B, G(\blank)}\big)$ to a left-exact functor.
\end{proposition}

\begin{proof}
By Remark~\ref{R:defect}, $\big(\overline{B, G(\blank)}\big)$ is the cokernel of $\big(F(\iota), \blank\big) : \big(F(I), \blank\big) \to \big(F(B), \blank\big)$, its defect is the kernel $\overline{F}(B)$ of $F(\iota)$, and $\rho_{B}$ is induced by composition with the inclusion $s_{B} : \overline{F}(B) \to F(B)$. Thus $\rho_{B}$ is the natural transformation of Lemma~\ref{L:defect-reflection}(1).
\end{proof}

If $\cat{C}$ has enough injectives, then, by the last assertion of Lemma~\ref{L:defect-reflection}, Proposition~\ref{P:rho-universal} recovers the second assertion of Theorem~\ref{T:rho}.

The defect also yields a criterion for $\rho_{B}$ to be an isomorphism. Recall that a morphism~$u$ is called von Neumann regular if $uvu = u$ for some morphism~$v$ in the opposite direction.

\begin{proposition}\label{P:rho-iso-criterion}
Let $u : X \to Y$ be a morphism of an abelian category~$\cat{C}$, with kernel $s : K \to X$ and cokernel~$L$.
\begin{enumerate}
\item[\textup{(1)}] The natural transformation $\Cok(u, \blank) \to (K, \blank)$ induced by $(s, \blank)$, i.e., that of Lemma~\ref{L:defect-reflection}\textup{(1)}, is an isomorphism if and only if $u$ is von Neumann regular, i.e., if and only if $s$ and the inclusion of the image of~$u$ into~$Y$ are split monomorphisms.
\item[\textup{(2)}] Dually, the natural transformation $\Cok(\blank, u) \to (\blank, L)$ of Lemma~\ref{L:defect-reflection}\textup{(2)} is an isomorphism if and only if $u$ is von Neumann regular.
\item[\textup{(3)}] In particular, for $B \in \cat{B}$ and $\iota : B \to I$ as in~\eqref{D:d-d-Adj}, the comparison map $\rho_{B}$ is an isomorphism if and only if $F(\iota)$ is von Neumann regular, i.e., if and only if the inclusion $\overline{F}(B) \to F(B)$ and the inclusion of the image of $F(\iota)$ into $F(I)$ are split monomorphisms. This holds whether or not $\cat{C}$ has enough injectives.
\end{enumerate}
\end{proposition}

\begin{proof}
(1) Put $H := \Cok(u, \blank)$, let $\theta : H \to (K, \blank)$ be the transformation induced by $(s, \blank)$, and factor $u = jp$ with $p : X \to J$ an epimorphism and $j : J \to Y$ a monomorphism. \revised{With $c : Y \to L$ a cokernel of~$u$, the morphisms involved form the diagram
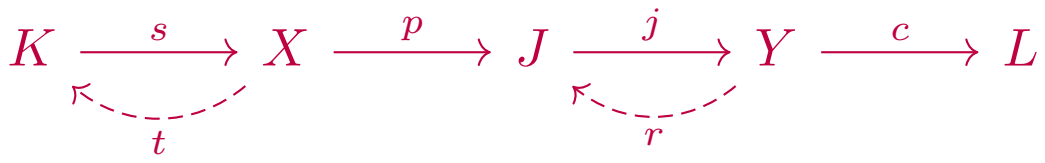
\[
\begin{tikzcd}[ampersand replacement=\&, column sep=3em]
K \arrow[r, "s"] \& X \arrow[r, "p"] \arrow[l, bend left=40, dashed, "t"] \& J \arrow[r, "j"] \& Y \arrow[r, "c"] \arrow[l, bend left=40, dashed, "r"] \& L
\end{tikzcd}
\]
with $u = jp$, in which the rows $K \to X \to J$ and $J \to Y \to L$ are short exact and the dashed arrows are the retractions $t$ of~$s$ and $r$ of~$j$ considered below.} If $\theta$ is an isomorphism, then surjectivity at $C = K$ shows that $\mathrm{id}_{K}$ \revised{extends along}~$s$, so that $s$ is a split monomorphism; and as $ps = 0$, injectivity at $C = J$ shows that $p = ru$ for some $r : Y \to J$, whence $rjp = p$ and, $p$ being an epimorphism, $rj = \mathrm{id}_{J}$. Conversely, suppose that $s$ and~$j$ have retractions $t$ and~$r$, respectively. Every $\chi : K \to C$ equals $(\chi t)s$, so $\theta_{C}$ is surjective. If $\varphi : X \to C$ satisfies $\varphi s = 0$, then $\varphi = \psi p$ for some $\psi : J \to C$, as $p$ is a cokernel of~$s$, and $\varphi = \psi r j p = (\psi r)u$; thus $\theta_{C}$ is injective. Finally, the two splitting conditions are equivalent to the regularity of~$u$: if they hold, then $v := s' (p s')^{-1} r$, where $s' : X' \to X$ is the inclusion of a complement of~$K$, satisfies $uvu = u$; conversely, if $uvu = u$, then $u(\mathrm{id}_{X} - vu) = 0$, so that $\mathrm{id}_{X} - vu = st'$ for some $t' : X \to K$, which is a retraction of~$s$ because $st's = s - vus = s$; and $pvj$ is a retraction of~$j$, because $j(pvj)p = uvu = jp$.

(2) Apply~(1) to~$u$, regarded as a morphism $Y \to X$ of the opposite category; its kernel there is the cokernel~$L$ of~$u$, and $u$ is von Neumann regular in~$\cat{C}$ if and only if it is so in $\cat{C}^{\mathrm{op}}$.

(3) By Remark~\ref{R:defect}, $\big(\overline{B, G(\blank)}\big)$ is the cokernel of $\big(F(\iota), \blank\big)$, and $\rho_{B}$ is induced by composition with the kernel $\overline{F}(B) \to F(B)$ of~$F(\iota)$. Thus $\rho_{B}$ is the transformation of~(1) for $u = F(\iota)$.
\end{proof}

Equivalently, $F(\iota)$ is isomorphic, in the category of morphisms of~$\cat{C}$, to a direct sum of morphisms of the forms $K \to 0$, $\mathrm{id}_{J}$, and $0 \to L$\revised{: in the notation of the proof of Proposition~\ref{P:rho-iso-criterion}, with $u = F(\iota)$, the morphisms $(t, p) : X \to K \oplus J$ and $(r, c) : Y \to J \oplus L$ are isomorphisms, under which $u$ becomes $\begin{psmallmatrix} 0 & 1_{J} \\ 0 & 0 \end{psmallmatrix} : K \oplus J \to J \oplus L$}; decompositions of this kind reappear in Proposition~\ref{P:tau-presentation} and Lemma~\ref{L:tau-minimal}. In particular, $F^{\sharp}$ is left adjoint to $\pi^{\cat{B}}G$ if and only if $F(\iota)$ is von Neumann regular for every~$B$, which is the case, for instance, when every object of~$\cat{C}$ is injective (Corollary~\ref{C:C consists of injectives}) or when $\cat{C}$ is a category of vector spaces. Indeed, if $F^{\sharp}$ is left adjoint to $\pi^{\cat{B}}G$ by some adjunction, then $\big(\overline{B, G(\blank)}\big)$ is representable and hence left-exact, so that its universal transformation to a left-exact functor, which is $\rho_{B}$ by Proposition~\ref{P:rho-universal}, is an isomorphism; the converse follows from Proposition~\ref{P:rho-iso-criterion}.

\begin{remark}\label{R:obstructions}
The failure of~$\rho_{B}$ to be an isomorphism can be measured explicitly. In the notation of the proof of Proposition~\ref{P:rho-iso-criterion}, let $L := \Cok u$. For every object~$C$, the kernel of $\rho_{B}C$ consists of the classes of morphisms $\psi p$ with $\psi : J \to C$, modulo those \revised{extending along}~$u$, and the cokernel of $\rho_{B}C$ is the cokernel of $(s, C)$. Hence
\[
\Ker \rho_{B}C \cong \Cok (j, C) \cong \Ker\big(\Ext^{1}_{\cat{C}}(L, C) \to \Ext^{1}_{\cat{C}}(Y, C)\big)
\]
and
\[
\Cok \rho_{B}C \cong \Cok (s, C) \cong \Ker\big(\Ext^{1}_{\cat{C}}(J, C) \to \Ext^{1}_{\cat{C}}(X, C)\big),
\]
by the long exact sequences for $0 \to J \to Y \to L \to 0$ and $0 \to K \to X \to J \to 0$. Thus the injectivity of~$\rho_{B}$ is governed by the sequence $0 \to J \to Y \to L \to 0$, and its surjectivity by the sequence $0 \to K \to X \to J \to 0$.
The first isomorphism for $\Ker \rho_{B}C$ expresses the description of the sub-stabilization of a finitely presented functor in~\cite[Proposition~6.1(3)]{MR-1}; see also~\cite[(4.2)]{Dec}.
\end{remark}

\begin{remark}\label{R:quot-functor-left-exact}
 Since $G \colon \cat{C} \to \cat{B}$ has a left adjoint, it is left-exact. If one now assumes that $\cat{C}$ has enough injectives and the quotient functor $\pi^{\cat{B}} : \cat{B} \to \overline{\cat{B}}$ is left-exact, i.e., takes kernels in~$\cat{B}$ to kernels in~$\overline{\cat{B}}$, then the functor $\big(\overline{B, G(\blank)}\big) = \overline{\cat{B}}\big(\pi^{\cat{B}}B, \pi^{\cat{B}}G(\blank)\big)$ is left-exact, and $\rho_{B}$ is an isomorphism by Theorem~\ref{T:rho}. However, a left-exact functor preserves monomorphisms, and if $\pi^{\cat{B}}$ preserves monomorphisms, then every object of~$\cat{B}$ is $\mathcal{F}$-injective (just apply $\pi^{\cat{B}}$ to an $\mathcal{F}$-injective container of the object). In that case both the domain and the codomain of $\rho_{B}$ are zero.
\end{remark}

\begin{example}\label{E:AR-modules}
 Let $\Bbbk$ be a commutative ring (for example, $\Z$) and $\Lambda$ a 
 $\Bbbk$-algebra. Let $\cat{B} := \LMod$ be the category of left $\Lambda$-modules and $\cat{C} := \Modk$. (Thus, if $\Bbbk$ is a field, then all objects of $\cat{C}$ are injective.) Assume that $\mathcal{F} = \Ext^{1}_{\cat{B}}(\blank, \blank)$. Choose a right 
 $\Lambda$-module $A$. Since $A$ is also a $\Bbbk \mhyphen \Lambda$-bimodule, we can set  
\[
F := A \otimes_{\Lambda} \blank : \LMod \lra \Modk
\]
and
\[
G := \Hom_{\Bbbk}(\prescript{}{\Bbbk}A_{\Lambda}, \blank) :  \Modk \lra \LMod.
\]
Choose an injective $\Bbbk$-module $J$ and set $D_{J} := \Hom_{\Bbbk} (\blank, J)$. By Theorem~\ref{T:rho}, for any $B \in \LMod$, we recover the binatural  isomorphism
\[
\rho_{B}J : (\overline{B, D_{J}A} ) \overset{\simeq}\lra D_{J} (A \ot B),
\] 
originally established in~\cite[Proposition 9.7]{MR-1} (see also~\cite[Section~11]{Dec}). Here $A \ot B$ denotes the value of the sub-stabilization of $A \otimes_{\Lambda} \blank$ at $B$. As was mentioned in~\cite{MR-1}, taking $A := \Tr X$ for a finitely presented left $\Lambda$-module $X$, we recover the original Auslander--Reiten formula:
\[
\rho_{B}J : (\overline{B, D_{J} \Tr X} ) \overset{\simeq} \lra 
D_{J} \Ext^{1}(X, B).
\]
\end{example}

\begin{example}
 Modify the previous example by setting $\mathcal{F} := \mathrm{Pext}^{1}_{\Lambda}(\blank, \blank)$, i.e.,~$\mathcal{F}$ is determined by the class of pure exact sequences. It is well known that $\mathcal{F}$ is indeed a sub-bifunctor of $\Ext^{1}(\blank, \blank)$ with enough relative injectives, namely, pure-injective modules. In this case, the codomain of $\rho_{B}$ is zero: tensoring a pure monomorphism with any module results in a monomorphism, and therefore the pure sub-stabilization of the tensor product is zero. When evaluated at an injective $\Bbbk$-module~$J$, the domain of~$\rho_{B}$ is zero as well, because $D_{J}A$ is pure-injective; in particular, if $\Bbbk$ is a field, both functors in the comparison transformation are zero. In general, however, the domain need not vanish: for $\Bbbk = \Lambda = A = \Z$, both adjoints are identity functors, and the identity of~$\Z$ does not factor through a pure-injective group.
\end{example}

\section{The quot-stabilization of a covariant right adjoint}\label{S:cov-right}

Since a right adjoint functor is left-exact, its sub-stabilization is zero. Thus we are led to examine the quot-stabilization (see the definition below) of such a functor.

Let $\cat{B}$ and $\cat{C}$ be abelian categories and $\mathcal{F}$ a sub-bifunctor of $\Ext^{1}_{\cat{C}}(\blank, \blank)$ having enough relative projectives. Let $\underline{\cat{C}}$ denote $\cat{C}$ modulo $\mathcal{F}$-projectives and $\pi_{\cat{C}} : \cat{C} \lra \underline{\cat{C}}$ be the quotient functor. The categories $\cat{C}$ and~$\underline{\cat{C}}$ have the same objects, but if $C \in \cat{C}$ is to be viewed as an object of $\underline{\cat{C}}$, we may sometimes use the notation~$\underline{C}$. Throughout this section, $\mathcal{F}$ is considered fixed and any mention of projectives in $\cat{C}$ is meant relative to~$\mathcal{F}$. On the other hand, projectives, derived functors, and stabilizations of functors defined on~$\cat{B}$ are the absolute ones.

Suppose that $F \dashv G$, where $F : \cat{B} \lra \cat{C}$ and $G : \cat{C} \lra \cat{B}$, is an adjoint pair of covariant functors. Recall~\cite[Definition (1.2)]{AB} that the quot-stabilization (formerly known as the projective stabilization)
$\underline{G}$ of $G$ is defined by the right-exact sequence
\[
L_{0}^{\mathcal{F}}G \lra G \lra \underline{G} \lra 0,
\]
where $L_{0}^{\mathcal{F}}G$ is the zeroth left $\mathcal{F}$-derived functor of~$G$, computed from resolutions by $\mathcal{F}$-projective objects that are spliced together from short exact sequences in~$\mathcal{F}$.\footnote{This definition applies to any additive functor on an abelian category whenever $L_{0}^{\mathcal{F}}G$ exists, regardless of whether the category has enough $\mathcal{F}$-projectives.} For $\mathcal{F} = \Ext^{1}_{\cat{C}}(\blank, \blank)$, this is the ordinary zeroth left-derived functor $L_{0}G$. When $\mathcal{F}$ has enough relative projectives, as assumed here, $\underline{G}$ is, equivalently, the largest quotient functor of $G$ vanishing on $\mathcal{F}$-projectives. Since $\cat{C}$ is assumed to have enough $\mathcal{F}$-projectives, the value $\underline{G}(C)$ for $C \in \cat{C}$ can also be computed, similarly to the absolute case, by the right-exact sequence 
\begin{equation}\label{D:comp-proj-stab}
G(P) \lra G(C) \lra  \underline{G}(C) \lra 0  
\end{equation}
obtained by applying $G$ to an admissible epimorphism $\sigma : P \lra C$, where $P \in \cat{C}$ is $\mathcal{F}$-projective.\footnote{The epimorphism $\sigma$ being admissible simply means that it is part of a short exact sequence from $\mathcal{F}$.} The following diagram of solid arrows  encodes our assumptions:
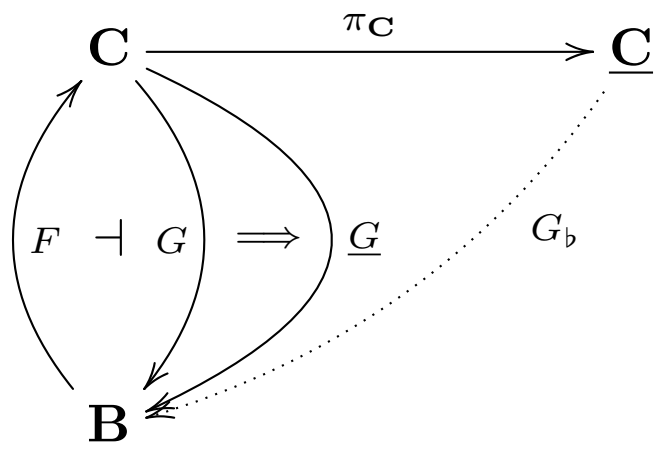
\[
\xymatrix@R-2pt
	{
	\cat{C} \ar[rrr]^{\pi_{\cat{C}}}   \ar@/^1.5pc/[dd]_{G}^{\, \,\Longrightarrow}
	\ar@/^3.5pc/[dd]^{\underline{G} \!\!\quad } 
	&
	&
	& \underline{\cat{C}} 
	\ar@{.>} @/^1pc/[ddlll]^>>>>>>>>>>>>>>>>>>{G_\flat}
\\
	 \dashv 
\\
	\cat{B}   \ar@/^1.5pc/[uu]_{F}
	}
\] 
Since $\underline{G}$ vanishes on $\mathcal{F}$-projectives, it extends in a unique way along $\pi_{\cat{C}}$ to a functor, denoted by $G_\flat$, making the rightmost triangle commute. Thus we have functors $\pi_{\cat{C}}F : \cat{B} \to \underline{\cat{C}}$ and $G_{\flat} : \underline{\cat{C}} \to \cat{B}$. They  are not necessarily adjoint, but for each $\underline{C} \in \underline{\cat{C}}$ and $B \in \cat{B}$, we shall construct a homomorphism of abelian groups 
\begin{equation}
\underline{\cat{C}}\big(\pi_{\cat{C}}F(B), \underline{C} \big) \lra 
\cat{B} \big(B, G_{\flat}(\underline{C}) \big)
\end{equation}
natural in $B$ and $\underline{C}$. As $\underline{C} = \pi_{\cat{C}}(C)$, we need to construct a homomorphism 
\[
\underline{\cat{C}}\big(\pi_{\cat{C}}F(B), \pi_{\cat{C}}(C) \big) \lra 
\cat{B} \big(B, G_{\flat}\pi_{\cat{C}}(C) \big).
\]
Morphisms in $\underline{\cat{C}}$ are just morphisms in $\cat{C}$ modulo projectives, and $G_\flat\pi_{\cat{C}} = \underline{G}$. Thus, in shortened notation, we need to construct a binatural homomorphism 
\[
\big(\underline{F(B), C}\big) \lra \big(B, \underline{G}(C)\big).
\]
Again, the reader should be cautioned that the underline on the left stands for $\Hom$ modulo projectives, whereas on the right it denotes the quot-stabilization of $G$. 

Applying $\big(F(B), \blank \big)$ to the $\mathcal{F}$-projective precover 
$\sigma : P \lra C$ and applying $(B, \blank)$ to~\eqref{D:comp-proj-stab}, we have a commutative diagram of solid arrows
\begin{equation}\label{D:b-b-Adj}
\begin{gathered}
\xymatrix
	{
	\big(F(B), P\big) \ar[r] \ar[d]^{\simeq}
	& \big(F(B), C\big) \ar[r] \ar[d]^{\simeq}
	& \big(\underline{F(B), C}\big) \ar[r] \ar@{.>}[d]^{\rho_{C}B}
	& 0
\\
	\big(B, G(P)\big) \ar[r]
	& \big(B, G(C)\big) \ar[r]
	& \big(B, \underline{G}(C)\big) \ar[r]
	& 0
	}
\end{gathered}
\end{equation}
where the top row is exact, and the bottom row is a complex. The universal property of cokernels yields a unique homomorphism $\rho_{C}B : \big(\underline{F(B), C}\big) \lra 
\big(B, \underline{G}(C)\big)$ making the right-hand square commute. Explicitly, if $\hat{g} : B \to G(C)$ denotes the morphism adjoint to $g : F(B) \to C$ and $q_{C} : G(C) \to \underline{G}(C)$ the canonical epimorphism, then $\rho_{C}B$ sends the class of~$g$ to $q_{C}\hat{g}$. This description shows that $\rho_{C}B$ does not depend on the choice of~$\sigma$ and that it is natural in $B$ and~$C$; in particular, we have a natural transformation 
\begin{equation}
\rho_{C} : \big(\underline{F(\blank), C}\big) \lra \big(\blank, \underline{G}(C)\big)
\end{equation}
between contravariant functors $\cat{B} \to \ab$.
\begin{theorem}\label{T:lambda}
For any $C \in \cat{C}$, 
\[
\rho_{C} : \big(\underline{F(\blank), C}\big) \lra \big(\blank, \underline{G}(C)\big)
\]
evaluates to an isomorphism on any projective object of $\cat{B}$. In particular, if $\cat{B}$ has enough projectives, then $\rho_{C}$ is the canonical natural transformation from $\big(\underline{F(\blank), C}\big)$ to its zeroth right-derived functor. In that case, 
\[
R^{0} \big(\underline{F(\blank), C}\big) \simeq \big(\blank, \underline{G}(C)\big)
\]
and $\Ker \rho_{C}$ is the sub-stabilization of the functor 
$\big(\underline{F(\blank), C}\big) : \cat{B} \to \ab$. 
\end{theorem}

\begin{proof}
 If $B$ is a projective object of $\cat{B}$, then the bottom row of the diagram~\eqref{D:b-b-Adj} turns into the exact sequence
 \[
 \big(B, G(P) \big) \lra \big(B, G(C) \big) \lra \big(B, \underline{G}(C) \big) \lra 0,
 \]
 which makes $\rho_{C}B$ an isomorphism. Together with the fact that  $\big(\blank, \underline{G}(C)\big)$ is left-exact, this yields the remaining assertions.
\end{proof}

In the absolute case, the first assertion of Theorem~\ref{T:lambda} is~\cite[Proposition~11.2]{Dec}.

\begin{corollary}\label{C:B consists of projectives}
 If every object of $\cat{B}$ is projective, then $\rho_{C}$ is an isomorphism for any 
 $C \in \cat{C}$ and  $G_{\flat} : \underline{\cat{C}} \lra \cat{B}$ is right adjoint to  
 $\pi_{\cat{C}}F : \cat{B} \lra \underline{\cat{C}}$.  \qed
\end{corollary}

\begin{remark}\label{R:defect-v}
 The diagram~\eqref{D:b-b-Adj} shows that the functor $\big(\underline{F(\blank), C}\big)$ is finitely presented, with presentation $\big(\blank, G(P)\big) \to \big(\blank, G(C)\big)$. The cokernel of the corresponding homomorphism $G(P) \to G(C)$  is, 
 by~\eqref{D:comp-proj-stab}, $\underline{G}(C)$. 
 Recall that, for any finitely presented contravariant functor $H$, the cokernel of the map between the representing objects is the defect $v(H)$ of~$H$ 
 (see Remark~\ref{R:defect}).  Thus, we have shown that 
 $v \big(\underline{F(\blank), C}\big) \simeq \underline{G}(C)$.\footnote{If $\cat{B}$ is the category of modules over a ring~$\Lambda$, then evaluating a presentation at~$\Lambda$ shows that $v(H) \simeq H(\Lambda)$ for any finitely presented contravariant functor~$H$. In particular, $\big(\underline{F(\Lambda), C}\big) \simeq \underline{G}(C)$, which also follows from Theorem~\ref{T:lambda}, as $\Lambda$ is projective.}
Notice that this argument does not require $\cat{B}$ to have enough projectives. Moreover, under the adjunction isomorphisms the presentation is the one induced by $G(\sigma)$, and, by the explicit description of~$\rho_{C}$ following~\eqref{D:b-b-Adj}, $\rho_{C}$ is induced by composition with the cokernel $q_{C} : G(C) \to \underline{G}(C)$ of~$G(\sigma)$. Thus $\rho_{C}$ is the natural transformation of Proposition~\ref{P:rho-iso-criterion}\textup{(2)} for $u = G(\sigma)$; see Proposition~\ref{P:rho-iso-criterion-dual} below.
\end{remark}

\begin{proposition}\label{P:rho-universal-dual}
Let $C \in \cat{C}$. Every natural transformation from $\big(\underline{F(\blank), C}\big)$ to a left-exact contravariant functor $L : \cat{B} \to \ab$ \revised{extends uniquely along}~$\rho_{C}$. Thus $\rho_{C}$ is the universal natural transformation from $\big(\underline{F(\blank), C}\big)$ to a left-exact contravariant functor.
\end{proposition}

\begin{proof}
By Remark~\ref{R:defect-v}, $\big(\underline{F(\blank), C}\big)$ is the cokernel of $\big(\blank, G(\sigma)\big) : \big(\blank, G(P)\big) \to \big(\blank, G(C)\big)$, its defect is the cokernel $\underline{G}(C)$ of $G(\sigma)$, and $\rho_{C}$ is induced by composition with $q_{C} : G(C) \to \underline{G}(C)$. Thus $\rho_{C}$ is the natural transformation of Lemma~\ref{L:defect-reflection}(2).
\end{proof}

The criterion of Proposition~\ref{P:rho-iso-criterion} has the following counterpart.

\begin{proposition}\label{P:rho-iso-criterion-dual}
Let $C \in \cat{C}$, and let $\sigma : P \to C$ be as in~\eqref{D:b-b-Adj}. Then $\rho_{C}$ is an isomorphism if and only if $G(\sigma)$ is von Neumann regular, i.e., if and only if the canonical epimorphism $q_{C} : G(C) \to \underline{G}(C)$ and the epimorphism from $G(P)$ onto the image of $G(\sigma)$ are split epimorphisms. This holds whether or not $\cat{B}$ has enough projectives.
\end{proposition}

\begin{proof}
By Remark~\ref{R:defect-v}, $\rho_{C}$ is the natural transformation of Proposition~\ref{P:rho-iso-criterion}\textup{(2)} for $u = G(\sigma)$, which gives the first assertion. For any morphism, the inclusion of its kernel is a split monomorphism if and only if the epimorphism onto its image is a split epimorphism, and the inclusion of its image is a split monomorphism if and only if the epimorphism onto its cokernel is a split epimorphism. As $\underline{G}(C)$ is the cokernel of $G(\sigma)$, the second assertion follows from Proposition~\ref{P:rho-iso-criterion}\textup{(1)}.
\end{proof}

In particular, $G_{\flat}$ is right adjoint to $\pi_{\cat{C}}F$ if and only if $G(\sigma)$ is von Neumann regular for every~$C$, which is the case, for instance, when every object of~$\cat{B}$ is projective (Corollary~\ref{C:B consists of projectives}). Indeed, if $G_{\flat}$ is right adjoint to $\pi_{\cat{C}}F$ by some adjunction, then $\big(\underline{F(\blank), C}\big)$ is representable and hence left-exact, so that its universal transformation to a left-exact contravariant functor, which is $\rho_{C}$ by Proposition~\ref{P:rho-universal-dual}, is an isomorphism; the converse follows from Proposition~\ref{P:rho-iso-criterion-dual}.

\begin{remark}\label{R:obstructions-dual}
The failure of~$\rho_{C}$ to be an isomorphism is measured dually to Remark~\ref{R:obstructions}. Let $K$ and~$J$ be the kernel and the image of $G(\sigma)$, and let $p : G(P) \to J$ be the epimorphism induced by $G(\sigma)$. For every $B \in \cat{B}$, the kernel of $\rho_{C}B$ consists of the classes of morphisms $B \to G(C)$ with values in~$J$, modulo those \revised{lifting against} $G(\sigma)$, and the cokernel of $\rho_{C}B$ is the cokernel of $(B, q_{C})$. Hence
\[
\Ker \rho_{C}B \cong \Cok (B, p) \cong \Ker\big(\Ext^{1}_{\cat{B}}(B, K) \to \Ext^{1}_{\cat{B}}(B, G(P))\big)
\]
and
\[
\Cok \rho_{C}B \cong \Cok (B, q_{C}) \cong \Ker\big(\Ext^{1}_{\cat{B}}(B, J) \to \Ext^{1}_{\cat{B}}(B, G(C))\big),
\]
by the long exact sequences for $0 \to K \to G(P) \to J \to 0$ and $0 \to J \to G(C) \to \underline{G}(C) \to 0$. Thus the injectivity of~$\rho_{C}$ is governed by the sequence $0 \to K \to G(P) \to J \to 0$, and its surjectivity by the sequence $0 \to J \to G(C) \to \underline{G}(C) \to 0$.
\end{remark}

\begin{remark}\label{R:quot-functor-right-exact}
 Since $F \colon \cat{B} \to \cat{C}$ has a right adjoint, it is right-exact. If one now assumes that $\cat{B}$ has enough projectives and the quotient functor $\pi_{\cat{C}} : \cat{C} \to \underline{\cat{C}}$ is right-exact, i.e., takes cokernels in~$\cat{C}$ to cokernels in~$\underline{\cat{C}}$, then the functor $\big(\underline{F(\blank), C}\big) = \underline{\cat{C}}\big(\pi_{\cat{C}}F(\blank), \pi_{\cat{C}}C\big)$ is left-exact, and $\rho_{C}$ is an isomorphism by Theorem~\ref{T:lambda}. However, a right-exact functor preserves epimorphisms, and if $\pi_{\cat{C}}$ preserves epimorphisms, then every object of~$\cat{C}$ is $\mathcal{F}$-projective (just apply $\pi_{\cat{C}}$ to an $\mathcal{F}$-projective precover of the object). In that case both the domain and the codomain of $\rho_{C}$ are zero.
\end{remark}

\section{The quot-stabilization of a contravariant right adjoint pair}\label{S:contra-right}
 
This section and the next one deal with contravariant functors. The stabilizations of such functors are defined the same way as in the covariant case: the sub-stabilization of a functor $F$ is the kernel of $F \to R^{0}F$, and the quot-stabilization of~$F$ is the cokernel of $L_{0}F \to F$. For a contravariant functor on $\cat{B}$, $R^0$ is computed from projective resolutions and $L_0$ from injective coresolutions; consequently, the sub-stabilization vanishes on projectives and the quot-stabilization on injectives. In the presence of a sub-bifunctor~$\mathcal{F}$ of $\Ext^{1}_{\cat{B}}(\blank, \blank)$, these derived functors are replaced, as in Sections~\ref{S:cov-left} and~\ref{S:cov-right}, by their relative versions $R^{0}_{\mathcal{F}}$ and~$L_{0}^{\mathcal{F}}$, computed from $\mathcal{F}$-projective resolutions and $\mathcal{F}$-injective coresolutions spliced together from short exact sequences in~$\mathcal{F}$; the resulting stabilizations vanish on $\mathcal{F}$-projectives and $\mathcal{F}$-injectives, respectively. Derived functors and stabilizations of functors defined on~$\cat{C}$ are the absolute ones.

\begin{remark}\label{R:dual-forms}
The main results of Sections~\ref{S:cov-right}--\ref{S:contra-left} are dual forms of Theorem~\ref{T:rho}:
\begin{itemize}
\item if $F \dashv G$ is a covariant adjoint pair as in Section~\ref{S:cov-right}, then $G^{\mathrm{op}} : \cat{C}^{\mathrm{op}} \to \cat{B}^{\mathrm{op}}$ is left adjoint to~$F^{\mathrm{op}}$, and Theorem~\ref{T:rho}, applied to this adjunction, yields Theorem~\ref{T:lambda};
\item a contravariant right adjoint pair, as in this section, amounts to a covariant adjunction in which $F : \cat{B} \to \cat{C}^{\mathrm{op}}$ is left adjoint to $G : \cat{C}^{\mathrm{op}} \to \cat{B}$, and Theorem~\ref{T:rho}, applied to it, yields Theorem~\ref{T:contra-right};
\item a contravariant left adjoint pair, as in Section~\ref{S:contra-left}, amounts to a covariant adjunction in which $F : \cat{B}^{\mathrm{op}} \to \cat{C}$ is left adjoint to $G : \cat{C} \to \cat{B}^{\mathrm{op}}$, and Theorem~\ref{T:rho}, applied to it, yields Theorem~\ref{T:contra-left}.
\end{itemize}
We nevertheless state the four results separately, as they are used in different situations.
The regularity criterion of Proposition~\ref{P:rho-iso-criterion} holds in each of the other three cases: the comparison maps of Theorems~\ref{T:lambda}, \ref{T:contra-right}, and~\ref{T:contra-left} are isomorphisms if and only if $G(\sigma)$, $F(\iota)$, and $F(\sigma)$, respectively, are von Neumann regular, where $\iota$ is an admissible monomorphism with $\mathcal{F}$-injective target and $\sigma$ an admissible epimorphism with $\mathcal{F}$-projective source; this is proved in Proposition~\ref{P:rho-iso-criterion-dual} and Remarks~\ref{R:defect-contra-right} and~\ref{R:defect-contra-left}. In each case, the computation of Remark~\ref{R:obstructions}, or of its dual, Remark~\ref{R:obstructions-dual}, describes the kernel and cokernel of the comparison map by extension groups.
Table~\ref{Tab:four} at the end of Section~\ref{S:contra-left} summarizes the four cases.
\end{remark}

Assume now that $F : \cat{B} \lra \cat{C}$ and $G : \cat{C} \lra \cat{B}$ form a contravariant right adjoint pair of functors between abelian categories, and 
$\mathcal{F}$ is a sub-bifunctor of $\Ext^{1}_{\cat{B}}(\blank, \blank)$ having enough relative injectives. Since right adjoints are left-exact, their sub-stabilizations are zero, and we are led to consider their quot-stabilizations $\underline{F}$ and~$\underline{G}$. Since $F$ and $G$ have identical properties as adjoints, it suffices to consider only one of them, say,~$F$. The symbol $\underline{F}$ is meaningful because we have assumed that $\cat{B}$ has enough relative injectives. Since the quot-stabilization $\underline{F}$ vanishes on injectives, its source category~$\cat{B}$ should be stabilized injectively. The following diagram of solid arrows encodes our assumptions:
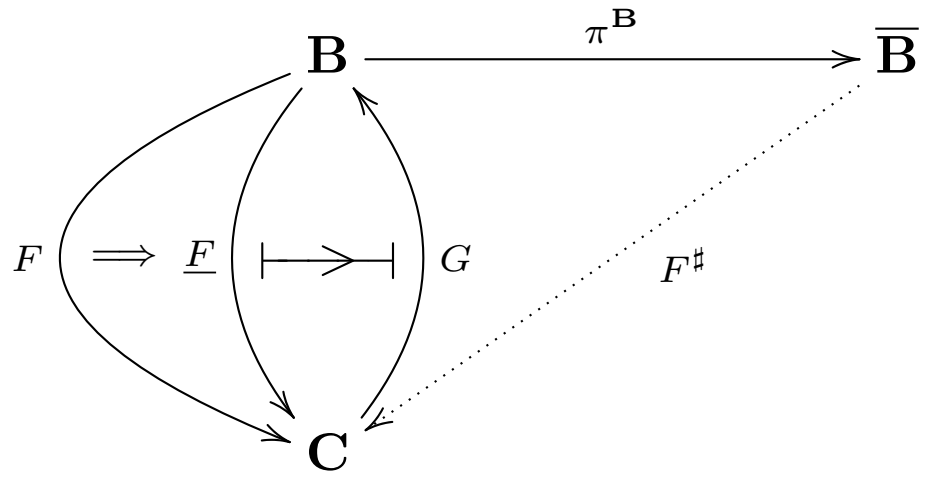
\[
\xymatrix
	{
	\cat{B} \ar[rrr]^{\pi^{\cat{B}}}  \ar@/_1.5pc/[dd]_{\underline{F}} 
	\ar@/_4.2pc/[dd]_{F}^{\,\, \Longrightarrow } 
	&
	&
	& \overline{\cat{B}} 
	\ar@{.>}[ddlll]^>>>>>>>>>>>>>>>>>>>>>>>{F^\sharp}
\\
	 \rcontradj 
\\
	\cat{C}  \ar@/_1.5pc/[uu]_{G} 
	}
\] 
where the symbol in the middle indicates that $F$ and $G$ form a contravariant right adjoint pair. The dotted arrow $F^{\sharp}$, extending $\underline{F}$ along $\pi^{\cat{B}}$, exists by the universal property of the latter.

\begin{example}
 Let $\Lambda$ be a ring. Then the functors 
 $(\blank, \prescript{}{\Lambda}\Lambda)$ and 
 $(\blank, \Lambda_{\Lambda})$ form a contravariant right adjoint pair. Their quot-stabilizations are just the corresponding quotients modulo injectives, 
 $(\overline{\blank, \prescript{}{\Lambda}\Lambda})$ and 
 $(\overline{\blank, \Lambda_{\Lambda}})$.
\end{example}

Let $\iota : B \to I$ be an admissible monomorphism with $\mathcal{F}$-injective~$I$, and let $q_{B} : F(B) \to \underline{F}(B)$ be the canonical epimorphism, i.e., the cokernel of $F(\iota) : F(I) \to F(B)$. For $C \in \cat{C}$, the comparison map $\rho_{B}C : \big(\overline{B, G(C)}\big) \to \big(C, \underline{F}(B)\big)$ sends the class of $f : B \to G(C)$ to $q_{B}\tilde{f}$, where $\tilde{f} : C \to F(B)$ corresponds to~$f$ under the adjunction. It is well defined: if $f$ factors through an $\mathcal{F}$-injective object, then it \revised{extends along}~$\iota$, say $f = g\iota$, and the naturality of the adjunction in~$B$ gives $\tilde{f} = F(\iota)\tilde{g}$, so that $q_{B}\tilde{f} = 0$. Clearly, $\rho_{B}C$ is natural in~$C$. \revised{In terms of the adjunction isomorphisms, $\rho_{B}C$ is the map induced on cokernels in the commutative diagram
\[
\begin{tikzcd}[ampersand replacement=\&, column sep=2.4em, row sep=2.4em]
\big(I, G(C)\big) \arrow[r] \arrow[d, "\cong"'] \& \big(B, G(C)\big) \arrow[r] \arrow[d, "\cong"'] \& \big(\overline{B, G(C)}\big) \arrow[r] \arrow[d, dashed, "\rho_{B}C"] \& 0 \\
\big(C, F(I)\big) \arrow[r, "{(C, F(\iota))}"'] \& \big(C, F(B)\big) \arrow[r, "{(C, q_{B})}"'] \& \big(C, \underline{F}(B)\big) \arrow[r] \& 0
\end{tikzcd}
\]
obtained by applying $\big(\blank, G(C)\big)$ to~$\iota$ and $(C, \blank)$ to the right-exact sequence $F(I) \to F(B) \to \underline{F}(B) \to 0$; its left-hand square commutes by the naturality of the adjunction in~$B$. The top row is exact, as morphisms from~$B$ to $\mathcal{F}$-injectives extend along~$\iota$, and the bottom row is a complex, which is exact if $C$ is projective. Hence $\rho_{B}C$ is an isomorphism for projective~$C$, and, as $\big(\blank, \underline{F}(B)\big)$ is left-exact, the argument of the proof of Theorem~\ref{T:rho} yields the following result.}

\begin{theorem}\label{T:contra-right}
For any $B \in \cat{B}$, 
\[
\rho_{B} : \big(\overline{B, G(\blank)}\big) \lra \big(\blank, \underline{F}(B)\big)
\]
evaluates to an isomorphism on any projective object of $\cat{C}$. In particular, if 
$\cat{C}$ has enough projectives, then $\rho_{B}$ is the canonical natural transformation from $\big(\overline{B, G(\blank)}\big)$ to its zeroth right-derived functor. In that case, 
\[
R^{0} \big(\overline{B, G(\blank)}\big) \simeq \big(\blank, \underline{F}(B)\big)
\]
and $\Ker \rho_{B}$ is the sub-stabilization of the functor 
$\big(\overline{B, G(\blank)}\big) : \cat{C} \to \ab$. \qed
\end{theorem}

\begin{remark}\label{R:defect-contra-right}
 Let $\iota : B \lra I$ be an admissible monomorphism with $\mathcal{F}$-injective~$I$. \revised{The diagram preceding Theorem~\ref{T:contra-right}} shows that the functor $\big(\overline{B, G(\blank)}\big)$ is finitely presented, with presentation $\big(\blank, F(I)\big) \to \big(\blank, F(B)\big)$ induced by $F(\iota) : F(I) \to F(B)$. If $B \overset{\iota}{\to} I \to I'$ is the beginning of an $\mathcal{F}$-injective coresolution, then $L_{0}^{\mathcal{F}}F(B)$ is the cokernel of $F(I') \to F(I)$, and its canonical map to $F(B)$ has the same image as $F(\iota)$; hence the cokernel of $F(\iota)$ is $\underline{F}(B)$. Thus, $v\big(\overline{B, G(\blank)}\big) \simeq \underline{F}(B)$ (see Remark~\ref{R:defect}). By its definition before Theorem~\ref{T:contra-right}, $\rho_{B}$ is induced by composition with the cokernel $q_{B}$ of $F(\iota)$, i.e., it is the natural transformation of Lemma~\ref{L:defect-reflection}\textup{(2)} for this presentation. Hence $\rho_{B}$ is the universal natural transformation from $\big(\overline{B, G(\blank)}\big)$ to a left-exact contravariant functor on~$\cat{C}$, and, by Proposition~\ref{P:rho-iso-criterion}\textup{(2)}, it is an isomorphism if and only if $F(\iota)$ is von Neumann regular.\footnote{If $\cat{C}$ is the category of modules over a ring~$\Lambda$, then evaluating a presentation at~$\Lambda$ shows that $v(H) \simeq H(\Lambda)$ for any finitely presented contravariant functor~$H$. In particular, $\big(\overline{B, G(\Lambda)}\big) \simeq \underline{F}(B)$, which also follows from Theorem~\ref{T:contra-right}, as $\Lambda$ is projective.} Notice that this argument does not require $\cat{C}$ to have enough projectives.
\end{remark}

\begin{remark}
To obtain the corresponding result for the quot-stabilization 
of~$G$ instead of that of $F$, one should interchange $\cat{B}$ and $\cat{C}$, $B$ and $C$, and $F$ and~$G$.
\end{remark}

\section{The sub-stabilization of a contravariant left adjoint pair}\label{S:contra-left}

Assume now that $F : \cat{B} \lra \cat{C}$ and $G : \cat{C} \lra \cat{B}$ form a contravariant left adjoint pair of functors between abelian categories, and 
$\mathcal{F}$ is a sub-bifunctor of $\Ext^{1}_{\cat{B}}(\blank, \blank)$ having enough relative projectives. Since left adjoints are right-exact, their quot-stabilizations are zero, and we turn our attention to their sub-stabilizations $\overline{F}$ and 
$\overline{G}$. Again, it suffices to consider only one of the functors, say,~$F$. The symbol $\overline{F}$ is meaningful because we have assumed that $\cat{B}$ has enough relative projectives. Since the sub-stabilization~$\overline{F}$ vanishes on projectives, its source category should be stabilized projectively. The following diagram of solid arrows encodes our assumptions:
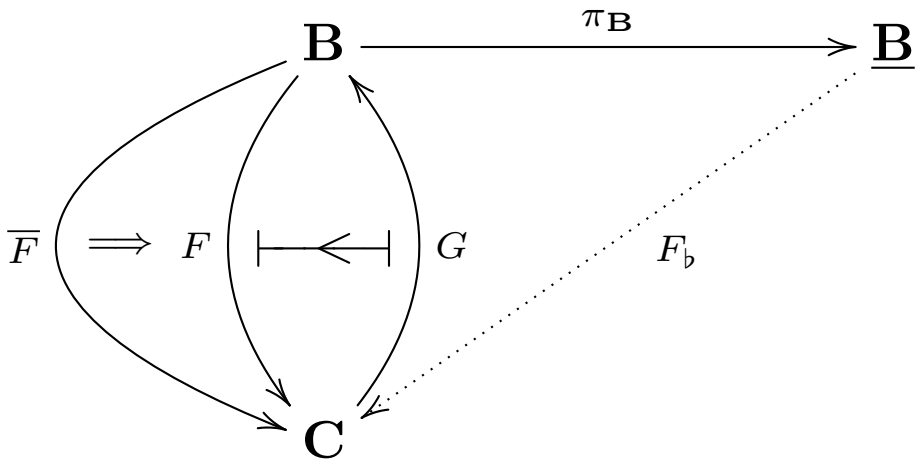
\[
\xymatrix
	{
	\cat{B} \ar[rrr]^{\pi_{\cat{B}}}  \ar@/_1.5pc/[dd]_{F} 
	\ar@/_4.2pc/[dd]_{\overline{F} }^{\,\, \Longrightarrow } 
	&
	&
	& \underline{\cat{B}} 
	\ar@{.>}[ddlll]^>>>>>>>>>>>>>>>>>>>>>>>{F_\flat}
\\
	 \lcontradj
\\
	\cat{C}  \ar@/_1.5pc/[uu]_{G} 
	}
\] 
where the symbol in the middle indicates that $F$ and $G$ form a contravariant left adjoint pair. Let $\sigma : P \to B$ be an admissible epimorphism with $\mathcal{F}$-projective~$P$, and let $s_{B} : \overline{F}(B) \to F(B)$ be the inclusion, i.e., the kernel of $F(\sigma) : F(B) \to F(P)$. For $C \in \cat{C}$, the comparison map $\rho_{B}C : \big(\underline{G(C), B}\big) \to \big(\overline{F}(B), C\big)$ sends the class of $g : G(C) \to B$ to $\tilde{g}s_{B}$, where $\tilde{g} : F(B) \to C$ corresponds to~$g$ under the adjunction. It is well defined: if $g$ factors through an $\mathcal{F}$-projective object, then it \revised{lifts against}~$\sigma$, say $g = \sigma h$, and the naturality of the adjunction in~$B$ gives $\tilde{g} = \tilde{h}F(\sigma)$, so that $\tilde{g}s_{B} = 0$. Clearly, $\rho_{B}C$ is natural in~$C$. \revised{In terms of the adjunction isomorphisms, $\rho_{B}C$ is the map induced on cokernels in the commutative diagram
\[
\begin{tikzcd}[ampersand replacement=\&, column sep=2.4em, row sep=2.4em]
\big(G(C), P\big) \arrow[r] \arrow[d, "\cong"'] \& \big(G(C), B\big) \arrow[r] \arrow[d, "\cong"'] \& \big(\underline{G(C), B}\big) \arrow[r] \arrow[d, dashed, "\rho_{B}C"] \& 0 \\
\big(F(P), C\big) \arrow[r, "{(F(\sigma), C)}"'] \& \big(F(B), C\big) \arrow[r, "{(s_{B}, C)}"'] \& \big(\overline{F}(B), C\big) \arrow[r] \& 0
\end{tikzcd}
\]
obtained by applying $\big(G(C), \blank\big)$ to~$\sigma$ and $(\blank, C)$ to the left-exact sequence $0 \to \overline{F}(B) \to F(B) \to F(P)$; its left-hand square commutes by the naturality of the adjunction in~$B$. The top row is exact, as morphisms from $\mathcal{F}$-projectives to~$B$ lift against~$\sigma$, and the bottom row is a complex, which is exact if $C$ is injective. Hence $\rho_{B}C$ is an isomorphism for injective~$C$, and, as $\big(\overline{F}(B), \blank\big)$ is left-exact, the argument of the proof of Theorem~\ref{T:rho} yields the following result.}

\begin{theorem}\label{T:contra-left}
For any $B \in \cat{B}$, 
\[
\rho_{B} : \big(\underline{G(\blank), B}\big) \lra \big(\overline{F}(B), \blank \big)
\]
evaluates to an isomorphism on any injective object of $\cat{C}$. In particular, if 
$\cat{C}$ has enough injectives, then $\rho_{B}$ is the canonical natural transformation from $\big(\underline{G(\blank), B}\big)$ to its zeroth right-derived functor. In that case, 
\[
R^{0} \big(\underline{G(\blank), B}\big) \simeq \big(\overline{F}(B), \blank \big)
\]
and $\Ker \rho_{B}$ is the sub-stabilization of the functor 
$\big(\underline{G(\blank), B}\big) : \cat{C} \to \ab$. \qed
\end{theorem}

\begin{remark}\label{R:defect-contra-left}
 Let $\sigma : P \lra B$ be an admissible epimorphism with $\mathcal{F}$-projective~$P$. \revised{The diagram preceding Theorem~\ref{T:contra-left}} shows that the functor $\big(\underline{G(\blank), B}\big)$ is finitely presented, with presentation $\big(F(P), \blank\big) \to \big(F(B), \blank\big)$ induced by $F(\sigma) : F(B) \to F(P)$. If $P' \to P \overset{\sigma}{\to} B$ is the end of an $\mathcal{F}$-projective resolution, then $R^{0}_{\mathcal{F}}F(B)$ is the kernel of $F(P) \to F(P')$, and the canonical map from $F(B)$ to it has the same kernel as $F(\sigma)$; hence the kernel of $F(\sigma)$ is $\overline{F}(B)$. Thus, $w\big(\underline{G(\blank), B}\big) \simeq \overline{F}(B)$ (see Remark~\ref{R:defect}). By its definition before Theorem~\ref{T:contra-left}, $\rho_{B}$ is induced by composition with the kernel $s_{B}$ of $F(\sigma)$, i.e., it is the natural transformation of Lemma~\ref{L:defect-reflection}\textup{(1)} for this presentation. Hence $\rho_{B}$ is the universal natural transformation from $\big(\underline{G(\blank), B}\big)$ to a left-exact functor on~$\cat{C}$, and, by Proposition~\ref{P:rho-iso-criterion}\textup{(1)}, it is an isomorphism if and only if $F(\sigma)$ is von Neumann regular. Notice that this argument does not require $\cat{C}$ to have enough injectives.
\end{remark}

\begin{remark}
To obtain the corresponding result for the sub-stabilization 
of~$G$ instead of that of $F$, one should interchange $\cat{B}$ and 
$\cat{C}$, $B$ and $C$, and $F$ and~$G$.
\end{remark}

The following result of M.~B.~Zvyagina~\cite[Theorem~2.5.1]{Z} shows that, unlike the theorems from the preceding sections, Theorem~\ref{T:contra-left} gives only a trivial statement for module categories: both the domain and the codomain of the comparison map are then zero.

\begin{theorem}
 A cocontinuous contravariant functor (i.e., a contravariant functor that sends limits to colimits) on the category of modules over a ring with values in abelian groups is zero. \qed
\end{theorem}

\begin{remark}
 Theorem~\ref{T:contra-left} gives a trivial result when both $\cat{B}$ and $\cat{C}$ are module categories. Indeed, a contravariant left adjoint is cocontinuous (viewed as a covariant functor $\cat{B}^{\mathrm{op}} \to \cat{C}$, it is a left adjoint). Composing~$F$ with the forgetful functor $\cat{C} \to \ab$, which preserves colimits and reflects zero objects, and applying Zvyagina's theorem, we see that $F = 0$. The adjunction isomorphism $\big(G(C), B\big) \simeq \big(F(B), C\big) = 0$ with $B := G(C)$ then shows that $G = 0$. Therefore, both the domain and the codomain of~$\rho_{B}$ are zero.
\end{remark}

The four cases are summarized in Table~\ref{Tab:four}.

\begin{table}[ht]
\centering
\footnotesize
\renewcommand{\arraystretch}{1.4}
\begin{tabular}{@{}l >{\raggedright\arraybackslash}p{2.45cm} l >{\raggedright\arraybackslash}p{1.45cm} l >{\raggedright\arraybackslash}p{1.6cm}@{}}
\hline
Thm. & Adjunction; $\mathcal{F}$ has enough & Comparison map $\rho$ & Isom.\ on & Defect & $\rho$ invertible iff \\
\hline
\ref{T:rho} & covariant left adjoint~$F$; rel.\ injectives in~$\cat{B}$ & $\big(\overline{B, G(\blank)}\big) \to \big(\overline{F}(B), \blank\big)$ & injectives of~$\cat{C}$ & $w = \overline{F}(B)$ & $F(\iota)$ von Neumann regular \\
\ref{T:lambda} & covariant right adjoint~$G$; rel.\ projectives in~$\cat{C}$ & $\big(\underline{F(\blank), C}\big) \to \big(\blank, \underline{G}(C)\big)$ & projectives of~$\cat{B}$ & $v = \underline{G}(C)$ & $G(\sigma)$ von Neumann regular \\
\ref{T:contra-right} & contravariant right adjoint pair; rel.\ injectives in~$\cat{B}$ & $\big(\overline{B, G(\blank)}\big) \to \big(\blank, \underline{F}(B)\big)$ & projectives of~$\cat{C}$ & $v = \underline{F}(B)$ & $F(\iota)$ von Neumann regular \\
\ref{T:contra-left} & contravariant left adjoint pair; rel.\ projectives in~$\cat{B}$ & $\big(\underline{G(\blank), B}\big) \to \big(\overline{F}(B), \blank\big)$ & injectives of~$\cat{C}$ & $w = \overline{F}(B)$ & $F(\sigma)$ von Neumann regular \\
\hline
\end{tabular}
\vspace{2ex}
\caption{The four stabilization theorems of Sections~\ref{S:cov-left}--\ref{S:contra-left}. Here $\iota : B \to I$ is an admissible monomorphism with $I$ $\mathcal{F}$-injective, and $\sigma : P \to C$ (second row) or $\sigma : P \to B$ (fourth row) is an admissible epimorphism with $P$ $\mathcal{F}$-projective. In each row, the stable Hom functor is finitely presented, and $\rho$ is its universal transformation to a left-exact functor, whose target is represented by the defect (Lemma~\ref{L:defect-reflection}, Propositions~\ref{P:rho-universal} and~\ref{P:rho-universal-dual}, and Remarks~\ref{R:defect-contra-right} and~\ref{R:defect-contra-left}). Moreover, $\rho$ is an isomorphism if and only if the morphism named in the last column is von Neumann regular (Propositions~\ref{P:rho-iso-criterion} and~\ref{P:rho-iso-criterion-dual}, and Remarks~\ref{R:defect-contra-right} and~\ref{R:defect-contra-left}).}
\label{Tab:four}
\end{table}

\section{Stabilizations of cokernels, and duality}\label{S:general}\label{SS:Ext-stab}

\revised{This section and the next three develop the results on abelian categories that are used in Part~II.}
\begin{itemize}
\item \revised{This section} shows that $\Ext^{1}(M, \blank)$ is the sub-stabilization of the cokernel of the natural transformation $(P_{0}, \blank) \to (P_{1}, \blank)$ induced by a projective presentation $P_{1} \to P_{0} \to M \to 0$, and dually for $\Ext^{1}(\blank, N)$; it also shows that stable Hom functors are quot-stabilizations of Hom functors, and it establishes a duality between sub- and quot-stabilizations.
\item Section~\ref{SS:HR} introduces the projectively trivial morphisms, which take the place of morphisms factoring through projectives when there are not enough projectives, and it proves a version of the Hilton--Rees theorem that does not require projectives.
\item Section~\ref{SS:AR-Grothendieck} constructs Auslander--Reiten translates from copresentations of representable functors in $\Bbbk$-linear Grothendieck categories (Theorem~\ref{T:AR-copresentation}). The first Auslander--Reiten formula is derived from Corollary~\ref{C:C consists of injectives} and Lemma~\ref{L:sub-stab-cokernel}, and the second from Lemma~\ref{L:sub-stab-Ext-dual} and the results of Section~\ref{SS:HR}. \revised{That section then treats coefficients, functoriality, and presentations by small projective objects.}
\item \revised{Section~\ref{S:AR-sequences} constructs almost split sequences, from projective presentations and, via reduced translates, from exact copresentations.}
\end{itemize}

\begin{figure}[ht]
\centering
\footnotesize
\begin{tikzcd}[column sep=0.8em, row sep=2.4em, cells={nodes={draw, rounded corners, inner sep=4pt}}]
\begin{tabular}{@{}c@{}}Sections~\ref{S:cov-left}--\ref{S:contra-left}\\ (Corollary~\ref{C:C consists of injectives})\end{tabular} \arrow[dr]
& \begin{tabular}{@{}c@{}}Section~\ref{SS:Ext-stab};\\ Lemmas~\ref{L:right-adjoint}, \ref{L:adjoint-cokernel}\end{tabular} \arrow[d]
& \begin{tabular}{@{}c@{}}Section~\ref{SS:HR}\\ (Hilton--Rees)\end{tabular} \arrow[dl] \arrow[d] \arrow[dd, start anchor=east, end anchor=east, bend left=90, looseness=1.5] \\
& \begin{tabular}{@{}c@{}}Theorem~\ref{T:AR-copresentation}\\ translates, both formulas\end{tabular} \arrow[dl] \arrow[d] \arrow[dr] & \begin{tabular}{@{}c@{}}\revised{Theorem~\ref{T:Krause-minimal-translate}, Corollary~\ref{C:Krause-minimal-almost-split}}\\ \revised{Krause's translate}\end{tabular} \\
\begin{tabular}{@{}c@{}}Theorems~\ref{T:AR-coefficients}, \ref{T:loc-coefficients}\\ coefficients\end{tabular} \arrow[dr]
& \begin{tabular}{@{}c@{}}Theorem~\ref{T:fully-faithful}\\ \revised{functoriality}\end{tabular} \arrow[d] \arrow[r]
& \begin{tabular}{@{}c@{}}Theorems~\ref{T:AR-Grothendieck}, \ref{T:AR-seq-Groth}, \ref{T:AR-seq-copres}\\ almost split sequences\end{tabular} \arrow[dl] \\
& \begin{tabular}{@{}c@{}}Part~II\\ (Sections~\ref{S:comodules}--\ref{S:bicomodules})\end{tabular} &
\end{tikzcd}
\caption{Main logical dependencies in Sections~\ref{S:general}--\ref{S:AR-sequences} and their use in Part~II; dependencies that follow by transitivity are not drawn. The first Auslander--Reiten formula of Theorem~\ref{T:AR-copresentation} rests on Corollary~\ref{C:C consists of injectives} and Lemma~\ref{L:sub-stab-cokernel} of Section~\ref{SS:Ext-stab}, and the second on Lemma~\ref{L:sub-stab-Ext-dual} of Section~\ref{SS:Ext-stab} and on Section~\ref{SS:HR}; Lemmas~\ref{L:right-adjoint} and~\ref{L:adjoint-cokernel} provide the adjoint functors used in both. Theorem~\ref{T:fully-faithful} also uses Theorem~\ref{T:HR}, \revised{and so does Theorem~\ref{T:loc-coefficients}, whose proof also uses Lemma~\ref{L:inj-radical}. Theorem~\ref{T:Krause-minimal-translate} and Corollary~\ref{C:Krause-minimal-almost-split} also rest on Krause's construction~\cite{Kr}}.}
\label{Fig:dependencies}
\end{figure}
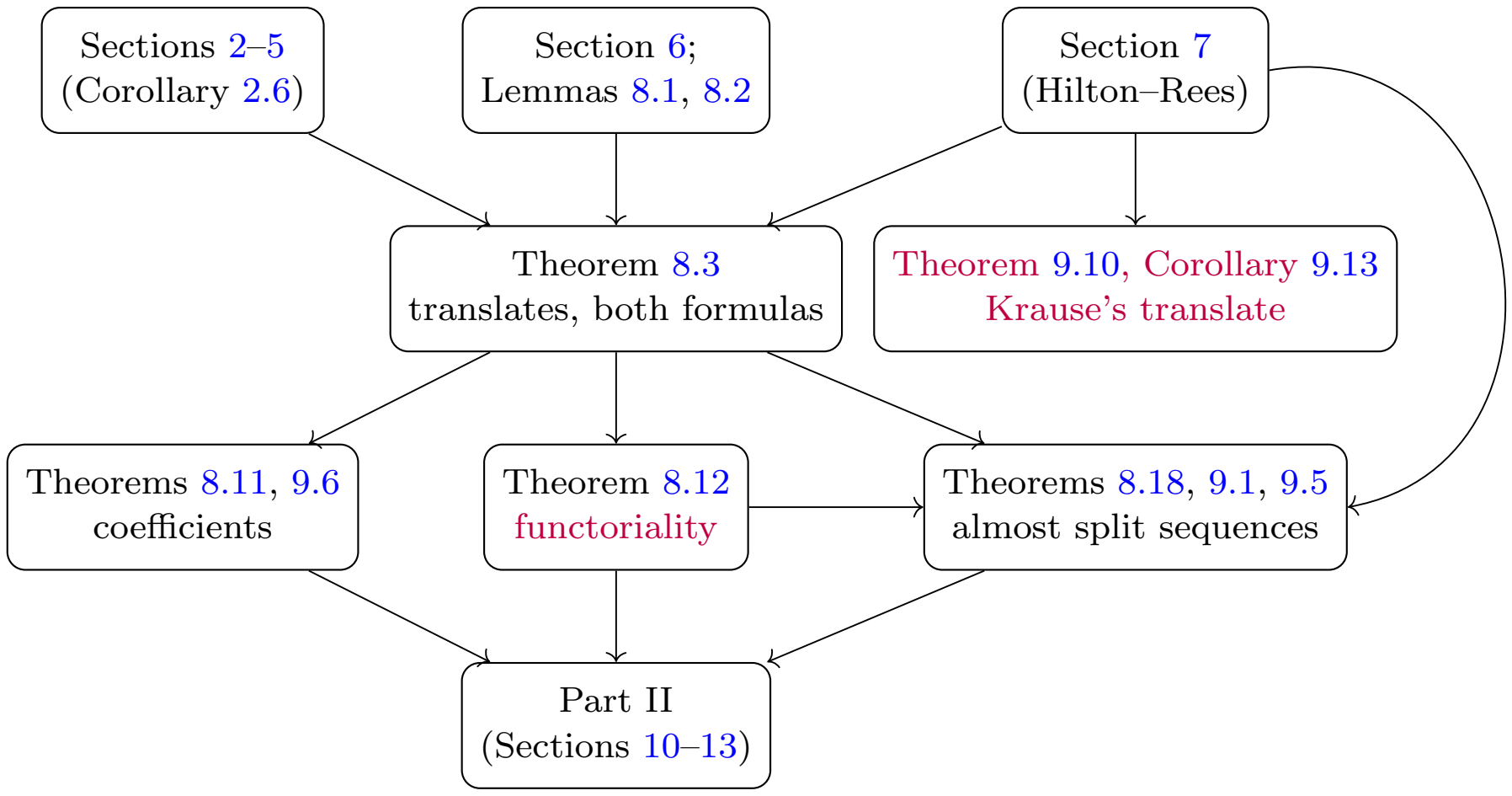

Figure~\ref{Fig:dependencies} shows the main dependencies among these results.

Throughout, we use the shortened notation $(X, Y)$ for $\cat{A}(X, Y)$.

\begin{lemma}\label{L:sub-stab-Ext}
Let $\cat{A}$ be an abelian category with enough injectives, and let
\[
P_{1} \overset{d}{\lra} P_{0} \overset{\pi}{\lra} M \lra 0
\]
be an exact sequence in $\cat{A}$ with $P_{0}$ and $P_{1}$ projective. Put $K := \Ker d$, and let $F_{M} : \cat{A} \to \ab$ be the cokernel of the natural transformation $(d, \blank) : (P_{0}, \blank) \to (P_{1}, \blank)$. Then there is an exact sequence
\[
0 \lra \Ext^{1}_{\cat{A}}(M, B) \overset{\alpha_{B}}{\lra} F_{M}(B) \overset{\beta_{B}}{\lra} (K, B),
\]
natural in $B \in \cat{A}$. Consequently, $\alpha$ identifies $\Ext^{1}_{\cat{A}}(M, \blank)$ with the sub-stabilization of~$F_{M}$; in particular, $\overline{F_{M}} \cong \Ext^{1}_{\cat{A}}(M, \blank)$.
\end{lemma}

\begin{proof}
Let $K_{0} := \Ker \pi$, and factor $d$ as $P_{1} \overset{p}{\lra} K_{0} \overset{j}{\lra} P_{0}$, where $j$ is the inclusion and $p$ is an epimorphism. Since $j$ is a monomorphism, $\Ker p = K$, and therefore $p$ is a cokernel of the inclusion $i : K \to P_{1}$.

Recall that $\Ext^{1}_{\cat{A}}(M, \blank)$ is the first right-derived functor of $(M, \blank)$. If $B \to I^{\bullet}$ is an injective resolution, applying $(\blank, I^{\bullet})$ to the short exact sequence $0 \to K_{0} \to P_{0} \to M \to 0$ yields a short exact sequence of complexes and hence a long exact sequence. Since $(P_{0}, \blank)$ is exact, $\Ext^{1}_{\cat{A}}(P_{0}, B) = 0$, and the connecting homomorphism induces an isomorphism from the cokernel of $(j, B) : (P_{0}, B) \to (K_{0}, B)$ onto $\Ext^{1}_{\cat{A}}(M, B)$, natural in~$B$.

As $p$ is a cokernel of~$i$, the homomorphism $(p, B) : (K_{0}, B) \to (P_{1}, B)$ is a monomorphism whose image consists of the morphisms $h : P_{1} \to B$ with $hi = 0$. Since $(d, B) = (p, B)(j, B)$, the monomorphism $(p, B)$ induces a monomorphism from the cokernel of $(j, B)$ to the cokernel $F_{M}(B)$ of $(d, B)$. Composing it with the inverse of the isomorphism of the preceding paragraph, we obtain the monomorphism~$\alpha_{B}$. Since $di = 0$, the homomorphism $(i, B) : (P_{1}, B) \to (K, B)$ vanishes on the image of $(d, B)$ and thus induces a homomorphism $\beta_{B} : F_{M}(B) \to (K, B)$. By the description of the image of $(p, B)$, we have $\Ker \beta_{B} = \Imr \alpha_{B}$. All the maps involved are natural in~$B$. \revised{The construction is summarized by the commutative diagram
\[
\begin{tikzcd}[ampersand replacement=\&, column sep=2.8em, row sep=2.4em]
(P_{0}, B) \arrow[r, "{(j, B)}"] \arrow[d, equal] \& (K_{0}, B) \arrow[r] \arrow[d, "{(p, B)}"] \& \Ext^{1}_{\cat{A}}(M, B) \arrow[r] \arrow[d, dashed, "\alpha_{B}"] \& 0 \\
(P_{0}, B) \arrow[r, "{(d, B)}"] \& (P_{1}, B) \arrow[r] \arrow[d, "{(i, B)}"] \& F_{M}(B) \arrow[r] \arrow[d, dashed, "\beta_{B}"] \& 0 \\
\& (K, B) \arrow[r, equal] \& (K, B) \&
\end{tikzcd}
\]
with exact rows, in which the middle column $0 \to (K_{0}, B) \to (P_{1}, B) \to (K, B)$ is exact, as $p$ is a cokernel of~$i$; the equality $\Ker \beta_{B} = \Imr \alpha_{B}$ follows by a diagram chase.}

Finally, recall that $\overline{F_{M}}$ is the largest subfunctor of $F_{M}$ vanishing on injectives. Since $\Ext^{1}_{\cat{A}}(M, \blank)$ vanishes on injectives, $\Imr \alpha \subseteq \overline{F_{M}}$. Conversely, let $B \in \cat{A}$, and choose a monomorphism $\iota : B \to I$ with $I$ injective. \revised{The exact sequences for $B$ and~$I$ form the commutative diagram
\[
\begin{tikzcd}[ampersand replacement=\&, column sep=2.6em, row sep=2.4em]
0 \arrow[r] \& \Ext^{1}_{\cat{A}}(M, B) \arrow[r, "\alpha_{B}"] \arrow[d] \& F_{M}(B) \arrow[r, "\beta_{B}"] \arrow[d, "F_{M}(\iota)"] \& (K, B) \arrow[d, "{(K, \iota)}"] \\
0 \arrow[r] \& \Ext^{1}_{\cat{A}}(M, I) \arrow[r, "\alpha_{I}"] \& F_{M}(I) \arrow[r, "\beta_{I}"] \& (K, I)
\end{tikzcd}
\]
with exact rows, in which $(K, \iota)$ is a monomorphism.} By naturality, $\beta_{I} \circ F_{M}(\iota) = (K, \iota) \circ \beta_{B}$. The homomorphism $F_{M}(\iota)$ maps $\overline{F_{M}}(B)$ into $\overline{F_{M}}(I) = 0$, so $(K, \iota) \circ \beta_{B}$ vanishes on $\overline{F_{M}}(B)$. As $(K, \iota)$ is a monomorphism, $\beta_{B}$ vanishes on $\overline{F_{M}}(B)$, i.e., $\overline{F_{M}}(B) \subseteq \Ker \beta_{B} = \Imr \alpha_{B}$.
\end{proof}

Lemma~\ref{L:sub-stab-Ext} can also be derived from the description of the sub-stabilization of a finitely presented functor of the form $\Cok(u, \blank)$, with $u : X \to Y$, as the kernel of $\Ext^{1}(\Cok u, \blank) \to \Ext^{1}(Y, \blank)$~\cite[Proposition~6.1(3)]{MR-1} (see also~\cite[(4.2)]{Dec} and Remark~\ref{R:obstructions}), applied to $u = d$, whose target is projective.

\begin{remark}\label{R:F_M-modules}
Let $\cat{A}$ be the category of left modules over a ring~$\Lambda$, and assume that $P_{0}$ and $P_{1}$ are finitely generated. Then $(P_{i}, \blank) \cong P_{i}^{*} \otimes_{\Lambda} \blank$, where $P_{i}^{*} := \Hom_{\Lambda}(P_{i}, \Lambda)$, and therefore $F_{M} \cong \Tr M \otimes_{\Lambda} \blank$, where $\Tr M$ is computed from the given presentation. In this case, Lemma~\ref{L:sub-stab-Ext} recovers the isomorphism $\Tr M \ot B \cong \Ext^{1}_{\Lambda}(M, B)$, which, combined with Theorem~\ref{T:rho}, yields the Auslander--Reiten formula. Thus $F_{M}$ may be viewed as a substitute for $\Tr M \otimes_{\Lambda} \blank$ in the absence of a tensor product.
\end{remark}

The following counterpart of Lemma~\ref{L:sub-stab-Ext} concerns contravariant functors. Recall that, for a contravariant functor, $R^{0}$ is computed from projective resolutions.

\begin{lemma}\label{L:sub-stab-Ext-dual}
Let $\cat{A}$ be an abelian category, and let
\[
0 \lra N \overset{\iota}{\lra} I^{0} \overset{e}{\lra} I^{1}
\]
be an exact sequence in $\cat{A}$ with $I^{0}$ and $I^{1}$ injective. Put $L := \Cok e$, and let $E_{N} : \cat{A} \to \ab$ be the contravariant functor given by the cokernel of the natural transformation $(\blank, e) : (\blank, I^{0}) \to (\blank, I^{1})$. Then there is an exact sequence
\[
0 \lra \Ext^{1}_{\cat{A}}(B, N) \overset{\alpha_{B}}{\lra} E_{N}(B) \overset{\beta_{B}}{\lra} (B, L),
\]
natural in $B \in \cat{A}$. If $\cat{A}$ has enough projectives, then $\alpha$ identifies $\Ext^{1}_{\cat{A}}(\blank, N)$ with the sub-stabilization of~$E_{N}$; in particular, $\overline{E_{N}} \cong \Ext^{1}_{\cat{A}}(\blank, N)$. Moreover, in that case, if $\sigma : P \to B$ is an epimorphism with $P$ projective, then $\overline{E_{N}}(B) = \Ker E_{N}(\sigma)$.
\end{lemma}

\begin{proof}
Let $C_{0} := \Cok \iota$, and factor $e$ as $I^{0} \overset{p}{\lra} C_{0} \overset{j}{\lra} I^{1}$, where $p$ is the canonical epimorphism and $j$ is a monomorphism. Since $p$ is an epimorphism, $\Cok j = L$, and therefore $j$ is a kernel of the canonical epimorphism $q : I^{1} \to L$.

The long exact sequence of Yoneda extension groups associated with the short exact sequence $0 \to N \to I^{0} \to C_{0} \to 0$, together with $\Ext^{1}_{\cat{A}}(B, I^{0}) = 0$, which holds as $I^{0}$ is injective, shows that the connecting homomorphism induces an isomorphism from the cokernel of $(B, p) : (B, I^{0}) \to (B, C_{0})$ onto $\Ext^{1}_{\cat{A}}(B, N)$, natural in~$B$.

As $j$ is a kernel of~$q$, the homomorphism $(B, j) : (B, C_{0}) \to (B, I^{1})$ is a monomorphism whose image consists of the morphisms $h : B \to I^{1}$ with $qh = 0$. Since $(B, e) = (B, j)(B, p)$, the monomorphism $(B, j)$ induces a monomorphism from the cokernel of $(B, p)$ to the cokernel $E_{N}(B)$ of $(B, e)$. Composing it with the inverse of the isomorphism of the preceding paragraph, we obtain the monomorphism~$\alpha_{B}$. Since $qe = 0$, the homomorphism $(B, q) : (B, I^{1}) \to (B, L)$ vanishes on the image of $(B, e)$ and thus induces a homomorphism $\beta_{B} : E_{N}(B) \to (B, L)$. By the description of the image of $(B, j)$, we have $\Ker \beta_{B} = \Imr \alpha_{B}$. All the maps involved are natural in~$B$. \revised{As in the proof of Lemma~\ref{L:sub-stab-Ext}, the construction is summarized by the commutative diagram
\[
\begin{tikzcd}[ampersand replacement=\&, column sep=2.8em, row sep=2.4em]
(B, I^{0}) \arrow[r, "{(B, p)}"] \arrow[d, equal] \& (B, C_{0}) \arrow[r] \arrow[d, "{(B, j)}"] \& \Ext^{1}_{\cat{A}}(B, N) \arrow[r] \arrow[d, dashed, "\alpha_{B}"] \& 0 \\
(B, I^{0}) \arrow[r, "{(B, e)}"] \& (B, I^{1}) \arrow[r] \arrow[d, "{(B, q)}"] \& E_{N}(B) \arrow[r] \arrow[d, dashed, "\beta_{B}"] \& 0 \\
\& (B, L) \arrow[r, equal] \& (B, L) \&
\end{tikzcd}
\]
with exact rows and exact middle column.}

Finally, let $\sigma : P \to B$ be an epimorphism with $P$ projective, and extend it to a projective presentation of~$B$. Then $R^{0}E_{N}(B)$ is a subobject of $E_{N}(P)$, and the canonical morphism $E_{N}(B) \to R^{0}E_{N}(B)$ is induced by $E_{N}(\sigma)$; hence $\overline{E_{N}}(B) = \Ker E_{N}(\sigma)$. \revised{The exact sequences for $B$ and~$P$ form the commutative diagram
\[
\begin{tikzcd}[ampersand replacement=\&, column sep=2.6em, row sep=2.4em]
0 \arrow[r] \& \Ext^{1}_{\cat{A}}(B, N) \arrow[r, "\alpha_{B}"] \arrow[d, "\sigma^{*}"'] \& E_{N}(B) \arrow[r, "\beta_{B}"] \arrow[d, "E_{N}(\sigma)"] \& (B, L) \arrow[d, "{(\sigma, L)}"] \\
0 \arrow[r] \& \Ext^{1}_{\cat{A}}(P, N) \arrow[r, "\alpha_{P}"] \& E_{N}(P) \arrow[r, "\beta_{P}"] \& (P, L)
\end{tikzcd}
\]
with exact rows, in which $(\sigma, L)$ is a monomorphism, as $\sigma$ is an epimorphism.} Since $\Ext^{1}_{\cat{A}}(P, N) = 0$, the naturality of~$\alpha$ yields $\Imr \alpha_{B} \subseteq \Ker E_{N}(\sigma)$. Conversely, let $\xi \in \Ker E_{N}(\sigma)$. By the naturality of~$\beta$, we have $\beta_{B}(\xi)\,\sigma = \beta_{P}\big(E_{N}(\sigma)(\xi)\big) = 0$, and since $\sigma$ is an epimorphism, $\beta_{B}(\xi) = 0$, i.e., $\xi \in \Imr \alpha_{B}$.
\end{proof}

Finally, we record an observation on the derived functors, and in particular the sub-stabilizations, of cokernels of exact functors.

\begin{lemma}\label{L:sub-stab-cokernel}
Let $\cat{A}$ be an abelian category with enough injectives, and let
\[
0 \lra K \lra F_{1} \lra F_{0} \lra F \lra 0
\]
be an exact sequence of additive functors $\cat{A} \to \ab$ with $F_{1}$ and~$F_{0}$ exact. Then $K$ is left-exact, $F$ is right-exact, and there is an exact sequence
\[
0 \lra R^{1}K \lra F \lra R^{0}F \lra R^{2}K \lra 0,
\]
in which the middle morphism is the canonical one; moreover, $R^{n}F \cong R^{n+2}K$ for $n \geq 1$. All these identifications are natural. In particular, $\overline{F} \cong R^{1}K$.
\end{lemma}

\begin{proof}
For a short exact sequence $0 \to B' \to B \to B'' \to 0$, the two-term complexes $F_{1}(X) \to F_{0}(X)$, for $X = B', B, B''$, form a short exact sequence of complexes, as $F_{1}$ and $F_{0}$ are exact. Its long exact homology sequence reads
\[
0 \to K(B') \to K(B) \to K(B'') \to F(B') \to F(B) \to F(B'') \to 0,
\]
which shows that $K$ is left-exact and $F$ is right-exact.

Let $Q$ be the image of the natural transformation $F_{1} \to F_{0}$, so that there are short exact sequences of functors $0 \to K \to F_{1} \to Q \to 0$ and $0 \to Q \to F_{0} \to F \to 0$. Evaluating them on an injective resolution yields short exact sequences of complexes, and hence long exact sequences of right-derived functors. As $F_{1}$ and~$F_{0}$ are exact, their right-derived functors vanish in positive degrees, and $R^{0}F_{j} = F_{j}$; moreover, $R^{0}K = K$, as $K$ is left-exact. The first sequence thus yields an exact sequence $0 \to K \to F_{1} \to R^{0}Q \to R^{1}K \to 0$ and isomorphisms $R^{n}Q \cong R^{n+1}K$ for $n \geq 1$; in particular, the canonical morphism $Q \to R^{0}Q$ is a monomorphism with cokernel $R^{1}K$. The second sequence yields an exact sequence $0 \to R^{0}Q \to F_{0} \to R^{0}F \to R^{1}Q \to 0$ and isomorphisms $R^{n}F \cong R^{n+1}Q \cong R^{n+2}K$ for $n \geq 1$. Let $J$ be the image of $F_{0} \to R^{0}F$. The canonical morphisms form a morphism from the short exact sequence $0 \to Q \to F_{0} \to F \to 0$ to the short exact sequence $0 \to R^{0}Q \to F_{0} \to J \to 0$ whose middle component is the identity\revised{:
\[
\begin{tikzcd}[ampersand replacement=\&, column sep=2.4em, row sep=2.4em]
0 \arrow[r] \& Q \arrow[r] \arrow[d] \& F_{0} \arrow[r] \arrow[d, equal] \& F \arrow[r] \arrow[d] \& 0 \\
0 \arrow[r] \& R^{0}Q \arrow[r] \& F_{0} \arrow[r] \& J \arrow[r] \& 0
\end{tikzcd}
\]} By the snake lemma, $F \to J$ is an epimorphism with kernel isomorphic to the cokernel of $Q \to R^{0}Q$, i.e., to $R^{1}K$. Hence the kernel of the canonical morphism $F \to R^{0}F$ is isomorphic to $R^{1}K$, and its cokernel is $R^{0}F/J \cong R^{1}Q \cong R^{2}K$. All these identifications are natural.
\end{proof}

Lemma~\ref{L:sub-stab-cokernel} can also be deduced from the right fundamental sequence of~$F$~\cite[Theorem~3.3]{Dec}, which is exact for right-exact functors and yields $R^{n}F \cong \overline{F} \circ \Sigma^{n+1}$ for $n \geq 1$~\cite[Corollary~3.4]{Dec}; the new input is the isomorphism $\overline{F} \cong R^{1}K$.

\begin{remark}\label{R:sub-stab-cokernel}
Applied to the exact sequence $0 \to (M, \blank) \to (P_{0}, \blank) \to (P_{1}, \blank) \to F_{M} \to 0$ of Lemma~\ref{L:sub-stab-Ext}, Lemma~\ref{L:sub-stab-cokernel} recovers the isomorphism $\overline{F_{M}} \cong \Ext^{1}_{\cat{A}}(M, \blank)$ and shows, moreover, that the cokernel of the canonical morphism $F_{M} \to R^{0}F_{M}$ is isomorphic to $\Ext^{2}_{\cat{A}}(M, \blank)$ and that $R^{n}F_{M} \cong \Ext^{n+2}_{\cat{A}}(M, \blank)$ for $n \geq 1$. By Lemma~\ref{L:defect-reflection}, $R^{0}F_{M} \cong (\Ker d, \blank)$, where $\Ker d$ is a second syzygy of~$M$. Thus, in any abelian category with enough injectives, there is an exact sequence
\[
0 \lra \Ext^{1}_{\cat{A}}(M, \blank) \lra F_{M} \lra (\Ker d, \blank) \lra \Ext^{2}_{\cat{A}}(M, \blank) \lra 0.
\]
For a finitely presented module~$M$, we have $F_{M} \cong \Tr M \otimes \blank$ (Remark~\ref{R:F_M-modules}) and $(\Tr M)^{*} \cong \Ker d$, and this is Auslander's exact sequence~\cite[Proposition~2.6(a)]{AB} for $A = \Tr M$; see also~\cite[Example~3.10]{Dec}. Thus the stabilization of~$F_{M}$ fits into a longer pattern relating the derived functors of~$F_{M}$ to those of $(M, \blank)$; for the cohom functor, see Remark~\ref{R:Cotor}.
\end{remark}

Stable Hom functors are themselves stabilizations, and duality exchanges the two kinds of stabilizations. Recall that, for a covariant functor, $L_{0}$ is computed from projective resolutions and $R^{0}$ from injective coresolutions, while for a contravariant functor it is the other way around.

\begin{lemma}\label{L:duality-stab}
Let $\cat{A}$ be a $\Bbbk$-linear abelian category, where $\Bbbk$ is a field, put $D := \Hom_{\Bbbk}(\blank, \Bbbk)$, and let $T : \cat{A} \to \Vect$ be a $\Bbbk$-linear covariant functor.
\begin{enumerate}
\item[\textup{(1)}] If $\cat{A}$ has enough projectives, then $R^{0}(DT) \cong D\,L_{0}T$ and $\overline{DT} \cong D\,\underline{T}$. Moreover, for every object~$X$, the stable functor $\big(\underline{X, \blank}\big)$, i.e., $(X, \blank)$ modulo the morphisms factoring through projective objects, is the quot-stabilization of $(X, \blank)$.
\item[\textup{(2)}] If $\cat{A}$ has enough injectives, then $L_{0}(DT) \cong D\,R^{0}T$ and $\underline{DT} \cong D\,\overline{T}$. Moreover, for every object~$X$, the stable functor $\big(\overline{\blank, X}\big)$, i.e., $(\blank, X)$ modulo the morphisms factoring through injective objects, is the quot-stabilization of the contravariant functor $(\blank, X)$.
\end{enumerate}
\end{lemma}

\begin{proof}
(1) Let $Q_{1} \to Q_{0} \overset{\sigma}{\lra} B \to 0$ be a projective presentation. Then $L_{0}T(B)$ is the cokernel of $T(Q_{1}) \to T(Q_{0})$, and $R^{0}(DT)(B)$ is the kernel of $DT(Q_{0}) \to DT(Q_{1})$, which is the dual of that cokernel, as $D$ is exact. Under this identification, the canonical morphism $DT \to R^{0}(DT)$ is the dual of the canonical morphism $L_{0}T \to T$, both being induced by~$\sigma$. Hence $\overline{DT}$, the kernel of the former, is the dual of $\underline{T}$, the cokernel of the latter. For $T = (X, \blank)$, the image of the canonical morphism $L_{0}T(B) \to (X, B)$ consists of the morphisms \revised{lifting against}~$\sigma$, which are those factoring through projective objects, as every morphism from a projective object to~$B$ \revised{lifts against}~$\sigma$. Hence $\underline{T}(B) = \big(\underline{X, B}\big)$.

(2) This is dual to~(1), with an injective coresolution $B \overset{\iota}{\lra} I^{0} \to I^{1}$ in place of the projective presentation.
\end{proof}

For modules, the last assertion of~(1) is~\cite[Example~6.5]{Dec}.

\section{Hilton--Rees completion and projectively trivial morphisms}\label{SS:HR}

Throughout this section, $\cat{A}$ is an abelian category. We assume that the Yoneda extension groups $\Ext^{1}_{\cat{A}}(X, Y)$ are sets, as is the case, for instance, if $\cat{A}$ has enough injectives or enough projectives.

\revised{\textbf{Pullbacks and pushouts of extensions.} For a class $\xi \in \Ext^{1}_{\cat{A}}(A, X)$ and morphisms $g : X \to Y$ and $f : B \to A$, we write $g_{*}\xi := \Ext^{1}_{\cat{A}}(A, g)(\xi)$ and $f^{*}\xi := \Ext^{1}_{\cat{A}}(f, X)(\xi)$; these classes are represented by the pushout along~$g$ and the pullback along~$f$ of an extension representing~$\xi$. We use the same letter for an extension and its class, which is zero if and only if the extension splits. The following three facts are standard (see~\cite[Chapter~III, Section~1]{MLH} and~\cite{Mi}); we recall them together with the diagrams that prove them, as they are used repeatedly below.}

\revised{Let $\xi : 0 \to K \overset{j}{\to} E \overset{p}{\to} A \to 0$ be exact, and let $f : B \to A$. Then $f^{*}\xi$ is represented by the top row of the commutative diagram
\begin{equation*}
\begin{tikzcd}[ampersand replacement=\&, column sep=2.2em, row sep=2em]
0 \arrow[r] \& K \arrow[r, "j'"] \arrow[d, equal] \& E \times_{A} B \arrow[r, "\mathrm{pr}_{B}"] \arrow[d, "\mathrm{pr}_{E}"'] \& B \arrow[r] \arrow[d, "f"] \& 0 \\
0 \arrow[r] \& K \arrow[r, "j"] \& E \arrow[r, "p"] \& A \arrow[r] \& 0
\end{tikzcd}
\tag{E1}
\end{equation*}
whose right-hand square is a pullback. This row splits if and only if $\mathrm{pr}_{B}$ has a section~$s$, and the sections of $\mathrm{pr}_{B}$ correspond to the lifts of~$f$ against~$p$, via $s \mapsto \mathrm{pr}_{E}\,s$. Thus $f$ lifts against~$p$ if and only if $f^{*}\xi = 0$. Dually, a morphism $g : K \to Y$ extends along~$j$ if and only if $g_{*}\xi = 0$.}

\revised{Next, let $\xi : 0 \to X \overset{j}{\to} E \overset{p}{\to} A \to 0$ and $\eta : 0 \to Y \overset{i}{\to} F \overset{q}{\to} B \to 0$ be exact, and suppose that the diagram
\begin{equation*}
\begin{tikzcd}[ampersand replacement=\&, column sep=2.2em, row sep=2em]
0 \arrow[r] \& X \arrow[r, "j"] \arrow[d, "g"'] \& E \arrow[r, "p"] \arrow[d, "h"] \& A \arrow[r] \arrow[d, "f"] \& 0 \\
0 \arrow[r] \& Y \arrow[r, "i"] \& F \arrow[r, "q"] \& B \arrow[r] \& 0
\end{tikzcd}
\tag{E2}
\end{equation*}
commutes, i.e., that $(g, h, f)$ is a morphism of extensions from~$\xi$ to~$\eta$. If $f = 1_{A}$, then $\eta = g_{*}\xi$: the morphisms $i$ and~$h$ induce a morphism from the pushout $Y \sqcup_{X} E$ to~$F$ that is compatible with the morphisms from~$Y$ and to~$A$, and it is an isomorphism by the five lemma. Dually, if $g = 1_{X}$, then $\xi = f^{*}\eta$.}

\revised{Finally, $f^{*}(g_{*}\xi) = g_{*}(f^{*}\xi)$ for $\xi \in \Ext^{1}_{\cat{A}}(A, X)$, $g : X \to Y$, and $f : B \to A$; that is, $\Ext^{1}_{\cat{A}}$ is a bifunctor. Let $\xi$ be represented by $0 \to X \overset{j}{\to} E \overset{p}{\to} A \to 0$, let $P := Y \sqcup_{X} E$, with canonical morphisms $\iota : Y \to P$ and $\mathrm{in}_{E} : E \to P$, and let $\bar p : P \to A$ be induced by $0$ and~$p$, so that $g_{*}\xi$ is represented by $0 \to Y \overset{\iota}{\to} P \overset{\bar p}{\to} A \to 0$. In the diagram
\begin{equation*}
\begin{tikzcd}[ampersand replacement=\&, row sep=2.4em, column sep=1.1em]
\& Y \arrow[rr, "\iota'"] \arrow[dd, equal] \& \& P \times_{A} B \arrow[rr, "\mathrm{pr}'_{B}"] \arrow[dd, "\mathrm{pr}_{P}" near start] \& \& B \arrow[dd, "f"] \\
X \arrow[ur, "g"] \arrow[rr, "j'" near end, crossing over] \& \& E \times_{A} B \arrow[ur, "h"] \arrow[rr, "\mathrm{pr}_{B}" near end, crossing over] \& \& B \arrow[ur, equal] \& \\
\& Y \arrow[rr, "\iota" near start] \& \& P \arrow[rr, "\bar p" near start] \& \& A \\
X \arrow[ur, "g"] \arrow[uu, equal, crossing over] \arrow[rr, "j"'] \& \& E \arrow[ur, "\mathrm{in}_{E}"'] \arrow[uu, leftarrow, "\mathrm{pr}_{E}" near end, crossing over] \arrow[rr, "p"'] \& \& A \arrow[ur, equal] \arrow[uu, leftarrow, "f" near end, crossing over] \&
\end{tikzcd}
\tag{E3}
\end{equation*}
the front and back faces are the pullback diagrams~(E1) defining $f^{*}\xi$ and $f^{*}(g_{*}\xi)$, the bottom face is the morphism of extensions $(g, \mathrm{in}_{E}, 1_{A})$ from~$\xi$ to $g_{*}\xi$, and $h$ is induced by $\mathrm{in}_{E}\,\mathrm{pr}_{E}$ and~$\mathrm{pr}_{B}$. Every square commutes; for the left-hand square of the top face, the two composites agree after composition with both projections of $P \times_{A} B$. Hence the top face is a morphism of extensions $(g, h, 1_{B})$ from $f^{*}\xi$ to $f^{*}(g_{*}\xi)$, and~(E2) yields $f^{*}(g_{*}\xi) = g_{*}(f^{*}\xi)$.}

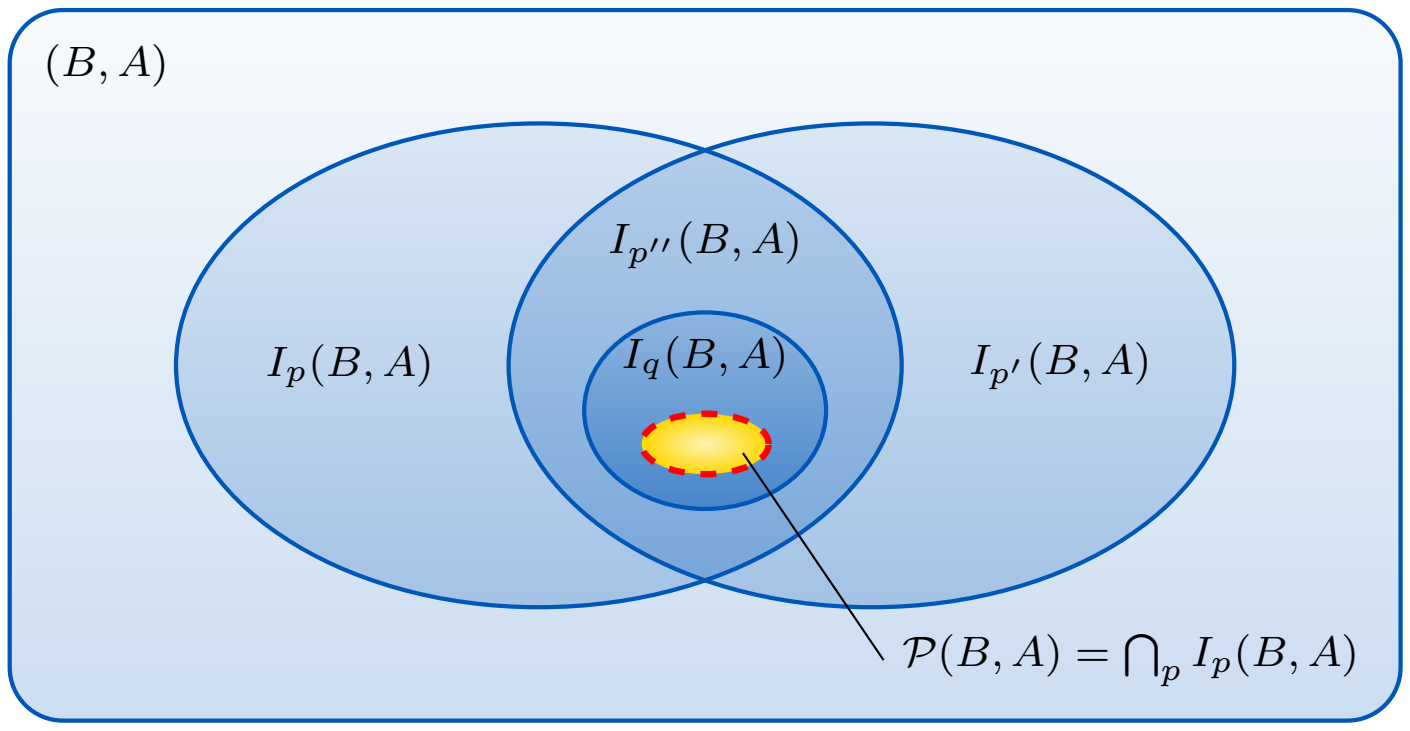
\begin{figure}[ht]
\centering
\begin{tikzpicture}[font=\footnotesize]
\shade[rounded corners=10pt, top color=uablue!3, bottom color=uablue!20, draw=uablue, thick] (-4.6,-2.35) rectangle (4.6,2.35);
\node[anchor=north west] at (-4.5,2.25) {$(B, A)$};
\shade[top color=uablue!14, bottom color=uablue!36] (-1.1,0) ellipse (2.4 and 1.6);
\shade[top color=uablue!14, bottom color=uablue!36] (1.1,0) ellipse (2.4 and 1.6);
\begin{scope}
\clip (-1.1,0) ellipse (2.4 and 1.6);
\shade[top color=uablue!28, bottom color=uablue!54] (1.1,0) ellipse (2.4 and 1.6);
\end{scope}
\draw[uablue, thick] (-1.1,0) ellipse (2.4 and 1.6);
\draw[uablue, thick] (1.1,0) ellipse (2.4 and 1.6);
\node at (-2.35,0) {$I_{p}(B, A)$};
\node at (2.35,0) {$I_{p'}(B, A)$};
\node at (0,0.8) {$I_{p''}(B, A)$};
\shade[top color=uablue!44, bottom color=uablue!72, draw=uablue, thick] (0,-0.3) ellipse (0.8 and 0.65);
\node at (0,0.05) {$I_{q}(B, A)$};
\shade[inner color=uayellow!30, outer color=uayellow, draw=red, very thick, dashed] (0,-0.52) ellipse (0.42 and 0.2);
\node[anchor=east] (P) at (4.45,-1.95) {$\mathcal{P}(B, A) = \bigcap_{p} I_{p}(B, A)$};
\draw[thin] (0.25,-0.58) -- (P.west);
\end{tikzpicture}
\revised{\caption[The family $\mathcal{I}(B, A)$]{A schematic picture of the set $\mathcal{I}(B, A)$ of subgroups of $(B, A)$. The intersection of any two members $I_{p}(B, A)$ and $I_{p'}(B, A)$ is again a member, namely $I_{p''}(B, A)$, where $p''$ is the projection onto~$A$ of the pullback of $p$ and~$p'$; the inner oval stands for a further member $I_{q}(B, A)$. In general, $\mathcal{I}(B, A)$ is not a chain: in Oort's example (Remark~\ref{R:HR-profinite}), it contains $2\Z$ and $3\Z$. The intersection of all members is $\mathcal{P}(B, A)$; its boundary is dashed because $\mathcal{P}(B, A)$ need not be a member, and the Hilton--Rees limit is attained at $(B, A)$ precisely when it is one.\label{Fig:HR-subgroups}}}
\end{figure}

Let $A$ and~$B$ be objects of~$\cat{A}$. For an epimorphism $p : E \to A$, put
\[
I_{p}(B, A) := \Imr\big((B, p) : (B, E) \to (B, A)\big).
\]
If $p' = pu$ for some morphism $u : E' \to E$, we say that $p'$ refines~$p$; then $I_{p'}(B, A) \subseteq I_{p}(B, A)$. Any two epimorphisms \revised{$p$ and~$p'$} onto~$A$ have a common refinement, namely the projection \revised{$p''$} of their pullback onto~$A$\revised{, and $I_{p''}(B, A) = I_{p}(B, A) \cap I_{p'}(B, A)$, as a pair of lifts of a morphism against $p$ and~$p'$ amounts to one lift against~$p''$}. Hence the subgroups $I_{p}(B, A)$ form a \revised{set $\mathcal{I}(B, A)$ of subgroups of $(B, A)$ that is closed under finite intersections and, in particular, downward directed (see Figure~\ref{Fig:HR-subgroups})}. The intersection
\[
\mathcal{P}(B, A) := \bigcap_{p} I_{p}(B, A)
\]
consists of the morphisms $f : B \to A$ that \revised{lift against} every epimorphism onto~$A$; we call such morphisms \emph{projectively trivial}, and we put
\[
\big(\underline{B, A}\big) := (B, A)/\mathcal{P}(B, A) \quad\text{and}\quad \underline{\End}_{\cat{A}}(A) := \big(\underline{A, A}\big).
\]
\revised{In the statements of the principal results, we also write $\underline{\Hom}_{\cat{A}}(B, A) := \big(\underline{B, A}\big)$ and $\overline{\Hom}_{\cat{A}}(B, A) := \big(\overline{B, A}\big)$, and, for the completion in Theorem~\ref{T:HR}, $\widehat{\underline{\Hom}}_{\cat{A}}(B, A)$. The groups $\underline{\Hom}_{\cat{A}}(M, B)$, $\widehat{\underline{\Hom}}_{\cat{A}}(M, B)$, and $D_{\mathrm{cont}}\underline{\Hom}_{\cat{A}}(M, B)$ of Section~\ref{SS:AR-Grothendieck} must be kept apart.} These groups replace morphisms modulo projectives in the absence of projectives, and the notation is consistent with the usual one by part~(4) of the following lemma; projectively trivial morphisms and the corresponding stable categories are also considered in~\cite{Kr} and~\cite[Section~1.5]{LL}, and in the references there.

\begin{lemma}\label{L:proj-trivial}
\begin{enumerate}
\item[\textup{(1)}] The projectively trivial morphisms form a two-sided ideal~$\mathcal{P}$ of~$\cat{A}$. Thus $\cat{A}/\mathcal{P}$ is an additive category with the same objects as~$\cat{A}$ and with groups of morphisms $\big(\underline{B, A}\big)$.
\item[\textup{(2)}] A morphism $f : B \to A$ is projectively trivial if and only if $\Ext^{1}_{\cat{A}}(f, \blank) = 0$. Consequently, each functor $\Ext^{1}_{\cat{A}}(\blank, Y)$ factors through $\cat{A}/\mathcal{P}$.
\item[\textup{(3)}] An object is isomorphic to zero in $\cat{A}/\mathcal{P}$ if and only if it is projective.
\item[\textup{(4)}] If there is an epimorphism $\sigma : P \to A$ with $P$ projective, then $I_{\sigma}(B, A)$ is the smallest element of $\mathcal{I}(B, A)$, and $\mathcal{P}(B, A)$ consists of the morphisms factoring through projective objects. In particular, if $\cat{A}$ has enough projectives, then $\cat{A}/\mathcal{P}$ is the usual stable category of~$\cat{A}$ modulo projectives.
\end{enumerate}
\end{lemma}

\begin{proof}
(1) Each $\mathcal{P}(B, A)$ is a subgroup, being an intersection of subgroups. Let $f \in \mathcal{P}(B, A)$. For $g : C \to B$, the composite $fg$ \revised{lifts against every epimorphism against which~$f$ lifts}. For $h : A \to A'$ and an epimorphism $p' : E' \to A'$, let $q : E' \times_{A'} A \to A$ be the pullback of~$p'$ along~$h$, which is an epimorphism, and let $h' : E' \times_{A'} A \to E'$ be the other projection. Then $f = qz$ for some~$z$, and $hf = hqz = p'h'z$\revised{, as the commutative diagram
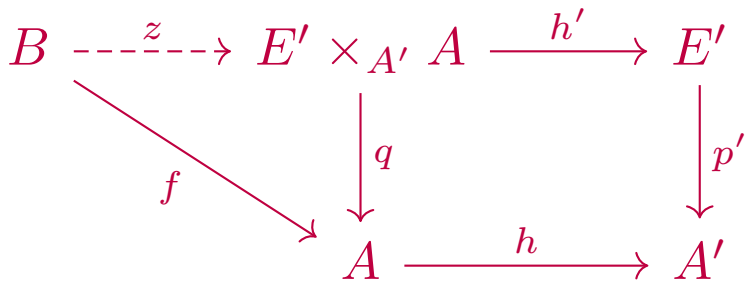
\[
\begin{tikzcd}[ampersand replacement=\&, column sep=3em, row sep=2.4em]
B \arrow[r, dashed, "z"] \arrow[dr, "f"'] \& E' \times_{A'} A \arrow[r, "h'"] \arrow[d, "q"] \& E' \arrow[d, "p'"] \\
\& A \arrow[r, "h"] \& A'
\end{tikzcd}
\]
shows}. Thus $hf \in \mathcal{P}(B, A')$.

(2) A morphism~$f$ \revised{lifts against} an epimorphism~$p$ with kernel~$K$ if and only if the pullback along~$f$ of the extension $0 \to K \to E \overset{p}{\to} A \to 0$ splits\revised{, by~(E1)}, and every extension of~$A$ arises in this way. Hence $f$ is projectively trivial if and only if $\Ext^{1}_{\cat{A}}(f, \blank) = 0$.

(3) An object~$A$ is isomorphic to zero in $\cat{A}/\mathcal{P}$ if and only if $1_{A}$ is projectively trivial, i.e., by~(2), if and only if $\Ext^{1}_{\cat{A}}(A, \blank) = 0$, i.e., if and only if every epimorphism onto~$A$ splits. \revised{The last condition holds if and only if $A$ is projective. One implication is clear. Conversely, suppose that every epimorphism onto~$A$ splits, and let $q : X \to Y$ be an epimorphism and $f : A \to Y$ a morphism. Form the pullback
\[
\begin{tikzcd}[ampersand replacement=\&, column sep=3em, row sep=2.4em]
A \arrow[r, dashed, "s"] \arrow[dr, "1_{A}"'] \& X \times_{Y} A \arrow[r, "\mathrm{pr}_{X}"] \arrow[d, "\mathrm{pr}_{A}"] \& X \arrow[d, "q"] \\
\& A \arrow[r, "f"] \& Y
\end{tikzcd}
\]
In an abelian category, a pullback of an epimorphism is an epimorphism, so $\mathrm{pr}_{A}$ is an epimorphism onto~$A$ and has a section~$s$. Then $g := \mathrm{pr}_{X}\,s$ satisfies $qg = q\,\mathrm{pr}_{X}\,s = f\,\mathrm{pr}_{A}\,s = f$, i.e., $f$ lifts against~$q$. Thus $A$ is projective.}

(4) \revised{Since} $P$ is projective, \revised{the epimorphism}~$\sigma$ \revised{lifts against} every epimorphism onto~$A$, so that $I_{\sigma}(B, A) \subseteq I_{p}(B, A)$ for every~$p$, and $\mathcal{P}(B, A) = I_{\sigma}(B, A)$. A morphism factoring through a projective object \revised{lifts against}~$\sigma$, and conversely.
\end{proof}

The subgroups $I_{p}(B, A)$ form a basis of neighborhoods of zero for a linear topology on $(B, A)$, which we call the \emph{Hilton--Rees topology}, and we equip $\big(\underline{B, A}\big)$ with the quotient topology\revised{, which is Hausdorff, as the intersection of the subgroups $I_{p}(B, A)$ is $\mathcal{P}(B, A)$}. We say that the Hilton--Rees limit is \emph{attained} at $(B, A)$ if $\mathcal{I}(B, A)$ has a smallest element, necessarily $\mathcal{P}(B, A)$, i.e., if the topology on $\big(\underline{B, A}\big)$ is discrete. If $\cat{A}$ is $\Bbbk$-linear and $V$ is a linearly topologized vector space, we write $D_{\mathrm{cont}}V$ for the space of continuous linear forms on~$V$, $\Bbbk$ being discrete, i.e., of the linear forms vanishing on some open subspace; thus $D_{\mathrm{cont}}V = DV$ if $V$ is discrete.

\begin{theorem}[\revised{Hilton--Rees completion theorem}]\label{T:HR}
For any objects $A$ and~$B$ of~$\cat{A}$, there is an isomorphism
\[
\mathrm{Nat}\big(\Ext^{1}_{\cat{A}}(A, \blank), \Ext^{1}_{\cat{A}}(B, \blank)\big) \cong \revised{\widehat{\underline{\Hom}}_{\cat{A}}(B, A) :=} \varprojlim_{I \in \mathcal{I}(B, A)} (B, A)/I,
\]
under which, for every morphism $f : B \to A$, the transformation $\Ext^{1}_{\cat{A}}(f, \blank)$ corresponds to the image of~$f$. In particular, the homomorphism from $(B, A)$ to the left-hand side given by $f \mapsto \Ext^{1}_{\cat{A}}(f, \blank)$ has kernel $\mathcal{P}(B, A)$, and it is surjective if $\mathcal{I}(B, A)$ has a smallest element. The latter holds if \revised{$\Ext^{1}_{\cat{A}}(A, \blank)$ is finitely generated, for instance, if} there is an epimorphism from a projective object onto~$A$, which yields the Hilton--Rees theorem~\cite{HR} (see also~\cite{M}), or if \revised{$\big(\underline{B, A}\big)$ is an Artinian module over $\End_{\cat{A}}(B)$, for instance, if $(B, A)$ is finite or, when $\cat{A}$ is $\Bbbk$-linear, finite-dimensional (Proposition~\ref{P:attained})}. It also holds under the hypotheses of Proposition~\ref{P:smallest-element} below, for instance, for comodules, whenever $B$ is finite-dimensional (Lemma~\ref{L:proj-trivial-epi}).
\end{theorem}

\begin{proof}
For an epimorphism $p : E \to A$ with kernel~$K$, let $\xi_{p} \in \Ext^{1}_{\cat{A}}(A, K)$ be the class of the extension $0 \to K \to E \overset{p}{\to} A \to 0$, and let $D_{p} \subseteq \Ext^{1}_{\cat{A}}(A, \blank)$ be the image of the connecting natural transformation $(K, \blank) \to \Ext^{1}_{\cat{A}}(A, \blank)$, $g \mapsto g_{*}\xi_{p}$. As the sequence $(E, \blank) \to (K, \blank) \to \Ext^{1}_{\cat{A}}(A, \blank)$ is exact, $D_{p}$ is the cokernel of $(E, \blank) \to (K, \blank)$. By the Yoneda lemma, a natural transformation $\varphi : D_{p} \to \Ext^{1}_{\cat{A}}(B, \blank)$ is determined by the element $\varphi(\xi_{p}) \in \Ext^{1}_{\cat{A}}(B, K)$, which can be any element of the kernel of $\Ext^{1}_{\cat{A}}(B, K) \to \Ext^{1}_{\cat{A}}(B, E)$. By the exact sequence
\[
(B, E) \overset{(B, p)}{\lra} (B, A) \lra \Ext^{1}_{\cat{A}}(B, K) \lra \Ext^{1}_{\cat{A}}(B, E),
\]
this kernel is the image of the connecting homomorphism $f \mapsto f^{*}\xi_{p}$, which induces an isomorphism from $(B, A)/I_{p}(B, A)$ onto it. Thus $\mathrm{Nat}\big(D_{p}, \Ext^{1}_{\cat{A}}(B, \blank)\big) \cong (B, A)/I_{p}(B, A)$, where the class of~$f$ corresponds to the restriction of $\Ext^{1}_{\cat{A}}(f, \blank)$ to~$D_{p}$, since $\Ext^{1}_{\cat{A}}(f, \blank)(\xi_{p}) = f^{*}\xi_{p}$.

If $p' = pu$ refines~$p$, then $u$ induces a morphism $v : K' \to K$ between the kernels, and $\xi_{p} = v_{*}\xi_{p'}$\revised{ by~(E2), applied to the morphism of extensions $(v, u, 1_{A})$ from~$\xi_{p'}$ to~$\xi_{p}$}. Hence $D_{p} \subseteq D_{p'}$, and restricting natural transformations from $D_{p'}$ to~$D_{p}$ corresponds to the quotient map $(B, A)/I_{p'}(B, A) \to (B, A)/I_{p}(B, A)$. Moreover, every element $\xi \in \Ext^{1}_{\cat{A}}(A, Y)$, represented by an extension $0 \to Y \to E \overset{p}{\to} A \to 0$, satisfies $\xi = \xi_{p} \in D_{p}(Y)$. Hence $\Ext^{1}_{\cat{A}}(A, \blank)$ is the directed union of the subfunctors~$D_{p}$, and a natural transformation $\Ext^{1}_{\cat{A}}(A, \blank) \to \Ext^{1}_{\cat{A}}(B, \blank)$ amounts to a compatible family of natural transformations $D_{p} \to \Ext^{1}_{\cat{A}}(B, \blank)$, i.e., to a compatible family of elements of the groups $(B, A)/I_{p}(B, A)$. Since these groups depend on~$p$ only through $I_{p}(B, A)$ and any two epimorphisms onto~$A$ have a common refinement, such families correspond to the elements of the displayed inverse limit. (No smallness assumption on~$\cat{A}$ is needed: although the epimorphisms onto~$A$ need not form a set, $\mathcal{I}(B, A)$ is a set of subgroups of the set~$(B, A)$.) The remaining assertions follow, because the kernel of the canonical map $(B, A) \to \varprojlim_{I} (B, A)/I$ is $\bigcap_{I} I = \mathcal{P}(B, A)$, and the map is surjective if $\mathcal{I}(B, A)$ has a smallest element.
\end{proof}

\begin{proposition}\label{P:attained}
\revised{Let $A$ and~$B$ be objects of~$\cat{A}$.
\begin{enumerate}
\item[\textup{(1)}] The functor $\Ext^{1}_{\cat{A}}(A, \blank)$ is finitely generated, i.e., a quotient of a representable functor, if and only if there is an epimorphism $p : E \to A$ with $\Ext^{1}_{\cat{A}}(p, \blank) = 0$. In this case, $\Ext^{1}_{\cat{A}}(A, \blank) \cong \Cok\big((E, \blank) \to (K, \blank)\big)$, where $K := \Ker p$, and $I_{p}(B, A) = \mathcal{P}(B, A)$ for every object~$B$.
\item[\textup{(2)}] The subgroups $I_{p}(B, A)$ are submodules of $(B, A)$, regarded as a right module over $\End_{\cat{A}}(B)$\revised{, and they contain $\mathcal{P}(B, A)$}. If \revised{the quotient module $\big(\underline{B, A}\big) = (B, A)/\mathcal{P}(B, A)$ is Artinian, for instance, if $(B, A)$ is,} then $\mathcal{I}(B, A)$ has a smallest element.
\end{enumerate}
In either case, the Hilton--Rees limit is attained at $(B, A)$.}
\end{proposition}

\begin{proof}
\revised{(1) Suppose that $(Y, \blank) \to \Ext^{1}_{\cat{A}}(A, \blank)$ is an epimorphism. By the Yoneda lemma, it is given by $g \mapsto g_{*}\xi$ for some $\xi \in \Ext^{1}_{\cat{A}}(A, Y)$, represented by an extension $0 \to Y \to E \overset{p}{\to} A \to 0$. As $p$ lifts against itself, the pullback of this extension along~$p$ splits\revised{ by~(E1)}, i.e., $p^{*}\xi = 0$, where $p^{*} := \Ext^{1}_{\cat{A}}(p, \blank)$. Hence $p^{*}(g_{*}\xi) = g_{*}(p^{*}\xi) = 0$ for every~$g$\revised{ by~(E3)}, i.e., $p^{*} = 0$. Conversely, let $p^{*} = 0$, let $\xi_{p} \in \Ext^{1}_{\cat{A}}(A, K)$ be the class of $0 \to K \to E \overset{p}{\to} A \to 0$, and let $\eta$ be represented by an extension $0 \to Z \to F \overset{q}{\to} A \to 0$. As $p^{*}\eta = 0$, the morphism~$p$ lifts against~$q$ \revised{by~(E1)}, say $p = qh$. Then $h$ restricts to a morphism $v : K \to Z$, \revised{and $(v, h, 1_{A})$ is a morphism of extensions from~$\xi_{p}$ to~$\eta$}, so that $\eta = v_{*}\xi_{p}$\revised{ by~(E2)}. Thus the natural transformation $(K, \blank) \to \Ext^{1}_{\cat{A}}(A, \blank)$, $v \mapsto v_{*}\xi_{p}$, is an epimorphism, and the exact sequence $(E, \blank) \to (K, \blank) \to \Ext^{1}_{\cat{A}}(A, \blank) \overset{p^{*}}{\lra} \Ext^{1}_{\cat{A}}(E, \blank)$, in which $p^{*} = 0$, yields the stated cokernel. Finally, if $f = pg$, then $\Ext^{1}_{\cat{A}}(f, \blank) = \Ext^{1}_{\cat{A}}(g, \blank)\, p^{*} = 0$, so that $f \in \mathcal{P}(B, A)$ by Lemma~\ref{L:proj-trivial}(2). Thus $I_{p}(B, A) \subseteq \mathcal{P}(B, A)$, and the reverse inclusion always holds. In the notation of the proof of Theorem~\ref{T:HR}, we have $D_{p} = \Ext^{1}_{\cat{A}}(A, \blank)$, and that proof reduces to the short proof of the classical theorem in~\cite{M}.}

\revised{(2) If $f = pg$ and $u \in \End_{\cat{A}}(B)$, then $fu = p(gu)$, which proves the first assertion. \revised{If $\big(\underline{B, A}\big)$ is Artinian, then, as the members of $\mathcal{I}(B, A)$ contain $\mathcal{P}(B, A)$ and thus correspond to submodules of $\big(\underline{B, A}\big)$, the family} $\mathcal{I}(B, A)$ has a minimal element~$I_{0}$. For every $I \in \mathcal{I}(B, A)$, the intersection $I \cap I_{0}$ belongs to $\mathcal{I}(B, A)$ and is contained in~$I_{0}$, so that $I \cap I_{0} = I_{0}$, i.e., $I_{0} \subseteq I$.}
\end{proof}

\begin{remark}\label{R:annihilators}
\revised{The subgroups $I_{p}(B, A)$ are annihilators. Let $\xi_{p} \in \Ext^{1}_{\cat{A}}(A, K)$ be the class of $0 \to K \to E \overset{p}{\to} A \to 0$, and write $f^{*} := \Ext^{1}_{\cat{A}}(f, \blank)$. The exact sequence $(B, E) \to (B, A) \to \Ext^{1}_{\cat{A}}(B, K)$ shows that $I_{p}(B, A) = \{f : f^{*}\xi_{p} = 0\}$. The exact sequence $(E, \blank) \to (K, \blank) \to \Ext^{1}_{\cat{A}}(A, \blank) \overset{p^{*}}{\lra} \Ext^{1}_{\cat{A}}(E, \blank)$ shows that the subfunctor $D_{p}$ generated by~$\xi_{p}$ is the kernel of~$p^{*}$, and every finitely generated subfunctor of $\Ext^{1}_{\cat{A}}(A, \blank)$ is of this form. Thus $I_{p}(B, A)$ is the annihilator of~$D_{p}$ for the pairing $(f, \xi) \mapsto f^{*}\xi$ of $(B, A)$ with $\Ext^{1}_{\cat{A}}(A, \blank)$, with values in $\Ext^{1}_{\cat{A}}(B, \blank)$, and $\mathcal{P}(B, A)$ is the left kernel of this pairing (Lemma~\ref{L:proj-trivial}(2)). The Hilton--Rees topology is the topology of annihilators of finitely generated subfunctors, and Theorem~\ref{T:HR} says that, since $\Ext^{1}_{\cat{A}}(A, \blank)$ is the directed union of the~$D_{p}$, natural transformations out of it form the inverse limit of the quotients $(B, A)/I_{p}(B, A)$. The identification $D_{p} = \Ker p^{*}$ also explains Proposition~\ref{P:attained}(1): $D_{p}$ is all of $\Ext^{1}_{\cat{A}}(A, \blank)$ exactly when $p^{*} = 0$. Finally, $I_{p}(B, A) + I_{p'}(B, A) = I_{[p \; p']}(B, A)$ for the epimorphism $[p \; p'] \colon E \oplus E' \to A$, so $\mathcal{I}(B, A)$ is a lattice of $\End_{\cat{A}}(B)$-submodules of $(B, A)$.}
\end{remark}

\begin{example}\label{E:finite-groups}
\revised{Let $\cat{A}$ be the category of finite abelian groups; it is essentially small, so its extension groups are sets. It has no nonzero projective or injective objects: a nonzero finite abelian group has a direct summand $\Z/\ell^{k}$ with $\ell$ prime and $k \geq 1$, which is neither projective nor injective, as the epimorphism $\Z/\ell^{k+1} \to \Z/\ell^{k}$ and the monomorphism $\Z/\ell^{k} \to \Z/\ell^{k+1}$ do not split. For $n \geq 2$, the functor $\Ext^{1}_{\cat{A}}(\Z/n, \blank)$ is not finitely generated. Otherwise, by Proposition~\ref{P:attained}(1), there is an epimorphism $\pi : E \to \Z/n$ with $\Ext^{1}_{\cat{A}}(\pi, \blank) = 0$. Choose~$j$ with $n^{j+1} > |E|$. The pullback along~$\pi$ of the extension $0 \to \Z/n^{j} \overset{n}{\lra} \Z/n^{j+1} \overset{r}{\lra} \Z/n \to 0$ splits, so $\pi$ lifts against the reduction~$r$, say $\pi = rq$. If $\pi(x) = 1$, then $q(x) \equiv 1 \pmod{n}$, so that $q(x)$ is prime to~$n$ and generates $\Z/n^{j+1}$. Hence $n^{j+1}$ divides the order of~$x$, which is at most $|E|$, a contradiction. Thus the short proof of the classical theorem is not available in~$\cat{A}$. Nevertheless, all groups of morphisms in~$\cat{A}$ are finite, so the Hilton--Rees limit is attained everywhere by Proposition~\ref{P:attained}(2), and Theorem~\ref{T:HR} yields the classical isomorphism $\big(\underline{B, A}\big) \cong \mathrm{Nat}\big(\Ext^{1}_{\cat{A}}(A, \blank), \Ext^{1}_{\cat{A}}(B, \blank)\big)$ for all objects $A$ and~$B$. In fact, $\mathcal{P}(B, A) = 0$ here: if $N$ is the exponent of~$B$ and $A \cong \bigoplus_{i} \Z/\ell_{i}^{b_{i}}$, then only the zero morphism lifts against the epimorphism $\bigoplus_{i} \Z/\ell_{i}^{b_{i}}N \to A$ given by reduction, as it kills the $N$-torsion; hence $\mathrm{Nat}\big(\Ext^{1}_{\cat{A}}(A, \blank), \Ext^{1}_{\cat{A}}(B, \blank)\big) \cong (B, A)$. By contrast, the limit is not attained in Oort's example, which follows.}
\end{example}

\begin{remark}\label{R:HR-profinite}
The assumption of enough projectives in the usual formulation of the Hilton--Rees theorem (see, e.g.,~\cite{M}) cannot be dropped: without it, the injective homomorphism of Theorem~\ref{T:HR} from $\big(\underline{B, A}\big)$ to the group of natural transformations from $\Ext^{1}_{\cat{A}}(A, \blank)$ to $\Ext^{1}_{\cat{A}}(B, \blank)$ need not be surjective. The following example is due to Oort~\cite{O}. Let $\cat{A}$ be the opposite of the category of finitely generated abelian groups; it has no nonzero projective objects, as finitely generated abelian groups have no nonzero injectives. Take $A = B = \Z$. Then $\Ext^{1}_{\cat{A}}(\Z, X) = \Ext^{1}_{\Z}(X, \Z)$ is finite for every~$X$, and it is isomorphic to $\Z/n$ for $X = \Z/n$. An epimorphism onto~$\Z$ in~$\cat{A}$ is a monomorphism $j : \Z \to E$ of finitely generated abelian groups, and\revised{, as lifting against an epimorphism in~$\cat{A}$ amounts to extending along the corresponding monomorphism of groups,} the corresponding subgroup of $\cat{A}(\Z, \Z) = \Z$ is the image of the restriction map $\Hom_{\Z}(E, \Z) \to \Hom_{\Z}(\Z, \Z)$. As $j(1)$ has infinite order\revised{ and $E$ is finitely generated, some homomorphism $E \to \Z$ is nonzero on~$j(1)$, so} this image is $m\Z$ for some $m \geq 1$, and multiplication by~$m$ on~$\Z$ shows that every such subgroup occurs. Hence $\mathcal{I}(\Z, \Z) = \{m\Z : m \geq 1\}$, and Theorem~\ref{T:HR} yields
\[
\mathrm{Nat}\big(\Ext^{1}_{\cat{A}}(\Z, \blank), \Ext^{1}_{\cat{A}}(\Z, \blank)\big) \cong \varprojlim_{n} \Z/n = \widehat{\Z},
\]
the ring of profinite integers. (Directly: a natural endomorphism acts on each $\Ext^{1}_{\Z}(\Z/n, \Z) \cong \Z/n$ by multiplication by a scalar, and naturality makes these scalars compatible.) Thus $\mathcal{P}(\Z, \Z) = 0$, and the Hilton--Rees homomorphism is the inclusion $\Z \to \widehat{\Z}$, which is injective but not surjective. In particular, the ring of natural endomorphisms of $\Ext^{1}_{\cat{A}}(\Z, \blank)$ is not a quotient of $\cat{A}(\Z, \Z)$ by any ideal.
\end{remark}

The Hilton--Rees topologies are compatible with composition, which turns Theorem~\ref{T:HR} into a statement about categories.

\begin{proposition}\label{P:HR-categorical}
\begin{enumerate}
\item[\textup{(1)}] Composition in~$\cat{A}$ is continuous for the Hilton--Rees topologies; thus $\cat{A}/\mathcal{P}$ is a category with linearly topologized groups of morphisms and continuous composition.
\item[\textup{(2)}] Under the isomorphism of Theorem~\ref{T:HR}, the inverse limit topology on the group
\[
\mathrm{Nat}\big(\Ext^{1}_{\cat{A}}(A, \blank), \Ext^{1}_{\cat{A}}(B, \blank)\big)
\]
is the topology of pointwise convergence, the groups $\Ext^{1}_{\cat{A}}(B, Y)$ being discrete; in particular, it does not depend on the inverse limit representation.
\end{enumerate}
Consequently, $A \mapsto \Ext^{1}_{\cat{A}}(A, \blank)$ identifies $\cat{A}/\mathcal{P}$, on each group of morphisms, with a dense subgroup of the corresponding group of natural transformations, whose composition is continuous; the full subcategory of extension functors is thus the morphismwise completion of $(\cat{A}/\mathcal{P})^{\mathrm{op}}$.
\end{proposition}

\begin{proof}
(1) Let $f : B \to A$ and $g : C \to B$, and let $p : E \to A$ be an epimorphism. Then $I_{p}(B, A) \circ g \subseteq I_{p}(C, A)$, and if $q : E \times_{A} B \to B$ is the pullback of~$p$ along~$f$, then $f \circ I_{q}(C, B) \subseteq I_{p}(C, A)$\revised{: if $y = qz$, then $fy = fqz = pf'z$, where $f' : E \times_{A} B \to E$ is the other projection, as in the commutative diagram
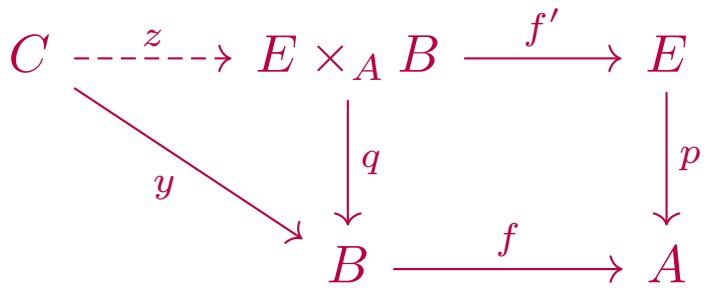
\[
\begin{tikzcd}[ampersand replacement=\&, column sep=3em, row sep=2.4em]
C \arrow[r, dashed, "z"] \arrow[dr, "y"'] \& E \times_{A} B \arrow[r, "f'"] \arrow[d, "q"] \& E \arrow[d, "p"] \\
\& B \arrow[r, "f"] \& A
\end{tikzcd}
\]}. Hence, if $x \in I_{p}(B, A)$ and $y \in I_{q}(C, B)$, then $(f + x)(g + y) - fg = fy + xg + xy$ lies in $I_{p}(C, A)$, as $x$ \revised{lifts against}~$p$; thus composition is continuous.

(2) In the notation of the proof of Theorem~\ref{T:HR}, the component of a natural transformation~$\eta$ in $(B, A)/I_{p}(B, A)$ is zero if and only if $\eta$ vanishes on~$D_{p}$, i.e., as $D_{p}$ is generated by~$\xi_{p}$, if and only if $\eta(\xi_{p}) = 0$. Every finite set of extension classes lies in some~$D_{p}$, the~$D_{p}$ forming a directed family, and $\eta$ vanishes on them whenever $\eta(\xi_{p}) = 0$. Hence the two topologies coincide. The last assertion follows from Theorem~\ref{T:HR}, as composition of natural transformations is continuous for pointwise convergence.
\end{proof}

Thus, when the Hilton--Rees theorem fails to give an isomorphism, its failure is measured by a canonical completion of the category $\cat{A}/\mathcal{P}$; Oort's example is an endomorphism ring whose completion is strictly larger.

The inverse limit is attained under a mild finiteness condition on generators.

\begin{proposition}\label{P:smallest-element}
Let $\cat{A}$ be a cocomplete abelian category with a set~$\mathcal{S}$ of generators, and let $M$ be a small object, i.e., an object such that $\cat{A}(M, \blank)$ commutes with direct sums. Suppose that $\mathcal{I}(M, S)$ has a smallest element for every $S \in \mathcal{S}$; this holds, for instance, if $\cat{A}$ is $\Bbbk$-linear and the spaces $\cat{A}(M, S)$ are finite-dimensional. Then for every object~$B$, there is an epimorphism $p : E \to B$ with $I_{p}(M, B) = \mathcal{P}(M, B)$; in particular, $\mathcal{P}(M, B)$ is the smallest element of $\mathcal{I}(M, B)$.
\end{proposition}

\begin{proof}
For $S \in \mathcal{S}$, the smallest element of $\mathcal{I}(M, S)$ is $\mathcal{P}(M, S)$, so there is an epimorphism $p_{S} : E_{S} \to S$ with $I_{p_{S}}(M, S) = \mathcal{P}(M, S)$. As $\mathcal{S}$ is a set of generators, there is an epimorphism $q : \bigoplus_{i} S_{i} \to B$ with all $S_{i} \in \mathcal{S}$; let $q_{i}$ be its components, and let $p : \bigoplus_{i} E_{S_{i}} \to B$ be the epimorphism with components $q_{i}p_{S_{i}}$. If $f : M \to B$ factors as $f = pg$, then, as $\cat{A}(M, \blank)$ commutes with direct sums, $g$ factors through a finite subsum, so that $f = \sum_{i \in J} q_{i}p_{S_{i}}g_{i}$ for a finite set~$J$ and morphisms $g_{i} : M \to E_{S_{i}}$. Each $p_{S_{i}}g_{i}$ lies in $I_{p_{S_{i}}}(M, S_{i}) = \mathcal{P}(M, S_{i})$ and is thus projectively trivial, and so is each $q_{i}p_{S_{i}}g_{i}$, as $\Ext^{1}_{\cat{A}}(q_{i}p_{S_{i}}g_{i}, \blank) = \Ext^{1}_{\cat{A}}(p_{S_{i}}g_{i}, \blank) \circ \Ext^{1}_{\cat{A}}(q_{i}, \blank) = 0$. Hence $f$ is projectively trivial, and $I_{p}(M, B) \subseteq \mathcal{P}(M, B)$; the reverse inclusion holds by definition.
\end{proof}

\begin{corollary}\label{C:HR-general}
Under the hypotheses of Proposition~\ref{P:smallest-element}, the assignment $f \mapsto \Ext^{1}_{\cat{A}}(f, \blank)$ induces, for every object~$B$, an isomorphism
\[
\big(\underline{M, B}\big) \cong \mathrm{Nat}\big(\Ext^{1}_{\cat{A}}(B, \blank), \Ext^{1}_{\cat{A}}(M, \blank)\big).
\]
\end{corollary}

\begin{proof}
Apply Theorem~\ref{T:HR}, with $B$ and~$M$ in place of $A$ and~$B$, and Proposition~\ref{P:smallest-element}.
\end{proof}

\begin{remark}\label{R:Krause-criterion}
Let $\cat{A}$ be a locally finitely presented $\Bbbk$-linear Grothendieck category in which the spaces of morphisms between finitely presented objects are finite-dimensional. A finitely presented object~$M$ satisfies the hypotheses of Proposition~\ref{P:smallest-element}, with $\mathcal{S}$ a set of representatives of the finitely presented objects: $\cat{A}(M, \blank)$ commutes with filtered colimits, hence with direct sums. Thus every object~$B$ admits an epimorphism $p$ such that a morphism $M \to B$ \revised{lifts against}~$p$ if and only if it is projectively trivial. This is Krause's criterion for his second Auslander--Reiten formula to hold for all injective coefficient modules~\cite[Theorem~2.15]{Kr}; consequently, such categories provide no examples for~\cite[Question~(2)]{Kr}.
\end{remark}

\begin{remark}\label{R:HR-Krause}
Krause showed, dually, that $\phi \mapsto \Ext^{1}_{\cat{A}}(\blank, \phi)$ induces an isomorphism from $\overline{\Hom}_{\cat{A}}(X, X')$ onto the group of natural transformations from $\Ext^{1}_{\cat{A}}(\blank, X)$ to $\Ext^{1}_{\cat{A}}(\blank, X')$, provided every object admits a monomorphism~$\iota$ with $\Ext^{1}_{\cat{A}}(\blank, \iota) = 0$~\cite[Lemma~2.7]{Kr}, and he rewrote his Auslander--Reiten formulas in terms of natural maps of extension functors~\cite[\revised{Remark~2.17}]{Kr}. In the dual of Theorem~\ref{T:HR}, the hypothesis of his lemma is a sufficient condition, uniform in the objects, for the relevant directed set to have a smallest element; Theorem~\ref{T:HR} requires no such hypothesis, and Remark~\ref{R:HR-profinite} shows that the inverse limit can then be a proper completion. \revised{In a Grothendieck category, the dual of Theorem~\ref{T:HR} is always in the attained case. Indeed, let $\varepsilon : X \to I$ be a monomorphism into an injective object. For every monomorphism~$\iota$ out of~$X$, the morphism~$\varepsilon$ \revised{extends along}~$\iota$, as $I$ is injective, so every morphism that extends along~$\varepsilon$ extends along~$\iota$. Thus the relevant directed set has a smallest element, consisting of the morphisms that factor through an injective object, and the dual theorem reduces to the classical isomorphism with $\overline{\Hom}_{\cat{A}}(X, X')$. This is why Hom modulo injectives appears in this paper only in its classical form, as in Theorem~\ref{T:AR-copresentation}(1). Proper completions do occur on the injective side in abelian categories without enough injectives: read in the category of finitely generated abelian groups itself, Remark~\ref{R:HR-profinite} says that the natural endomorphisms of $\Ext^{1}_{\Z}(\blank, \Z)$ form $\widehat{\Z}$.}
\end{remark}

\section{Auslander--Reiten duality from exact copresentations}\label{SS:AR-Grothendieck}

\subsection{Exact copresentations}\label{SS:exact-copresentations}

Throughout this section, $\Bbbk$ is a field and $D := \Hom_{\Bbbk}(\blank, \Bbbk)$, as in Lemma~\ref{L:duality-stab}. Recall from Proposition~\ref{P:smallest-element} that an object~$X$ of~$\cat{A}$ is called small if $\cat{A}(X, \blank)$ commutes with direct sums; we shall mostly use small projective objects. In a $\Bbbk$-linear category, the functor~$F_{M}$ of Lemma~\ref{L:sub-stab-Ext} takes values in $\Vect$.

\begin{lemma}\label{L:right-adjoint}
Let $\cat{A}$ be a $\Bbbk$-linear Grothendieck category, and let $H : \cat{A} \to \Vect$ be a $\Bbbk$-linear functor preserving colimits. Then $H$ has a right adjoint~$R$. If $H$ is exact, then $R(V)$ is injective for every vector space~$V$.
\end{lemma}

\begin{proof}
For a vector space~$V$, the contravariant functor $\Hom_{\Bbbk}\big(H(\blank), V\big)$ converts colimits into limits. The opposite category $\cat{A}^{\mathrm{op}}$ is locally small, as $\cat{A}$ is; it is complete, as $\cat{A}$ is cocomplete; it is well-powered, as every object of~$\cat{A}$ has only a set of subobjects~\cite{G}, and hence, via kernels and cokernels, only a set of quotient objects; and it has a cogenerating set, as a generating set of~$\cat{A}$~\cite{G} is a cogenerating set of~$\cat{A}^{\mathrm{op}}$, the two conditions being the same condition on the functors $\cat{A}(G, \blank) = \cat{A}^{\mathrm{op}}(\blank, G)$. By the special adjoint functor theorem~\cite[\S V.8]{ML}, the functor $\Hom_{\Bbbk}\big(H(\blank), V\big)$, viewed as a functor $\cat{A}^{\mathrm{op}} \to \set$, is representable: there are an object $R(V)$ and bijections $\cat{A}\big(Y, R(V)\big) \to \Hom_{\Bbbk}\big(H(Y), V\big)$, natural in~$Y$, which are $\Bbbk$-linear because $H$ is $\Bbbk$-linear on morphisms. By the Yoneda lemma, $R$ extends uniquely to a functor for which these bijections are natural in~$V$ as well~\cite[\S IV.1]{ML}. If $H$ is exact, then $\cat{A}\big(\blank, R(V)\big) \cong \Hom_{\Bbbk}\big(H(\blank), V\big)$ is exact, so that $R(V)$ is injective.
\end{proof}

\begin{lemma}\label{L:adjoint-cokernel}
Let $\cat{A}$ be an additive category with kernels, let $H_{0}, H_{1} : \cat{A} \to \Vect$ be functors with right adjoints $R_{0}, R_{1}$, and let $d : H_{0} \to H_{1}$ be a natural transformation. Let $d^{\sharp} : R_{1} \to R_{0}$ be the natural transformation corresponding to~$d$, i.e., the unique one such that, under the adjunction isomorphisms, $\cat{A}(B, d^{\sharp}_{V})$ corresponds to $\Hom_{\Bbbk}(d_{B}, V)$ for all $B$ and~$V$. Then the cokernel of~$d$ is left adjoint to the kernel of~$d^{\sharp}$.
\end{lemma}

\begin{proof}
For $B \in \cat{A}$ and a vector space~$V$, we have, naturally in $B$ and~$V$,
\[
\Hom_{\Bbbk}(\Cok d_{B}, V) \cong \Ker \Hom_{\Bbbk}(d_{B}, V) \cong \Ker \cat{A}(B, d^{\sharp}_{V}) \cong \cat{A}(B, \Ker d^{\sharp}_{V}). \qedhere
\]
\end{proof}

The following theorem produces both Auslander--Reiten formulas from a copresentation of a representable functor by exact functors preserving colimits.

\begin{theorem}[\revised{Exact copresentation theorem}]\label{T:AR-copresentation}
Let $\cat{A}$ be a $\Bbbk$-linear Grothendieck category, let $M$ be an object of~$\cat{A}$, and let
\[
0 \lra \cat{A}(M, \blank) \lra H_{0} \overset{d}{\lra} H_{1}
\]
be an exact sequence of $\Bbbk$-linear functors $\cat{A} \to \Vect$ such that $H_{0}$ and~$H_{1}$ are exact and preserve colimits. Let $R_{0}$ and~$R_{1}$ be their right adjoints (Lemma~\ref{L:right-adjoint}), let $d^{\sharp} : R_{1} \to R_{0}$ correspond to~$d$ as in Lemma~\ref{L:adjoint-cokernel}, and put
\[
\tau_{H}M := \Ker\big(d^{\sharp}_{\Bbbk} : R_{1}(\Bbbk) \to R_{0}(\Bbbk)\big).
\]
\begin{enumerate}
\item[\textup{(1)}] Put $G := \Ker d^{\sharp}$, so that $G(\Bbbk) = \tau_{H}M$. For every object~$B$ and every vector space~$V$, there is an isomorphism $\big(\overline{B, G(V)}\big) \simeq \Hom_{\Bbbk}\big(\Ext^{1}_{\cat{A}}(M, B), V\big)$, natural in $B$ and~$V$; in particular, $\revised{\overline{\Hom}_{\cat{A}}(B, \tau_{H}M)} \simeq D\Ext^{1}_{\cat{A}}(M, B)$.
\item[\textup{(2)}] For every object~$B$, there is an isomorphism
\[
\Ext^{1}_{\cat{A}}(B, \tau_{H}M) \simeq D_{\mathrm{cont}}\revised{\underline{\Hom}_{\cat{A}}(M, B)},
\]
natural in~$B$, where $\revised{\underline{\Hom}_{\cat{A}}(M, B)} = \cat{A}(M, B)/\mathcal{P}(M, B)$ carries the quotient of the Hilton--Rees topology on $\cat{A}(M, B)$ (Section~\ref{SS:HR}). In particular, if the Hilton--Rees limit is attained at $(M, B)$ for every object~$B$, then there is an isomorphism $\Ext^{1}_{\cat{A}}(B, \tau_{H}M) \simeq D\revised{\underline{\Hom}_{\cat{A}}(M, B)}$, natural in~$B$.
\end{enumerate}
\end{theorem}

\begin{proof}
(1) Let $F$ be the cokernel of~$d$. By Lemma~\ref{L:sub-stab-cokernel}, applied to the exact sequence $0 \to \cat{A}(M, \blank) \to H_{0} \to H_{1} \to F \to 0$, we have $\overline{F} \cong R^{1}\cat{A}(M, \blank) = \Ext^{1}_{\cat{A}}(M, \blank)$. By Lemma~\ref{L:adjoint-cokernel}, $F$ is left adjoint to $G := \Ker d^{\sharp}$, and $G(\Bbbk) = \tau_{H}M$. As $\cat{A}$ has enough injectives and every object of $\Vect$ is injective, Corollary~\ref{C:C consists of injectives}, applied with $\mathcal{F} = \Ext^{1}_{\cat{A}}(\blank, \blank)$, yields isomorphisms $\big(\overline{B, G(V)}\big) \simeq \Hom_{\Bbbk}\big(\overline{F}(B), V\big) \cong \Hom_{\Bbbk}\big(\Ext^{1}_{\cat{A}}(M, B), V\big)$, natural in $B$ and~$V$.

(2) By Lemma~\ref{L:right-adjoint}, $R_{0}(\Bbbk)$ and $R_{1}(\Bbbk)$ are injective, so that $0 \to \tau_{H}M \to R_{1}(\Bbbk) \to R_{0}(\Bbbk)$ is an injective copresentation. Let $E(B)$ be the cokernel of $\cat{A}(B, d^{\sharp}_{\Bbbk})$. Under the adjunction isomorphisms $\cat{A}\big(B, R_{j}(\Bbbk)\big) \cong DH_{j}(B)$, the homomorphism $\cat{A}(B, d^{\sharp}_{\Bbbk})$ corresponds to $D(d_{B})$; as $D$ is exact, $E(B) \cong D\Ker d_{B} = D\cat{A}(M, B)$, naturally in~$B$. The first assertion of Lemma~\ref{L:sub-stab-Ext-dual}, which does not require projectives, yields an exact sequence
\[
0 \lra \Ext^{1}_{\cat{A}}(B, \tau_{H}M) \overset{\alpha_{B}}{\lra} E(B) \overset{\beta_{B}}{\lra} (B, L),
\]
natural in~$B$, where $L := \Cok d^{\sharp}_{\Bbbk}$. We claim that $\Imr \alpha_{B}$ is the union of the subspaces $\Ker E(\sigma)$, where $\sigma : X \to B$ ranges over the epimorphisms onto~$B$. \revised{For such an epimorphism $\sigma : X \to B$, both inclusions are read off the commutative diagram
\[
\begin{tikzcd}[ampersand replacement=\&, column sep=2.6em, row sep=2.4em]
0 \arrow[r] \& \Ext^{1}_{\cat{A}}(B, \tau_{H}M) \arrow[r, "\alpha_{B}"] \arrow[d, "\sigma^{*}"'] \& E(B) \arrow[r, "\beta_{B}"] \arrow[d, "E(\sigma)"] \& (B, L) \arrow[d, "{(\sigma, L)}"] \\
0 \arrow[r] \& \Ext^{1}_{\cat{A}}(X, \tau_{H}M) \arrow[r, "\alpha_{X}"] \& E(X) \arrow[r, "\beta_{X}"] \& (X, L)
\end{tikzcd}
\]
with exact rows, in which $(\sigma, L)$ is a monomorphism.} Indeed, if $\xi' \in \Ker E(\sigma)$, then $\beta_{B}(\xi')\,\sigma = \beta_{X}\big(E(\sigma)(\xi')\big) = 0$, so that $\beta_{B}(\xi') = 0$ and $\xi' \in \Imr \alpha_{B}$. Conversely, let $\xi \in \Ext^{1}_{\cat{A}}(B, \tau_{H}M)$ be represented by an extension $0 \to \tau_{H}M \to X \overset{\sigma}{\to} B \to 0$. The pullback of this extension along its own epimorphism~$\sigma$ splits\revised{ by~(E1)}, i.e., $\sigma^{*}\xi = 0$, and hence $E(\sigma)\big(\alpha_{B}(\xi)\big) = \alpha_{X}(\sigma^{*}\xi) = 0$. This proves the claim.

Next, we compute $\Ker E(\sigma)$. Under the isomorphisms $E(B) \cong D\cat{A}(M, B)$ and $E(X) \cong D\cat{A}(M, X)$, the map $E(\sigma)$ corresponds to $D\cat{A}(M, \sigma)$. As $D$ is exact, its kernel is the dual of the cokernel of $\cat{A}(M, \sigma) : \cat{A}(M, X) \to \cat{A}(M, B)$, and this cokernel is $\cat{A}(M, B)/I_{\sigma}(M, B)$, as $I_{\sigma}(M, B)$ is the image of $\cat{A}(M, \sigma)$. Thus $\Ker E(\sigma)$ corresponds to $D\big(\cat{A}(M, B)/I_{\sigma}(M, B)\big)$, the annihilator of $I_{\sigma}(M, B)$.

Finally, the subgroups $I_{\sigma}(M, B)$ form a basis of neighborhoods of zero for the Hilton--Rees topology on $\cat{A}(M, B)$ (Section~\ref{SS:HR}). Hence $\Imr \alpha_{B}$ corresponds to the union of the annihilators of these basic neighborhoods of zero, i.e., to the space of linear forms on $\cat{A}(M, B)$ that are continuous for the Hilton--Rees topology. Each such form vanishes on $\mathcal{P}(M, B)$, which is contained in every $I_{\sigma}(M, B)$, and therefore induces a linear form on the quotient $\big(\underline{M, B}\big) = \cat{A}(M, B)/\mathcal{P}(M, B)$ that is continuous for the quotient topology; conversely, every continuous linear form on $\big(\underline{M, B}\big)$ arises in this way. Hence $\Imr \alpha_{B}$ corresponds to $D_{\mathrm{cont}}\big(\underline{M, B}\big)$, which equals $D\big(\underline{M, B}\big)$ when the topology is discrete.
\end{proof}

\begin{remark}\label{R:copresentation-independence}
By Theorem~\ref{T:AR-copresentation}(1) and the Yoneda lemma in the stable category modulo injectives, the objects $\tau_{H}M$ obtained from different copresentations of $\cat{A}(M, \blank)$ are isomorphic in that category, as they all represent the functor $D\Ext^{1}_{\cat{A}}(M, \blank)$ there. They need not be isomorphic in~$\cat{A}$, and stable isomorphism alone does not determine end terms of almost split sequences; minimal presentations select the representative used in Theorem~\ref{T:AR-seq-Groth} below, and Theorem~\ref{T:AR-seq-copres} achieves the same by splitting off injective direct summands. By Proposition~\ref{P:smallest-element}, the Hilton--Rees limit is attained at $(M, B)$ for every~$B$ whenever $M$ is small and $\cat{A}(M, S)$ is finite-dimensional for all objects~$S$ of a set of generators.
\end{remark}

\begin{remark}\label{R:HR-continuous-dual}
By Theorem~\ref{T:HR}, the group $\mathrm{Nat}\big(\Ext^{1}_{\cat{A}}(B, \blank), \Ext^{1}_{\cat{A}}(M, \blank)\big)$ is the completion of $\big(\underline{M, B}\big)$ for the Hilton--Rees topology. As a continuous linear form on a linearly topologized space extends uniquely to its completion, Theorem~\ref{T:AR-copresentation}(2) can be restated as
\[
\Ext^{1}_{\cat{A}}(B, \tau_{H}M) \simeq D_{\mathrm{cont}}\mathrm{Nat}\big(\Ext^{1}_{\cat{A}}(B, \blank), \Ext^{1}_{\cat{A}}(M, \blank)\big),
\]
with the inverse limit topology on the right. Thus the Hilton--Rees theorem describes the completion, and the second Auslander--Reiten formula describes its continuous dual. \revised{When the limit is attained, the topology is discrete and the two duals coincide. The following variant of Oort's example (Remark~\ref{R:HR-profinite}) gives a proper completion under the hypotheses of Theorem~\ref{T:AR-copresentation} and shows why its second formula requires the continuous dual.}
\end{remark}

\begin{example}[The $t$-adic Hilton--Rees topology]\label{E:HR-DVR}
\revised{Let $R=\Bbbk[t]_{(t)}$ and $K=\Bbbk(t)$. Let $\cat{C}$ be the opposite
of a small skeleton of the category of finitely generated $R$-modules,
and put
\[
  \cat{A}=\operatorname{Ind}(\cat{C}), \qquad M=R^{\mathrm{op}}\in\cat{C}\subseteq\cat{A}.
\]
Then $\cat{A}$ is a locally coherent $\Bbbk$-linear Grothendieck category
and $\cat{A}(M,\blank)$ admits a copresentation as in
Theorem~\ref{T:AR-copresentation}. The Hilton--Rees topology on
$\End_{\cat{A}}(M)=R$ is the $t$-adic topology. In particular,
\[
  \underline{\End}_{\cat{A}}(M)=R,\qquad
  \End\big(\Ext^1_{\cat{A}}(M,\blank)\big)\cong\Bbbk[[t]],
\]
and the Hilton--Rees map is the proper inclusion $R\hookrightarrow\Bbbk[[t]]$.
For the resulting translate one has
\[
  \Ext^1_{\cat{A}}(M,\tau_H M)
  \cong D_{\mathrm{cont}}R
  =\bigcup_{n\geq 1}D(R/t^nR)\subsetneq DR.
\]
In fact, for the injective right $R$-module $I=DR$, the monomorphism
of~\cite[Theorem~2.15]{Kr} evaluated at~$M$ has image exactly
$D_{\mathrm{cont}}R$ in $DR$. This answers~\cite[Question~(2)]{Kr}
affirmatively.}
\end{example}

\begin{proof}
\revised{Since $R$ is noetherian, $\cat{C}$ is abelian. By
\cite[Theorems~6.1.8 and~8.6.5]{KS}, $\cat{A}$ is Grothendieck,
the embedding of~$\cat{C}$ is fully faithful and exact, and filtered
colimits of ind-objects are computed pointwise in the presheaf category.
Thus the objects of~$\cat{C}$ are finitely presented by Yoneda.
Every ind-object is a filtered colimit of such objects. If it is
finitely presented, its identity factors through one of the terms,
so it belongs to~$\cat{C}$ up to isomorphism, since idempotents split
in~$\cat{C}$. This proves local coherence. The $\Bbbk$-linear structure
is inherited from~$\cat{C}$ by the ind-category Hom formula, and
$\End_{\cat{A}}(M)=\End_R(R)^{\mathrm{op}}=R$.}

\revised{\emph{The copresentation.}
For a finitely generated $R$-module~$X$, write $X^{\mathrm{op}}$ for
the corresponding object of~$\cat{C}$. Put
\[
 H_0(X^{\mathrm{op}})=\Hom_R(X,K),\qquad
 H_1(X^{\mathrm{op}})=\Hom_R(X,K/R).
\]
Both $K$ and $K/R$ are divisible, hence injective by Baer's criterion
since $R$ is a principal ideal domain. Thus $H_0$ and $H_1$ are exact
covariant $\Bbbk$-linear functors on~$\cat{C}$. As
$\cat{C}(M,X^{\mathrm{op}})=\Hom_R(X,R)$, the quotient $K\to K/R$
induces an exact sequence
\[
  0\lra\cat{C}(M,\blank)\lra H_0\overset{d}{\lra}H_1.
\]
Extend the functors and maps to~$\cat{A}$ by filtered colimits
\cite[Corollary~6.3.2]{KS}, retaining the notation $H_0,H_1,d$.
The extended sequence is exact with first nonzero term
$\cat{A}(M,\blank)$, since $M$ is finitely presented and filtered
colimits are exact in~$\Vect$. The extended functors $H_i$ are
themselves exact, since every short exact sequence in~$\cat{A}$
is a filtered colimit of short exact sequences in~$\cat{C}$
\cite[Proposition~8.6.6(a)]{KS}. They preserve arbitrary coproducts,
as these are filtered colimits of finite sums, and hence all small
colimits, since they also preserve cokernels.}

\revised{\emph{The lifting ideals.}
For $n\geq 0$, the endomorphism $p_n=t^n$ of~$M$ is epic, being
opposite to the monomorphism $t^n:R\to R$. Thus
$I_{p_n}(M,M)=t^nR$. Conversely, let $p:E\twoheadrightarrow M$
be any epimorphism in~$\cat{A}$. Exactness of~$H_0$ gives a lift of
$1\in H_0(M)=K$ to $H_0(E)$. Since $H_0$ preserves filtered colimits,
we can represent this lift by $h:X\to K$ at some stage
$u:X^{\mathrm{op}}\to E$ of a filtered colimit presentation of~$E$.
Let $j:R\to X$ be opposite to $pu$. Then $h(j(1))=1$.
Since $X$ is finitely generated and $K=R[1/t]$, we can clear
denominators on a finite set of generators to get $t^nh:X\to R$
for some $n\geq 0$. Its opposite $g:M\to X^{\mathrm{op}}$ satisfies
\[
  p u g=p_n.
\]
Hence $t^nR\subseteq I_p(M,M)$. In particular, the $p_n$ are cofinal
under refinement, even among epimorphisms with arbitrary ind-objects
as domains.}

\revised{It follows that $\mathcal{P}(M,M)=\bigcap_{n\geq 0}t^nR=0$, and
the limit is not attained. By Theorem~\ref{T:HR} and
Proposition~\ref{P:HR-categorical}, the endomorphism ring of the
extension functor is the completion of~$R^{\mathrm{op}}=R$, namely
$\varprojlim_n R/t^nR=\Bbbk[[t]]$, with the usual map from~$R$.
The inclusion is strict. For example,
$S=\sum_{m\geq 0}t^{2^m}$ does not belong to~$R$. If $q\in\Bbbk[t]$
and $q(0)\ne 0$, the coefficient of $t^{2^m}$ in $qS$ is $q(0)$
for every $m\geq 1$ with $2^{m-1}>\deg q$, so $qS$ cannot be a polynomial.}

\revised{\emph{The two duals.}
By Theorem~\ref{T:AR-copresentation}(2), the extension group
in the statement is the continuous dual of~$R$. A linear form is
continuous precisely when it vanishes on some $t^nR$, i.e., when it
lies in the image of $D(R/t^nR)\hookrightarrow DR$. A linear form
on~$R$ extending evaluation at~$1$ on the polynomial subspace
$\Bbbk[t]\subset R$ takes the value~$1$ on every~$t^n$. Such an
extension exists by extending a vector space basis, and it is
discontinuous.}

\revised{In fact the two duals have different dimensions. The continuous dual
is the increasing union of spaces of dimensions $1,2,\ldots$, whereas
$DR$ maps onto $D(\Bbbk[t])\cong\Bbbk^{\mathbb N}$ by restriction.
No sequence $v_1,v_2,\ldots$ spans this product. Partition the
coordinates into blocks $B_n$ of size $n+1$, $n\geq 1$. On each
$B_n$ choose a vector outside the span of the restrictions of
$v_1,\ldots,v_n$. Together these choices give a vector in none of
the finite initial spans.}

\revised{\emph{Krause's monomorphism.}
Give $I=DR$ the right action $(\lambda r)(s)=\lambda(rs)$.
Evaluation at~$1$ gives $\Hom_R(U,I)\cong DU$ naturally for every
right $R$-module~$U$, with inverse
$\ell\mapsto [u\mapsto(r\mapsto\ell(ur))]$. Thus $I$ is injective.
By~\cite[Theorem~2.9 and Corollary~2.13]{Kr} and
Theorem~\ref{T:AR-copresentation}(1), Krause's $\tau_M(I)$ and
$\tau_HM$ represent $D\Ext^1_{\cat{A}}(M,\blank)$ modulo injectives.
They are therefore isomorphic in that stable category. Since
$\Ext^1_{\cat{A}}(\blank,-)$ kills maps in the second variable
factoring through injectives, we obtain isomorphisms of right
$R$-modules
\[
 \Ext^1_{\cat{A}}(M,\tau_M(I))
 \cong \Ext^1_{\cat{A}}(M,\tau_H M)
 \cong D_{\mathrm{cont}}R,
\]
where the action on extensions is by pullback. By naturality in
the first variable, the component
\[
 \alpha_M:\Ext^1_{\cat{A}}(M,\tau_M(I))
 \lhook\joinrel\longrightarrow
 \Hom_R\big(\underline{\End}_{\cat{A}}(M),I\big)
 \cong DR
\]
of~\cite[Theorem~2.15]{Kr} is $R$-linear. Indeed, on the target,
precomposition with multiplication by $r$ on~$R$ acts on~$I$ by
$\lambda\mapsto\lambda r$ under evaluation at~$1$.
Every element of the source is killed by some power of~$t$.
This also follows directly, since $p_n$ lifts against the epimorphism
of any given extension for some~$n$, so its pullback splits.
For each $n\geq 1$ the subspaces
killed by~$t^n$ in the source and target both have dimension~$n$,
since in $DR$ this subspace is $D(R/t^nR)\subseteq D_{\mathrm{cont}}R$.
Injectivity therefore gives equality on each of these subspaces.
Taking their union yields $\Imr\alpha_M=D_{\mathrm{cont}}R\subsetneq DR$.}
\end{proof}

\begin{proposition}\label{P:locally-coherent}
\revised{Let $\cat{A}$ be a locally coherent $\Bbbk$-linear Grothendieck category. Then, for every finitely presented object~$M$, the functor $\cat{A}(M, \blank)$ admits a copresentation as in Theorem~\ref{T:AR-copresentation}.}
\end{proposition}

\begin{proof}
\revised{Let $\cat{C}$ be a small skeleton of the category of finitely presented objects. By local coherence, $\cat{C}$ is abelian, and $\cat{A} \simeq \operatorname{Ind}(\cat{C})$: the extension of the inclusion is fully faithful by the Hom formula for ind-objects and finite presentability~\cite[Proposition~6.3.4]{KS}, and essentially surjective by local finite presentability. Put $\cat{B} := \operatorname{Ind}(\cat{C}^{\mathrm{op}})$, a $\Bbbk$-linear Grothendieck category in which $\cat{C}^{\mathrm{op}}$ is a full subcategory closed under kernels and cokernels~\cite[Theorems~6.1.8 and~8.6.5]{KS}. Choose an injective copresentation $0 \to M^{\mathrm{op}} \to J^{0} \to J^{1}$ in~$\cat{B}$, and put $H_{j}(X) := \cat{B}(X^{\mathrm{op}}, J^{j})$ for $X \in \cat{C}$. The two reversals of variance make $H_{j}$ covariant, injectivity of~$J^{j}$ makes it exact, and full faithfulness identifies the kernel of $H_{0} \to H_{1}$ with $\cat{B}(X^{\mathrm{op}}, M^{\mathrm{op}}) = \cat{C}(M, X)$. Extending by filtered colimits as in the proof of Example~\ref{E:HR-DVR}~\cite[Corollary~6.3.2 and Proposition~8.6.6(a)]{KS}, we obtain a copresentation as in Theorem~\ref{T:AR-copresentation}.}
\end{proof}

\revised{For $\cat{C}$ the opposite of the category of finitely generated modules over a right noetherian $\Bbbk$-algebra~$R$, an injective copresentation of a module~$X$ in $\mathrm{Mod}\mhyphen R$ gives the copresentation directly, as in Example~\ref{E:HR-DVR}. Proposition~\ref{P:locally-coherent} gives a substantial sufficient condition in Question~\ref{Q:copresentations}, which applies, in particular, to all comodule categories; it does not characterize the categories in question, as module categories over arbitrary \revised{$\Bbbk$-algebras} show.}

\begin{remark}\label{R:copresentation-necessary}
If $\cat{A}(M, \blank)$ admits a copresentation as in Theorem~\ref{T:AR-copresentation}, then it preserves filtered colimits, being the kernel of a natural transformation between functors preserving filtered colimits, and filtered colimits of vector spaces being exact. Thus $M$ is necessarily finitely presented. Conversely, every finitely presented module over a $\Bbbk$-algebra, and every finite-dimensional comodule, admits such a copresentation (Subsection~\ref{SS:cofree}).
\end{remark}

\begin{remark}\label{R:tensor-copresentations}
\revised{Let $\cat{A}$ be the category of left modules over a $\Bbbk$-algebra~$\Lambda$. By the Eilenberg--Watts theorem~\cite{Ei}, \cite{Wa}, a functor $H : \cat{A} \to \Vect$ preserving colimits is isomorphic to $F \otimes_{\Lambda} \blank$, where $F := H(\Lambda)$ is a right $\Lambda$-module, and $H$ is exact if and only if $F$ is flat; moreover, the natural transformations $F \otimes_{\Lambda} \blank \to F' \otimes_{\Lambda} \blank$ are induced by the homomorphisms $F \to F'$~\cite[Corollary~7.4]{Dec}. Thus a copresentation as in Theorem~\ref{T:AR-copresentation} is a tensor copresentation
\[
0 \lra \cat{A}(M, \blank) \lra F_{0} \otimes_{\Lambda} \blank \overset{f \otimes \blankd}{\lra} F_{1} \otimes_{\Lambda} \blank
\]
in the sense of~\cite[Definition~7.1]{Dec}, with $F_{0}$ and~$F_{1}$ flat. The cokernel of $f \otimes \blank$ is $C \otimes_{\Lambda} \blank$, where $C := \Cok f$, and, as the right adjoint of $F_{i} \otimes_{\Lambda} \blank$ is $\Hom_{\Bbbk}(F_{i}, \blank)$, we obtain $\tau_{H}M \cong \Ker(Df) \cong DC$. For a projective presentation as in Remark~\ref{R:F_M-modules}, we have $F_{i} = P_{i}^{*}$ and $C = \Tr M$, which recovers $\tau M \cong D\Tr M$.}

\revised{\revised{The exactness hypotheses cannot simply be omitted: the conclusion may fail even when $H_{0}$ is exact and $H_{1}$ preserves all colimits.} Let $\Lambda$ be a $\Bbbk$-algebra that is not left coherent, for instance, the quotient of $\Bbbk[x, y_{1}, y_{2}, \ldots]$ by the ideal $(xy_{1}, xy_{2}, \ldots)$, in which the annihilator of~$x$ is not finitely generated. By a theorem of Chase~\cite[Theorem~2.1]{Ch}, some direct product $\Lambda^{N}$ is not flat as a right $\Lambda$-module. Then $0 \to \cat{A}(0, \blank) \to 0 \to \Lambda^{N} \otimes_{\Lambda} \blank$ is a copresentation of the zero functor by functors preserving colimits, and the construction of Theorem~\ref{T:AR-copresentation} yields $D(\Lambda^{N})$. As $\Hom_{\Lambda}\big(\blank, D(\Lambda^{N})\big) \cong D(\Lambda^{N} \otimes_{\Lambda} \blank)$ is not exact, $D(\Lambda^{N})$ is not injective, so that $\big(\overline{B, D(\Lambda^{N})}\big) \neq 0$ for $B = D(\Lambda^{N})$, whereas $D\Ext^{1}_{\Lambda}(0, B) = 0$. The same mechanism underlies~\cite[Example~2.1]{Dec}, where the Auslander--Reiten formula fails for a transpose computed from an infinite presentation.}

\revised{Dually, the argument of Lemma~\ref{L:sub-stab-cokernel}, with left-derived functors in place of right-derived ones, shows the following. If $\cat{A}$ has enough projectives and $0 \to K \to F_{1} \to F_{0} \to F \to 0$ is an exact sequence of additive functors $\cat{A} \to \ab$ with $F_{1}$ and~$F_{0}$ exact, then there is an exact sequence
\[
0 \lra L_{2}F \lra L_{0}K \lra K \lra L_{1}F \lra 0,
\]
in which the middle morphism is the canonical one; thus the quot-stabilization of~$K$ is $L_{1}F$, and $L_{n}K \cong L_{n+2}F$ for $n \geq 1$. Let $\mathbf{C}$ be a complex of right $\Lambda$-modules with $\mathrm{B}_{n}$ the boundaries and $\mathrm{C}_{n}/\mathrm{B}_{n}$ and $\mathrm{C}_{n-1}$ flat. Its homology functor $\mathrm{H}_{n}(\mathbf{C} \otimes_{\Lambda} \blank)$ has the tensor copresentation $0 \to \mathrm{H}_{n}(\mathbf{C} \otimes_{\Lambda} \blank) \to \mathrm{C}_{n}/\mathrm{B}_{n} \otimes_{\Lambda} \blank \to \mathrm{C}_{n-1} \otimes_{\Lambda} \blank \to \mathrm{C}_{n-1}/\mathrm{B}_{n-1} \otimes_{\Lambda} \blank \to 0$ of~\cite[(8.3)]{Dec}, with exact middle terms, and $L_{0}\mathrm{H}_{n}(\mathbf{C} \otimes_{\Lambda} \blank) \cong \mathrm{H}_{n}(\mathbf{C}) \otimes_{\Lambda} \blank$ for every complex~\cite[Section~8]{Dec}. The exact sequence above then becomes
\begin{multline*}
0 \lra \Tor_{2}^{\Lambda}(\mathrm{C}_{n-1}/\mathrm{B}_{n-1}, \blank) \lra \mathrm{H}_{n}(\mathbf{C}) \otimes_{\Lambda} \blank \\
\lra \mathrm{H}_{n}(\mathbf{C} \otimes_{\Lambda} \blank) \lra \Tor_{1}^{\Lambda}(\mathrm{C}_{n-1}/\mathrm{B}_{n-1}, \blank) \lra 0,
\end{multline*}
which is part of the universal coefficient theorem for the homology of flat complexes in~\cite[Section~8]{Dec}. Thus the first Auslander--Reiten formula of Theorem~\ref{T:AR-copresentation}, which rests on Lemma~\ref{L:sub-stab-cokernel}, and this universal coefficient theorem are two instances of one statement about functors copresented by exact functors: one computes the sub-stabilization of the cokernel, the other the quot-stabilization of the kernel.}
\end{remark}

\begin{question}\label{Q:copresentations}
Characterize the $\Bbbk$-linear Grothendieck categories in which, for every finitely presented object~$M$, the functor $\cat{A}(M, \blank)$ admits a copresentation by exact functors to $\Vect$ preserving colimits, as in Theorem~\ref{T:AR-copresentation}.
\end{question}

\begin{theorem}\label{T:AR-coefficients}
Let the notation and hypotheses be as in Theorem~\ref{T:AR-copresentation}, and let $\Lambda$ be a $\Bbbk$-algebra. Suppose that $H_{0}$, $H_{1}$, and $\cat{A}(M, \blank)$ take values in right $\Lambda$-modules, that $\Lambda$ acts on $\cat{A}(M, \blank)$ by precomposition, through a ring homomorphism $\Lambda \to \End_{\cat{A}}(M)$, and that the maps in the copresentation are $\Lambda$-linear. Let $J$ be an injective right $\Lambda$-module. Then $H_{0}$ and~$H_{1}$, as functors to $\mathrm{Mod}\mhyphen\Lambda$, have right adjoints $R_{0}$ and~$R_{1}$, the objects $R_{0}(J)$ and $R_{1}(J)$ are injective, and $\tau_{H}(M, J) := \Ker\big(d^{\sharp}_{J} : R_{1}(J) \to R_{0}(J)\big)$ satisfies
\begin{align*}
\big(\overline{B, \tau_{H}(M, J)}\big) &\simeq \Hom_{\Lambda}\big(\Ext^{1}_{\cat{A}}(M, B), J\big),\\
\Ext^{1}_{\cat{A}}\big(B, \tau_{H}(M, J)\big) &\simeq \Hom_{\Lambda}^{\mathrm{cont}}\big(\big(\underline{M, B}\big), J\big),
\end{align*}
naturally in~$B$, where $\Hom_{\Lambda}^{\mathrm{cont}}$ consists of the $\Lambda$-linear maps that vanish on some $I_{\sigma}(M, B)$. If the Hilton--Rees limit is attained at $(M, B)$, the second isomorphism takes the form $\Ext^{1}_{\cat{A}}\big(B, \tau_{H}(M, J)\big) \simeq \Hom_{\Lambda}\big(\big(\underline{M, B}\big), J\big)$.
\end{theorem}

\begin{proof}
The argument of Lemma~\ref{L:right-adjoint} shows that $\Hom_{\Lambda}\big(H_{j}(\blank), J'\big)$ is representable for every right $\Lambda$-module~$J'$, which yields $R_{j}$, and that $R_{j}(J)$ is injective, as $\Hom_{\Lambda}\big(H_{j}(\blank), J\big)$ is exact. The proof of Theorem~\ref{T:AR-copresentation} applies with two changes: in~(1), Theorem~\ref{T:rho}, applied to the adjunction between $\Cok d$ and $\Ker d^{\sharp}$ and evaluated at the injective object~$J$ of $\mathrm{Mod}\mhyphen\Lambda$, replaces Corollary~\ref{C:C consists of injectives}; in~(2), the exact functor $\Hom_{\Lambda}(\blank, J)$ replaces~$D$. Note that $\mathcal{P}(M, B)$ and the $I_{\sigma}(M, B)$ are $\Lambda$-submodules of $\cat{A}(M, B)$, as they are closed under composition with endomorphisms of~$M$.
\end{proof}

For $\Lambda = \Bbbk$ and $J = \Bbbk$, Theorem~\ref{T:AR-coefficients} is Theorem~\ref{T:AR-copresentation}. The natural choice is $\Lambda = \End_{\cat{A}}(M)$, acting on $\cat{A}(M, \blank)$ by composition, which is the setting of Krause's Auslander--Reiten duality~\cite{Kr}, formulated for injective modules over the endomorphism ring.

The translates are functorial in the following sense; in the comodule case, this strengthens the bijections of Corollary~\ref{C:tau-bijection} to an equivalence of stable categories in the right semiperfect case (Corollary~\ref{C:stable-equivalence}) and yields a fully faithful functor in general (Corollary~\ref{C:fully-faithful-comod}).

\begingroup\revisedcolor
\begin{theorem}[Stable translate theorem]\label{T:fully-faithful}
Let $\cat{A}$ be a $\Bbbk$-linear Grothendieck category and let
$\mathcal{M}$ be a class of objects $M$ for which $\cat{A}(M,\blank)$
admits a copresentation as in Theorem~\ref{T:AR-copresentation}. Choose
one such copresentation for each $M$ and write $\tau_H M$ for the
corresponding translate. Put $\cat{S}=\cat{A}/\mathcal{P}$ and give its
morphism spaces the Hilton--Rees topology.

The assignment $M\mapsto\tau_H M$ extends to a faithful $\Bbbk$-linear
functor from the full subcategory of $\cat{S}$ on $\mathcal{M}$ to
$\overline{\cat{A}}$. For every $M,M'\in\mathcal{M}$ there is an
isomorphism of vector spaces
\[
 \overline{\cat{A}}(\tau_H M,\tau_H M')
   \cong D\bigl(D_{\mathrm{cont}}\cat{S}(M,M')\bigr)
\]
under which the map on morphisms is evaluation,
$f\mapsto(\lambda\mapsto\lambda(f))$. Here the outer dual is algebraic.

The functor is full at $(M,M')$ if and only if $V=\cat{S}(M,M')$ is
complete and every open subspace of $V$ has finite codimension.
In particular, it is full on every pair with finite-dimensional $V$.
\end{theorem}

\begin{proof}
For $M\in\mathcal{M}$ put $Q_M=D_{\mathrm{cont}}\cat{S}(M,\blank)$.
By Proposition~\ref{P:HR-categorical}, composition is continuous, so
$Q_M$ is a contravariant $\Bbbk$-linear functor on $\cat{S}$. We also
regard it as a functor on $\cat{A}$. Fix, for each $M$, the natural
isomorphism
\[
  Q_M\simeq\Ext^1_{\cat{A}}(\blank,\tau_H M)
\]
of Theorem~\ref{T:AR-copresentation}(2). Since $\cat{A}$ has enough
injectives, Theorem~\ref{T:HR} applied to the opposite category gives
an isomorphism
\[
 \overline{\cat{A}}(\tau_H M,\tau_H M')
       \xrightarrow{\ \sim\ }\mathrm{Nat}(Q_M,Q_{M'}).
\]
It sends a morphism to pushout of extensions, transported by the fixed
isomorphisms. It therefore respects identities and composition
\cite[Lemma~2.7]{Kr}. Naturality with respect to scalar multiples of
identity morphisms also shows that every additive natural transformation
between the $Q_M$ is componentwise $\Bbbk$-linear.

Each $f\in\cat{S}(M,M')$ defines a transformation $\beta^f:Q_M\to Q_{M'}$
by
\[
  (\beta^f_B x)(g)=x(gf)
  \qquad(x\in Q_M(B),\ g\in\cat{S}(M',B)).
\]
Continuity of precomposition with $f$ ensures that $\beta^f_B x$ is
continuous. Associativity gives naturality and
$\beta^{f'f}=\beta^{f'}\beta^f$, and $\beta^{1_M}=1_{Q_M}$.
Transport through the preceding isomorphism defines the asserted
$\Bbbk$-linear functor.

Consider the linear map
\[
 \mathrm{Nat}(Q_M,Q_{M'})\longrightarrow DQ_M(M'),\qquad
 \alpha\longmapsto\bigl(x\longmapsto\alpha_{M'}(x)(1_{M'})\bigr).
\]
For $\psi\in DQ_M(M')$, the only possible inverse formula, by naturality
with respect to $g:M'\to B$, is
\[
  (\alpha^\psi_B x)([g])=\psi\bigl(Q_M(g)x\bigr)
  \qquad(x\in Q_M(B)).
\]
The expression is linear in $[g]$ because $Q_M$ factors through
$\cat{S}$. To check continuity, choose an epimorphism $p:E\to B$ such
that $x$ vanishes on the image of $I_p(M,B)$ in $\cat{S}(M,B)$.
This says exactly that $Q_M(p)x=0$. If $g=pu$ for some $u:M'\to E$,
then
\[
  Q_M(g)x=Q_M(u)Q_M(p)x=0.
\]
Thus $\alpha^\psi_B x$ vanishes on the image of $I_p(M',B)$, which is
open. The same epimorphism works for every $\psi$.

For $h:B'\to B$ and $g':M'\to B'$ the identity
$Q_M(hg')=Q_M(g')Q_M(h)$ gives naturality in $B$. Evaluation at
$1_{M'}$ recovers $\psi$. Conversely, for any $\alpha:Q_M\to Q_{M'}$,
naturality gives
\[
 \alpha_{M'}\bigl(Q_M(g)x\bigr)(1_{M'})
     =\bigl(Q_{M'}(g)\alpha_B(x)\bigr)(1_{M'})
     =\alpha_B(x)([g]).
\]
This proves that the two maps are inverse. Taking $\alpha=\beta^f$
shows that the corresponding functional is evaluation at $f$.

We finish by determining when evaluation is bijective. Let $U$ run
through the open linear subspaces of $V$, with transition maps
$V/U'\to V/U$ for $U'\subseteq U$. The topology is Hausdorff because the
intersection of the lifting subspaces before taking the quotient is
$\mathcal P(M,M')$. Thus for $0\ne f\in V$ there exists $U$ with $f\notin U$. A functional on
$V/U$ nonzero at $f+U$ separates $f$ from zero. This proves
faithfulness. Moreover,
\[
 D_{\mathrm{cont}}V=\bigcup_U D(V/U)\subseteq DV,\qquad
 D(D_{\mathrm{cont}}V)\cong\varprojlim_U DD(V/U).
\]
Indeed, a continuous linear form has open kernel, and a compatible
family of linear forms on the directed union defines a unique linear
form on that union. Under this identification evaluation is the composite
\[
 V\longrightarrow\varprojlim_U V/U
    \longrightarrow\varprojlim_U DD(V/U)
\]
of the completion map and the map induced by ordinary evaluation on
each quotient.

If evaluation on $V$ is onto, its composite with restriction to $D(V/U)$
is onto $DD(V/U)$ for every $U$, since linear forms on a subspace
extend to the ambient vector space. This composite factors through
evaluation on $V/U$. A vector space $W$ with surjective evaluation
$W\to DDW$ is finite-dimensional. Indeed, for an infinite basis the
coordinate forms span a proper subspace of $DW$, as the form taking
value $1$ on every basis vector lies outside that span. A nonzero
functional on $DW$ vanishing on the span cannot be evaluation at any
vector, since the coordinate forms separate points. Thus every $V/U$
is finite-dimensional. In this case the second arrow in the display
is an isomorphism, so evaluation is onto exactly when $V$ is complete.
Finally, a finite-dimensional Hausdorff linearly topologized vector
space is discrete, since an open subspace of least dimension lies in
every open subspace and hence is zero. This gives the last assertion.
\end{proof}

\begin{remark}\label{R:fully-faithful-sharp}
If the Hilton--Rees limit is attained at $(M,M')$, the smallest
lifting subspace is $\mathcal P(M,M')$. Thus zero is open in
$\cat{S}(M,M')$, and the topology is discrete. The map of
Theorem~\ref{T:fully-faithful} is then the ordinary biduality map.
It is surjective precisely when $\cat{S}(M,M')$ is finite-dimensional.
No attainment hypothesis at other pairs is needed.
\end{remark}

\begin{example}\label{E:stable-translate-DVR}
In Example~\ref{E:HR-DVR}, for $R=\Bbbk[t]_{(t)}$, there is a ring
isomorphism
\[
  \overline{\End}_{\cat{A}}(\tau_H M)\cong\Bbbk[[t]]
\]
under which the homomorphism induced by the translate is the
$t$-adic completion map $R\hookrightarrow\Bbbk[[t]]$.
\end{example}

\begin{proof}
Here $\cat{S}(M,M)=R$ with its $t$-adic topology. Put $R_n=R/t^nR$
and $W_n=DR_n$ for $n\geq 1$. Then $Q_M(M)=\bigcup_n W_n$.
Since $R_n\cong\Bbbk[t]/(t^n)$ is finite-dimensional, the vector space
isomorphism in Theorem~\ref{T:fully-faithful} identifies the stable
endomorphism space with $\varprojlim_n R_n=\Bbbk[[t]]$.

To verify multiplication, let $a=(a_n)_n$ belong to this limit and
let $\psi_a$ restrict to evaluation at $a_n$ on $W_n$. Write
$\alpha^a=\alpha^{\psi_a}$. For $s\in R$ denote its image in $R_n$
by $s_n$. If $\lambda\in W_n$, the formula in the proof of the theorem
gives
\[
 (\alpha^a_M\lambda)(s)=\psi_a(Q_M(s)\lambda)=\lambda(s_n a_n),
\]
since $(Q_M(s)\lambda)(r)=\lambda(s_n r_n)$. Thus each $W_n$ is preserved,
and $(\alpha^a_M\alpha^b_M\lambda)(s)=\lambda(s_n a_n b_n)$.
The component at $M$ determines the transformation, since it recovers
$\psi_a$ by evaluation at $1_M$. Hence $\alpha^a\alpha^b=\alpha^{ab}$
and $\alpha^1$ is the identity. The image of $r\in R$ is
$(r+t^nR)_n$ by the evaluation formula. The inclusion is proper by
Example~\ref{E:HR-DVR}.
\end{proof}
\endgroup

\begin{example}\label{E:HR-complete-DVR}
\revised{The construction of Example~\ref{E:HR-DVR} applies to the complete discrete valuation ring $R = \Bbbk[[t]]$, with fraction field $K = \Bbbk((t)) = R[1/t]$; its proof goes through verbatim, except for the last step, as the $t$-adic completion of~$R$ is now $R$ itself. Again $\underline{\End}_{\cat{A}}(M) = R$ with the $t$-adic topology, the Hilton--Rees limit is not attained, and $\Ext^{1}_{\cat{A}}(M, \tau_{H}M) \cong D_{\mathrm{cont}}R \subsetneq DR$. Now, however, $R$ is complete, and every open subspace contains some $t^{n}R$ and therefore has finite codimension, so that $R$ is linearly compact. Hence the Hilton--Rees map $\underline{\End}_{\cat{A}}(M) \to \End\big(\Ext^{1}_{\cat{A}}(M, \blank)\big) \cong \varprojlim_{n} R/t^{n}R = R$ is bijective, although the limit is not attained, and, by Theorem~\ref{T:fully-faithful}, $\tau_{H}$ is full at $(M, M)$, although $\underline{\End}_{\cat{A}}(M)$ is infinite-dimensional. Thus attainment, completeness, and finite-dimensionality are distinct: attainment implies that the Hilton--Rees map is bijective, but not conversely, and fullness of the translate at a pair is governed by linear compactness rather than by finite dimension.}

\begingroup\revisedcolor
The following table compares Examples~\ref{E:HR-DVR} and~\ref{E:stable-translate-DVR} with the present one.
\begin{center}
\renewcommand{\arraystretch}{1.1}
\begin{tabular}{@{}lcc@{}}
\hline
 & $R = \Bbbk[t]_{(t)}$ & $R = \Bbbk[[t]]$ \\
\hline
Hilton--Rees limit attained & no & no \\
$R$ complete & no & yes \\
$R$ linearly compact & no & yes \\
Hilton--Rees map surjective & no & yes \\
$D_{\mathrm{cont}}R = DR$ & no & no \\
$\tau_{H}$ full at $(M, M)$ & no & yes \\
\hline
\end{tabular}
\end{center}
\endgroup
\end{example}

\subsection{Presentations by small projective objects}\label{SS:small-projectives}

We now specialize to presentations by small projective objects, beginning with an analogue of the Nakayama functor $D\Hom_{\Lambda}(\blank, \Lambda)$ of an artin algebra~$\Lambda$.

\begin{lemma}\label{L:nu-general}
Let $\cat{A}$ be a $\Bbbk$-linear Grothendieck category, and let $P$ be a small projective object of~$\cat{A}$. There exist an injective object $\nu P$ and isomorphisms
\[
\eta^{P}_{Y} : \cat{A}(Y, \nu P) \overset{\simeq}{\lra} D\cat{A}(P, Y)
\]
natural in $Y \in \cat{A}$. Moreover, for every morphism $f : P \to P'$ of small projective objects, there is a unique morphism $\nu f : \nu P \to \nu P'$ such that
\[
\eta^{P'}_{Y} \circ \cat{A}(Y, \nu f) = D\cat{A}(f, Y) \circ \eta^{P}_{Y}
\]
for all~$Y$. Thus $\nu$ is a $\Bbbk$-linear functor from the category of small projective objects to that of injective objects.
\end{lemma}

\begin{proof}
The functor $\cat{A}(P, \blank)$ is exact, as $P$ is projective, and it preserves colimits, as it is exact and commutes with direct sums and every colimit is the cokernel of a morphism between direct sums. By Lemma~\ref{L:right-adjoint}, it has a right adjoint~$R_{P}$, and $\nu P := R_{P}(\Bbbk)$ is injective; the adjunction isomorphisms at $V = \Bbbk$ are the isomorphisms $\eta^{P}_{Y}$. Finally, let $f : P \to P'$ be a morphism of small projective objects. Transporting the natural transformation $D\cat{A}(f, \blank) : D\cat{A}(P, \blank) \to D\cat{A}(P', \blank)$ along $\eta^{P}$ and $\eta^{P'}$, we obtain a natural transformation from $\cat{A}(\blank, \nu P)$ to $\cat{A}(\blank, \nu P')$. By the Yoneda lemma, it is of the form $\cat{A}(\blank, \nu f)$ for a unique morphism $\nu f : \nu P \to \nu P'$. The uniqueness implies that $\nu$ preserves identities, composition, and $\Bbbk$-linear combinations of morphisms.
\end{proof}

In the terminology of Liu and Niu~\cite[(5.4)]{LN}, Lemma~\ref{L:nu-general} says that the small projective objects of a $\Bbbk$-linear Grothendieck category always admit a Nakayama functor.

\begin{lemma}\label{L:F_M-adjoint}
Let $\cat{A}$ be a $\Bbbk$-linear Grothendieck category, let $P_{1} \overset{d}{\lra} P_{0} \lra M \lra 0$ be an exact sequence in~$\cat{A}$ with $P_{0}$ and~$P_{1}$ small projective, and let $F_{M}$ be as in Lemma~\ref{L:sub-stab-Ext}, regarded as a functor $\cat{A} \to \Vect$. Then $F_{M}$ has a right adjoint~$G_{M}$, and
\[
G_{M}(\Bbbk) \simeq \Ker\big(\nu P_{1} \overset{\nu d}{\lra} \nu P_{0}\big).
\]
\end{lemma}

\begin{proof}
By the proof of Lemma~\ref{L:nu-general}, the functors $(P_{i}, \blank)$ have right adjoints whose values at~$\Bbbk$ are the objects $\nu P_{i}$, and, by the defining property of~$\nu d$ in Lemma~\ref{L:nu-general}, the natural transformation corresponding to $(d, \blank)$ as in Lemma~\ref{L:adjoint-cokernel} is~$\nu d$ at~$\Bbbk$. Hence the assertion follows from Lemma~\ref{L:adjoint-cokernel}.
\end{proof}

\begin{theorem}[cf.~{\cite[Theorem~2.3.3]{LL}}]\label{T:AR-Grothendieck}
Let $\cat{A}$ be a $\Bbbk$-linear Grothendieck category, let $P_{1} \overset{d}{\lra} P_{0} \lra M \lra 0$ be an exact sequence in~$\cat{A}$ with $P_{0}$ and~$P_{1}$ small projective, and put $\tau M := \Ker(\nu d)$.
\begin{enumerate}
\item[\textup{(1)}] For every object~$B$, there is an isomorphism
\[
\big(\overline{B, \tau M}\big) \simeq D\Ext^{1}_{\cat{A}}(M, B),
\]
natural in~$B$, where $\big(\overline{B, \tau M}\big)$ denotes $\cat{A}(B, \tau M)$ modulo the morphisms factoring through injective objects.
\item[\textup{(2)}] If $\cat{A}$ has enough projectives, then for every object~$B$, there is an isomorphism
\[
\Ext^{1}_{\cat{A}}(B, \tau M) \simeq D\big(\underline{M, B}\big),
\]
natural in~$B$, where $\big(\underline{M, B}\big)$ denotes $\cat{A}(M, B)$ modulo the morphisms factoring through projective objects.
\end{enumerate}
\end{theorem}

\begin{proof}
The sequence $0 \to (M, \blank) \to (P_{0}, \blank) \overset{(d, \revised{\blankd})}{\lra} (P_{1}, \blank)$ is exact, and its last two terms are exact functors preserving colimits. By the proof of Lemma~\ref{L:F_M-adjoint}, the object $\tau_{H}M$ of Theorem~\ref{T:AR-copresentation} for this copresentation is $\Ker \nu d = \tau M$. Hence (1) follows from Theorem~\ref{T:AR-copresentation}(1). If $\cat{A}$ has enough projectives and $\sigma : P \to B$ is an epimorphism with $P$ projective, then $I_{\sigma}(M, B)$ is the smallest element of $\mathcal{I}(M, B)$, and $\mathcal{P}(M, B)$ consists of the morphisms factoring through projective objects (Section~\ref{SS:HR}); hence (2) follows from Theorem~\ref{T:AR-copresentation}(2).
\end{proof}

\begin{remark}\label{R:AR-Grothendieck}
For the category of left modules over a $\Bbbk$-algebra~$\Lambda$, the small projective objects are the finitely generated projective modules, $\nu P \cong D\Hom_{\Lambda}(P, \Lambda)$, and $\tau M \cong D\Tr M$, so that, for $J = \Bbbk$, Theorem~\ref{T:AR-Grothendieck}(1) recovers the Auslander--Reiten formula of Example~\ref{E:AR-modules}, and Theorem~\ref{T:AR-Grothendieck}(2) yields the second classical formula $\Ext^{1}_{\Lambda}(B, D\Tr M) \simeq D\underline{\Hom}_{\Lambda}(M, B)$ for every module~$B$. If $\cat{A}$ is locally finitely presented, then $\tau M$ represents the same functor on the stable category modulo injectives as the Auslander--Reiten translate $\tau(M, \Bbbk)$ of Krause~\cite[Corollary~2.13]{Kr}, and the two objects are therefore isomorphic in that category; see Remark~\ref{R:Krause}. \revised{Lin and Zhu~\cite{LZ} construct an analogue of the Nakayama functor of Lemma~\ref{L:nu-general}, with respect to the duality $\Hom_{\mathbb{Z}}(\blank, \mathbb{Q}/\mathbb{Z})$, for compact projective objects of cocomplete abelian categories with a projective generator, by means of an Eilenberg--Watts type representability theorem, and deduce Auslander--Reiten formulas as in Theorem~\ref{T:AR-Grothendieck} from~\cite[Theorem~2.3.3]{LL}.}
\end{remark}

\begin{remark}\label{R:left-derived}
In the theorems of Sections~\ref{S:cov-left}--\ref{S:contra-left}, the comparison maps take values in Hom functors, which are left-exact; accordingly, zeroth right-derived functors appear in their conclusions (Propositions~\ref{P:rho-universal} and~\ref{P:rho-universal-dual}). Zeroth left-derived functors enter through the stable Hom functors themselves, which are quot-stabilizations by Lemma~\ref{L:duality-stab}, and duality converts them into sub-stabilizations. Theorem~\ref{T:AR-Grothendieck} exhibits both Auslander--Reiten formulas in this form: each identifies a quot-stabilized Hom functor with the dual of a sub-stabilized functor, namely $\overline{F_{M}}$ in~(1) and $\overline{D(M, \blank)}$ in~(2); indeed, with enough projectives, Lemmas~\ref{L:sub-stab-Ext-dual} and~\ref{L:duality-stab} give $\Ext^{1}_{\cat{A}}(\blank, \tau M) \cong \overline{D(M, \blank)} \cong D\big(\underline{M, \blank}\big)$, since the cokernel of $(\blank, \nu d)$ is isomorphic to $D(M, \blank)$. When there are enough projectives, the universal transformation from a right-exact functor to a given functor~$H$ is $L_{0}H \to H$; however, unlike the universal transformation from a finitely presented functor to a left-exact functor, whose target is represented by the defect (Lemma~\ref{L:defect-reflection}), $L_{0}H$ need not be representable, and an explicit description of it may require additional structure, such as a tensor product. For instance, for a finitely generated module~$X$ over a ring~$\Lambda$, one has $L_{0}\Hom_{\Lambda}(X, \blank) \cong \Hom_{\Lambda}(X, \Lambda) \otimes_{\Lambda} \blank$~\cite[Section~6, after Corollary~6.6]{Dec}. A first instance of such a tensor version is the theory of tensor-copresented functors in~\cite[Section~7]{Dec}. Tensor and cohom versions of the stabilization theorems, which would describe zeroth left-derived functors explicitly, will be considered elsewhere.
\end{remark}

We now turn to almost split sequences. A projective presentation $P_{1} \overset{d}{\lra} P_{0} \overset{\pi}{\lra} M \lra 0$ in an abelian category is said to be minimal if $\pi$ and the epimorphism $P_{1} \to \Ker \pi$ induced by~$d$ are projective covers, i.e., epimorphisms from projective objects with superfluous kernels. A non-split exact sequence $0 \to A \overset{f}{\lra} E \overset{g}{\lra} C \to 0$ is called almost split if $f$ is left almost split and $g$ is right almost split, i.e., every morphism $A \to Y$ that is not a split monomorphism \revised{extends along}~$f$, and every morphism $Y \to C$ that is not a split epimorphism \revised{lifts against}~$g$. For an object~$M$, we write $\underline{\End}_{\cat{A}}(M) := \big(\underline{M, M}\big)$.

\begin{proposition}\label{P:tau-presentation}
Let $\cat{A}$ be a $\Bbbk$-linear Grothendieck category, let $M$ be an object with a minimal projective presentation $P'_{1} \overset{d'}{\lra} P'_{0} \lra M \lra 0$ by small projective objects, and put $\tau M := \Ker \nu d'$. If $P_{1} \overset{d}{\lra} P_{0} \lra M \lra 0$ is another exact sequence with $P_{0}$ and $P_{1}$ small projective, then there is a small projective object~$Q$ such that
\[
\Ker \nu d \simeq \tau M \oplus \nu Q.
\]
In particular, $\big(\overline{B, \Ker \nu d}\big) \simeq \big(\overline{B, \tau M}\big)$ for every object~$B$, and $\tau M$ does not depend, up to isomorphism, on the choice of the minimal projective presentation.
\end{proposition}

\begin{proof}
Let $\pi : P_{0} \to M$ and $\pi' : P'_{0} \to M$ be the given epimorphisms, and put $K_{0} := \Ker \pi$ and $K'_{0} := \Ker \pi'$. Since $P_{0}$ is projective, there is a morphism $g : P_{0} \to P'_{0}$ with $\pi' g = \pi$. Then $\Imr g + K'_{0} = P'_{0}$, and as $K'_{0}$ is superfluous in $P'_{0}$, the morphism~$g$ is an epimorphism. Since $P'_{0}$ is projective, $g$ splits, so that $P_{0} = P''_{0} \oplus Q_{0}$, where $g$ restricts to an isomorphism $P''_{0} \to P'_{0}$ and $Q_{0} := \Ker g \subseteq K_{0}$. It follows that $K_{0} = (K_{0} \cap P''_{0}) \oplus Q_{0}$ and that $g$ restricts to an isomorphism $K_{0} \cap P''_{0} \to K'_{0}$. Thus, under the isomorphism $P_{0} \to P'_{0} \oplus Q_{0}$ induced by~$g$, the subobject $K_{0}$ corresponds to $K'_{0} \oplus Q_{0}$.

Let $p'_{1} : P'_{1} \to K'_{0}$ be the projective cover induced by~$d'$. Then $p'_{1} \oplus \mathrm{id}_{Q_{0}} : P'_{1} \oplus Q_{0} \to K'_{0} \oplus Q_{0}$ is a projective cover as well. Applying the argument of the preceding paragraph to the epimorphism $P_{1} \to K_{0} \simeq K'_{0} \oplus Q_{0}$ induced by~$d$, we obtain a decomposition $P_{1} = P''_{1} \oplus Q$, where $P''_{1} \simeq P'_{1} \oplus Q_{0}$ compatibly with the morphisms to $K'_{0} \oplus Q_{0}$, and $Q$ is mapped to zero. Consequently, $d$ is isomorphic, in the category of morphisms of~$\cat{A}$, to
\[
d' \oplus \mathrm{id}_{Q_{0}} \oplus (Q \to 0) : P'_{1} \oplus Q_{0} \oplus Q \lra P'_{0} \oplus Q_{0}.
\]
Since $\nu$ is additive (Lemma~\ref{L:nu-general}), $\nu d$ is isomorphic to $\nu d' \oplus \mathrm{id}_{\nu Q_{0}} \oplus (\nu Q \to 0)$, and therefore $\Ker \nu d \simeq \Ker \nu d' \oplus \nu Q = \tau M \oplus \nu Q$. As $\nu Q$ is injective, the second assertion follows. If both presentations are minimal, then $Q_{0}$ and~$Q$ are direct summands contained in superfluous subobjects, hence zero, which gives the last assertion.
\end{proof}

\begin{lemma}[cf.~{\cite[Lemma~5.6]{LN}}]\label{L:nu-faithful}
Let $\cat{A}$ be a $\Bbbk$-linear Grothendieck category. The functor~$\nu$ of Lemma~\ref{L:nu-general} is faithful. If $P$ and~$P'$ are small projective objects with $\cat{A}(P, P')$ finite-dimensional, then $\nu$ induces a bijection $\cat{A}(P, P') \to \cat{A}(\nu P, \nu P')$.
\end{lemma}

\begin{proof}
If $\nu f = 0$ for a morphism $f : P \to P'$, then $D\cat{A}(f, Y) = 0$ for every~$Y$ by Lemma~\ref{L:nu-general}, so that $\cat{A}(f, Y) = 0$; taking $Y = P'$ and evaluating at $\mathrm{id}_{P'}$, we obtain $f = 0$. Now suppose that $\cat{A}(P, P')$ is finite-dimensional. The isomorphisms $\eta^{P'}_{\nu P}$ and $\eta^{P}_{P'}$ yield $\cat{A}(\nu P, \nu P') \cong D\cat{A}(P', \nu P) \cong DD\cat{A}(P, P')$, so that $\cat{A}(\nu P, \nu P')$ has the same finite dimension as $\cat{A}(P, P')$. As $\nu$ is $\Bbbk$-linear and injective on $\cat{A}(P, P')$, it is bijective.
\end{proof}

\section{Reduced translates and almost split sequences}\label{S:AR-sequences}

\revised{We now construct almost split sequences, first from projective presentations (Theorem~\ref{T:AR-seq-Groth}) and then from exact copresentations, via reduced translates (Theorem~\ref{T:AR-seq-copres}).}

\begin{theorem}[cf.~{\cite[Theorem~2.5.1]{LL}}]\label{T:AR-seq-Groth}
Let $\cat{A}$ be a $\Bbbk$-linear Grothendieck category with enough projectives, and let $M$ be a non-projective object with $\End_{\cat{A}}(M)$ local. Suppose that $M$ has a minimal projective presentation $P_{1} \overset{d}{\lra} P_{0} \overset{\pi}{\lra} M \lra 0$ with $P_{0}$ and~$P_{1}$ small and $\cat{A}(P_{i}, P_{j})$ finite-dimensional for $i, j \in \{0, 1\}$, and put $\tau M := \Ker(\nu d)$. Then $\End_{\cat{A}}(\tau M)$ is a local ring, and there is an almost split sequence
\[
0 \lra \tau M \lra E \lra M \lra 0
\]
in~$\cat{A}$.
\end{theorem}

\begin{proof}
We first show that $\End_{\cat{A}}(\tau M)$ is local. Let $\alpha \in \End_{\cat{A}}(\tau M)$. As $\nu P_{1}$ is injective (Lemma~\ref{L:nu-general}), $\alpha$ extends to an endomorphism $\alpha_{1}$ of $\nu P_{1}$. As $\alpha_{1}$ maps $\tau M = \Ker \nu d$ into itself, $\nu d \circ \alpha_{1}$ vanishes on $\Ker \nu d$ and therefore factors through the image of $\nu d$; as $\nu P_{0}$ is injective, there is an endomorphism $\alpha_{0}$ of $\nu P_{0}$ with $\alpha_{0} \circ \nu d = \nu d \circ \alpha_{1}$. By Lemma~\ref{L:nu-faithful}, $\alpha_{j} = \nu\beta_{j}$ for unique endomorphisms $\beta_{j}$ of~$P_{j}$, $j = 0, 1$, and $d\beta_{1} = \beta_{0}d$, as $\nu$ is faithful. Hence $\beta_{0}$ induces an endomorphism $\gamma$ of~$M$ with $\gamma\pi = \pi\beta_{0}$. \revised{Thus we obtain the commutative diagrams with exact rows
\[
\begin{tikzcd}[ampersand replacement=\&, column sep=2em, row sep=2em]
0 \arrow[r] \& \tau M \arrow[r] \arrow[d, "\alpha"'] \& \nu P_{1} \arrow[r, "\nu d"] \arrow[d, "\alpha_{1}"] \& \nu P_{0} \arrow[d, "\alpha_{0}"] \\
0 \arrow[r] \& \tau M \arrow[r] \& \nu P_{1} \arrow[r, "\nu d"] \& \nu P_{0}
\end{tikzcd}
\qquad\qquad
\begin{tikzcd}[ampersand replacement=\&, column sep=2em, row sep=2em]
P_{1} \arrow[r, "d"] \arrow[d, "\beta_{1}"'] \& P_{0} \arrow[r, "\pi"] \arrow[d, "\beta_{0}"] \& M \arrow[r] \arrow[d, "\gamma"] \& 0 \\
P_{1} \arrow[r, "d"] \& P_{0} \arrow[r, "\pi"] \& M \arrow[r] \& 0
\end{tikzcd}
\]
the right-hand square of the first being the image under~$\nu$ of the left-hand square of the second.} If $(\alpha_{1}', \alpha_{0}')$ is another choice, leading to $\beta_{1}'$, $\beta_{0}'$, and~$\gamma'$, then $\alpha_{1} - \alpha_{1}'$ vanishes on $\tau M = \Ker \nu d$ and therefore, by the injectivity of $\nu P_{1}$, factors as $s \circ \nu d$ for some $s : \nu P_{0} \to \nu P_{1}$. By Lemma~\ref{L:nu-faithful}, $s = \nu t$ for some $t : P_{0} \to P_{1}$, and we obtain $\beta_{1} - \beta_{1}' = td$, and hence $(\beta_{0} - \beta_{0}' - dt)d = 0$. Thus $\beta_{0} - \beta_{0}' - dt$ vanishes on $\Imr d = \Ker \pi$ and factors as $w\pi$ for some $w : M \to P_{0}$, so that $\gamma - \gamma' = \pi w$ factors through the projective object~$P_{0}$. \revised{In other words, the differences fit into the commutative diagram
\[
\begin{tikzcd}[ampersand replacement=\&, column sep=5.4em, row sep=3em]
P_{1} \arrow[r, "d"] \arrow[d, "\beta_{1} - \beta_{1}'"'] \& P_{0} \arrow[r, "\pi"] \arrow[d, "\beta_{0} - \beta_{0}'"'] \arrow[dl, dashed, "t"{description, pos=0.74}] \& M \arrow[r] \arrow[d, "\gamma - \gamma'"] \arrow[dl, dashed, "w"{description, pos=0.74}] \& 0 \\
P_{1} \arrow[r, "d"'] \& P_{0} \arrow[r, "\pi"'] \& M \arrow[r] \& 0
\end{tikzcd}
\]
with $\beta_{1} - \beta_{1}' = td$, $\beta_{0} - \beta_{0}' = dt + w\pi$, and $\gamma - \gamma' = \pi w$; the diagonal arrows form a homotopy, and the last component shows that $\gamma - \gamma'$ factors through~$P_{0}$.} Consequently, the class of~$\gamma$ in $\underline{\End}_{\cat{A}}(M)$ depends only on~$\alpha$. Moreover, if $(\alpha_{1}, \alpha_{0})$ and $(\alpha_{1}', \alpha_{0}')$ are choices for $\alpha$ and~$\alpha'$, then $(\alpha_{1} + \alpha_{1}', \alpha_{0} + \alpha_{0}')$ and $(\alpha_{1}\alpha_{1}', \alpha_{0}\alpha_{0}')$ are choices for $\alpha + \alpha'$ and~$\alpha\alpha'$, leading, by the uniqueness of the~$\beta_{j}$, to $\gamma + \gamma'$ and~$\gamma\gamma'$, and $(1, 1)$ is a choice for~$1$. Hence the assignment $\alpha \mapsto \gamma$ yields a well-defined ring homomorphism $\Phi : \End_{\cat{A}}(\tau M) \to \underline{\End}_{\cat{A}}(M)$.

The ideal of endomorphisms of~$M$ factoring through projective objects is proper, as $M$ is not projective. Hence it is contained in the radical of the local ring $\End_{\cat{A}}(M)$, so that $\underline{\End}_{\cat{A}}(M)$ is a nonzero local ring and an endomorphism of~$M$ whose image in $\underline{\End}_{\cat{A}}(M)$ is a unit is an automorphism. We claim that $\Phi$ reflects units. If $\Phi(\alpha)$ is a unit, then $\gamma$ is an automorphism. Since $\pi\beta_{0} = \gamma\pi$ is an epimorphism, $\Imr \beta_{0} + \Ker \pi = P_{0}$, and as $\Ker \pi$ is superfluous, $\beta_{0}$ is an epimorphism. As $P_{0}$ is projective, $\beta_{0}$ splits, and its kernel, a direct summand of~$P_{0}$ contained in $\Ker(\gamma\pi) = \Ker \pi$, is zero, because a direct summand contained in a superfluous subobject is zero. Thus $\beta_{0}$ is an automorphism. It maps $\Ker \pi$ onto itself, and as the epimorphism $P_{1} \to \Ker \pi$ induced by~$d$ is a projective cover, the same argument shows that $\beta_{1}$ is an automorphism. Hence $\alpha_{0}$ and~$\alpha_{1}$ are automorphisms, and since $\alpha_{0} \circ \nu d = \nu d \circ \alpha_{1}$, the automorphism $\alpha_{1}$ maps $\Ker \nu d = \tau M$ onto itself; thus $\alpha$ is an automorphism. Consequently, the non-units of $\End_{\cat{A}}(\tau M)$ are precisely the elements of the preimage under~$\Phi$ of the radical of $\underline{\End}_{\cat{A}}(M)$, and they form an ideal. As $\Phi(1) = 1 \neq 0$, the ring $\End_{\cat{A}}(\tau M)$ is nonzero, and therefore it is local.

Next, choose a linear form $\varphi$ on the local algebra $\underline{\End}_{\cat{A}}(M)$ that vanishes on its radical and satisfies $\varphi(1) \neq 0$; such a form exists, as $1$ does not lie in the radical. By Theorem~\ref{T:AR-Grothendieck}(2), applied with $B = M$, the form $\varphi$ corresponds to a nonzero element $\xi \in \Ext^{1}_{\cat{A}}(M, \tau M)$, represented by a non-split exact sequence
\[
0 \lra \tau M \overset{f}{\lra} E \overset{g}{\lra} M \lra 0.
\]
Let $h : B \to M$ be a morphism that is not a split epimorphism. By the naturality in~$B$ of the isomorphism of Theorem~\ref{T:AR-Grothendieck}(2), the pullback $h^{*}\xi \in \Ext^{1}_{\cat{A}}(B, \tau M)$ corresponds to the linear form $[x] \mapsto \varphi([hx])$ on $\big(\underline{M, B}\big)$, where $[\,\cdot\,]$ denotes residue classes\revised{: in the commutative square
\[
\begin{tikzcd}[ampersand replacement=\&, column sep=3.4em, row sep=2.4em]
\Ext^{1}_{\cat{A}}(M, \tau M) \arrow[r, "\simeq"] \arrow[d, "h^{*}"'] \& D\big(\underline{M, M}\big) \arrow[d, "D(\underline{M{,}\, h})"] \\
\Ext^{1}_{\cat{A}}(B, \tau M) \arrow[r, "\simeq"] \& D\big(\underline{M, B}\big)
\end{tikzcd}
\]
the class~$\xi$ corresponds to~$\varphi$, and $D(\underline{M, h})$ sends $\varphi$ to $[x] \mapsto \varphi([hx])$}. For every $x : M \to B$, the endomorphism $hx$ of~$M$ is not an automorphism, as $h$ is not a split epimorphism; hence its image lies in the radical of $\underline{\End}_{\cat{A}}(M)$, and $\varphi([hx]) = 0$. Therefore $h^{*}\xi = 0$, i.e., $h$ \revised{lifts against}~$g$. Thus $g$ is right almost split.

Finally, let $h : \tau M \to Y$ be a morphism that is not a split monomorphism, and suppose that $h$ does not \revised{extend along}~$f$. Then the pushout $h_{*}\xi \in \Ext^{1}_{\cat{A}}(M, Y)$ is nonzero, so that its epimorphism onto~$M$ is not a split epimorphism and therefore \revised{lifts against}~$g$. This yields a morphism from the extension $h_{*}\xi$ to the extension~$\xi$ that is the identity on~$M$\revised{; let $u : Y \to \tau M$ be its component on the left. Placing this morphism under the canonical morphism from~$\xi$ to $h_{*}\xi$, whose middle term is the pushout $Y \sqcup_{\tau M} E$, we obtain the commutative diagram
\[
\begin{tikzcd}[ampersand replacement=\&, column sep=2.2em, row sep=2em]
\xi : \& 0 \arrow[r] \& \tau M \arrow[r, "f"] \arrow[d, "h"'] \& E \arrow[r, "g"] \arrow[d] \& M \arrow[r] \arrow[d, equal] \& 0 \\
h_{*}\xi : \& 0 \arrow[r] \& Y \arrow[r] \arrow[d, "u"'] \& Y \sqcup_{\tau M} E \arrow[r] \arrow[d] \& M \arrow[r] \arrow[d, equal] \& 0 \\
\xi : \& 0 \arrow[r] \& \tau M \arrow[r, "f"] \& E \arrow[r, "g"] \& M \arrow[r] \& 0
\end{tikzcd}
\]
whose outer frame is a morphism of extensions from~$\xi$ to itself with left component~$uh$ and right component~$1_{M}$. By~(E2), $u$ satisfies} $(uh)_{*}\xi = \xi$. Since $h$ is not a split monomorphism, $uh$ is not an automorphism and therefore lies in the radical of the local ring $\End_{\cat{A}}(\tau M)$. Hence $(1 - uh)_{*}\xi = 0$, and as $1 - uh$ is an automorphism, $\xi = 0$, a contradiction. Thus $f$ is left almost split, and the sequence is almost split.
\end{proof}

The hypothesis that $M$ has a minimal projective presentation can be removed by passing from Theorem~\ref{T:AR-Grothendieck} to Theorem~\ref{T:AR-copresentation}, provided injective direct summands are split off from the translate. We need two lemmas.

\begin{lemma}\label{L:inj-radical}
Let $\cat{A}$ be an abelian category in which every object has an injective envelope, and let $X$ be an object without nonzero injective direct summands. Then every endomorphism of~$X$ factoring through an injective object lies in the Jacobson radical of $\End_{\cat{A}}(X)$. In particular, an endomorphism of~$X$ whose residue class modulo morphisms factoring through injective objects is invertible is an automorphism.
\end{lemma}

\begin{proof}
As the endomorphisms of~$X$ factoring through injective objects form a two-sided ideal, it suffices to show that $1 - f$ is an automorphism whenever $f = ba$ with $a : X \to I$, $b : I \to X$, and $I$ injective. Suppose that $K := \Ker(1 - f)$ is nonzero. Then $f$ restricts to the identity on~$K$. By the injectivity of~$I$, the restriction of~$a$ to~$K$ extends to a morphism $c : E(K) \to I$, where $E(K)$ is an injective envelope of~$K$. The restriction of $bc : E(K) \to X$ to~$K$ is the inclusion of~$K$, so that $bc$ is a monomorphism, $K$ being essential in $E(K)$. Thus $X$ has a nonzero injective subobject, which is a direct summand, a contradiction. Hence $1 - f$ is a monomorphism, and by the injectivity of~$I$, there is $a' : X \to I$ with $a'(1 - f) = a$. Then $(1 + ba')(1 - f) = 1 - f + ba = 1$, so that $1 - f$ is a split monomorphism. Write $X = \Imr(1 - f) \oplus L$, and let $q : X \to L$ be the projection. As $q(1 - f) = 0$, we have $q = qf = qba$; restricting to~$L$, we see that the identity of~$L$ factors through~$I$, so that $L$ is injective and hence zero. Thus $1 - f$ is an automorphism. The last assertion follows, as invertibility modulo an ideal contained in the radical implies invertibility.
\end{proof}

\begin{lemma}\label{L:inj-decomp}
Let $\cat{A}$ be a Grothendieck category in which direct sums of injective objects are injective, for instance, a locally noetherian Grothendieck category. Then every object~$X$ decomposes as $X = N \oplus J$, where $J$ is injective and $N$ has no nonzero injective subobjects; in particular, $N$ has no nonzero injective direct summands.
\end{lemma}

\begin{proof}
Call a family of nonzero injective subobjects of~$X$ independent if the induced morphism from their direct sum to~$X$ is a monomorphism. As filtered colimits are exact, a family is independent if and only if all its finite subfamilies are, so that Zorn's lemma yields a maximal independent family $(E_{i})_{i}$. Its direct sum $J$ is injective by assumption and hence a direct summand: $X = N \oplus J$. If $N$ had a nonzero injective subobject~$E$, then $(E_{i})_{i}$ together with~$E$ would be independent, as $N \cap J = 0$, contradicting maximality.
\end{proof}

\begin{proposition}\label{P:stable-iso-reduced}
Let $\cat{A}$ be an abelian category in which every object has an injective envelope, and let $X$ and~$Y$ be objects without nonzero injective direct summands. If $X$ and~$Y$ are isomorphic in the stable category modulo injective objects, then they are isomorphic in~$\cat{A}$.
\end{proposition}

\begin{proof}
Let $f : X \to Y$ and $g : Y \to X$ represent mutually inverse isomorphisms in the stable category. Then $1_{X} - gf$ and $1_{Y} - fg$ factor through injective objects, so that $gf$ and $fg$ are automorphisms by Lemma~\ref{L:inj-radical}. Hence $f$ has a left and a right inverse, and it is an isomorphism.
\end{proof}

In particular, under the hypotheses of Lemma~\ref{L:inj-decomp}, the objects obtained from the translates $\tau_{H}M$ of Theorem~\ref{T:AR-copresentation} by splitting off injective direct summands do not depend, up to isomorphism, on the chosen copresentation (Remark~\ref{R:copresentation-independence}); we call them reduced translates.

\begin{theorem}[\revised{Reduced translate theorem}]\label{T:AR-seq-copres}
Let $\cat{A}$ be a $\Bbbk$-linear Grothendieck category in which direct sums of injective objects are injective, and let $M$ be a non-projective object with $\End_{\cat{A}}(M)$ local and \revised{every open subspace of $\underline{\End}_{\cat{A}}(M)$, for the Hilton--Rees topology, of finite codimension, for instance, with $\underline{\End}_{\cat{A}}(M)$ finite-dimensional}. Let $0 \to \cat{A}(M, \blank) \to H_{0} \overset{d}{\lra} H_{1}$ be a copresentation as in Theorem~\ref{T:AR-copresentation}, and write $\tau_{H}M = N \oplus J$ as in Lemma~\ref{L:inj-decomp}. Then $\End_{\cat{A}}(N)$ is local, and there is an almost split sequence
\[
0 \lra N \lra E \lra M \lra 0
\]
in~$\cat{A}$. If, moreover, $M$ satisfies the hypotheses of Theorem~\ref{T:AR-seq-Groth}, then $N \cong \tau M$.
\end{theorem}

\begin{proof}
As $J$ is injective, the two Auslander--Reiten formulas of Theorem~\ref{T:AR-copresentation} remain valid with $N$ in place of $\tau_{H}M$: we have $\big(\overline{B, N}\big) \simeq D\Ext^{1}_{\cat{A}}(M, B)$ and $\Ext^{1}_{\cat{A}}(B, N) \simeq D_{\mathrm{cont}}\big(\underline{M, B}\big)$, naturally in~$B$. \revised{Put $R := \underline{\End}_{\cat{A}}(M)$, so that $\Ext^{1}_{\cat{A}}(M, N) \simeq D_{\mathrm{cont}}R$. The ring~$R$ is a quotient of the local ring $\End_{\cat{A}}(M)$, and it is nonzero, as $1_{M} \notin \mathcal{P}(M, M)$, $M$ being non-projective; hence $R$ is local. Moreover, some $I_{p}(M, M)$ does not contain~$1_{M}$, and its image in~$R$ is an open proper right ideal, hence contained in $\rad R$. Thus $\rad R$ is open, so that $D_{\mathrm{cont}}R \neq 0$, and therefore $\Ext^{1}_{\cat{A}}(M, N) \neq 0$ and $N \neq 0$.}

\revised{The basic open subspaces of~$R$, the images of the subgroups $I_{p}(M, M)$, are right ideals, of finite codimension by hypothesis. For such a right ideal~$U$, the annihilator $\mathfrak{a}_{U} := \{r \in R : Rr \subseteq U\}$ of the right $R$-module $R/U$ is a two-sided ideal contained in~$U$, of finite codimension, as the action on the right $R$-module $R/U$ embeds $(R/\mathfrak{a}_{U})^{\mathrm{op}}$ in $\End_{\Bbbk}(R/U)$. It is open: if $a_{1}, \ldots, a_{n}$ represent a basis of $R/U$, then $\mathfrak{a}_{U}$ is the intersection of the preimages of~$U$ under the left multiplications by the~$a_{i}$, which are continuous by Proposition~\ref{P:HR-categorical}(1). Hence the open two-sided ideals~$\mathfrak{a}$ of finite codimension form a basis of neighborhoods of zero, and Theorem~\ref{T:fully-faithful}, applied to $\mathcal{M} = \{M\}$, gives
\[
\overline{\End}_{\cat{A}}(\tau_{H}M) \cong D(D_{\mathrm{cont}}R) \cong \varprojlim_{\mathfrak{a}} R/\mathfrak{a} =: \widehat{R}.
\]
This identification is a ring isomorphism. Indeed, let $a = (a_{\mathfrak{a}})$ and $b = (b_{\mathfrak{a}})$ belong to~$\widehat{R}$, let $\alpha^{a}$ and~$\alpha^{b}$ be the corresponding transformations, and, for $s \in R$, let $s_{\mathfrak{a}}$ be its image in $R/\mathfrak{a}$. As in the proof of Example~\ref{E:stable-translate-DVR}, for $\lambda \in D(R/\mathfrak{a})$,
\[
(\alpha^{a}_{M}\lambda)(s) = \lambda(s_{\mathfrak{a}}a_{\mathfrak{a}}), \qquad\text{hence}\qquad (\alpha^{a}_{M}\alpha^{b}_{M}\lambda)(s) = \lambda(s_{\mathfrak{a}}a_{\mathfrak{a}}b_{\mathfrak{a}}),
\]
and, as the component at~$M$ determines the transformation, $\alpha^{a}\alpha^{b} = \alpha^{ab}$. Each quotient $R/\mathfrak{a}$ with $\mathfrak{a} \neq R$ is a local ring with residue ring $R/\rad R$, and therefore $\widehat{R}$ is local: an element whose image in $R/\rad R$ is nonzero is invertible in every such quotient, and the inverses are compatible. As $J$ is injective, the inclusion of~$N$ into $\tau_{H}M$ and the projection onto~$N$ are mutually inverse isomorphisms in the stable category~$\overline{\cat{A}}$, so that $\overline{\End}_{\cat{A}}(N) \cong \overline{\End}_{\cat{A}}(\tau_{H}M)$ is local. As $N$ has no nonzero injective direct summands, Lemma~\ref{L:inj-radical} shows that the kernel of the residue map $\End_{\cat{A}}(N) \to \overline{\End}_{\cat{A}}(N)$ is contained in the Jacobson radical of $\End_{\cat{A}}(N)$. A ring whose quotient by an ideal contained in its radical is local is itself local; hence $\End_{\cat{A}}(N)$ is local.}

\revised{For later use, we record an injective copresentation of~$N$. Put $R_{j} := R_{j}(\Bbbk)$; these objects are injective by the proof of Theorem~\ref{T:AR-copresentation}. Let $r : R_{1} \to J$ extend the projection of $\tau_{H}M = N \oplus J$ onto~$J$, which is possible as $J$ is injective, and put $I := \Ker r$. Then $R_{1} = J \oplus I$ and $N \subseteq I$; as $d^{\sharp}_{\Bbbk}$ vanishes on $J \subseteq \tau_{H}M$, its restriction $e : I \to R_{0}$ has kernel~$N$ and the same image as $d^{\sharp}_{\Bbbk}$. Thus $0 \to N \to I \overset{e}{\to} R_{0}$ is an injective copresentation of~$N$, with $I$ a direct summand of~$R_{1}$.}

The almost split sequence is now constructed as in the last two paragraphs of the proof of Theorem~\ref{T:AR-seq-Groth}, with the local ring $\underline{\End}_{\cat{A}}(M)$ of Section~\ref{SS:HR}, which, under the hypotheses of that theorem, is the ring used there (Lemma~\ref{L:proj-trivial}\textup{(4)}). Choose a linear form~$\varphi$ on it that vanishes on its radical and satisfies $\varphi(1) \neq 0$\revised{; as $\rad R$ is open, $\varphi$ is continuous,} and let $\xi \in \Ext^{1}_{\cat{A}}(M, N)$ correspond to~$\varphi$. If $h : B \to M$ is not a split epimorphism, then, by the naturality of the isomorphism $\Ext^{1}_{\cat{A}}(B, N) \simeq D_{\mathrm{cont}}\big(\underline{M, B}\big)$, the pullback $h^{*}\xi$ corresponds to the linear form $[x] \mapsto \varphi([hx])$\revised{ (by the square displayed in the proof of Theorem~\ref{T:AR-seq-Groth}, with $N$ in place of~$\tau M$ and $D_{\mathrm{cont}}$ in place of~$D$)}, which is continuous, as composition is continuous for the Hilton--Rees topologies (Proposition~\ref{P:HR-categorical}(1)), and which vanishes, as no $hx$ is an automorphism. Thus no attainment hypothesis is needed, and the rest of the argument applies unchanged. Finally, under the hypotheses of Theorem~\ref{T:AR-seq-Groth}, the endomorphism ring of~$\tau M$ is local, and $\tau M$ is not injective, as $M$ is not projective; hence $\tau M$ has no nonzero injective direct summands. As $N$ and $\tau M$ are isomorphic in the stable category modulo injectives (Remark~\ref{R:copresentation-independence}), Proposition~\ref{P:stable-iso-reduced} shows that $N \cong \tau M$.
\end{proof}

With injective coefficient modules, strong indecomposability holds without any finiteness assumption on the endomorphism ring of~$M$.

\begin{theorem}\label{T:loc-coefficients}
Let $\cat{A}$ be a $\Bbbk$-linear Grothendieck category in which direct sums of injective objects are injective, let $M$ be an object, put $\Lambda := \End_{\cat{A}}(M)$, and let $0 \to \cat{A}(M, \blank) \to H_{0} \to H_{1}$ be a $\Lambda$-linear copresentation as in Theorem~\ref{T:AR-coefficients}, with $\Lambda$ acting on $\cat{A}(M, \blank)$ by composition. Let $J$ be an injective right $\Lambda$-module with local endomorphism ring, and write $\tau_{H}(M, J) = N \oplus I$ as in Lemma~\ref{L:inj-decomp}. If $N \neq 0$, then $\End_{\cat{A}}(N)$ is local.
\end{theorem}

\begin{proof}
\revised{Put $Q := \Ext^{1}_{\cat{A}}(\blank, N)$ and $Q_{J} := \Hom_{\Lambda}\big(\cat{A}(M, \blank), J\big)$, contravariant functors on~$\cat{A}$. As $I$ is injective, Theorem~\ref{T:AR-coefficients} yields $Q \cong \Ext^{1}_{\cat{A}}\big(\blank, \tau_{H}(M, J)\big) \cong \Hom_{\Lambda}^{\mathrm{cont}}\big(\big(\underline{M, \blank}\big), J\big)$, and composition with the residue maps $\cat{A}(M, B) \to \big(\underline{M, B}\big)$ identifies the last functor with a subfunctor of~$Q_{J}$. Let $\iota : Q \to Q_{J}$ be the resulting monomorphism.}

\revised{For a contravariant additive functor $H : \cat{A} \to \ab$, the group $H(M)$ is a right $\Lambda$-module via $x\lambda := H(\lambda)x$, and $\alpha \mapsto \big(x \mapsto \alpha_{M}(x)(1_{M})\big)$ is a bijection from $\mathrm{Nat}(H, Q_{J})$ onto $\Hom_{\Lambda}\big(H(M), J\big)$, with inverse $\theta \mapsto \alpha$, where $\alpha_{B}(x)(f) := \theta\big(H(f)x\big)$. Here $\alpha_{B}(x)$ is $\Lambda$-linear, as $H(f\lambda) = H(\lambda)H(f)$; the family~$\alpha$ is natural, as $H(gf) = H(f)H(g)$; and the two assignments are mutually inverse by evaluation at~$1_{M}$ and naturality. Evaluation at~$1_{M}$ identifies $Q_{J}(M) = \Hom_{\Lambda}(\Lambda, J)$ with~$J$, and hence, via~$\iota_{M}$, the module $Q(M)$ with a $\Lambda$-submodule of~$J$.}

\revised{Every $\theta \in \End_{\Lambda}(J)$ induces, by composition, an endomorphism $\theta_{*}$ of~$Q_{J}$, which maps the image of~$\iota$ into itself, as composition with~$\theta$ preserves vanishing on the subgroups $I_{\sigma}(M, B)$. This yields a ring homomorphism $\End_{\Lambda}(J) \to \End(Q)$, and we claim that it is surjective. Let $\varepsilon \in \End(Q)$. The transformation $\iota\varepsilon : Q \to Q_{J}$ corresponds to a $\Lambda$-linear map $\theta_{0} : Q(M) \to J$, which extends to some $\theta \in \End_{\Lambda}(J)$, as $J$ is injective. The transformation $\theta_{*}\iota : Q \to Q_{J}$ corresponds to the restriction of~$\theta$ to~$Q(M)$, that is, to~$\theta_{0}$. Hence $\iota\varepsilon = \theta_{*}\iota$, and, as $\iota$ is a monomorphism, $\varepsilon$ is the endomorphism of~$Q$ induced by~$\theta$.}

\revised{As $N \neq 0$ and $N$ has no nonzero injective direct summands, $N$ is not injective, so that $Q \neq 0$. Hence $\End(Q)$ is a nonzero quotient of the local ring $\End_{\Lambda}(J)$, and it is local. By Theorem~\ref{T:HR}, applied to the opposite category, in which the limit is attained, as $\cat{A}$ has enough injectives, the assignment $g \mapsto \Ext^{1}_{\cat{A}}(\blank, g)$ induces a ring isomorphism $\overline{\End}_{\cat{A}}(N) \cong \End(Q)$ (compare the proof of Theorem~\ref{T:fully-faithful}). Thus $\overline{\End}_{\cat{A}}(N)$ is local, and, as in the proof of Theorem~\ref{T:AR-seq-copres}, Lemma~\ref{L:inj-radical} shows that $\End_{\cat{A}}(N)$ is local.}
\end{proof}

\revised{When $\Lambda$ is finite-dimensional and the copresentation in Theorem~\ref{T:AR-seq-copres} is $\Lambda$-linear, as is the cofree copresentation of a finite-dimensional comodule (Subsection~\ref{SS:cofree}), on which $\Lambda$ acts by precomposition, the locality of $\End_{\cat{A}}(N)$ in Theorem~\ref{T:AR-seq-copres} is also the case $J = D\Lambda$ of Theorem~\ref{T:loc-coefficients}: the functor $\Hom_{\Lambda}(\blank, D\Lambda)$ is isomorphic to~$D$ for every~$\Lambda$, so that $\tau_{H}(M, D\Lambda) = \tau_{H}M$, and $\End_{\Lambda}(D\Lambda) \cong \Lambda$ is local, as $\Lambda$ is finite-dimensional and local. Without finite-dimensionality of~$\Lambda$, this specialization fails, although Theorem~\ref{T:AR-seq-copres} still applies (Example~\ref{E:DLambda-not-local}).} The hypothesis on~$J$ cannot be dropped: as right adjoints and kernels commute with finite direct sums, $\tau_{H}(M, J_{1} \oplus J_{2}) \cong \tau_{H}(M, J_{1}) \oplus \tau_{H}(M, J_{2})$. If neither summand is injective, the endomorphism ring of this object modulo morphisms factoring through injectives contains nontrivial idempotents, and so does that of its reduced part, which is isomorphic to it in the stable category; hence the endomorphism ring of the reduced part is not local, as a nonzero object without injective direct summands has a local stable endomorphism ring whenever its endomorphism ring is local.

\begin{example}\label{E:DLambda-not-local}
\revised{Let $A = \Bbbk[x, y]_{(x, y)}/(xy)$ and $M = A/(x)$ in the locally noetherian category $A\mhyphen\mathrm{Mod}$, in which direct sums of injective modules are injective. Then $\Lambda = \End_{A}(M) = \Bbbk[y]_{(y)}$, a discrete valuation ring contained in~$A$. A homomorphism $M \to A$ sends $1$ into $\operatorname{ann}_{A}(x) = yA$, and every homomorphism from the finitely generated module~$M$ that factors through a projective module factors through a free module of finite rank; hence the endomorphisms of~$M$ factoring through projectives, which are the projectively trivial ones by Lemma~\ref{L:proj-trivial}(4), form $y\Lambda$, so that $\underline{\End}_{A}(M) = \Lambda/y\Lambda = \Bbbk$, and $M$ is not projective. The presentation $A \overset{x}{\to} A \to M \to 0$ yields a copresentation of $\Hom_{A}(M, \blank)$ by two copies of the forgetful functor, which is $\Lambda$-linear, as $\Lambda \subseteq A$ acts on both by multiplication, commuting with~$x$. Thus Theorem~\ref{T:AR-seq-copres} applies. However, $\End_{\Lambda}(D\Lambda)$ is not local: the submodule $U := \bigcup_{n \geq 1} D(\Lambda/y^{n}\Lambda)$ of~$D\Lambda$ is proper, as the discontinuous form of Example~\ref{E:HR-DVR}, with $y$ in place of~$t$, does not lie in it, and it is divisible, as multiplication by~$y$ maps $D(\Lambda/y^{n+1}\Lambda)$ onto $D(\Lambda/y^{n}\Lambda)$; hence $U$ is injective over~$\Lambda$ and a nonzero proper direct summand of~$D\Lambda$.}
\end{example}

\begin{remark}\label{R:decomposition-hypothesis}
In Theorems~\ref{T:AR-seq-copres} and~\ref{T:loc-coefficients}, the hypothesis that direct sums of injective objects are injective is used only to decompose the translate as $N \oplus J$, with $J$ injective and $N$ without nonzero injective direct summands (Lemma~\ref{L:inj-decomp}). Both theorems therefore hold, with the same proofs, in any $\Bbbk$-linear Grothendieck category, for every object~$M$ whose translate admits such a decomposition. This is the case, for instance, if the translate has finite uniform dimension, e.g., if it is contained in a finite direct sum of indecomposable injective objects: injective direct summands can then be split off one at a time, the uniform dimension decreasing at each step.
\end{remark}

\begin{remark}\label{R:AR-seq-Groth}
Nakayama functors on subcategories of projective objects, defined by the representability property of Lemma~\ref{L:nu-general}, were introduced by Liu and Niu~\cite[(5.4)]{LN}, who showed that they are faithful, and fully faithful on Hom-reflexive subcategories~\cite[Lemma~5.6]{LN}; compare Lemma~\ref{L:nu-faithful}. Recently, Lin and Liu~\cite{LL} used such functors to derive both Auslander--Reiten dualities in abelian categories, the second one in the presence of enough projectives and the first one in the presence of enough injectives~\cite[Theorem~2.3.3]{LL}; to show that, for a Hom-reflexive Krull--Schmidt subcategory of projective objects, the translate computed from a minimal presentation preserves strong indecomposability~\cite[Proposition~2.4.5]{LL}; and to obtain almost split sequences~\cite[Theorem~2.5.1]{LL}. Theorems~\ref{T:AR-Grothendieck} and~\ref{T:AR-seq-Groth} are thus closely related to their results, and our proof of the locality of $\End_{\cat{A}}(\tau M)$ follows the same pattern as the proof of~\cite[Proposition~2.4.5]{LL}. Our approach differs in three respects. First, the first formula is obtained from the stabilization of an adjunction (Corollary~\ref{C:C consists of injectives}). Second, the Nakayama functor is constructed, by the special adjoint functor theorem, for the small projective objects of any $\Bbbk$-linear Grothendieck category (Lemma~\ref{L:nu-general}), rather than assumed. Third, Theorem~\ref{T:AR-copresentation} produces both formulas from copresentations of representable functors that need not come from projective objects, which yields Auslander--Reiten translates, and, by Theorem~\ref{T:AR-seq-copres}, almost split sequences, in categories without nonzero projective objects (Theorem~\ref{T:AR-cofree} and Corollary~\ref{C:AR-cofree}).

For module categories, the existence of almost split sequences ending at finitely presented modules with local endomorphism rings goes back to Auslander~\cite{Au78}. Krause points out that his second formula is suited for constructing almost split sequences~\cite[Section~1]{Kr}, while Liu and Niu observe that it is not known whether his translate is strongly indecomposable, even for \revised{the injective envelope of the simple module over $\End_{\cat{A}}(M)$~\cite[Remark~(2) following Theorem~3.8]{LN}; Theorem~\ref{T:Krause-minimal-translate} and Corollary~\ref{C:Krause-minimal-almost-split} below answer this question}. Theorem~\ref{T:loc-coefficients} shows that, once injective direct summands are removed, the translate $\tau_{H}(M, J)$ obtained from a copresentation has a local endomorphism ring for every injective $\End_{\cat{A}}(M)$-module~$J$ with local endomorphism ring, such as an injective envelope of a simple $\End_{\cat{A}}(M)$-module; by Proposition~\ref{P:stable-iso-reduced}, the same holds for the reduced part of any object representing $\Hom_{\End_{\cat{A}}(M)}\big(\Ext^{1}_{\cat{A}}(M, \blank), J\big)$ in the stable category modulo injectives, such as Krause's translate. For comodule categories, this applies to every finite-dimensional comodule (Corollary~\ref{C:cofree-coefficients}).
\end{remark}

\begingroup\revisedcolor
We return to the question of strong indecomposability raised by Liu and
Niu \cite[Remark~(2) following Theorem~3.8]{LN}. In the locally finitely
presented case one can use the minimal presentation in Krause's
construction to choose a representative of the translate with no
nonzero injective direct summand. The argument for locality in
Theorem~\ref{T:loc-coefficients} then applies in this setting as well.
Here we use Krause's existence theorem for minimal presentations, which
relies on flat covers. No linearity over a field is needed.

\begin{theorem}\label{T:Krause-minimal-translate}
Let $\cat{A}$ be a locally finitely presented Grothendieck category,
let $M$ be finitely presented, put $\Lambda=\End_{\cat{A}}(M)$, and
let $J$ be an injective right $\Lambda$-module. Give $\cat{A}(M,B)$
its right $\Lambda$-action by precomposition. Let $T=\tau_M(J)$ be
the representative obtained from a minimal projective presentation
in the proof of \cite[Theorem~2.9]{Kr}.
\begin{enumerate}
\item[\textup{(1)}] The ideal of endomorphisms of $T$ factoring through
injectives is contained in $\rad\End_{\cat{A}}(T)$. In particular,
$T$ has no nonzero injective direct summands. Every object isomorphic
to $T$ in $\overline{\cat{A}}$ is isomorphic in $\cat{A}$ to
$T\oplus I$ for some injective object $I$.
\item[\textup{(2)}] For every $B$, the monomorphism of
\cite[Theorem~2.15]{Kr} induces an isomorphism, natural in $B$,
\[
 \Ext^1_{\cat{A}}(B,T)
 \xrightarrow{\ \sim\ }
 \Hom_\Lambda^{\mathrm{cont}}
       \bigl(\underline{\Hom}_{\cat{A}}(M,B),J\bigr),
\]
where $\underline{\Hom}_{\cat{A}}(M,B)$ carries the quotient
Hilton--Rees topology and $J$ is discrete.
\item[\textup{(3)}] Postcomposition on the right hand side of
\textup{(2)} induces a surjective ring homomorphism
\[
  \End_\Lambda(J)\longrightarrow \overline{\End}_{\cat{A}}(T).
\]
If $T\ne 0$ and $\End_\Lambda(J)$ is local, then
$\End_{\cat{A}}(T)$ is local.
\end{enumerate}
\end{theorem}

\begin{proof}
Write $h_X=\cat{A}(\blank,X)$ and
$F(B)=\Hom_\Lambda(\cat{A}(M,B),J)$. Since $M$ is finitely presented,
$F$ takes filtered colimits in $\cat{A}$ to limits of abelian groups.
Its restriction to the finitely presented objects is the coinduction of
$J$ from the full subcategory on $M$. It is injective in the category
of additive contravariant functors on the finitely presented objects,
since coinduction is right adjoint to exact restriction
\cite[Lemma~2.1]{Kr}. By \cite[Corollaries~2.4 and~2.6]{Kr}, we have
an exact sequence
\[
 0\lra h_T\xrightarrow{h_i} h_{T_1}
   \xrightarrow{h_d}h_{T_0}\lra F\lra 0,
\]
where $i$ is the kernel of $d:T_1\to T_0$, the objects $T_1,T_0$ are
injective, and the last two representables give a minimal projective
presentation of $F$. This is the construction in the proof of
\cite[Theorem~2.9]{Kr}. In particular there are natural isomorphisms
\[
 \overline{\cat{A}}(X,T)
    \cong\Hom_\Lambda\bigl(\Ext^1_{\cat{A}}(M,X),J\bigr).
\]

\textup{(1)} Minimality means, in particular, that
$h_{T_1}\to\Imr h_d$ is right minimal
\cite[Section~2, before Theorem~2.3]{Kr}. Thus any endomorphism $u$
of $T_1$ with $du=d$ is invertible. Indeed, $h_u$ fixes the map onto
$\Imr h_d$ and hence is invertible, so the assertion follows by Yoneda.

Suppose $a:T\to T$ factors as $T\to I\to T$ with $I$ injective.
Extending the first map along $i$ and composing with the second gives
$b:T_1\to T$ with $bi=a$. Set $u=1_{T_1}-ib$. Since $di=0$, we have
$du=d$, so $u$ is invertible. Also $du^{-1}=d$. Thus $u$ and $u^{-1}$
preserve $\Ker d$, and the restriction of $u$ to $T$ is $1_T-a$.
In particular $1_T-a$ is invertible. The same argument applies to
$ca$ for every $c\in\End_{\cat{A}}(T)$, which proves the radical
inclusion. A projection onto a nonzero injective summand would give
a nonzero idempotent in this ideal, whereas $e(1_T-e)=0$ and
invertibility of $1_T-e$ force any such idempotent $e$ to be zero.

Now let $f:T\to X$ and $g:X\to T$ induce mutually inverse stable
isomorphisms. Then $gf-1_T$ factors through an injective, so $gf$ is
invertible. Replacing $g$ by $(gf)^{-1}g$ leaves its stable class
unchanged and gives $gf=1_T$. Hence $X\cong T\oplus\Ker g$. Since
$1_X-fg$ factors through an injective, so does its restriction and
corestriction to $\Ker g$, which is the identity. It follows that
$\Ker g$ is a direct summand of an injective object, hence injective.

\textup{(2)} Factor $d$ as $T_1\xrightarrow{q}L\xrightarrow{j}T_0$,
where $L=\Imr d$, $q$ is epic and $j$ is monic. The exact sequence
$0\to T\to T_1\to L\to0$ and injectivity of $T_1$ give
\[
 \Ext^1_{\cat{A}}(B,T)
 \cong \frac{\cat{A}(B,L)}{q\cat{A}(B,T_1)}
 \ \lhook\joinrel\longrightarrow\
 \frac{\cat{A}(B,T_0)}{d\cat{A}(B,T_1)}\cong F(B).
\]
The middle map is induced by $j$ and is injective since $j$ is monic.
This is the inclusion of the effaceable part of $F$ in $F$
\cite[Lemma~2.8 and (2.3)]{Kr}. In the proof of
\cite[Theorem~2.15]{Kr}, the comparison is obtained by applying
$\mathrm{Nat}(\underline{\Hom}_{\cat{A}}(\blank,B),\blank)$ to
this inclusion and using Yoneda and coinduction. Explicitly, a class
$x\in\Ext^1_{\cat{A}}(B,T)$ gives the transformation $[g]\mapsto g^*x$
by Lemma~\ref{L:proj-trivial}(2). If its image in $F(B)$ is $\ell$,
the adjunction sends this transformation to
$[g]\mapsto (F(g)\ell)(1_M)=\ell(g)$ for $g:M\to B$. Thus the
displayed injection is precisely Krause's comparison followed by
precomposition with the quotient $\cat{A}(M,B)\to
\underline{\Hom}_{\cat{A}}(M,B)$.

We determine the image of the injection into $F(B)$. A class represented
by $v:B\to T_0$ with $v=jw$ is killed by pulling back along the
epimorphism $B\times_L T_1\to B$ formed using $w$ and $q$. Conversely,
if $vp=dz$ for an epimorphism $p:E\to B$ and some $z:E\to T_1$, then
the composite of $v$ with $T_0\to T_0/L$ vanishes after precomposition
with $p$, hence vanishes. Thus $v$ factors through $j$. It follows that
the image consists exactly of those $\ell\in F(B)$ for which
$F(p)\ell=0$ for some epimorphism $p:E\to B$.

Now $(F(p)\ell)(s)=\ell(ps)$ for $s:M\to E$, so this condition means
that $\ell$ kills $I_p(M,B)$. Such a homomorphism kills
$\mathcal{P}(M,B)=\bigcap_p I_p(M,B)$ and induces a continuous
homomorphism on the quotient. Conversely, the kernel of any continuous
homomorphism into the discrete module $J$ contains the image of some
$I_p(M,B)$, by the definition of the topology in Section~\ref{SS:HR}.
This proves \textup{(2)}, including naturality since the injection and
the quotient maps are natural.

\textup{(3)} Identify $Q=\Ext^1_{\cat{A}}(\blank,T)$ with the
subfunctor of $F$ just described. Postcomposition with any
$\theta\in\End_\Lambda(J)$ preserves the vanishing condition on $I_p$,
so it defines a ring homomorphism $\End_\Lambda(J)\to\End(Q)$.

Give $Q(M)$ its right $\Lambda$-action $x r=Q(r)x$.
Evaluation at $1_M$ embeds $Q(M)$ as a right submodule of $J$.
Indeed, $F(M)=\Hom_\Lambda(\Lambda,J)$ and
$(F(r)x)(1_M)=x(r)=x(1_M)r$. Let $\epsilon\in\End(Q)$. By naturality
$\epsilon_M$ is $\Lambda$-linear. The map $x(1_M)\mapsto
(\epsilon_M x)(1_M)$ on this submodule extends to an endomorphism
$\theta$ of $J$ by injectivity. For every $x\in Q(B)$ and $f:M\to B$
we obtain
\[
 (\epsilon_B x)(f)
  =\bigl(Q(f)\epsilon_B x\bigr)(1_M)
  =\bigl(\epsilon_M Q(f)x\bigr)(1_M)
  =\theta\bigl(x(f)\bigr).
\]
Thus $\epsilon$ is postcomposition with $\theta$, proving surjectivity.
Since $\cat{A}$ has enough injectives, pushout of extensions induces
a ring isomorphism $\overline{\End}_{\cat{A}}(T)\cong\End(Q)$
\cite[Lemma~2.7]{Kr}.

If $T\ne0$, its identity cannot factor through an injective by
\textup{(1)}. Hence the stable endomorphism ring is a nonzero quotient
of $\End_\Lambda(J)$ and is local whenever the latter is local.
The kernel of $\End_{\cat{A}}(T)\to\overline{\End}_{\cat{A}}(T)$
lies in the Jacobson radical by \textup{(1)}. Units lift modulo this ideal.
Indeed, if $c$ and $b$ are inverse modulo the ideal, then both $bc$
and $cb$ are units, giving $c$ a left and a right inverse. Consequently,
for each endomorphism $c$ of $T$, either $c$ or $1_T-c$ is invertible.
This proves locality.
\end{proof}

\begingroup\revisedcolor
\begin{remark}\label{R:Krause-locality-lifting}
Krause's minimal presentation gives a direct answer to the question of
Liu and Niu~\cite[Remark~(2) following Theorem~3.8]{LN}. We use a
lifting argument akin to that of Lin and Liu~\cite[Proposition~2.4.5]{LL}.

We use the notation of the proof of Theorem~\ref{T:Krause-minimal-translate}, write $\pi : h_{T_0} \to F$ for the last map of the minimal presentation there, put $K = \Ker\pi$, and let $q : h_{T_1} \twoheadrightarrow K$ be the map induced by~$h_d$. By minimality, $\pi$ and~$q$ are projective covers in the category of finitely presented contravariant additive functors on~$\cat{A}$.

We claim that if $\End_\Lambda(J)$ is local and $T\ne0$, then
$\End_{\cat{A}}(T)$ is local. First, postcomposition gives a ring
isomorphism $\End_\Lambda(J)\xrightarrow{\sim}\End(F)$.
Indeed, evaluation at $1_M$ identifies $F(M)$ with $J$ as a right
$\Lambda$-module, since $(F(r)x)(1_M)=x(r)=x(1_M)r$ for $r\in\Lambda$.
If $b\in\End(F)$, its component at $M$ therefore induces a
$\Lambda$-endomorphism $\theta$ of $J$ by naturality with respect to
endomorphisms of $M$. For any $f:M\to B$ and $x\in F(B)$, we have
\[
 (b_B x)(f)=\bigl(F(f)b_B x\bigr)(1_M)
 =\bigl(b_M F(f)x\bigr)(1_M)=\theta\bigl(x(f)\bigr),
\]
which proves the assertion.

Let $a\in\End_{\cat{A}}(T)$. Extend $ia$ along $i$ to an endomorphism
$a_1$ of $T_1$. The induced endomorphism of $T_1/T\cong\Imr d$
extends to an endomorphism $a_0$ of $T_0$. Thus $a_0d=da_1$, and
$h_{a_0}$ induces an endomorphism $b$ of $F$. Since $\End(F)$ is
local, either $b$ or $1_F-b$ is invertible.

Recall that if $p:P\twoheadrightarrow Y$ is a projective cover and
$pu=vp$ with $v$ invertible, then $u$ is invertible. Indeed,
projectivity gives $w$ with $pw=v^{-1}p$. Then $puw=p=pwu$,
so right minimality of $p$ makes both $uw$ and $wu$ invertible.

Suppose first that $b$ is invertible. Applying this observation to
$\pi h_{a_0}=b\pi$ gives an automorphism $h_{a_0}$ inducing an
automorphism $k$ of $K$, since $\pi h_{a_0}^{-1}=b^{-1}\pi$.
Applying it again to $q h_{a_1}=kq$ shows that $h_{a_1}$ is invertible.
As $q h_{a_1}^{-1}=k^{-1}q$, the restriction $h_a$ to $\Ker q$,
identified with $h_T$ via $h_i$, is invertible. Thus $a$ is invertible
by Yoneda. If $1_F-b$ is invertible, subtracting the same endomorphism
of the exact sequence from the identity gives the result for $1_T-a$.
This proves the claim.

Now suppose that $\Lambda$ is local and $J$ is the injective envelope
of $S=\Lambda/\rad\Lambda$. For $u\in\End_\Lambda(J)$, one of $u$
and $1_J-u$ is nonzero on $S$, hence monic on $J$ by essentiality.
It splits by injectivity and is invertible since every nonzero
submodule of $J$ contains $S$. Thus $\End_\Lambda(J)$ is local.

If $M$ is nonprojective, some epimorphism onto $M$ does not split.
Let $X$ be its kernel and $0\ne x\in\Ext^1_{\cat{A}}(M,X)$ its
extension class. The annihilator of $x$ is a proper right ideal of
$\Lambda$, hence is contained in $\rad\Lambda$. Thus the map
$x\Lambda\twoheadrightarrow S$, $xr\mapsto r+\rad\Lambda$, followed
by $S\hookrightarrow J$, extends to a nonzero map on
$\Ext^1_{\cat{A}}(M,X)$. By~\cite[Theorem~2.9]{Kr},
\[
 \overline{\cat{A}}(X,T)
 \cong\Hom_\Lambda\bigl(\Ext^1_{\cat{A}}(M,X),J\bigr)\ne0.
\]
In particular, $T$ is nonzero and noninjective. Thus $M$ and $T$ are
strongly indecomposable, and the canonical maps
$\Lambda\twoheadrightarrow\underline{\End}_{\cat{A}}(M)$ and
$\End_{\cat{A}}(T)\twoheadrightarrow\overline{\End}_{\cat{A}}(T)$
are nonzero. The natural monomorphism of~\cite[Theorem~2.15]{Kr}
\[
 \Ext^1_{\cat{A}}(\blank,T)\lhook\joinrel\longrightarrow
 \Hom_\Lambda\bigl(\underline{\Hom}_{\cat{A}}(M,\blank),J\bigr)
\]
has nonzero source since $T$ is noninjective. Hence~\cite[Theorem~3.8, (3)$\Rightarrow$(1)]{LN}
gives an almost split sequence $0\to T\to E\to M\to0$ in $\cat{A}$
(see also~\cite[Lemmas~2.7--2.9 and Proposition~3.3]{LN}).

For completeness, if $M$ is projective, the same duality gives
$\overline{\cat{A}}(T,T)=0$, so $T$ is injective. A retraction $r$
of $i$ then satisfies $d(1_{T_1}-ir)=d$. Right minimality of $q$
and Yoneda make $1_{T_1}-ir$ invertible. Since it annihilates $i$,
we obtain $T=0$.
\end{remark}
\endgroup

\begin{corollary}\label{C:Krause-stable-translate}
\revised{Let $\cat{A}$ be a locally finitely presented $\Bbbk$-linear Grothendieck category. For a finitely presented object~$M$, put $\Lambda_{M} := \End_{\cat{A}}(M)$ and $T_{M} := \tau_{M}(D\Lambda_{M})$, computed from a minimal presentation as in Theorem~\ref{T:Krause-minimal-translate}; this is Krause's translate $\tau(M, \Bbbk)$~\cite[Corollary~2.13]{Kr}. Then
\[
\Ext^{1}_{\cat{A}}(\blank, T_{M}) \cong D_{\mathrm{cont}}\underline{\Hom}_{\cat{A}}(M, \blank)
\]
naturally, and $M \mapsto T_{M}$ extends to a faithful $\Bbbk$-linear functor from the category of finitely presented objects modulo projectively trivial morphisms to~$\overline{\cat{A}}$, with
\[
\overline{\Hom}_{\cat{A}}(T_{M}, T_{M'}) \cong D\big(D_{\mathrm{cont}}\underline{\Hom}_{\cat{A}}(M, M')\big).
\]
It is full at $(M, M')$ if and only if $\underline{\Hom}_{\cat{A}}(M, M')$ is linearly compact in the Hilton--Rees topology, for instance, finite-dimensional.}
\end{corollary}

\begin{proof}
\revised{For a right $\Lambda_{M}$-module~$V$, evaluation at~$1$ gives a natural isomorphism $\Hom_{\Lambda_{M}}(V, D\Lambda_{M}) \to DV$, with inverse sending $\ell$ to $v \mapsto \big(r \mapsto \ell(vr)\big)$. If $U \subseteq V$ is a right $\Lambda_{M}$-submodule, a homomorphism $\phi$ vanishes on~$U$ if and only if $\ell = \phi(\blank)(1)$ does: if $\ell(U) = 0$, then $\phi(u)(r) = \ell(ur) = 0$, as $ur \in U$. The basic open subspaces of $V = \underline{\Hom}_{\cat{A}}(M, B)$, the images of the subgroups $I_{p}(M, B)$, are right $\Lambda_{M}$-submodules, so that the isomorphism restricts to $\Hom^{\mathrm{cont}}_{\Lambda_{M}}(V, D\Lambda_{M}) \cong D_{\mathrm{cont}}V$, naturally in~$B$. With Theorem~\ref{T:Krause-minimal-translate}(2), this gives the first assertion. The remaining assertions follow as in the proof of Theorem~\ref{T:fully-faithful}, which uses only an isomorphism of this form and the existence of enough injective objects.}

\revised{The functor induced by Krause's construction~\cite[Corollary~2.13]{Kr} has the same effect on morphisms. Write $\alpha_{M, B} : \Ext^{1}_{\cat{A}}(B, T_{M}) \to D_{\mathrm{cont}}\underline{\Hom}_{\cat{A}}(M, B)$ for the isomorphism just established, and $\Phi_{M, X} : \overline{\Hom}_{\cat{A}}(X, T_{M}) \to D\Ext^{1}_{\cat{A}}(M, X)$ for Krause's isomorphism, which is natural in $M$ and~$X$. Tracing the adjunctions in the proof of~\cite[Theorem~2.9]{Kr}, where the natural transformation corresponding to $\bar{a}$ is the pushout along~$a$ and coinduction recovers the corresponding linear form by evaluation at~$1_{M}$, we obtain $\Phi_{M, X}(\bar{a})(\eta) = \alpha_{M, M}(a_{*}\eta)(1_{M})$ for $a : X \to T_{M}$ and $\eta \in \Ext^{1}_{\cat{A}}(M, X)$. Hence, for $f : M \to M'$ and $\xi \in \Ext^{1}_{\cat{A}}(M', T_{M})$, the naturality of $\Phi$ in~$M$ and of~$\alpha$ in~$B$ gives
\[
\Phi_{M', T_{M}}\big(\tau(f)\big)(\xi) = \Phi_{M, T_{M}}(1_{T_{M}})(f^{*}\xi) = \alpha_{M, M}(f^{*}\xi)(1_{M}) = \alpha_{M, M'}(\xi)(\underline{f}),
\]
so that Krause's functor, too, induces the evaluation map $\underline{\Hom}_{\cat{A}}(M, M') \to D\big(D_{\mathrm{cont}}\underline{\Hom}_{\cat{A}}(M, M')\big)$.}
\end{proof}

\revised{Thus the stable functoriality of the translate and the fullness criterion of Theorem~\ref{T:fully-faithful} hold for all finitely presented objects of a locally finitely presented $\Bbbk$-linear Grothendieck category, without exact copresentations; exact copresentations remain important as an explicit construction that avoids flat covers. In particular, $M \mapsto \tau(M, \Bbbk)$ is fully faithful on the stable category of finitely presented objects whenever its Hom spaces are finite-dimensional, which bears on~\cite[Question~(3)]{Kr}; the finite presentability of the translates and the essential surjectivity asked for there are separate questions.}

The choice of representative matters here. If $T$ and $I$ are nonzero
and $I$ is injective, then $T\oplus I$ represents the same stable
object as $T$, but projection onto $I$ gives a nontrivial idempotent
in $\End_{\cat{A}}(T\oplus I)$.

\begin{corollary}\label{C:Krause-minimal-almost-split}
In the setting of Theorem~\ref{T:Krause-minimal-translate}, suppose
that $M$ is nonprojective and $\Lambda$ is local. Let
$S=\Lambda/\rad\Lambda$ and take $J=E_\Lambda(S)$, the injective
envelope of the simple right $\Lambda$-module $S$. Then the minimal
representative $T$ has local endomorphism ring and there is an almost
split sequence
\[
  0\lra T\lra E\lra M\lra 0.
\]
The same $T$, up to isomorphism in $\cat{A}$, is the reduced
representative for the injective envelope of $S$ over
$\underline{\End}_{\cat{A}}(M)$.
\end{corollary}

\begin{proof}
Since $S$ is simple and essential in $J$, every nonzero submodule of
$J$ contains $S$. In particular $J$ is indecomposable. For any
$a\in\End_\Lambda(J)$ at least one of $a$ and $1_J-a$ is nonzero on
$S$, hence injective there and therefore injective on $J$ by
essentiality. This monomorphism splits by injectivity of $J$, and is
an automorphism by indecomposability. Thus $\End_\Lambda(J)$ is local.

There is a nonsplit epimorphism $p:P\to M$, since $M$ is nonprojective.
Indeed, pulling back an epimorphism along a map from $M$ which does
not lift gives such a $p$. No element of $I_p(M,M)$ is invertible,
since an invertible $ps$ would give a right inverse to $p$. Hence
\[
 \mathcal P(M,M)\subseteq I_p(M,M)\subseteq\rad\Lambda.
\]
The nonzero homomorphism $\varphi:\Lambda\twoheadrightarrow S
\hookrightarrow J$ therefore induces a continuous homomorphism on
$\underline{\End}_{\cat{A}}(M)$. By
Theorem~\ref{T:Krause-minimal-translate}(2) it corresponds to a nonzero
class $\xi\in\Ext^1_{\cat{A}}(M,T)$. In particular $T\ne0$, and part
\textup{(3)} of that theorem gives locality of $\End_{\cat{A}}(T)$.

Represent $\xi$ by $0\to T\xrightarrow{i}E\xrightarrow{e}M\to0$.
If $h:B\to M$ is not a retraction, then $hf$ is a nonunit of $\Lambda$
for every $f:M\to B$. Thus $\varphi(hf)=0$ for all such $f$.
By naturality the class $h^*\xi$ is zero, so $h$ factors through $e$.
Since $\xi\ne0$, the morphism $e$ is right almost split.

Let $u:T\to Y$ be a nonsection. If the pushout $u_*\xi$ were nonzero,
its epimorphism $e':E'\to M$ would fail to be a retraction. We could
then write $e'=ew$ for some $w:E'\to E$. Restriction to kernels
would give $v:Y\to T$ and a morphism of extensions from $u_*\xi$ to
$\xi$ inducing $1_M$ on the right. Hence $(vu)_*\xi=\xi$.
Since $u$ is a nonsection, $vu$ is a nonunit. Locality makes
$1_T-vu$ invertible, contradicting $(1_T-vu)_*\xi=0$. Thus
$u_*\xi=0$, which says that $u$ extends along $i$. As $i$ is not a
section, it is left almost split.

Finally, set $\mathfrak a=\mathcal P(M,M)$ and
$\underline{\Lambda}=\Lambda/\mathfrak a=\underline{\End}_{\cat{A}}(M)$.
Since $\mathfrak a\subseteq\rad\Lambda$, the module $S$ is also the
simple right $\underline{\Lambda}$-module. The right adjoint to
restriction of scalars along $\Lambda\to\underline{\Lambda}$ sends $J$
to
\[
 \underline J=\Hom_\Lambda(\underline{\Lambda},J)
   \cong\{y\in J\mid y\mathfrak a=0\}
\]
by evaluation at $1+\mathfrak a$, with right action on the Hom group by
precomposition with left multiplication. Restriction is exact, so
$\underline J$ is injective over $\underline{\Lambda}$. It contains
$S$ essentially, being a submodule of $J$ containing $S$. Thus it is
the required injective envelope over the quotient ring
\cite[(3.1) and Lemma~3.2]{Kr}.

The ideal $\mathfrak a$ annihilates
$\underline{\Hom}_{\cat{A}}(M,B)$ by Lemma~\ref{L:proj-trivial}(1).
Consequently every $\Lambda$-homomorphism from this module to $J$
has image in $\underline J$, and corestriction gives a
$\underline{\Lambda}$-homomorphism with the same kernel. In particular
the continuity condition in Theorem~\ref{T:Krause-minimal-translate}(2)
is unchanged on passing to the stable coefficient.

By Lemma~\ref{L:proj-trivial}(2), $\mathfrak a$ also annihilates
$\Ext^1_{\cat{A}}(M,X)$ for every $X$. Adjunction therefore gives
natural isomorphisms
\[
 \begin{aligned}
 \Hom_{\underline{\Lambda}}\bigl(\Ext^1_{\cat{A}}(M,X),\underline J\bigr)
 &\cong \Hom_\Lambda\bigl(\Ext^1_{\cat{A}}(M,X),J\bigr)\\
 &\cong \overline{\cat{A}}(X,T).
 \end{aligned}
\]
By Yoneda in $\overline{\cat{A}}$, any other representing object is
stably isomorphic to $T$. By Theorem~\ref{T:Krause-minimal-translate}(1)
it is isomorphic to $T\oplus I$ with $I$ injective. If it has no
nonzero injective direct summand, it is therefore isomorphic to $T$
in $\cat{A}$. The argument uses injectivity of $\underline J$ only
over $\underline{\Lambda}$.
\end{proof}

\begin{remark}\label{R:Krause-determined-existence}
The existence of an almost split sequence ending at $M$ also follows
from Krause's theorem on morphisms determined by objects
\cite[Theorem~1.1, the paragraph following Remark~1.3, and Section~3]{Kr2}.
\revised{\v{S}aroch notes that, by~\cite{Kr2}, every finitely presented object with local endomorphism ring in a finitely accessible additive category is the codomain of a right almost split map~\cite[Remark~5 following Theorem~4.4]{Sa}.}
Indeed, taking $M$ as both determining object and target, and
$\rad\Lambda$ as the prescribed submodule, gives a right minimal
morphism $g:E'\to M$ with $\Imr\cat{A}(M,g)=\rad\Lambda$.
It is not a retraction. Every nonretraction $h:B\to M$ satisfies
$\Imr\cat{A}(M,h)\subseteq\rad\Lambda$, so it factors through $g$ by
the determining property. In particular a nonsplit epimorphism onto
$M$ factors through $g$, whence $g$ is epic. Its kernel sequence is
almost split by the criterion recalled in \cite[Section~3]{Kr2}.
Corollary~\ref{C:Krause-minimal-almost-split} identifies the left
end term up to isomorphism and specifies the extension class through
the map $\Lambda\to S\hookrightarrow J$.
\end{remark}
\endgroup

\part{Auslander--Reiten theory for comodules}

\section{Preliminaries on comodules}\label{S:comodules}

Let $\Gamma$ be a coalgebra over a field $\Bbbk$ with comultiplication $\Delta : \Gamma\to \Gamma\otimes \Gamma$ and counit $\varepsilon : \Gamma\to \Bbbk$. Unadorned tensor products are taken over~$\Bbbk$. The coaction of a right $\Gamma$-comodule~$M$ will be denoted by $\rho_{M} : M \to M \otimes \Gamma$, and we use the Sweedler notation $\Delta(c) = \sum c_{1} \otimes c_{2}$ and $\rho_{M}(m) = \sum m_{0} \otimes m_{1}$. We denote the category of right $\Gamma$-comodules by $\rComod{\Gamma}$. The category of finite-dimensional right comodules will be denoted by $\rcomod{\Gamma}$. The corresponding categories of left comodules are denoted by $\lComod{\Gamma}$ and $\lcomod{\Gamma}$. Unless stated otherwise, comodules are right comodules. The category of $\Bbbk$-vector spaces will be denoted by $\Vect$, and $D := \Hom_{\Bbbk}(\blank, \Bbbk)$ will denote the $\Bbbk$-dual.

Recall that a Grothendieck category is a cocomplete abelian category with exact filtered colimits and a generator. The following result is well known (see~\cite[Corollary~2.2.8]{dnr} and Remark~\ref{R:rational}); we give a direct proof that does not use rational modules.

\begin{proposition}\label{P:Comod-Grothendieck}
The category $\rComod{\Gamma}$ is Grothendieck.
\end{proposition}

\begin{proof}
Let $U : \rComod{\Gamma} \to \Vect$ be the forgetful functor. If $f : M \to N$ is a homomorphism of comodules, then the kernel and the cokernel of the underlying linear map carry unique comodule structures for which the inclusion, respectively the projection, is a homomorphism of comodules, and with these structures they are the kernel and the cokernel of~$f$ in $\rComod{\Gamma}$. For the cokernel, this uses only the functoriality of $\blank \otimes \Gamma$. For the kernel $\iota : K \to M$, it uses the exactness of $\blank \otimes \Gamma$: since $(f \otimes \mathrm{id}_{\Gamma})\rho_{M}\iota = \rho_{N} f \iota = 0$ and $\iota \otimes \mathrm{id}_{\Gamma}$ is a kernel of $f \otimes \mathrm{id}_{\Gamma}$, the map $\rho_{M}\iota$ \revised{lifts uniquely against} $\iota \otimes \mathrm{id}_{\Gamma}$, which yields the coaction~$\rho_{K}$. The comodule axioms for~$K$ and the universal property of the kernel then follow from the injectivity of $\iota \otimes \mathrm{id}_{\Gamma}$ and $\iota \otimes \mathrm{id}_{\Gamma} \otimes \mathrm{id}_{\Gamma}$. Likewise, the direct sum of a family of comodules is computed as the direct sum of the underlying vector spaces equipped with the induced coaction. It follows that $\rComod{\Gamma}$ is abelian (the canonical morphism from the coimage to the image of a homomorphism is a bijective homomorphism of comodules and hence an isomorphism) and cocomplete (every colimit is the cokernel of a morphism between direct sums). Moreover, $U$ is exact, faithful, and preserves colimits.

Applying $U$ to a filtered colimit of short exact sequences in $\rComod{\Gamma}$, we obtain a filtered colimit of short exact sequences in $\Vect$, which is exact. Being exact and faithful, $U$ reflects exact sequences. Therefore, filtered colimits are exact in $\rComod{\Gamma}$.

By the Fundamental Theorem of Comodules~\cite[Theorem~2.1.7]{dnr}, every comodule is the union of its finite-dimensional subcomodules. Each finite-dimensional comodule is isomorphic to a comodule whose underlying vector space is $\Bbbk^{n}$ for some~$n$, so the isomorphism classes of finite-dimensional comodules form a set. Let $\{M_i\}_{i \in I}$ be a set of representatives of these classes. If $f, g : M \to X$ are distinct homomorphisms of comodules, then $\Ker(f - g)$ is a proper subcomodule of~$M$, and therefore some finite-dimensional subcomodule~$M'$ of~$M$ is not contained in it. Composing an isomorphism $M_i \to M'$, for a suitable $i \in I$, with the inclusion $M' \to M$, we obtain a homomorphism $h : M_i \to M$ such that $fh \ne gh$. Thus $\{M_i\}_{i \in I}$ is a set of generators of $\rComod{\Gamma}$, and $\bigoplus_{i \in I} M_i$ is a generator.
\end{proof}

Every Grothendieck category has enough injectives. For $\rComod{\Gamma}$, this can also be seen directly. The functor $\Vect \to \rComod{\Gamma}$, $V \mapsto V \otimes \Gamma$, where $V \otimes \Gamma$ is equipped with the coaction $\mathrm{id}_{V} \otimes \Delta$, is right adjoint to~$U$: a homomorphism of comodules $g : N \to V \otimes \Gamma$ corresponds to the linear map $(\mathrm{id}_{V} \otimes \varepsilon)g : N \to V$, and a linear map $\varphi : N \to V$ corresponds to $(\varphi \otimes \mathrm{id}_{\Gamma})\rho_{N}$. Since $U$ is exact and every vector space is injective, every comodule of the form $V \otimes \Gamma$ is injective. Now, for any comodule~$M$, the coaction $\rho_{M} : M \to M \otimes \Gamma$ is a homomorphism of comodules by coassociativity, and it is a monomorphism since $(\mathrm{id}_{M} \otimes \varepsilon)\rho_{M} = \mathrm{id}_{M}$. Moreover, every comodule~$M$ has an injective envelope~\cite[p.~362, Theorem~2]{G}, which we denote by~$E(M)$.

The dual space $\Gamma^{*} = D(\Gamma)$ is an algebra with respect to the convolution product $(f*g)(c)= \sum f(c_1)g(c_2)$, where $f,g\in \Gamma^*$ and $c\in \Gamma$; its identity element is~$\varepsilon$. Every right $\Gamma$-comodule~$A$ is naturally a left $\Gamma^*$-module via
\[
f \cdot a := \sum a_{0} f(a_{1}), \qquad f \in \Gamma^{*}, \ a \in A,
\]
and homomorphisms of comodules are $\Gamma^{*}$-linear. This yields a functor $\rComod{\Gamma} \to \Gamma^{*}\mhyphen\mathrm{Mod}$. A left $\Gamma^*$-module is said to be rational if it belongs to the image of this functor. The rational left $\Gamma^{*}$-modules form a full subcategory $\mathrm{Rat}(\Gamma^{*}\mhyphen\mathrm{Mod})$ of $\Gamma^{*}\mhyphen\mathrm{Mod}$, and the functor above induces an isomorphism of categories $\rComod{\Gamma} \cong \mathrm{Rat}(\Gamma^{*}\mhyphen\mathrm{Mod})$~\cite[Theorem~2.2.5]{dnr}.\footnote{This is an isomorphism, and not merely an equivalence, of categories. The functor does not change underlying vector spaces or linear maps, and everything follows from the injectivity of the linear map $M \otimes \Gamma \to \Hom_{\Bbbk}(\Gamma^{*}, M)$, $m \otimes c \mapsto \big(f \mapsto f(c)\,m\big)$, for any vector space~$M$. Indeed, if $\sum_{i} m_{i} \otimes c_{i}$, with the $m_{i}$ linearly independent, is sent to zero, then $f(c_{i}) = 0$ for all $f \in \Gamma^{*}$, whence $c_{i} = 0$ for all~$i$. Since $f \cdot m = (\mathrm{id}_{M} \otimes f)\rho_{M}(m)$, two coactions on~$M$ inducing the same $\Gamma^{*}$-action coincide; thus the functor is injective on objects. Similarly, a linear map $g : M \to N$ between comodules is $\Gamma^{*}$-linear if and only if $(\mathrm{id}_{N} \otimes f)\big((g \otimes \mathrm{id}_{\Gamma})\rho_{M} - \rho_{N} g\big) = 0$ for all $f \in \Gamma^{*}$, i.e., if and only if $g$ is a homomorphism of comodules; thus the functor is full and faithful. Note also that its image is closed under isomorphisms, since a coaction can be transported along an isomorphism of $\Gamma^{*}$-modules.} In particular, the functor is full and faithful. Every left $\Gamma^*$-module~$X$ has a largest rational submodule $\mathrm{Rat}(X)$, called the rational part of~$X$, and the resulting functor $\mathrm{Rat} : \Gamma^{*}\mhyphen\mathrm{Mod} \to \rComod{\Gamma}$ is right adjoint to the functor $\rComod{\Gamma} \to \Gamma^{*}\mhyphen\mathrm{Mod}$ above (see~\cite[\S2.2]{dnr}).

\begin{remark}\label{R:rational}
Proposition~\ref{P:Comod-Grothendieck} can also be derived from the isomorphism of categories $\rComod{\Gamma} \cong \mathrm{Rat}(\Gamma^{*}\mhyphen\mathrm{Mod})$; see~\cite[Corollary~2.2.8]{dnr}. Indeed, the subcategory $\mathrm{Rat}(\Gamma^{*}\mhyphen\mathrm{Mod})$ is closed under submodules, quotients, and direct sums in $\Gamma^{*}\mhyphen\mathrm{Mod}$. Therefore it is abelian and cocomplete, with exact filtered colimits, as kernels, cokernels, and colimits can be computed in $\Gamma^{*}\mhyphen\mathrm{Mod}$. Moreover, every rational module is the sum of its cyclic submodules, which are rational, so the rational cyclic modules form a set of generators (up to isomorphism, cyclic modules are of the form $\Gamma^{*}/L$ for left ideals~$L$).
\end{remark}

\section{Auslander--Reiten formulas for comodules}\label{S:comod-AR}

In this section, $\Gamma$ is a coalgebra over a field~$\Bbbk$ and, as in Section~\ref{S:comodules}, comodules are right comodules; ``projective'' always means projective in $\rComod{\Gamma}$. For comodules $Y$ and~$Z$, we write $\Hom_{\Gamma}(Y, Z)$ for the space of comodule homomorphisms from $Y$ to~$Z$. Our goal is to establish the two Auslander--Reiten formulas $\big(\overline{B, \tau M}\big) \simeq D\Ext^{1}_{\Gamma}(M, B)$ and $\Ext^{1}_{\Gamma}(B, \tau M) \simeq D\big(\underline{M, B}\big)$ for an arbitrary comodule~$B$. Both are established in Subsection~\ref{SS:AR-formula} as special cases of Theorem~\ref{T:AR-Grothendieck}; the first is obtained from Corollary~\ref{C:C consists of injectives}, applied to a suitable left adjoint with values in~$\Vect$. In Subsection~\ref{SS:tau-properties}, we study the comodules $\tau M$ and show that they are the left end terms of almost split sequences, and in Subsection~\ref{SS:comparison}, we compare our constructions with those of~\cite{CKQ}, \cite{ChS}, and~\cite{SS}.

We shall also use left comodules. For a left comodule~$Z$, we write $\rho_{Z} : Z \to \Gamma \otimes Z$, $z \mapsto \sum z_{-1} \otimes z_{0}$, for its coaction, and $\Hom_{\Gamma}$ will also denote homomorphisms of left comodules. If $N$ is a finite-dimensional right comodule, then $DN$ is a left comodule, with coaction $\rho_{DN} : DN \to \Gamma \otimes DN \cong \Hom_{\Bbbk}(N, \Gamma)$ sending $\varphi$ to the linear map $(\varphi \otimes \mathrm{id}_{\Gamma})\rho_{N} : N \to \Gamma$; in Sweedler notation, $\sum \varphi_{-1}\, \varphi_{0}(n) = \sum \varphi(n_{0})\, n_{1}$ for $\varphi \in DN$ and $n \in N$. The coassociativity and the counit property of $\rho_{DN}$ follow from those of~$\rho_{N}$. Similarly, the dual of a finite-dimensional left comodule is a right comodule, and $D$ induces a duality between $\rcomod{\Gamma}$ and $\lcomod{\Gamma}$ (see~\cite[Lemma~1.2]{ChS}). A comodule~$X$, right or left, is called quasi-finite if $\Hom_{\Gamma}(Y, X)$ is finite-dimensional for every finite-dimensional comodule~$Y$ on the same side.

\subsection{The Nakayama functor on finite-dimensional projective comodules}\label{SS:nu}

We begin by constructing, on finite-dimensional projective comodules, an analogue of the Nakayama functor $D\Hom_{\Lambda}(\blank, \Lambda)$ of an artin algebra~$\Lambda$.

\begin{lemma}\label{L:nu}
Let $P$ be a finite-dimensional projective comodule. There exist a comodule $\nu P$ and isomorphisms
\[
\eta^{P}_{Y} : \Hom_{\Gamma}(Y, \nu P) \overset{\simeq}{\lra} D\Hom_{\Gamma}(P, Y)
\]
natural in $Y \in \rComod{\Gamma}$. The comodule $\nu P$ is injective and quasi-finite. Moreover, for every homomorphism $f : P \to P'$ of finite-dimensional projective comodules, there is a unique homomorphism $\nu f : \nu P \to \nu P'$ such that
\[
\eta^{P'}_{Y} \circ \Hom_{\Gamma}(Y, \nu f) = D\Hom_{\Gamma}(f, Y) \circ \eta^{P}_{Y}
\]
for all~$Y$. Thus $\nu$ is a $\Bbbk$-linear functor from the category of finite-dimensional projective comodules to that of injective comodules.
\end{lemma}

\begin{proof}
Since $P$ is finite-dimensional, the image of a homomorphism $P \to \bigoplus_{j} Y_{j}$ is finite-dimensional and hence contained in a finite subsum. Thus $P$ is a small projective object of the $\Bbbk$-linear Grothendieck category $\rComod{\Gamma}$ (Proposition~\ref{P:Comod-Grothendieck}), and Lemma~\ref{L:nu-general} yields all assertions except the quasi-finiteness of~$\nu P$. For finite-dimensional~$Y$, the space $\Hom_{\Gamma}(Y, \nu P) \simeq D\Hom_{\Gamma}(P, Y)$ is finite-dimensional, as $\Hom_{\Gamma}(P, Y) \subseteq \Hom_{\Bbbk}(P, Y)$.
\end{proof}

\subsection{The Auslander--Reiten formulas}\label{SS:AR-formula}

Let $M$ be a comodule with an exact sequence $P_{1} \overset{d}{\lra} P_{0} \lra M \lra 0$ in which $P_{0}$ and~$P_{1}$ are finite-dimensional and projective. Finite-dimensional projective comodules are small (see the proof of Lemma~\ref{L:nu}), so that the results of Section~\ref{SS:AR-Grothendieck} apply to $\cat{A} = \rComod{\Gamma}$.

\begin{theorem}\label{T:AR-comodules}
Let $M$ be a (necessarily finite-dimensional) comodule admitting an exact sequence $P_{1} \overset{d}{\lra} P_{0} \lra M \lra 0$ with $P_{0}$ and $P_{1}$ finite-dimensional and projective, and put
\[
\tau M := \Ker\big(\nu P_{1} \overset{\nu d}{\lra} \nu P_{0}\big).
\]
Then for every comodule~$B$, there is an isomorphism
\[
\big(\overline{B, \tau M}\big) \simeq D\Ext^{1}_{\Gamma}(M, B),
\]
natural in~$B$, where $\big(\overline{B, \tau M}\big)$ denotes $\Hom_{\Gamma}(B, \tau M)$ modulo the homomorphisms factoring through injective comodules.
\end{theorem}

\begin{proof}
The comodule~$M$ is finite-dimensional, being a quotient of~$P_{0}$, and the assertion is Theorem~\ref{T:AR-Grothendieck} for $\cat{A} = \rComod{\Gamma}$.
\end{proof}

\begin{remark}\label{R:cohom-viewpoint}
The left adjoint $F_{M}$ of Lemma~\ref{L:F_M-adjoint} is a cohom functor in the sense of Takeuchi~\cite{T}, so that Theorem~\ref{T:AR-comodules} can be viewed as an instance of Corollary~\ref{C:C consists of injectives} for the cohom adjunction. By~\cite[Proposition~1.3]{T}, a comodule~$X$ is quasi-finite if and only if the functor $X \otimes \blank : \Vect \to \rComod{\Gamma}$, where $X \otimes V$ carries the coaction induced by that of~$X$, has a left adjoint $h_{\Gamma}(X, \blank) : \rComod{\Gamma} \to \Vect$, the cohom functor. If $Y$ is finite-dimensional, then $\Hom_{\Bbbk}\big(h_{\Gamma}(X, Y), V\big) \cong \Hom_{\Gamma}(Y, X \otimes V) \cong \Hom_{\Gamma}(Y, X) \otimes V$ for every vector space~$V$, and hence $h_{\Gamma}(X, Y) \cong D\Hom_{\Gamma}(Y, X)$.

Now let $M$, $d$, and $\tau M$ be as in Theorem~\ref{T:AR-comodules}. By the proof of Lemma~\ref{L:F_M-adjoint}, there is an isomorphism $\Hom_{\Gamma}(Y, \tau M) \simeq DF_{M}(Y)$, natural in~$Y$. If $Y$ is finite-dimensional, then so is $F_{M}(Y)$, being a quotient of $\Hom_{\Gamma}(P_{1}, Y)$. Hence $\tau M$ is quasi-finite, and
\[
F_{M}(Y) \cong DDF_{M}(Y) \simeq D\Hom_{\Gamma}(Y, \tau M) \cong h_{\Gamma}(\tau M, Y),
\]
naturally in the finite-dimensional comodule~$Y$. Both $F_{M}$ and $h_{\Gamma}(\tau M, \blank)$ preserve filtered colimits, by Lemma~\ref{L:F_M-adjoint} and because $h_{\Gamma}(\tau M, \blank)$ is a left adjoint, and every comodule is the directed union of its finite-dimensional subcomodules. Therefore, $F_{M} \simeq h_{\Gamma}(\tau M, \blank)$. Consequently, Lemma~\ref{L:sub-stab-Ext} yields an isomorphism $\overline{h_{\Gamma}(\tau M, \blank)} \simeq \Ext^{1}_{\Gamma}(M, \blank)$, and Corollary~\ref{C:C consists of injectives}, applied to the adjunction $h_{\Gamma}(\tau M, \blank) \dashv \tau M \otimes \blank$, gives isomorphisms
\[
\big(\overline{B, \tau M \otimes V}\big) \simeq \Hom_{\Bbbk}\big(\Ext^{1}_{\Gamma}(M, B), V\big),
\]
natural in the comodule~$B$ and the vector space~$V$. For $V = \Bbbk$, this is the isomorphism of Theorem~\ref{T:AR-comodules}.
\end{remark}

Recall that $\Gamma$ is called right semiperfect if every finite-dimensional comodule has a projective cover in $\rComod{\Gamma}$~\cite{Lin}. By~\cite[Theorem~3.2.3]{dnr}, this is the case if and only if every simple left comodule has a finite-dimensional injective envelope in $\lComod{\Gamma}$.

\begin{corollary}\label{C:AR-semiperfect}
Let $\Gamma$ be right semiperfect. Then every finite-dimensional comodule~$M$ admits an exact sequence $P_{1} \lra P_{0} \lra M \lra 0$ with $P_{0}$ and $P_{1}$ finite-dimensional and projective. Consequently, the isomorphism of Theorem~\ref{T:AR-comodules} holds for every finite-dimensional comodule~$M$ and every comodule~$B$.
\end{corollary}

\begin{proof}
We first show that if $E$ is a finite-dimensional injective left comodule, then $DE$ is projective in $\rComod{\Gamma}$. As $D$ is a duality between $\lcomod{\Gamma}$ and $\rcomod{\Gamma}$ and $E$ is injective in $\lcomod{\Gamma}$, the comodule $DE$ is projective in $\rcomod{\Gamma}$. Now let $q : Y \to Y''$ be an epimorphism in $\rComod{\Gamma}$ and $g : DE \to Y''$ a homomorphism. Since the image of~$g$ is finite-dimensional, the Fundamental Theorem of Comodules~\cite[Theorem~2.1.7]{dnr} shows that it is contained in $q(Y_{0})$ for some finite-dimensional subcomodule $Y_{0} \subseteq Y$. Then $Y_{1} := Y_{0} \cap q^{-1}(\Imr g)$ is a finite-dimensional comodule with $q(Y_{1}) = \Imr g$, and the projectivity of $DE$ in $\rcomod{\Gamma}$ yields a homomorphism $h : DE \to Y_{1}$ with $qh = g$. Thus $DE$ is projective in $\rComod{\Gamma}$. The same argument shows that every finite-dimensional comodule that is projective in $\rcomod{\Gamma}$ is projective in $\rComod{\Gamma}$.

Now let $M$ be a finite-dimensional comodule. Then $DM$ is a finite-dimensional left comodule. Its socle is a finite direct sum $T_{1} \oplus \dots \oplus T_{n}$ of simple comodules, and it is essential in $DM$, as every nonzero comodule contains a simple subcomodule. Hence the injective envelope of $DM$ in $\lComod{\Gamma}$ is $E(DM) \simeq E(T_{1}) \oplus \dots \oplus E(T_{n})$, which is finite-dimensional because $\Gamma$ is right semiperfect. Dualizing the inclusion $DM \to E(DM)$, we obtain an epimorphism $P_{0} := DE(DM) \to DDM \cong M$, and $P_{0}$ is finite-dimensional and projective by the first part of the proof. Applying the same argument to the finite-dimensional kernel of $P_{0} \to M$, we obtain a finite-dimensional projective comodule $P_{1}$ and an epimorphism from $P_{1}$ onto this kernel. The last assertion now follows from Theorem~\ref{T:AR-comodules}.
\end{proof}

We now turn to the other half of the Auslander--Reiten formula. It rests on Lemma~\ref{L:sub-stab-Ext-dual}.

\begin{theorem}\label{T:AR-comodules-dual}
Let $\Gamma$ be right semiperfect, let $M$ be a finite-dimensional comodule, and let $\tau M := \Ker\big(\nu P_{1} \overset{\nu d}{\lra} \nu P_{0}\big)$, where $P_{1} \overset{d}{\lra} P_{0} \lra M \lra 0$ is an exact sequence with $P_{0}$ and~$P_{1}$ finite-dimensional and projective, as in Theorem~\ref{T:AR-comodules} and Corollary~\ref{C:AR-semiperfect}. Then for every comodule~$B$, there is an isomorphism
\[
\Ext^{1}_{\Gamma}(B, \tau M) \simeq D\big(\underline{M, B}\big),
\]
natural in~$B$, where $\big(\underline{M, B}\big)$ denotes $\Hom_{\Gamma}(M, B)$ modulo the homomorphisms factoring through projective comodules.
\end{theorem}

\begin{proof}
The category $\rComod{\Gamma}$ has enough projectives: by Corollary~\ref{C:AR-semiperfect}, each finite-dimensional subcomodule of a comodule~$B$ is an epimorphic image of a projective comodule, and $B$ is the union of these subcomodules. As finite-dimensional projective comodules are small, the assertion is Theorem~\ref{T:AR-Grothendieck}(2) for $\cat{A} = \rComod{\Gamma}$.
\end{proof}

\begin{remark}\label{R:AR-dual-general}
Right semiperfectness is used in Theorem~\ref{T:AR-comodules-dual} only to guarantee that $M$ has a finite-dimensional projective presentation and to identify the projectively trivial homomorphisms with those factoring through projective comodules. For an arbitrary coalgebra and a finite-dimensional comodule~$M$ with a presentation as above, Theorem~\ref{T:AR-copresentation}(2), applied to the copresentation $0 \to (M, \blank) \to (P_{0}, \blank) \to (P_{1}, \blank)$, together with Lemma~\ref{L:proj-trivial-epi}, yields isomorphisms
\[
\Ext^{1}_{\Gamma}(B, \tau M) \simeq D\big(\underline{M, B}\big)
\]
for all comodules~$B$, where $\big(\underline{M, B}\big)$ denotes $\Hom_{\Gamma}(M, B)$ modulo projectively trivial homomorphisms, as in Section~\ref{SS:HR}.
\end{remark}

\begin{remark}\label{R:AR-dual-form}
Theorems~\ref{T:AR-comodules} and~\ref{T:AR-comodules-dual} together give, for a finite-dimensional comodule~$M$ over a right semiperfect coalgebra and an arbitrary comodule~$B$, isomorphisms
\[
\big(\overline{B, \tau M}\big) \simeq D\Ext^{1}_{\Gamma}(M, B) \qquad \text{and} \qquad \Ext^{1}_{\Gamma}(B, \tau M) \simeq D\big(\underline{M, B}\big).
\]
Note that the duality~$D$ occurs on different sides in the two formulas. If $B$ is quasi-finite, then $\Hom_{\Gamma}(M, B)$, and hence $\big(\underline{M, B}\big)$, is finite-dimensional, and the second isomorphism can be dualized to $\big(\underline{M, B}\big) \simeq D\Ext^{1}_{\Gamma}(B, \tau M)$. Without a finiteness assumption on~$B$, this dual form fails. Indeed, if $M$ is not projective, then $\mathrm{id}_{M}$ does not factor through a projective comodule, so that $\Ext^{1}_{\Gamma}(M, \tau M) \simeq D\big(\underline{M, M}\big) \neq 0$. For $B := M^{(\mathbb{N})}$, the space $\big(\underline{M, B}\big) \cong \big(\underline{M, M}\big)^{(\mathbb{N})}$ has countable dimension, because $M$ is finite-dimensional, whereas $D\Ext^{1}_{\Gamma}(B, \tau M) \cong D\big(\Ext^{1}_{\Gamma}(M, \tau M)^{\mathbb{N}}\big)$ has uncountable dimension, as the dual of an infinite-dimensional vector space has strictly larger dimension.
\revised{Lin and Liu make the analogous observation for the first formula, in the setting of abelian categories with a Nakayama functor: dualizing it yields only a monomorphism $\Ext^{1}(M, X) \to D\overline{\Hom}(X, \tau M)$~\cite[Introduction]{LL}.}
\end{remark}

\subsection{Properties of the comodules \texorpdfstring{$\tau M$}{tau M}}\label{SS:tau-properties}

For a finite-dimensional comodule~$P$, we denote by $\mathrm{rad}\,P$ the intersection of the maximal subcomodules of~$P$; as $P$ has finite length, the quotient $P/\mathrm{rad}\,P$ is semisimple. Recall also that $\Gamma$ is called left semiperfect if every finite-dimensional left comodule has a projective cover in $\lComod{\Gamma}$; by~\cite[Theorem~3.2.3]{dnr}, applied to the co-opposite coalgebra, this is the case if and only if every simple comodule has a finite-dimensional injective envelope.

\begin{proposition}\label{P:nu-socle}
\begin{enumerate}
\item[\textup{(1)}] If $P$ is a finite-dimensional projective comodule, then $\soc \nu P \simeq P/\mathrm{rad}\,P$, and $\nu P$ is an injective envelope of $\soc \nu P$. In particular, if $P \to S$ is a projective cover of a simple comodule~$S$, then $\nu P \simeq E(S)$.
\item[\textup{(2)}] Assume that $\Gamma$ is right semiperfect. Then $\nu P$ is finite-dimensional for every finite-dimensional projective comodule~$P$ if and only if $\Gamma$ is left semiperfect.
\end{enumerate}
\end{proposition}

\begin{proof}
(1) Let $S$ be a simple comodule. Every homomorphism $P \to S$ vanishes on $\mathrm{rad}\,P$, and every homomorphism $S \to \nu P$ takes values in $\soc \nu P$. Therefore, Lemma~\ref{L:nu} yields isomorphisms
\[
\Hom_{\Gamma}(S, \soc \nu P) = \Hom_{\Gamma}(S, \nu P) \simeq D\Hom_{\Gamma}(P, S) = D\Hom_{\Gamma}(P/\mathrm{rad}\,P, S).
\]
Write $P/\mathrm{rad}\,P \simeq \bigoplus_{T} T^{m_{T}}$ and $\soc \nu P \simeq \bigoplus_{T} T^{(n_{T})}$, where $T$ ranges over a set of representatives of the isomorphism classes of simple comodules, the $m_{T}$ are nonnegative integers, almost all equal to zero, and the $n_{T}$ are cardinals. Comparing dimensions, we obtain $n_{S} \dim_{\Bbbk} \End_{\Gamma}(S) = m_{S} \dim_{\Bbbk} \End_{\Gamma}(S)$, and hence $n_{S} = m_{S}$, for every simple comodule~$S$. Thus $\soc \nu P \simeq P/\mathrm{rad}\,P$. Since every nonzero comodule contains a simple subcomodule, $\soc \nu P$ is essential in $\nu P$; as $\nu P$ is injective by Lemma~\ref{L:nu}, it is an injective envelope of $\soc \nu P$. Finally, if $P \to S$ is a projective cover, then its kernel is a superfluous maximal subcomodule of~$P$ and therefore equals $\mathrm{rad}\,P$. Thus $P/\mathrm{rad}\,P \simeq S$, and $\nu P \simeq E(S)$.

(2) By~(1), $\nu P$ is a finite direct sum of injective envelopes $E(S)$ of simple comodules~$S$. If $\Gamma$ is left semiperfect, these envelopes are finite-dimensional, and so is $\nu P$. Conversely, let $S$ be a simple comodule. Since $\Gamma$ is right semiperfect, $S$ has a projective cover $P \to S$. A projective cover of~$S$ is a direct summand of every projective comodule mapping onto~$S$, and by the proof of Corollary~\ref{C:AR-semiperfect}, there is such a comodule of finite dimension; hence $P$ is finite-dimensional. By~(1), $\nu P \simeq E(S)$. Thus, if $\nu P$ is finite-dimensional for every finite-dimensional projective~$P$, then every simple comodule has a finite-dimensional injective envelope, i.e., $\Gamma$ is left semiperfect.
\end{proof}

\begin{corollary}\label{C:nu-equivalence}
Let $\Gamma$ be right semiperfect. Then $\nu$ induces an equivalence between the category of finite-dimensional projective comodules and the category of injective comodules with finite-dimensional socles.
\end{corollary}

\begin{proof}
By Proposition~\ref{P:nu-socle}(1), $\nu P$ is an injective comodule with finite-dimensional socle for every finite-dimensional projective comodule~$P$. As Hom spaces between finite-dimensional comodules are finite-dimensional, $\nu$ is fully faithful on finite-dimensional projective comodules by Lemma~\ref{L:nu-faithful}. Finally, let $I$ be an injective comodule whose socle $S_{1} \oplus \dots \oplus S_{n}$, with the $S_{i}$ simple, is finite-dimensional. As the socle is essential in~$I$, we have $I \simeq E(S_{1}) \oplus \dots \oplus E(S_{n})$. By the proof of Proposition~\ref{P:nu-socle}(2), each $S_{i}$ has a finite-dimensional projective cover $P_{i} \to S_{i}$, and $\nu P_{i} \simeq E(S_{i})$ by Proposition~\ref{P:nu-socle}(1). Since $\nu$ is additive, $I \simeq \nu(P_{1} \oplus \dots \oplus P_{n})$.
\end{proof}

Recall from Section~\ref{SS:AR-Grothendieck} that a projective presentation $P_{1} \overset{d}{\lra} P_{0} \overset{\pi}{\lra} M \lra 0$ is minimal if $\pi$ and the epimorphism $P_{1} \to \Ker \pi$ induced by~$d$ are projective covers. If $\Gamma$ is right semiperfect, then every finite-dimensional comodule has a minimal projective presentation, and $P_{0}$ and~$P_{1}$ are then finite-dimensional: a projective cover $P \to N$ is a direct summand of every projective comodule mapping onto~$N$, in particular of the finite-dimensional one constructed in the proof of Corollary~\ref{C:AR-semiperfect}. By Proposition~\ref{P:tau-presentation}, applied to $\cat{A} = \rComod{\Gamma}$, the comodule $\tau M$ computed from a minimal projective presentation does not depend on its choice, and any other presentation by finite-dimensional projective comodules changes $\Ker \nu d$ only by an injective direct summand.

Theorem~\ref{T:AR-seq-Groth} yields almost split sequences of comodules; we refer to Section~\ref{SS:AR-Grothendieck} for the terminology.

\begin{theorem}\label{T:AR-sequences}
Let $\Gamma$ be right semiperfect, let $M$ be a finite-dimensional comodule that is indecomposable and not projective, and let $\tau M$ be computed from a minimal projective presentation $P_{1} \overset{d}{\lra} P_{0} \overset{\pi}{\lra} M \lra 0$. Then $\End_{\Gamma}(\tau M)$ is a local ring, and there is an almost split sequence
\[
0 \lra \tau M \lra E \lra M \lra 0
\]
in $\rComod{\Gamma}$.
\end{theorem}

\begin{proof}
We verify the hypotheses of Theorem~\ref{T:AR-seq-Groth} for $\cat{A} = \rComod{\Gamma}$. This category has enough projectives (see the proof of Theorem~\ref{T:AR-comodules-dual}), and finite-dimensional projective comodules are small (see the proof of Lemma~\ref{L:nu}). The ring $\End_{\Gamma}(M)$ is local, as $M$ is indecomposable and finite-dimensional. Finally, $P_{0}$ and~$P_{1}$ are finite-dimensional, so that the spaces $\Hom_{\Gamma}(P_{i}, P_{j})$ are finite-dimensional.
\end{proof}

Almost split sequences of comodules are constrained by a theorem of \v{S}aroch, which holds over every coalgebra.

\begin{lemma}\label{L:AR-end-terms}
Let $\Gamma$ be an arbitrary coalgebra.
\begin{enumerate}
\item[\textup{(1)}] If $g : E \to M$ is a right almost split map in $\rComod{\Gamma}$, then $M$ is finite-dimensional and $\End_{\Gamma}(M)$ is local.
\item[\textup{(2)}] If $0 \to N \overset{f}{\lra} E \overset{g}{\lra} M \to 0$ is an almost split sequence in $\rComod{\Gamma}$, then $M$ is finite-dimensional, indecomposable, and not projective, and $N$ is pure-injective, i.e., every exact sequence $0 \to N \to X \to Y \to 0$ on which $\Hom_{\Gamma}(Z, \blank)$ is exact for all finite-dimensional comodules~$Z$ splits.
\end{enumerate}
\end{lemma}

\begin{proof}
(1) The category $\rComod{\Gamma}$ is locally finitely presented, and its finitely presented objects are the finite-dimensional comodules~\cite[(5.5)]{CB}. By~\cite[Proposition~2.1, Theorem~4.4, and Remark~5]{Sa}, the codomain of a right almost split map in a locally finitely presented (equivalently, finitely accessible) additive category is finitely presented and has a local endomorphism ring.

(2) By~(1), $M$ is finite-dimensional and indecomposable, and it is not projective, as the sequence does not split. As $\rComod{\Gamma}$ has products, \cite[(3.3) Theorem]{CB} and the proof of~\cite[(3.5) Lemma~1]{CB} yield an exact sequence $\eta : 0 \to N \overset{u}{\lra} P \lra Q \to 0$ with $P$ pure-injective on which $\Hom_{\Gamma}(Z, \blank)$ is exact for every finite-dimensional comodule~$Z$. Suppose that $N$ is not pure-injective. Then $u$ is not a split monomorphism, as direct summands of pure-injective objects are pure-injective, and therefore $u = vf$ for some $v : E \to P$. Let $\xi \in \Ext^{1}_{\Gamma}(M, N)$ be the class of the almost split sequence. \revised{As $vf = u$, the homomorphism~$v$ induces a homomorphism $h : M \to Q$, and $(1_{N}, v, h)$ is a morphism of extensions from~$\xi$ to~$\eta$, so that $\xi = h^{*}\eta$ by~(E2).} As $M$ is finite-dimensional, $h$ \revised{lifts against} $P \to Q$, so that $h^{*}\eta = 0$. Thus $\xi = 0$, a contradiction. This is the argument of~\cite[Corollary~4.5]{Sa}.
\end{proof}

An injective copresentation $0 \to N \to I^{0} \overset{e}{\lra} I^{1}$ is said to be minimal if $I^{0}$ is an injective envelope of~$N$ and $I^{1}$ is an injective envelope of the image of~$e$. In this case, a direct summand of~$e$ in the category of morphisms of comodules that is of the form $\mathrm{id}_{J} : J \to J$ or $0 \to J$ is zero: in the first case $J \cap N = 0$ inside~$I^{0}$, and in the second case $J \cap \Imr e = 0$ inside~$I^{1}$, contradicting the essentiality of $N$ in~$I^{0}$ and of $\Imr e$ in~$I^{1}$.

Conversely, an injective copresentation $0 \to N \to I^{0} \overset{e}{\lra} I^{1}$ without nonzero direct summands of the forms $\mathrm{id}_{J}$ and $0 \to J$ is minimal. Indeed, if $N$ is not essential in~$I^{0}$, then $I^{0} = E(N) \oplus J$ for an injective envelope $E(N) \subseteq I^{0}$ of~$N$ and some $J \neq 0$. The restriction of~$e$ to~$J$ is a monomorphism, its image $e(J)$ is injective, and $e(J) \cap e\big(E(N)\big) = 0$, as $N \subseteq E(N)$. Extending the projection $e\big(E(N)\big) \oplus e(J) \to e(J)$ to~$I^{1}$, we find a complement of $e(J)$ in~$I^{1}$ containing $e\big(E(N)\big)$, and it follows that $e$ has a direct summand isomorphic to $\mathrm{id}_{J}$. Similarly, if $\Imr e$ is not essential in~$I^{1}$, then $I^{1} = E(\Imr e) \oplus J$ for an injective envelope $E(\Imr e) \subseteq I^{1}$ of $\Imr e$ and some $J \neq 0$, and $0 \to J$ is a direct summand of~$e$.

\begin{corollary}\label{C:AR-start}
Let $\Gamma$ be right semiperfect, and let $N$ be an indecomposable non-injective comodule with a minimal injective copresentation $0 \to N \to I^{0} \overset{e}{\lra} I^{1}$ in which $I^{0}$ and~$I^{1}$ have finite-dimensional socles. Then there are finite-dimensional projective comodules $Q^{0}$ and~$Q^{1}$ and a homomorphism $q : Q^{0} \to Q^{1}$ such that $\nu q$ is isomorphic to~$e$, and the following hold for $M := \Cok q$.
\begin{enumerate}
\item[\textup{(1)}] $Q^{0} \overset{q}{\lra} Q^{1} \lra M \lra 0$ is a minimal projective presentation, and $N \simeq \tau M$.
\item[\textup{(2)}] $M$ is an indecomposable non-projective finite-dimensional comodule.
\item[\textup{(3)}] $\End_{\Gamma}(N)$ is a local ring, and there is an almost split sequence
\[
0 \lra N \lra E \lra M \lra 0
\]
in $\rComod{\Gamma}$.
\end{enumerate}
\end{corollary}

\begin{proof}
By Corollary~\ref{C:nu-equivalence}, there exist finite-dimensional projective comodules $Q^{0}$ and~$Q^{1}$ with $\nu Q^{0} \simeq I^{0}$ and $\nu Q^{1} \simeq I^{1}$, and, as $\nu$ is full, a homomorphism $q : Q^{0} \to Q^{1}$ such that $\nu q$ is isomorphic to~$e$. The comodule $M = \Cok q$ is finite-dimensional, being a quotient of~$Q^{1}$, and $\tau M$, computed from the presentation $Q^{0} \overset{q}{\lra} Q^{1} \lra M \lra 0$, satisfies $\tau M = \Ker \nu q \simeq \Ker e \cong N$. Since $\nu$ is additive and faithful, a direct sum decomposition of~$q$ in the category of morphisms of comodules yields one of~$e$, and $\nu X \neq 0$ for every nonzero finite-dimensional projective comodule~$X$.

(1) By the proof of Proposition~\ref{P:tau-presentation}, $q$ is isomorphic to $q' \oplus \mathrm{id}_{Q_{0}} \oplus (Q \to 0)$, where $q'$ is a minimal projective presentation of~$M$ and $Q_{0}$ and~$Q$ are finite-dimensional projective comodules. Hence $e$ has the direct summands $\mathrm{id}_{\nu Q_{0}}$ and $\nu Q \to 0$. The former is zero by the minimality of the copresentation. The latter is zero because $\nu Q \subseteq \Ker e = N$ would otherwise be a nonzero injective direct summand of the indecomposable non-injective comodule~$N$. Thus $Q_{0} = 0$ and $Q = 0$, so that $q \simeq q'$ is minimal.

(2) Suppose that $M = M_{1} \oplus M_{2}$, and let $q_{1}$ and~$q_{2}$ be minimal projective presentations of $M_{1}$ and~$M_{2}$. Then $q_{1} \oplus q_{2}$ is a minimal projective presentation of~$M$, and therefore $q \simeq q_{1} \oplus q_{2}$ by~(1) and the uniqueness of minimal projective presentations up to isomorphism. It follows that $N \simeq \Ker \nu q_{1} \oplus \Ker \nu q_{2}$, and as $N$ is indecomposable, we may assume that $\Ker \nu q_{2} = 0$. Then $\nu q_{2}$ is a monomorphism between injective comodules, which splits, as its source is injective, and hence is isomorphic to $\mathrm{id}_{J} \oplus (0 \to J')$ for some injective comodules $J$ and~$J'$. As $\nu q_{2}$ is a direct summand of~$e$, the minimality of the copresentation yields $J = 0 = J'$, so that the source and the target of $\nu q_{2}$ are zero. Hence the source and the target of $q_{2}$ are zero, and $M_{2} = \Cok q_{2} = 0$. Since $N \neq 0$, also $M \neq 0$; thus $M$ is indecomposable. If $M$ were projective, then its minimal projective presentation would be $0 \to M \overset{\mathrm{id}}{\lra} M$, and $e \simeq \nu q$ would be of the form $0 \to \nu M$, so that $N = 0$, a contradiction.

(3) This follows from Theorem~\ref{T:AR-sequences}, applied to~$M$ and its minimal projective presentation~$q$, since $\tau M \simeq N$.
\end{proof}

\begin{lemma}\label{L:tau-minimal}
Let $\Gamma$ be right semiperfect, and let $M$ be a finite-dimensional comodule without nonzero projective direct summands, with a minimal projective presentation $P_{1} \overset{d}{\lra} P_{0} \overset{\pi}{\lra} M \lra 0$. Then
\[
0 \lra \tau M \lra \nu P_{1} \overset{\nu d}{\lra} \nu P_{0}
\]
is a minimal injective copresentation, and $\tau M$ has no nonzero injective direct summands.
\end{lemma}

\begin{proof}
The morphism~$d$ has no nonzero direct summands, in the category of morphisms of comodules, of the forms $\mathrm{id}_{P}$, $0 \to P$, and $P \to 0$. Indeed, a summand $\mathrm{id}_{P}$ would yield a direct summand~$P$ of~$P_{0}$ contained in the superfluous subcomodule $\Ker \pi$; a summand $0 \to P$ would yield a projective direct summand~$P$ of $M = \Cok d$; and a summand $P \to 0$ would yield a direct summand~$P$ of~$P_{1}$ contained in the kernel of the projective cover $P_{1} \to \Ker \pi$. By Corollary~\ref{C:nu-equivalence}, $\nu$ is fully faithful on finite-dimensional projective comodules. Hence the idempotent endomorphisms of~$\nu d$ in the category of morphisms are the images under~$\nu$ of the idempotent endomorphisms of~$d$, and as idempotents split, every direct summand of~$\nu d$ is isomorphic to the image under~$\nu$ of a direct summand of~$d$. Since $\nu$ reflects isomorphisms and zero objects, $\nu d$ has no nonzero direct summands of the forms $\mathrm{id}_{J}$, $0 \to J$, and $J \to 0$. By the characterization of minimal injective copresentations given before Corollary~\ref{C:AR-start}, the displayed copresentation is minimal. Finally, if $J$ were a nonzero injective direct summand of $\tau M = \Ker \nu d$, then $J$ would be a direct summand of~$\nu P_{1}$ contained in $\Ker \nu d$, and $J \to 0$ would be a nonzero direct summand of~$\nu d$.
\end{proof}

For a comodule~$N$ with a minimal injective copresentation $0 \to N \to I^{0} \overset{e}{\lra} I^{1}$ by injectives with finite-dimensional socles, we put $\tau^{-1}N := \Cok q$, where $q : Q^{0} \to Q^{1}$ is a homomorphism of finite-dimensional projective comodules such that $\nu q$ is isomorphic to~$e$, as in Corollary~\ref{C:AR-start}. By Corollary~\ref{C:nu-equivalence} and the uniqueness of minimal injective copresentations up to isomorphism, $\tau^{-1}N$ is well defined up to isomorphism.

\begin{corollary}\label{C:tau-bijection}
Let $\Gamma$ be right semiperfect, and let $\tau M$ be computed from minimal projective presentations. Then $\tau$ and~$\tau^{-1}$ induce mutually inverse bijections between the isomorphism classes of indecomposable non-projective finite-dimensional comodules and the isomorphism classes of indecomposable non-injective comodules with a minimal injective copresentation by injectives with finite-dimensional socles.
\end{corollary}

\begin{proof}
Let $M$ be an indecomposable non-projective finite-dimensional comodule with a minimal projective presentation~$d$. By Theorem~\ref{T:AR-sequences}, $\End_{\Gamma}(\tau M)$ is local, so that $\tau M$ is indecomposable. By Lemma~\ref{L:tau-minimal} and Proposition~\ref{P:nu-socle}(1), the sequence $0 \to \tau M \to \nu P_{1} \overset{\nu d}{\lra} \nu P_{0}$ is a minimal injective copresentation by injectives with finite-dimensional socles, and $\tau M$ is not injective. Taking $q = d$ in the definition of $\tau^{-1}$, we obtain $\tau^{-1}\tau M \simeq \Cok d \cong M$. Conversely, if $N$ is an indecomposable non-injective comodule with a minimal injective copresentation by injectives with finite-dimensional socles, then $\tau^{-1}N$ is an indecomposable non-projective finite-dimensional comodule with $\tau\tau^{-1}N \simeq N$, by Corollary~\ref{C:AR-start}.
\end{proof}

The bijections of Corollary~\ref{C:tau-bijection} are induced by an equivalence of stable categories.

\begin{corollary}\label{C:stable-equivalence}
Let $\Gamma$ be right semiperfect. Then $\tau$ induces an equivalence between the stable category of finite-dimensional comodules modulo homomorphisms factoring through projective comodules and the full subcategory of the stable category $\overline{\mathrm{Comod}}\mhyphen\Gamma$ of comodules modulo injectives whose objects are the comodules with a minimal injective copresentation by injectives with finite-dimensional socles.
\end{corollary}

\begin{proof}
Every finite-dimensional comodule~$M$ has a presentation $P_{1} \overset{d}{\lra} P_{0} \lra M \lra 0$ by finite-dimensional projective comodules, which yields a copresentation $0 \to (M, \blank) \to (P_{0}, \blank) \to (P_{1}, \blank)$ as in Theorem~\ref{T:AR-copresentation}, whose translate is $\Ker \nu d$, isomorphic to~$\tau M$ in the stable category by Proposition~\ref{P:tau-presentation}. As $\rComod{\Gamma}$ has enough projectives, the projectively trivial homomorphisms are those factoring through projective comodules (Lemma~\ref{L:proj-trivial}(4)). As the spaces of homomorphisms between finite-dimensional comodules are finite-dimensional, Theorem~\ref{T:fully-faithful} yields a fully faithful functor $M \mapsto \tau M$. \revised{It takes values in the indicated subcategory:} $\tau M = \Ker \nu d$ has an injective copresentation $0 \to \tau M \to \nu P_{1} \to \nu P_{0}$ by injectives with finite-dimensional socles (Proposition~\ref{P:nu-socle}), and a minimal injective copresentation is a direct summand of any injective copresentation. Conversely, if $N$ has a minimal injective copresentation $0 \to N \to I^{0} \overset{e}{\lra} I^{1}$ by injectives with finite-dimensional socles, then, as in the proof of Corollary~\ref{C:AR-start}, there are finite-dimensional projective comodules $Q^{0}$, $Q^{1}$ and a homomorphism $q : Q^{0} \to Q^{1}$ with $\nu q$ isomorphic to~$e$; hence $N \cong \Ker \nu q$, which is isomorphic to $\tau(\Cok q)$ in the stable category by Proposition~\ref{P:tau-presentation}. \revised{Thus the functor is essentially surjective onto the indicated subcategory. That subcategory is not closed under isomorphism in $\overline{\mathrm{Comod}}\mhyphen\Gamma$, as adding an injective direct summand need not preserve the condition on socles, but this does not affect the equivalence.}
\end{proof}

\begin{remark}\label{R:tau-fc}
Let $M$ and $\tau M$ be as in Theorem~\ref{T:AR-comodules}. By Lemma~\ref{L:nu} and Proposition~\ref{P:nu-socle}, the exact sequence
\[
0 \lra \tau M \lra \nu P_{1} \overset{\nu d}{\lra} \nu P_{0}
\]
is a copresentation of $\tau M$ by injective comodules with finite-dimensional socles. Following~\cite[Section~1]{ChS}, we call a comodule socle-finite if its socle is finite-dimensional, and finitely copresented if it admits an exact sequence $0 \to N \to I^{0} \to I^{1}$ with $I^{0}$ and $I^{1}$ injective and socle-finite. Thus $\tau M$ is finitely copresented; in particular, it is socle-finite. Every socle-finite comodule~$N$ is quasi-finite: for a finite-dimensional comodule~$Y$, the space $\Hom_{\Gamma}(Y, N)$ embeds in $\Hom_{\Gamma}\big(Y, E(\soc N)\big)$, where $E(\soc N)$ is a finite direct sum of injective envelopes $E(S)$ of simple comodules~$S$, and the dimension of $\Hom_{\Gamma}\big(Y, E(S)\big)$ is at most the length of~$Y$ times $\dim_{\Bbbk} \End_{\Gamma}(S)$. If $\Gamma$ is left semiperfect, then $\nu P_{0}$ and $\nu P_{1}$ are finite direct sums of finite-dimensional injective envelopes of simple comodules, by Proposition~\ref{P:nu-socle}(1), and therefore $\tau M$ is finite-dimensional. This agrees with~\cite[Proposition~1.16(b)]{ChS}, according to which the Auslander--Reiten translate takes finite-dimensional comodules \revised{with a top-finite projective presentation over the pseudocompact dual algebra} to finitely copresented ones.
\end{remark}

Combined with Lemma~\ref{L:AR-end-terms}, Corollaries~\ref{C:AR-start} and~\ref{C:tau-bijection} describe all left end terms of almost split sequences over a right semiperfect coalgebra. We use the terminology of Remark~\ref{R:tau-fc}.

\begin{corollary}\label{C:AR-left-ends}
Let $\Gamma$ be right semiperfect. The following are equivalent for a comodule~$N$.
\begin{enumerate}
\item[\textup{(1)}] $N$ is the left end term of an almost split sequence in $\rComod{\Gamma}$.
\item[\textup{(2)}] $N$ is indecomposable, not injective, and finitely copresented.
\item[\textup{(3)}] $N \simeq \tau M$ for an indecomposable non-projective finite-dimensional comodule~$M$.
\end{enumerate}
In this case, $N$ is pure-injective, and there is an almost split sequence $0 \to N \to E \to \tau^{-1}N \to 0$ in $\rComod{\Gamma}$. Consequently, $\tau$ and~$\tau^{-1}$ induce mutually inverse bijections between the isomorphism classes of indecomposable non-projective finite-dimensional comodules and the isomorphism classes of left end terms of almost split sequences in $\rComod{\Gamma}$.
\end{corollary}

\begin{proof}
We first show that $N$ is finitely copresented if and only if its minimal injective copresentation $0 \to N \to I^{0} \to I^{1}$ has socle-finite terms. One implication is clear. Conversely, let $0 \to N \to J^{0} \overset{e}{\lra} J^{1}$ be exact with $J^{0}$ and~$J^{1}$ injective and socle-finite. An injective envelope $I^{0} \subseteq J^{0}$ of~$N$ is a direct summand of~$J^{0}$, so $I^{0}$ is socle-finite, and $I^{0}/N$ is a direct summand of $J^{0}/N$, which embeds in~$J^{1}$ via~$e$. Hence $I^{0}/N$ is socle-finite, and so is its injective envelope~$I^{1}$, which has the same socle.

(1)$\Rightarrow$(3) Let $0 \to N \to E \to M \to 0$ be an almost split sequence. By Lemma~\ref{L:AR-end-terms}, $M$ is finite-dimensional, indecomposable, and not projective, and $N$ is pure-injective. By Theorem~\ref{T:AR-sequences}, there is an almost split sequence ending at~$M$ with left end term~$\tau M$. As the left end term of an almost split sequence is determined by its right end term up to isomorphism~\cite[\revised{Propositions~3.2 and~3.3}]{LN}, we obtain $N \simeq \tau M$.

(3)$\Rightarrow$(2) By Theorem~\ref{T:AR-sequences}, the ring $\End_{\Gamma}(\tau M)$ is local, so that $\tau M$ is indecomposable, and $\tau M$ is not injective, as the almost split sequence of that theorem does not split. By Remark~\ref{R:tau-fc}, $\tau M$ is finitely copresented.

(2)$\Rightarrow$(1) By the first paragraph, $N$ has a minimal injective copresentation by socle-finite injective comodules, and Corollary~\ref{C:AR-start} yields an almost split sequence $0 \to N \to E \to \tau^{-1}N \to 0$.

The remaining assertions follow from the above and Corollary~\ref{C:tau-bijection}.
\end{proof}

If $\Gamma$ is semiperfect on both sides, the answer takes the same form as for artin algebras.

\begin{corollary}\label{C:AR-left-ends-fd}
Let $\Gamma$ be right and left semiperfect. Then the left end terms of almost split sequences in $\rComod{\Gamma}$ are precisely the indecomposable non-injective finite-dimensional comodules. Moreover, every almost split sequence in $\rComod{\Gamma}$ consists of finite-dimensional comodules and is also almost split in $\rcomod{\Gamma}$.
\end{corollary}

\begin{proof}
As $\Gamma$ is left semiperfect, every simple comodule has a finite-dimensional injective envelope (see the paragraph preceding Proposition~\ref{P:nu-socle}). An injective comodule with finite-dimensional socle is a finite direct sum of injective envelopes of simple comodules, as in the proof of Corollary~\ref{C:nu-equivalence}, and is therefore finite-dimensional. Hence every finitely copresented comodule is finite-dimensional. Conversely, if $N$ is finite-dimensional, then so are $E(N)$, $E(N)/N$, and $E\big(E(N)/N\big)$, by the same argument, so that $N$ is finitely copresented. The first assertion now follows from Corollary~\ref{C:AR-left-ends}. If $0 \to N \to E \to M \to 0$ is an almost split sequence, then $M$ is finite-dimensional by Lemma~\ref{L:AR-end-terms} and $N$ by the first assertion, hence so is~$E$, and the defining properties of an almost split sequence are inherited by the full subcategory $\rcomod{\Gamma}$.
\end{proof}

\begin{remark}\label{R:Sigma-pure}
A quasi-finite comodule~$L$ is $\Sigma$-pure-injective, i.e., every direct sum of copies of~$L$ is pure-injective. Indeed, for every finite-dimensional comodule~$X$, the space $\Hom_{\Gamma}(X, L)$ is finite-dimensional, hence of finite length as a module over $\End_{\Gamma}(L)$, which contains the scalars. Thus $L$ has finite endolength, and finite endolength implies $\Sigma$-pure-injectivity~\cite[(3.6)]{CB}. In particular, the left end terms of almost split sequences described in Corollary~\ref{C:AR-left-ends}, being finitely copresented and hence quasi-finite (Remark~\ref{R:tau-fc}), are $\Sigma$-pure-injective, and so are the left end terms of the almost split sequences of Corollary~\ref{C:AR-sequences-general} below, which are quasi-finitely copresented. By contrast, the left end term of the almost split sequence of Proposition~\ref{P:Kronecker} below is pure-injective by Lemma~\ref{L:AR-end-terms}, but it is not quasi-finite.
\end{remark}

\begin{remark}\label{R:Donkin-groups}
Let $G$ be a group scheme over~$\Bbbk$ that is virtually linearly reductive in the sense of Donkin, i.e., every finite-dimensional $G$-module has a finite-dimensional injective envelope, where $G$-modules are right comodules over the coordinate algebra $\Gamma = \Bbbk[G]$. Then $\Gamma$ is left semiperfect, and as the antipode of the commutative Hopf algebra~$\Gamma$ is bijective and interchanges left and right comodules, $\Gamma$ is right semiperfect as well. Let $Z$ be an indecomposable non-projective finite-dimensional $G$-module. By Theorem~\ref{T:AR-sequences} and Remark~\ref{R:tau-fc}, the comodule $\tau Z$ is finite-dimensional and is the left end term of an almost split sequence ending at~$Z$, which is then also almost split in the category of finite-dimensional $G$-modules. Donkin showed that the left end term of the almost split sequence ending at~$Z$ in that category is $\Delta \otimes \Omega^{2}(Z)$, where $\Omega$ is the Heller operator and $\Delta$ is a certain one-dimensional $G$-module~\cite[5.4, Theorem]{D2}. By the uniqueness of almost split sequences~\cite[1.2]{D1}, we obtain $\tau Z \simeq \Delta \otimes \Omega^{2}(Z)$. As $\Gamma$ is semiperfect on both sides, Corollary~\ref{C:AR-left-ends-fd} shows that the left end terms of almost split sequences in the category of all $G$-modules are precisely the indecomposable non-injective finite-dimensional $G$-modules, each of the form $\Delta \otimes \Omega^{2}(Z)$ for an indecomposable non-projective finite-dimensional $G$-module~$Z$. Consequently, for finite-dimensional $G$-modules $U$ and~$V$, Theorem~\ref{T:AR-comodules-dual} takes the form
\[
\Ext^{1}_{G}\big(V, \Delta \otimes \Omega^{2}(U)\big) \simeq D\big(\underline{U, V}\big),
\]
in accordance with the Auslander--Reiten-type isomorphisms of~\cite[5.4, Lemma~2]{D2}.
\end{remark}

\subsection{Comparison with the literature}\label{SS:comparison}

Because the Auslander--Reiten theory of comodules has so far been developed by means quite different from ours, we feel that a detailed comparison with the existing literature is in order. Our constructions in Subsections~\ref{SS:nu}--\ref{SS:tau-properties} are intrinsic: $\nu$ and $\tau M$ are defined solely in terms of the category of comodules, by the representability of the functors $D\Hom_{\Gamma}(P, \blank)$ (Lemma~\ref{L:nu}), and the results of those subsections are proved without using the cohom functor or the transpose. In the literature, by contrast, the Auslander--Reiten translate of comodules is defined by means of the transpose of Chin, Kleiner, and Quinn~\cite{CKQ}, which is built from Takeuchi's cohom functor~\cite{T}, and several different functors are called Nakayama functors~\cite{ChS}, \cite{SS}. Moreover, Krause's Auslander--Reiten duality for Grothendieck abelian categories provides an Auslander--Reiten translate by means of flat covers~\cite{Kr}; we compare it with ours in Remark~\ref{R:Krause}. The purpose of this subsection is to show that these approaches lead to the same objects, so that our results apply to the established Auslander--Reiten translate and can be compared with earlier ones.

Table~\ref{Tab:comparison} summarizes how our results compare with those of the works discussed in this subsection and in Remark~\ref{R:AR-seq-Groth}.

\afterpage{%
\begin{landscape}
\begin{table}
\centering
\normalfont\scriptsize
\renewcommand{\arraystretch}{1.0}
\begin{tabularx}{\columnwidth}{@{}>{\raggedright\arraybackslash}p{2.1cm} >{\raggedright\arraybackslash\hsize=1.3\hsize}X >{\raggedright\arraybackslash\hsize=1.1\hsize}X >{\raggedright\arraybackslash\hsize=0.9\hsize}X >{\raggedright\arraybackslash\hsize=1.05\hsize}X >{\raggedright\arraybackslash\hsize=0.9\hsize}X >{\raggedright\arraybackslash\hsize=0.75\hsize}X@{}}
\hline
 & This paper & Krause~\cite{Kr}, \revised{\cite{Kr2}} & Lin--Liu~\cite{LL} & Chin--Kleiner--Quinn~\cite{CKQ} & Chin--Simson~\cite{ChS} & Fu--Yao~\cite{FY} \\
\hline
Setting & abelian categories; $\Bbbk$-linear Grothendieck categories; comodules over any coalgebra & locally finitely presented Grothendieck categories & abelian $R$-categories with a Nakayama functor & comodules over any coalgebra & comodules; locally bounded Gabriel quiver for existence & comodules over right semiperfect coalgebras \\
Construction of $\tau$ & from a copresentation of $\cat{A}(M, \blank)$ (Thm.~\ref{T:AR-copresentation}): Nakayama, cofree, or cohom & representing object via flat covers; explicit for modules, sheaves & $\Ker \nu d$ for a given Nakayama functor~$\nu$ & transpose via the cohom functor & transpose of~\cite{CKQ} & transpose of~\cite{CKQ} \\
No projectives needed & \checkmark\ (Thms.~\ref{T:AR-copresentation}, \ref{T:AR-cofree}) & \checkmark & --- & \checkmark, under finiteness conditions \cite[Cor.~4.3]{CKQ} & \checkmark, via the pseudocompact dual algebra & --- \\
First AR formula & \checkmark\ (Thms.~\ref{T:AR-copresentation}(1), \ref{T:AR-comodules}, \ref{T:AR-general-first}) & \checkmark\ \cite[Thm.~1.1]{Kr} & \checkmark, with enough injectives \cite[Thm.~2.3.3]{LL} & --- (factorization criterion \cite[Thm.~4.1(c)]{CKQ}) & --- & stated \cite[Thm.~2.11]{FY}; see Appendix~\ref{S:appendix-FY} \\
Second AR formula & \checkmark\ (Thms.~\ref{T:AR-copresentation}(2), \ref{T:AR-comodules-dual}, \ref{T:AR-general-second}); continuous dual in general & monomorphism; isomorphism under the criterion \cite[Thm.~2.15]{Kr} & \checkmark, with enough projectives \cite[Thm.~2.3.3]{LL} & --- & --- & stated \cite[Thm.~2.11]{FY}; see Appendix~\ref{S:appendix-FY} \\
Variable object in each formula & arbitrary & arbitrary & arbitrary & --- & --- & finitely copresented \\
AR sequences ending at a given object & \checkmark: Grothendieck categories, under the stated hypotheses (Thms.~\ref{T:AR-seq-Groth}, \ref{T:AR-seq-copres}\revised{, Cor.~\ref{C:Krause-minimal-almost-split}}); f.d.\ \revised{indecomposable non-projective} comodules, any coalgebra (Cor.~\ref{C:AR-cofree}) & \revised{\checkmark, f.p.\ non-projective objects with local endomorphism rings~\cite[Thm.~1.1]{Kr2}} & \checkmark, with enough projectives \cite[Thm.~2.5.1]{LL} & \checkmark, if $DN$ is quasi-finitely copresented \cite[Cor.~4.3(b)]{CKQ} & \checkmark, under hypotheses \cite[Thm.~1.20(c)]{ChS} & --- \\
AR sequences starting at a given object & \checkmark\ (Cors.~\ref{C:AR-start}, \ref{C:AR-sequences-general}); all left end terms, right semiperfect case (Cor.~\ref{C:AR-left-ends}) & --- & \checkmark, with enough injectives \cite[Thm.~2.5.1]{LL} & \checkmark, if $\Tr M$ is finite-dimensional \cite[Cor.~4.3(a)]{CKQ} & \checkmark, under hypotheses \cite[Thm.~1.20]{ChS} & --- \\
Coefficients over $\End(M)$ & \checkmark\ (Thms.~\ref{T:AR-coefficients}, \ref{T:loc-coefficients}; Cor.~\ref{C:cofree-coefficients}) & \checkmark\ \cite[Thm.~1.1]{Kr} & --- & --- & --- & --- \\
Functoriality of $\tau$ & \revised{faithful; full iff linearly compact} (Thm.~\ref{T:fully-faithful}, \revised{Cor.~\ref{C:Krause-stable-translate}}, Cor.~\ref{C:fully-faithful-comod}); stable equivalence (Cor.~\ref{C:stable-equivalence}) & functor $(C, I) \mapsto \tau(C, I)$ \cite[Cor.~2.13]{Kr}; equivalence asked \cite[Qu.~(3)]{Kr} & $\tau^{-}\tau M \cong M$ \cite[Prop.~2.4.5]{LL} & bijection on indecomposables \cite[Prop.~3.2(e)]{CKQ} & equivalence of stable categories \cite[Prop.~1.16]{ChS} & --- \\
Method & stabilized adjunctions, defects, Hilton--Rees completion & flat covers in functor categories & Nakayama duality & cohom functor; factorization criterion & method of~\cite{CKQ}; Coxeter transformations & cohom functor \\
\hline
\end{tabularx}
\vspace{0.8ex}
\caption{Comparison with related work. A check mark means that the result is established, under the hypotheses indicated; a dash, that it is not addressed. Numbers without citations refer to this paper. For precise statements, see the cited results and Remark~\ref{R:AR-seq-Groth}, Subsection~\ref{SS:comparison}, Section~\ref{S:no-projectives}, and Appendix~\ref{S:appendix-FY}.}
\label{Tab:comparison}
\end{table}
\end{landscape}}

\begin{remark}\label{R:Lin-Liu}
For right semiperfect~$\Gamma$, the functor~$\nu$ of Lemma~\ref{L:nu} is a Nakayama functor, in the sense of Liu and Niu~\cite[(5.4)]{LN}, on the category of finite-dimensional projective comodules, which is Hom-finite and Krull--Schmidt. Consequently, Theorems~\ref{T:AR-comodules}, \ref{T:AR-comodules-dual}, and~\ref{T:AR-sequences}, as well as the bijection of Corollary~\ref{C:tau-bijection}, can also be deduced from the general results of Lin and Liu~\cite[Theorem~2.3.3, Proposition~2.4.5, and Theorem~2.5.1]{LL}, who mention coalgebras only in passing. Our proofs are independent of~\cite{LL}. What is specific to comodules in Subsections~\ref{SS:nu}--\ref{SS:tau-properties} is the construction of~$\nu$ (Lemma~\ref{L:nu}), its description in terms of socles (Proposition~\ref{P:nu-socle} and Corollary~\ref{C:nu-equivalence}), and the results that follow from it, such as Corollary~\ref{C:AR-start}; the results of Section~\ref{S:no-projectives} require no projective comodules at all.
\end{remark}

For right semiperfect~$\Gamma$, $\tau M$, computed from a minimal projective presentation, agrees with the translate obtained from the transpose (Corollary~\ref{C:tau-TrD}), and $\nu$ agrees with the right-exact Nakayama functor of Shibata and Shimizu (Proposition~\ref{P:nu-SS}). Combined with Theorem~\ref{T:AR-sequences} and Corollaries \ref{C:AR-start} and~\ref{C:tau-bijection}, these identifications give new proofs of existence results of~\cite{CKQ} (Remark~\ref{R:CKQ-recovered}), and they allow us to compare our results with earlier ones (Corollary~\ref{C:FY-form} and Remark~\ref{R:Fu-Yao}). The results of this subsection are not used in Subsections~\ref{SS:nu}--\ref{SS:tau-properties}; the cohom techniques recalled here are used again in Section~\ref{S:no-projectives}.

We begin with the comparison with~\cite{CKQ}, which requires some facts about the cohom functor. For a right comodule~$M$ and a left comodule~$Z$, the cotensor product $M \Box_{\Gamma} Z$ is the kernel of the linear map $\rho_{M} \otimes \mathrm{id}_{Z} - \mathrm{id}_{M} \otimes \rho_{Z} : M \otimes Z \to M \otimes \Gamma \otimes Z$.

\begin{lemma}\label{L:cohom}
Let $X$ be a quasi-finite left comodule.
\begin{enumerate}
\item[\textup{(1)}] The functor $X \otimes \blank : \Vect \to \lComod{\Gamma}$ has a left adjoint $h_{\Gamma}(X, \blank) : \lComod{\Gamma} \to \Vect$, the cohom functor. Regarding $\Gamma$ as a bicomodule, the right coaction of~$\Gamma$ induces a right comodule structure on $X^{*} := h_{\Gamma}(X, \Gamma)$, and $X \mapsto X^{*}$ is a contravariant functor from quasi-finite left comodules to right comodules.
\item[\textup{(2)}] If $Z$ is a finite-dimensional left comodule, then $h_{\Gamma}(X, Z) \cong D\Hom_{\Gamma}(Z, X)$, naturally in $X$ and~$Z$.
\item[\textup{(3)}] If $X$ is injective, then $h_{\Gamma}(X, Z) \cong X^{*} \Box_{\Gamma} Z$, naturally in $X$ and in the left comodule~$Z$.
\item[\textup{(4)}] If $M$ is a right comodule and $N$ a finite-dimensional right comodule, then $M \Box_{\Gamma} DN \cong \Hom_{\Gamma}(N, M)$, naturally in $M$ and~$N$.
\end{enumerate}
\end{lemma}

\begin{proof}
Parts (1) and~(3) are due to Takeuchi; see~\cite[1.3, 1.4, 1.7, and 1.19]{T} for~(1) and~\cite[1.14(b)]{T} for~(3). Detailed proofs, valid for coalgebras over commutative rings, can be found in~\cite[Lemma~3.4, Corollary~3.12]{AT}. Since we need the naturality of the isomorphism in~(3) in the variable~$X$, we recall its construction (cf.~\cite[\revised{Corollary~3.5 and} Proposition~3.11]{AT}). For every left comodule~$M$ and vector space~$V$, the adjunction in~(1) yields a canonical isomorphism $h_{\Gamma}(X, M \otimes V) \cong h_{\Gamma}(X, M) \otimes V$, natural in $X$, $M$, and~$V$~\cite[Corollary~3.3]{AT}; by definition, the coaction of~$X^{*}$ corresponds under it to $h_{\Gamma}(X, \Delta)$. If $X$ is injective, then $h_{\Gamma}(X, \blank)$ is exact, as its right adjoint $X \otimes \blank$ preserves injectives: $X \otimes V$ is a direct summand of the cofree comodule $\Gamma \otimes X \otimes V$. Applying $h_{\Gamma}(X, \blank)$ to the exact sequence of left comodules
\[
0 \lra Z \overset{\rho_{Z}}{\lra} \Gamma \otimes Z \overset{\delta_{Z}}{\lra} \Gamma \otimes \Gamma \otimes Z, \qquad \delta_{Z} := \Delta \otimes \mathrm{id}_{Z} - \mathrm{id}_{\Gamma} \otimes \rho_{Z},
\]
\revised{we obtain the top row of the commutative diagram
\[
\begin{tikzcd}[ampersand replacement=\&, column sep=3.2em, row sep=2.4em]
0 \arrow[r] \& h_{\Gamma}(X, Z) \arrow[r, "h_{\Gamma}(X{,}\, \rho_{Z})"] \arrow[d, dashed, "\phi_{X, Z}"'] \& h_{\Gamma}(X, \Gamma \otimes Z) \arrow[r, "h_{\Gamma}(X{,}\, \delta_{Z})"] \arrow[d, "c", "\cong"'] \& h_{\Gamma}(X, \Gamma \otimes \Gamma \otimes Z) \arrow[d, "c", "\cong"'] \\
0 \arrow[r] \& X^{*} \Box_{\Gamma} Z \arrow[r] \& X^{*} \otimes Z \arrow[r, "\delta_{X^{*}, Z}"] \& X^{*} \otimes \Gamma \otimes Z
\end{tikzcd}
\]
whose bottom row is the defining sequence of $X^{*} \Box_{\Gamma} Z$, with $\delta_{X^{*}, Z} := \rho_{X^{*}} \otimes \mathrm{id}_{Z} - \mathrm{id}_{X^{*}} \otimes \rho_{Z}$. The vertical isomorphisms~$c$ are the canonical isomorphisms just mentioned, and the right-hand square commutes by their naturality and the definition of the coaction of~$X^{*}$. As both rows are exact, there is a unique isomorphism $\phi_{X, Z} : h_{\Gamma}(X, Z) \to X^{*} \Box_{\Gamma} Z$ making the left-hand square commute, and it is natural in~$Z$; this identifies $h_{\Gamma}(X, Z)$ with $X^{*} \Box_{\Gamma} Z$.} \revised{A homomorphism $f : X \to X'$ of quasi-finite left comodules induces a natural transformation $h_{\Gamma}(f, \blank) : h_{\Gamma}(X', \blank) \to h_{\Gamma}(X, \blank)$ and a homomorphism of right comodules $f^{*} := h_{\Gamma}(f, \Gamma) : X'^{*} \to X^{*}$. In the diagram
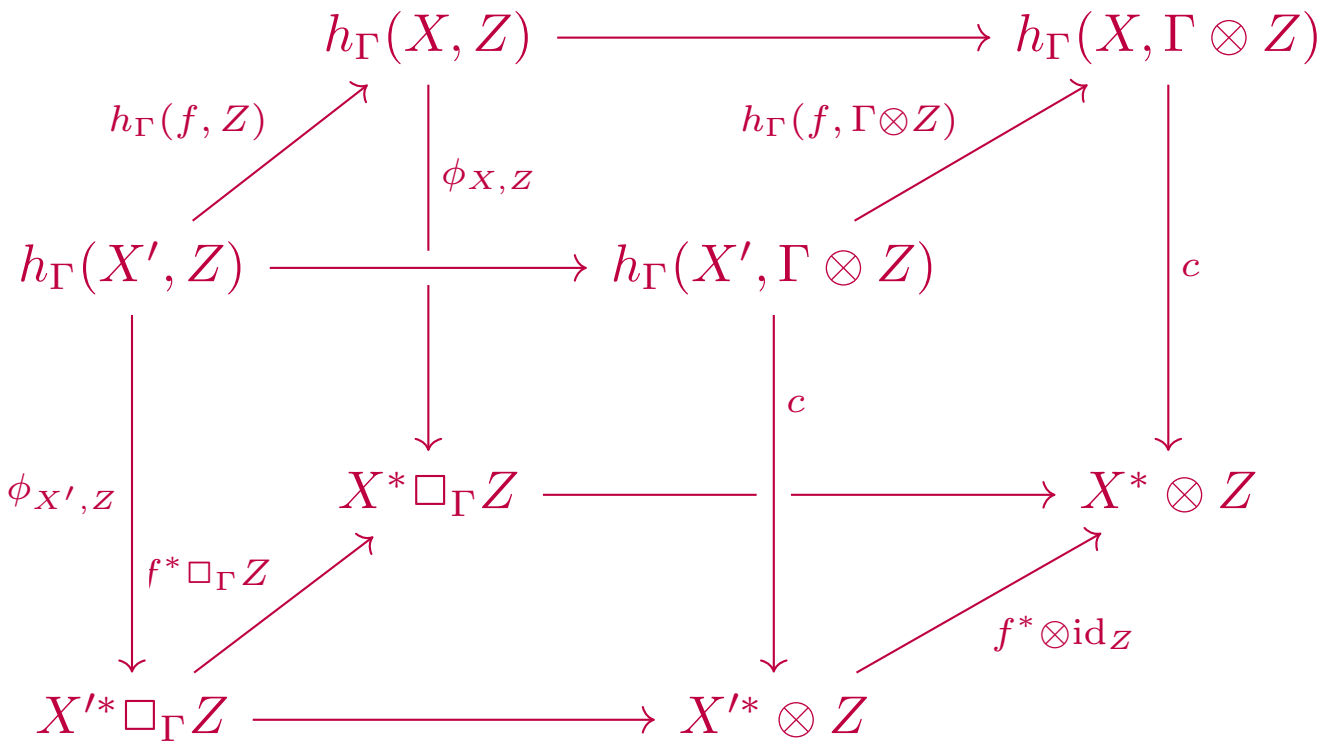
\[
\begin{tikzcd}[ampersand replacement=\&, row sep=2.6em, column sep=0.6em]
\& h_{\Gamma}(X, Z) \arrow[rr] \arrow[dd, "\phi_{X, Z}" near start] \& \& h_{\Gamma}(X, \Gamma \otimes Z) \arrow[dd, "c"] \\
h_{\Gamma}(X', Z) \arrow[ur, "h_{\Gamma}(f{,}\, Z)"] \arrow[rr, crossing over] \& \& h_{\Gamma}(X', \Gamma \otimes Z) \arrow[ur, "h_{\Gamma}(f{,}\, \Gamma \otimes Z)"] \& \\
\& X^{*} \Box_{\Gamma} Z \arrow[rr] \& \& X^{*} \otimes Z \\
X'^{*} \Box_{\Gamma} Z \arrow[ur, "f^{*} \Box_{\Gamma} Z"] \arrow[uu, leftarrow, "\phi_{X', Z}", crossing over] \arrow[rr] \& \& X'^{*} \otimes Z \arrow[ur, "f^{*} \otimes \mathrm{id}_{Z}"'] \arrow[uu, leftarrow, "c"' near end, crossing over] \&
\end{tikzcd}
\]
the front and back faces are left-hand squares of the preceding diagram, for $X'$ and~$X$; the top face commutes by the naturality of $h_{\Gamma}(f, \blank)$, the right-hand face by the naturality of the canonical isomorphisms~$c$ in the quasi-finite comodule, and the bottom face by the functoriality of the cotensor and tensor products. Hence the left-hand face commutes after composition with the monomorphism $X^{*} \Box_{\Gamma} Z \to X^{*} \otimes Z$ at the back, and therefore it commutes. Thus the isomorphism $\phi_{X, Z} : h_{\Gamma}(X, Z) \cong X^{*} \Box_{\Gamma} Z$ is natural in~$X$ as well as in~$Z$.}

(2) For every vector space~$V$, we have natural isomorphisms
\begin{align*}
\Hom_{\Bbbk}\big(h_{\Gamma}(X, Z), V\big) &\cong \Hom_{\Gamma}(Z, X \otimes V) \cong \Hom_{\Gamma}(Z, X) \otimes V \\
&\cong \Hom_{\Bbbk}\big(D\Hom_{\Gamma}(Z, X), V\big),
\end{align*}
where the second isomorphism holds because $Z$ is finite-dimensional and the third because $\Hom_{\Gamma}(Z, X)$ is finite-dimensional. The Yoneda lemma yields the assertion.

(4) Since $N$ is finite-dimensional, sending $\sum m_{i} \otimes \varphi_{i}$ to the linear map $f : n \mapsto \sum \varphi_{i}(n)\, m_{i}$ defines an isomorphism $M \otimes DN \cong \Hom_{\Bbbk}(N, M)$. Applying $\rho_{M} \otimes \mathrm{id}_{DN}$ and $\mathrm{id}_{M} \otimes \rho_{DN}$ to $\sum m_{i} \otimes \varphi_{i}$ and evaluating the third tensor factor at $n \in N$, we obtain $\rho_{M}\big(f(n)\big)$ and $\sum f(n_{0}) \otimes n_{1}$, respectively. As these evaluations, for $n \in N$, jointly detect elements of $M \otimes \Gamma \otimes DN$, the element $\sum m_{i} \otimes \varphi_{i}$ lies in $M \Box_{\Gamma} DN$ if and only if $f$ is a homomorphism of comodules.
\end{proof}

\begin{remark}\label{R:star-notation}
The notation $X^{*} = h_{\Gamma}(X, \Gamma)$, which is that of~\cite{CKQ}, should not be confused with the notation $\Gamma^{*} = D\Gamma$ for the dual algebra of~$\Gamma$, used in Section~\ref{S:comodules}. The two notations clash for $X = \Gamma$. Indeed, the left comodule~$\Gamma$ is quasi-finite, and $h_{\Gamma}(\Gamma, \blank)$ is the forgetful functor, because the cofree functor $\Gamma \otimes \blank$ is right adjoint to it; thus $h_{\Gamma}(\Gamma, \Gamma)$ is $\Gamma$ itself and not $D\Gamma$. In this paper, $(\blank)^{*}$ is applied only to quasi-finite comodules, left or right, in the context of the transpose, whereas $\Gamma^{*}$ always denotes the dual algebra.
\end{remark}

Following~\cite{CKQ}, with the roles of left and right interchanged, let $X$ be a left comodule with a minimal injective copresentation $0 \to X \to I_{0} \to I_{1}$ in which $I_{0}$ and $I_{1}$ are quasi-finite. The transpose $\Tr X$ of~$X$ is the right comodule defined by the exact sequence
\[
0 \lra \Tr X \lra I_{1}^{*} \lra I_{0}^{*}.
\]

\begin{proposition}\label{P:nu-dual}
Let $P$ be a finite-dimensional projective comodule. Then $DP$ is an injective and quasi-finite left comodule, and there is an isomorphism $(DP)^{*} \simeq \nu P$, natural in~$P$.
\end{proposition}

\begin{proof}
Since $D$ is a duality between $\rcomod{\Gamma}$ and $\lcomod{\Gamma}$, the comodule $DP$ is injective in $\lcomod{\Gamma}$. To see that it is injective in $\lComod{\Gamma}$, let $A \subseteq B$ be left comodules and $f : A \to DP$ a homomorphism. By Zorn's lemma, $f$ has a maximal extension $f' : A' \to DP$ to a subcomodule $A'$ with $A \subseteq A' \subseteq B$. If $A' \neq B$, choose a finite-dimensional subcomodule $Z \subseteq B$ with $Z \not\subseteq A'$. As $DP$ is injective in $\lcomod{\Gamma}$, the restriction of~$f'$ to $Z \cap A'$ extends to a homomorphism $h : Z \to DP$, and $f'$ and~$h$ together define an extension of~$f'$ to $A' + Z$, contradicting the maximality of~$f'$. Thus $DP$ is injective. Being finite-dimensional, it is quasi-finite.

Put $X := DP$, so that $DX \cong P$. If $Y$ is a finite-dimensional comodule, then parts (4), (3), and~(2) of Lemma~\ref{L:cohom} and the duality~$D$ yield isomorphisms
\begin{align*}
\Hom_{\Gamma}(Y, X^{*}) &\cong X^{*} \Box_{\Gamma} DY \cong h_{\Gamma}(X, DY) \cong D\Hom_{\Gamma}(DY, X) \\
&\cong D\Hom_{\Gamma}(DX, Y) \cong D\Hom_{\Gamma}(P, Y),
\end{align*}
natural in $Y$ and~$P$. An arbitrary comodule~$Y$ is the union of the directed family of its finite-dimensional subcomodules~$Y_{i}$. The functor $\Hom_{\Gamma}(\blank, X^{*})$ converts this union into the inverse limit of the spaces $\Hom_{\Gamma}(Y_{i}, X^{*})$, and so does $D\Hom_{\Gamma}(P, \blank)$, because $P$ is finite-dimensional. Hence we obtain an isomorphism $\Hom_{\Gamma}(Y, X^{*}) \cong D\Hom_{\Gamma}(P, Y)$, natural in $Y$ and~$P$, for every comodule~$Y$. Comparing it with the isomorphism $\eta^{P}$ of Lemma~\ref{L:nu} and applying the Yoneda lemma, we conclude that $(DP)^{*} = X^{*} \simeq \nu P$, naturally in~$P$.
\end{proof}

\begin{corollary}\label{C:tau-TrD}
Let $\Gamma$ be right semiperfect and $M$ a finite-dimensional comodule, and let $\tau M$ be computed from a minimal projective presentation of~$M$. Then $\tau M \simeq \Tr DM$.
\end{corollary}

\begin{proof}
Let $P_{1} \overset{d}{\lra} P_{0} \lra M \lra 0$ be a minimal projective presentation, with $P_{0}$ and~$P_{1}$ finite-dimensional. Applying~$D$, we obtain an exact sequence
\[
0 \lra DM \lra DP_{0} \overset{Dd}{\lra} DP_{1}
\]
of left comodules, in which $DP_{0}$ and $DP_{1}$ are injective and quasi-finite by Proposition~\ref{P:nu-dual}. Since $D$ is a duality between finite-dimensional comodules, it takes epimorphisms with superfluous kernels to monomorphisms with essential images; hence this sequence is a minimal injective copresentation of~$DM$. By definition, $\Tr DM$ is the kernel of $(Dd)^{*} : (DP_{1})^{*} \to (DP_{0})^{*}$, and Proposition~\ref{P:nu-dual} identifies $(Dd)^{*}$ with $\nu d : \nu P_{1} \to \nu P_{0}$\revised{: by the naturality in~$P$ of its isomorphism, the square
\[
\begin{tikzcd}[ampersand replacement=\&, column sep=3em, row sep=2.4em]
(DP_{1})^{*} \arrow[r, "(Dd)^{*}"] \arrow[d, "\simeq"'] \& (DP_{0})^{*} \arrow[d, "\simeq"] \\
\nu P_{1} \arrow[r, "\nu d"] \& \nu P_{0}
\end{tikzcd}
\]
commutes}. Therefore, $\Tr DM \simeq \Ker \nu d = \tau M$.
\end{proof}

For a quasi-finite comodule~$X$, Takeuchi's cohom functor $h_{\Gamma}(X, \blank) : \rComod{\Gamma} \to \Vect$ (see Remark~\ref{R:cohom-viewpoint}) yields, by means of the left coaction of~$\Gamma$, a left comodule $X^{*} := h_{\Gamma}(X, \Gamma)$, and Lemma~\ref{L:cohom} holds, with the same proof, with the roles of left and right interchanged. Following~\cite{CKQ}, the transpose $\Tr N$ of a comodule~$N$ with a minimal injective copresentation $0 \to N \to I^{0} \to I^{1}$ by quasi-finite injective comodules is the left comodule defined by the exact sequence $0 \to \Tr N \to (I^{1})^{*} \to (I^{0})^{*}$. If $\Tr N$ is finite-dimensional, then $D\Tr N$ is the Auslander--Reiten translate of~$N$ considered in~\cite[Corollary~4.3]{CKQ} and~\cite[(1.17)]{ChS}; we show below that it agrees with~$\tau^{-1}N$.

\begin{proposition}\label{P:nu-star}
Let $Q$ be a finite-dimensional projective comodule. Then there is an isomorphism of left comodules $(\nu Q)^{*} \simeq DQ$, natural in~$Q$.
\end{proposition}

\begin{proof}
By Lemma~\ref{L:nu}, the comodule $I := \nu Q$ is injective and quasi-finite. If $Z$ is a finite-dimensional left comodule, then parts (4), (3), and~(2) of Lemma~\ref{L:cohom}, with left and right interchanged, Lemma~\ref{L:nu}, and the duality~$D$ yield isomorphisms
\begin{align*}
\Hom_{\Gamma}(Z, I^{*}) &\cong DZ \Box_{\Gamma} I^{*} \cong h_{\Gamma}(I, DZ) \cong D\Hom_{\Gamma}(DZ, I) \\
&\simeq DD\Hom_{\Gamma}(Q, DZ) \cong \Hom_{\Gamma}(Q, DZ) \cong \Hom_{\Gamma}(Z, DQ),
\end{align*}
natural in $Z$ and~$Q$. As in the proof of Proposition~\ref{P:nu-dual}, both $\Hom_{\Gamma}(\blank, I^{*})$ and $\Hom_{\Gamma}(\blank, DQ)$ convert the union of the finite-dimensional subcomodules of an arbitrary left comodule into an inverse limit. Hence $\Hom_{\Gamma}(\blank, I^{*}) \simeq \Hom_{\Gamma}(\blank, DQ)$ on all left comodules, naturally in~$Q$, and the Yoneda lemma yields the assertion.
\end{proof}

Together with Corollary~\ref{C:nu-equivalence}, Proposition~\ref{P:nu-star} is consistent with the fact that $(\blank)^{*}$ restricts to a duality between quasi-finite injective left and right comodules~\cite[Proposition~3.1(c)]{CKQ}, and hence between injective left and right comodules with finite-dimensional socles. See also~\cite[Theorem~1.8(b)]{ChS}, where $(\blank)^{*}$ appears as the functor $\nabla_{\Gamma}$, which satisfies $\nabla_{\Gamma} M \cong h_{\Gamma}(M, \Gamma) = M^{*}$ by~\cite[Theorem~1.8(a)]{ChS}.

\begin{corollary}\label{C:FY-form}
Let $\Gamma$ be right semiperfect, and let $N$ be a comodule with a minimal injective copresentation $0 \to N \to I^{0} \overset{e}{\lra} I^{1}$ in which $I^{0}$ and $I^{1}$ have finite-dimensional socles. Then there are finite-dimensional projective comodules $Q^{0}$ and~$Q^{1}$ and a homomorphism $q : Q^{0} \to Q^{1}$ such that $\nu q$ is isomorphic to~$e$. The comodule $M := \Cok q = \tau^{-1}N$ is finite-dimensional, $M \simeq D\Tr N$, and $N \simeq \tau M$, where $\tau M$ is computed from the presentation $Q^{0} \overset{q}{\lra} Q^{1} \lra M \lra 0$. Consequently, for every comodule~$B$, there are isomorphisms
\[
\big(\overline{B, N}\big) \simeq D\Ext^{1}_{\Gamma}(\tau^{-1}N, B) \qquad \text{and} \qquad \Ext^{1}_{\Gamma}(B, N) \simeq D\big(\underline{\tau^{-1}N, B}\big),
\]
natural in~$B$.
\end{corollary}

\begin{proof}
By Corollary~\ref{C:nu-equivalence}, there exist finite-dimensional projective comodules $Q^{0}$ and~$Q^{1}$ with $\nu Q^{0} \simeq I^{0}$ and $\nu Q^{1} \simeq I^{1}$, and, as $\nu$ is full, a homomorphism $q : Q^{0} \to Q^{1}$ such that $\nu q$ corresponds to~$e$ under these isomorphisms. The comodule $M = \Cok q$ is finite-dimensional, being a quotient of~$Q^{1}$, and $N \cong \Ker e \simeq \Ker \nu q = \tau M$. By Proposition~\ref{P:nu-star}, the isomorphisms $(I^{j})^{*} \simeq (\nu Q^{j})^{*} \simeq DQ^{j}$ identify $e^{*} : (I^{1})^{*} \to (I^{0})^{*}$ with $Dq : DQ^{1} \to DQ^{0}$\revised{: as $e$ corresponds to~$\nu q$, the naturality in~$Q$ of the isomorphism of Proposition~\ref{P:nu-star} shows that the square
\[
\begin{tikzcd}[ampersand replacement=\&, column sep=3em, row sep=2.4em]
(I^{1})^{*} \arrow[r, "e^{*}"] \arrow[d, "\simeq"'] \& (I^{0})^{*} \arrow[d, "\simeq"] \\
DQ^{1} \arrow[r, "Dq"] \& DQ^{0}
\end{tikzcd}
\]
commutes}. Hence $\Tr N \simeq \Ker Dq \cong D\Cok q = DM$, so that $\Tr N$ is finite-dimensional and $D\Tr N \simeq DDM \cong M$. The displayed isomorphisms now follow from Theorems~\ref{T:AR-comodules} and~\ref{T:AR-comodules-dual}, applied to~$M$.
\end{proof}

\revised{Higher-dimensional analogues of these formulas, for finitely $n$-copresented comodules over left semiperfect coalgebras and $n$-Auslander--Reiten translations, were obtained by Li and Yao~\cite{LY} from a higher-dimensional version of Auslander's defect formula. The defects there are those of Auslander's defect formula, which assign finitely presented functors to short exact sequences. They should not be confused with the defect $w(H)$ of a finitely presented functor~$H$ used in this paper (Remark~\ref{R:defect}), which assigns to a functor an object of the underlying category. Auslander introduced it, without a name, for covariant finitely presented functors, as the analog of his construction~$v$ for contravariant finitely presented functors~\cite[p.~209]{A}; for an arbitrary covariant additive functor on a module category, the defect is defined in~\cite[Definition~4.1]{Def}\revised{, and for a contravariant one in~\cite[Definition~4.12]{Def}}.}

\begin{remark}\label{R:CKQ-recovered}
By Corollary~\ref{C:FY-form}, the comodule $M = \tau^{-1}N$ of Corollary~\ref{C:AR-start} is isomorphic to $D\Tr N$. Hence Theorem~\ref{T:AR-sequences} and Corollary~\ref{C:AR-start}, together with Corollaries \ref{C:tau-TrD} and~\ref{C:FY-form}, give new proofs, for right semiperfect coalgebras, of the existence of the almost split sequences $0 \to \Tr DM \to E \to M \to 0$ and $0 \to N \to E' \to D\Tr N \to 0$ of~\cite[Theorem~5.1 and Corollary~4.3(a)]{CKQ}, the latter for comodules~$N$ with a minimal injective copresentation by injectives with finite-dimensional socles. By~\cite[Corollary~5.3]{CKQ}, this includes~\cite[Corollary~5.4]{CKQ}. Likewise, Corollary~\ref{C:tau-bijection} is the analogue of~\cite[Proposition~3.2(e)]{CKQ}; see also~\cite[Proposition~1.16(c),(d)]{ChS}. For arbitrary coalgebras, see Corollary~\ref{C:AR-sequences-general} and Remark~\ref{R:CKQ-general}.
\end{remark}

Next, we compare $\nu$ with the right-exact Nakayama functor of Shibata and Shimizu~\cite{SS}. Regard $\Gamma$ as a right $\Gamma^{*}$-module via its left coaction, i.e., $c \cdot f := \sum f(c_{1})\, c_{2}$ for $c \in \Gamma$ and $f \in \Gamma^{*}$. For a right comodule~$P$, viewed as a left $\Gamma^{*}$-module as in Section~\ref{S:comodules}, the tensor product
\[
\mathbb{N}^{\mathrm{r}}(P) := \Gamma \otimes_{\Gamma^{*}} P
\]
is a right comodule via the right coaction of~$\Gamma$; this is the functor $\mathbb{N}^{\mathrm{r}}_{\Gamma}$ of~\cite[Section~3.1]{SS}. For a right comodule~$Y$, the dual $DY$ is a right $\Gamma^{*}$-module via $(\lambda f)(y) := \lambda(f \cdot y)$.

\begin{proposition}\label{P:nu-SS}
Let $P$ be a finite-dimensional projective comodule.
\begin{enumerate}
\item[\textup{(1)}] $P$ is a finitely generated projective left $\Gamma^{*}$-module.
\item[\textup{(2)}] There is an isomorphism $\mathbb{N}^{\mathrm{r}}(P) \simeq \nu P$, natural in~$P$.
\end{enumerate}
\end{proposition}

\begin{proof}
(1) By Proposition~\ref{P:nu-dual}, $DP$ is a finite-dimensional injective left comodule. Hence its coaction $DP \to \Gamma \otimes DP$, a monomorphism into a cofree comodule, splits, and $DP$ is a direct summand of $\Gamma \otimes DP \cong \Gamma^{n}$, where $n = \dim_{\Bbbk} P$. The functor $D$ takes right $\Gamma^{*}$-modules to left $\Gamma^{*}$-modules, and $D\Gamma = \Gamma^{*}$ with its left regular module structure, as $(f \cdot \lambda)(c) = \lambda(c \cdot f) = (f * \lambda)(c)$. Therefore, $P \cong DDP$ is a direct summand of the left $\Gamma^{*}$-module $(\Gamma^{*})^{n}$.

(2) Put $P^{\vee} := \Hom_{\Gamma^{*}}(P, \Gamma^{*})$, a right $\Gamma^{*}$-module. For a finitely generated projective left $\Gamma^{*}$-module~$P$ and a right comodule~$Y$, define
\[
\theta_{P, Y} : \Hom_{\Gamma}(Y, \Gamma \otimes_{\Gamma^{*}} P) \lra \Hom_{\Gamma^{*}}(P^{\vee}, DY), \qquad \theta_{P, Y}(g)(\varphi) := \varepsilon \circ (\mathrm{id}_{\Gamma} \otimes \varphi) \circ g,
\]
where $\mathrm{id}_{\Gamma} \otimes \varphi : \Gamma \otimes_{\Gamma^{*}} P \to \Gamma \otimes_{\Gamma^{*}} \Gamma^{*} = \Gamma$. Explicitly, if $g(y) = \sum c_{i} \otimes p_{i}$, then $\theta_{P, Y}(g)(\varphi)(y) = \sum \varphi(p_{i})(c_{i})$, and the colinearity of~$g$ implies that $\theta_{P, Y}(g)$ is $\Gamma^{*}$-linear. The map $\theta_{P, Y}$ is natural in $P$ and~$Y$. For $P = \Gamma^{*}$, we have $\Gamma \otimes_{\Gamma^{*}} \Gamma^{*} = \Gamma$ and $\Hom_{\Gamma^{*}}\big((\Gamma^{*})^{\vee}, DY\big) \cong DY$, and $\theta_{\Gamma^{*}, Y}$ becomes the isomorphism $\Hom_{\Gamma}(Y, \Gamma) \to DY$, $g \mapsto \varepsilon \circ g$, of the cofree adjunction (Section~\ref{S:comodules}). As both sides are additive in~$P$, the map $\theta_{P, Y}$ is an isomorphism for every finitely generated projective~$P$.

Now let $P$ be a finite-dimensional projective comodule. By~(1), we may apply the preceding paragraph and obtain isomorphisms
\begin{align*}
\Hom_{\Gamma}\big(Y, \mathbb{N}^{\mathrm{r}}(P)\big) &\cong \Hom_{\Gamma^{*}}(P^{\vee}, DY) \cong D(P^{\vee} \otimes_{\Gamma^{*}} Y) \\
&\cong D\Hom_{\Gamma^{*}}(P, Y) = D\Hom_{\Gamma}(P, Y),
\end{align*}
natural in $Y$ and~$P$. Here the second isomorphism is the tensor--hom adjunction, the third holds because $P$ is finitely generated and projective, and the equality holds because homomorphisms of comodules are precisely the $\Gamma^{*}$-linear maps (Section~\ref{S:comodules}). Comparing these isomorphisms with the isomorphism $\eta^{P}$ of Lemma~\ref{L:nu} and applying the Yoneda lemma, we obtain an isomorphism $\mathbb{N}^{\mathrm{r}}(P) \simeq \nu P$, natural in~$P$.
\end{proof}

\begin{remark}\label{R:second-formula-kernel}
The second Auslander--Reiten formula identifies $\Ext^{1}_{\Gamma}(\blank, \tau M)$ with the kernel of a canonical transformation to a representable functor. Let $\Gamma$ be right semiperfect, and let $P_{1} \overset{d}{\lra} P_{0} \lra M \lra 0$ be a presentation of a finite-dimensional comodule~$M$ by finite-dimensional projective comodules. By the proof of Theorem~\ref{T:AR-Grothendieck}(2), the functor $D\Hom_{\Gamma}(M, \blank)$ is the cokernel of the transformation $(\blank, \nu d) : (\blank, \nu P_{1}) \to (\blank, \nu P_{0})$, whose kernel is $(\blank, \tau M)$, and the functors $(\blank, \nu P_{j})$ are exact. Lemma~\ref{L:sub-stab-cokernel}, applied in the opposite category, together with Lemma~\ref{L:defect-reflection}(2), yields an exact sequence
\begin{multline*}
0 \lra \Ext^{1}_{\Gamma}(\blank, \tau M) \lra D\Hom_{\Gamma}(M, \blank) \\
\lra \Hom_{\Gamma}(\blank, \Cok \nu d) \lra \Ext^{2}_{\Gamma}(\blank, \tau M) \lra 0,
\end{multline*}
whose middle map is the canonical one. By Proposition~\ref{P:nu-SS}(2) and the right-exactness of $\mathbb{N}^{\mathrm{r}}$, we have $\Cok \nu d \cong \mathbb{N}^{\mathrm{r}}(M)$. Thus $\Ext^{1}_{\Gamma}(\blank, \tau M)$ is the kernel of the canonical transformation $D\Hom_{\Gamma}(M, \blank) \to \Hom_{\Gamma}\big(\blank, \mathbb{N}^{\mathrm{r}}(M)\big)$, whose cokernel is $\Ext^{2}_{\Gamma}(\blank, \tau M)$. For artin algebras, this is the dual of Auslander's exact sequence $0 \to \Tor_{2}(\Tr A, \blank) \to A^{*} \otimes \blank \to (A, \blank) \to \Tor_{1}(\Tr A, \blank) \to 0$~\cite[Proposition~7.1]{A}; see also~\cite[(2.3)]{Dec}.
\end{remark}

\begin{remark}\label{R:Nakayama-comparison}
By Propositions~\ref{P:nu-dual} and~\ref{P:nu-SS}, for every finite-dimensional projective comodule~$P$ there are isomorphisms
\[
\nu P \simeq \mathbb{N}^{\mathrm{r}}(P) \simeq (DP)^{*},
\]
natural in~$P$. Thus $\nu$ is the restriction of the right-exact Nakayama functor of~\cite{SS} to finite-dimensional projective comodules, and it agrees with the construction underlying the transpose of~\cite{CKQ}. The reader should be aware that the functor called the Nakayama functor by Chin and Simson~\cite[(1.12)]{ChS} is, in our notation, the functor $D(\blank)^{*}$; see~\cite[Theorem~1.8(a)]{ChS}. It goes in the opposite direction, taking injective comodules to projective ones, and it is a restriction of the left-exact Nakayama functor $\mathbb{N}^{\mathrm{l}}$ of~\cite{SS}; see~\cite[Remark~3.5]{SS}.
\end{remark}

Finally, we relate Theorem~\ref{T:AR-comodules} to the work of Fu and Yao~\cite{FY}.

\begin{remark}\label{R:Fu-Yao}
Let $M$ be as in Theorem~\ref{T:AR-comodules}, and let $N$ be a quasi-finite comodule. Then $\Ext^{1}_{\Gamma}(M, N)$ is finite-dimensional: by the proof of Lemma~\ref{L:sub-stab-Ext}, it is a quotient of $\Hom_{\Gamma}(K_{0}, N)$, where $K_{0} := \Ker(P_{0} \to M)$ is finite-dimensional. Dualizing the isomorphism of Theorem~\ref{T:AR-comodules}, we therefore obtain an isomorphism
\[
\Ext^{1}_{\Gamma}(M, N) \simeq D\big(\overline{N, \tau M}\big).
\]
This applies, in particular, to every finitely copresented comodule~$N$, in the sense of Remark~\ref{R:tau-fc}, since such a comodule is socle-finite and hence quasi-finite.

Without a finiteness assumption on~$N$, the dual form of Theorem~\ref{T:AR-comodules} fails. Indeed, if $M$ is not projective, then $\Ext^{1}_{\Gamma}(M, K_{0}) \neq 0$, as the sequence $0 \to K_{0} \to P_{0} \to M \to 0$ does not split. Since $\Hom_{\Gamma}(P_{0}, \blank)$ and $\Hom_{\Gamma}(K_{0}, \blank)$ commute with direct sums, so does $\Ext^{1}_{\Gamma}(M, \blank)$. Therefore, for $N := K_{0}^{(\mathbb{N})}$, the space $\Ext^{1}_{\Gamma}(M, N) \cong \Ext^{1}_{\Gamma}(M, K_{0})^{(\mathbb{N})}$ is infinite-dimensional, and $D\big(\overline{N, \tau M}\big) \simeq DD\Ext^{1}_{\Gamma}(M, N)$ is not isomorphic to $\Ext^{1}_{\Gamma}(M, N)$, because the dual of an infinite-dimensional vector space has strictly larger dimension.

For finite-dimensional comodules $M$ over a right semiperfect coalgebra (Corollary~\ref{C:AR-semiperfect}), the displayed isomorphism is the first isomorphism stated in~\cite[Theorem~2.11]{FY}, as $\tau M$, computed from a minimal projective presentation, agrees with the Auslander--Reiten translate used there, which is defined by means of the transpose of~\cite{CKQ} (Corollary~\ref{C:tau-TrD}). Likewise, by Corollary~\ref{C:FY-form}, the second isomorphism stated in~\cite[Theorem~2.11]{FY}, $\Ext^{1}_{\Gamma}(B, N) \simeq D\big(\underline{\tau^{-1}N, B}\big)$, holds for every finitely copresented comodule~$N$ and every comodule~$B$, whereas~\cite{FY} requires $B$ to be finitely copresented as well; note that the minimal injective copresentation of a finitely copresented comodule has terms with finite-dimensional socles, being a direct summand of an arbitrary injective copresentation. Our proofs are independent of~\cite{FY}.

The arguments in~\cite{FY} leading to this theorem are incorrect; we describe their errors in Appendix~\ref{S:appendix-FY}.
Our results recover the Auslander--Reiten formulas of~\cite{FY} on the domains where they are meaningful (Corollary~\ref{C:FY-form}), and they prove and strengthen the application of~\cite{FY} to partial tilting comodules (Corollary~\ref{C:partial-tilting} and Theorem~\ref{T:partial-tilting-general}).
\end{remark}

When the injective dimension is at most one, the second Auslander--Reiten formula involves no stabilization at all. This yields a proof of a result of Fu and Yao on partial tilting comodules~\cite[Theorem~2.15]{FY}, which answers a question of Wang~\cite{WM} as recorded in~\cite[p.~227]{FY}, and a strengthening of it.

\begin{proposition}\label{P:inj-dim-one}
Let $\Gamma$ be right semiperfect, and let $N$ be a comodule with a minimal injective copresentation $0 \to N \to I^{0} \overset{e}{\lra} I^{1}$ by injectives with finite-dimensional socles. If $\idim N \leq 1$, then $\Hom_{\Gamma}(\tau^{-1}N, Q) = 0$ for every projective comodule~$Q$, and for every comodule~$B$ there is an isomorphism
\[
\Ext^{1}_{\Gamma}(B, N) \simeq D\Hom_{\Gamma}(\tau^{-1}N, B),
\]
natural in~$B$.
\end{proposition}

\begin{proof}
As $\idim N \leq 1$, the image of~$e$, which is isomorphic to $I^{0}/N$, is injective; being essential in~$I^{1}$, it equals~$I^{1}$, so that $e$ is an epimorphism. Let $q : Q^{0} \to Q^{1}$ be a homomorphism of finite-dimensional projective comodules with $\nu q$ isomorphic to~$e$, so that $\tau^{-1}N = \Cok q$. For a finite-dimensional projective comodule~$P$, Corollary~\ref{C:nu-equivalence} identifies $\Hom_{\Gamma}(\tau^{-1}N, P)$, the kernel of $\Hom_{\Gamma}(q, P)$, with the kernel of $\Hom_{\Gamma}(\nu q, \nu P)$, which is zero, as $\nu q$ is an epimorphism. An arbitrary projective comodule~$Q$ is a direct summand of a direct sum of finite-dimensional projective comodules, namely of the direct sum of the projective covers of its finite-dimensional subcomodules. As $\tau^{-1}N$ is finite-dimensional, every homomorphism from $\tau^{-1}N$ to such a direct sum takes values in a finite subsum, which is a finite-dimensional projective comodule; hence $\Hom_{\Gamma}(\tau^{-1}N, Q) = 0$. Consequently, no nonzero homomorphism from $\tau^{-1}N$ factors through a projective comodule, and the assertion follows from Corollary~\ref{C:FY-form}.
\end{proof}

Following~\cite[Definition~2.14]{FY}, we call a comodule~$T$ \emph{partial tilting} if $\mathrm{Cogen}(T) \subseteq {}^{\perp}T$ and ${}^{\perp}T$ is closed under subcomodules, extensions, and direct products, where $\mathrm{Cogen}(T)$ is the class of subcomodules of direct products of copies of~$T$ and ${}^{\perp}T := \{B \in \rComod{\Gamma} : \Ext^{1}_{\Gamma}(B, T) = 0\}$.

\revised{We keep this terminology for consistency with~\cite{FY}, but it is dual to the usual one for modules: for modules, the conditions above, which say that $\mathrm{Cogen}(T) \subseteq {}^{\perp}T$ and that ${}^{\perp}T$ is a torsion-free class, define partial cotilting modules~\cite{CTT}. Accordingly, Corollary~\ref{C:partial-tilting} shows that, under its hypotheses, a comodule is partial tilting in this sense if and only if it has injective dimension at most one and no self-extensions, the conditions that define partial cotilting modules in the classical setting of finitely generated modules over an artin algebra.}

\begin{corollary}\label{C:partial-tilting}
Let $\Gamma$ be right semiperfect, and let $T$ be a comodule with a minimal injective copresentation by injectives with finite-dimensional socles. If $\idim T \leq 1$, then
\[
{}^{\perp}T = \{B \in \rComod{\Gamma} : \Hom_{\Gamma}(\tau^{-1}T, B) = 0\};
\]
in particular, ${}^{\perp}T$ is closed under subcomodules, extensions, and direct products. Moreover, the following are equivalent:
\begin{enumerate}
\item[\textup{(1)}] $T$ is partial tilting;
\item[\textup{(2)}] $\idim T \leq 1$ and $\Ext^{1}_{\Gamma}(T^{\Lambda}, T) = 0$ for every cardinal~$\Lambda$;
\item[\textup{(3)}] $\idim T \leq 1$ and $\Ext^{1}_{\Gamma}(T, T) = 0$.
\end{enumerate}
\end{corollary}

\begin{proof}
The description of ${}^{\perp}T$ follows from Proposition~\ref{P:inj-dim-one}, and the closure properties follow, as $\Hom_{\Gamma}(\tau^{-1}T, \blank)$ is left-exact and commutes with direct products. Assume~(1). As $T^{\Lambda} \in \mathrm{Cogen}(T) \subseteq {}^{\perp}T$, we have $\Ext^{1}_{\Gamma}(T^{\Lambda}, T) = 0$. For a comodule~$C$, let $0 \to K \to P \to C \to 0$ be exact with $P$ projective. Then $P \in {}^{\perp}T$, hence $K \in {}^{\perp}T$, and $\Ext^{2}_{\Gamma}(C, T)$, being a quotient of $\Ext^{1}_{\Gamma}(K, T) = 0$, vanishes; thus $\idim T \leq 1$, and (2) holds. (This implication is attributed to Wang in~\cite[p.~227]{FY}.) The implication (2)~$\Rightarrow$~(3) is trivial. Assume~(3). Then $\Hom_{\Gamma}(\tau^{-1}T, T) = 0$, and hence $\Hom_{\Gamma}(\tau^{-1}T, T^{\Lambda}) \cong \Hom_{\Gamma}(\tau^{-1}T, T)^{\Lambda} = 0$ for every cardinal~$\Lambda$. Thus every subcomodule of a direct product of copies of~$T$ lies in ${}^{\perp}T$, i.e., $\mathrm{Cogen}(T) \subseteq {}^{\perp}T$, and (1) follows from the closure properties.
\end{proof}

\begin{remark}\label{R:partial-tilting}
The implication (2)~$\Rightarrow$~(1) of Corollary~\ref{C:partial-tilting} is~\cite[Theorem~2.15]{FY}, for comodules~$T$ that are finitely copresented in the standard sense. The proof in~\cite{FY} applies the isomorphism of~\cite[Corollary~2.12(i)]{FY} to direct products of finitely copresented comodules, which need not be finitely copresented, and hence lie outside the range justified by the derivation of~\cite[Corollary~2.12]{FY} from~\cite[Theorem~2.11]{FY}. Proposition~\ref{P:inj-dim-one} holds for an arbitrary comodule~$B$, and Corollary~\ref{C:partial-tilting} shows, moreover, that in~\cite[Theorem~2.15]{FY} the condition $\Ext^{1}_{\Gamma}(T^{\Lambda}, T) = 0$ for all cardinals~$\Lambda$ may be replaced by $\Ext^{1}_{\Gamma}(T, T) = 0$. Theorem~\ref{T:partial-tilting-general} below gives the sufficiency of the latter condition over arbitrary coalgebras.
\end{remark}

\section{Coalgebras without projectives}\label{S:no-projectives}

The intrinsic constructions of Subsections~\ref{SS:nu}--\ref{SS:tau-properties} rely on finite-dimensional projective presentations, and Theorem~\ref{T:AR-comodules-dual} requires enough projectives. In general, however, $\rComod{\Gamma}$ may have no nonzero projectives \revised{(Example~\ref{E:proj-trivial-comod})}, while almost split sequences may still exist~\cite[Corollary~4.3]{CKQ}\revised{. For instance, for the path coalgebra of a quiver of type ${}_{\infty}A_{\infty}$, the category of finite-dimensional comodules has no nonzero projective or injective objects, and yet every indecomposable finite-dimensional comodule is the end term of almost split sequences on both sides~\cite[Example~4.2]{ChS}}. In this section, we extend both Auslander--Reiten formulas, and the existence of almost split sequences, to arbitrary coalgebras. Two modifications are needed.
\begin{enumerate}
\item[\textup{(1)}] We index the formulas by the left end term~$N$ rather than by~$M$, and we replace the representable functors $\Hom_{\Gamma}(P, \blank)$ by Takeuchi's cohom functors, which exist without any projectives and are again characterized by a universal property. (When projectives exist, $h_{\Gamma}(\nu P, \blank) \simeq \Hom_{\Gamma}(P, \blank)$ for every finite-dimensional projective comodule~$P$, as both functors preserve filtered colimits and, by Remark~\ref{R:cohom-viewpoint} and Lemma~\ref{L:nu}, agree on finite-dimensional comodules.)
\item[\textup{(2)}] We replace morphisms modulo projectives by morphisms modulo projectively trivial ones, which we analyze by means of the Hilton--Rees theorem without projectives (Theorem~\ref{T:HR}).
\end{enumerate}

\subsection{The first formula}\label{SS:first-formula-general}

We now return to comodules over an arbitrary coalgebra~$\Gamma$. Following~\cite{CKQ}, a comodule~$N$ is said to be quasi-finitely copresented if it has a minimal injective copresentation $0 \to N \to I^{0} \overset{e}{\lra} I^{1}$ in which $I^{0}$ and~$I^{1}$ are quasi-finite; its transpose $\Tr N$ is then defined as in Subsection~\ref{SS:comparison}. We shall use Lemma~\ref{L:sub-stab-cokernel}.

\begin{proposition}\label{P:cohom-sub-stab}
Let $N$ be a quasi-finitely copresented comodule. Then $N$ is quasi-finite, and
\[
\overline{h_{\Gamma}(N, \blank)} \cong R^{1}(\blank \Box_{\Gamma} \Tr N).
\]
If, moreover, $\Tr N$ is finite-dimensional, then $\overline{h_{\Gamma}(N, \blank)} \cong \Ext^{1}_{\Gamma}(D\Tr N, \blank)$.
\end{proposition}

\begin{proof}
Let $0 \to N \to I^{0} \overset{e}{\lra} I^{1}$ be a minimal injective copresentation with quasi-finite $I^{0}$ and~$I^{1}$. As $N \subseteq I^{0}$, the comodule~$N$ is quasi-finite. For every quasi-finite comodule~$X$, the adjunction $h_{\Gamma}(X, \blank) \dashv X \otimes \blank$, evaluated at $V = \Bbbk$, gives isomorphisms
\[
Dh_{\Gamma}(X, B) \cong \Hom_{\Gamma}(B, X),
\]
natural in $X$ and in every comodule~$B$ (see~\cite[1.12]{T}). As $\Hom_{\Gamma}(B, \blank)$ is left-exact and $D$ reflects exactness, the sequence $h_{\Gamma}(I^{1}, B) \to h_{\Gamma}(I^{0}, B) \to h_{\Gamma}(N, B) \to 0$ is exact for every comodule~$B$. Similarly, the functors $h_{\Gamma}(I^{j}, \blank)$ are exact, as $\Hom_{\Gamma}(\blank, I^{j})$ is exact. Recall from Subsection~\ref{SS:comparison} that Lemma~\ref{L:cohom} holds with the roles of left and right interchanged. By Lemma~\ref{L:cohom}(3), $h_{\Gamma}(I^{j}, \blank) \cong \blank \Box_{\Gamma} (I^{j})^{*}$, naturally in~$I^{j}$. As the cotensor product is left-exact, we obtain an exact sequence of functors
\[
0 \lra \blank \Box_{\Gamma} \Tr N \lra h_{\Gamma}(I^{1}, \blank) \lra h_{\Gamma}(I^{0}, \blank) \lra h_{\Gamma}(N, \blank) \lra 0,
\]
and Lemma~\ref{L:sub-stab-cokernel} yields the first assertion. If $\Tr N$ is finite-dimensional, then, as $DD\Tr N \cong \Tr N$, Lemma~\ref{L:cohom}(4) yields an isomorphism
\[
\blank \Box_{\Gamma} \Tr N \cong \Hom_{\Gamma}(D\Tr N, \blank),
\]
and hence $R^{1}(\blank \Box_{\Gamma} \Tr N) \cong \Ext^{1}_{\Gamma}(D\Tr N, \blank)$.
\end{proof}

\begin{remark}\label{R:Cotor}
The right-derived functors $R^{i}(\blank \Box_{\Gamma} Z)$ of the cotensor product in its first variable are Cotor functors $\mathrm{Cotor}^{i}_{\Gamma}(\blank, Z)$ in the sense of Eilenberg and Moore~\cite{EM}. In this terminology, Proposition~\ref{P:cohom-sub-stab} states that
\[
\overline{h_{\Gamma}(N, \blank)} \cong \mathrm{Cotor}^{1}_{\Gamma}(\blank, \Tr N),
\]
and the argument at the end of its proof shows that $\mathrm{Cotor}^{i}_{\Gamma}(\blank, T) \cong \Ext^{i}_{\Gamma}(DT, \blank)$ for every finite-dimensional left comodule~$T$, over an arbitrary coalgebra. Moreover, Lemma~\ref{L:sub-stab-cokernel}, applied to the exact sequence of functors in that proof, yields an exact sequence
\[
0 \lra \mathrm{Cotor}^{1}_{\Gamma}(\blank, \Tr N) \lra h_{\Gamma}(N, \blank) \lra R^{0}h_{\Gamma}(N, \blank) \lra \mathrm{Cotor}^{2}_{\Gamma}(\blank, \Tr N) \lra 0
\]
and isomorphisms $R^{n}h_{\Gamma}(N, \blank) \cong \mathrm{Cotor}^{n+2}_{\Gamma}(\blank, \Tr N)$ for $n \geq 1$; thus Cotor controls both the kernel and the cokernel of the canonical morphism to the zeroth right-derived functor. The latter can be identified. By the proof of Proposition~\ref{P:cohom-sub-stab}, $h_{\Gamma}(N, \blank)$ is the cokernel of the natural transformation $\blank \Box_{\Gamma} (I^{1})^{*} \to \blank \Box_{\Gamma} (I^{0})^{*}$ induced by~$e$, and evaluating the exact sequence of functors in that proof at~$\Gamma$ yields an exact sequence $(I^{1})^{*} \to (I^{0})^{*} \to N^{*} \to 0$. Hence the canonical transformation from $h_{\Gamma}(N, \blank)$ to $\blank \Box_{\Gamma} N^{*}$ is an isomorphism on injective comodules, which are coflat, and its target is left-exact. Thus $R^{0}h_{\Gamma}(N, \blank) \cong \blank \Box_{\Gamma} N^{*}$, and the sequence above becomes
\[
0 \lra \mathrm{Cotor}^{1}_{\Gamma}(\blank, \Tr N) \lra h_{\Gamma}(N, \blank) \lra \blank \Box_{\Gamma} N^{*} \lra \mathrm{Cotor}^{2}_{\Gamma}(\blank, \Tr N) \lra 0,
\]
a comodule analogue of Auslander's exact sequence~\cite[Proposition~2.6(a)]{AB}, with $N^{*}$ in the role of~$A^{*}$.
\end{remark}

\begin{theorem}\label{T:AR-general-first}
Let $N$ be a quasi-finitely copresented comodule. Then for every comodule~$B$ and every vector space~$V$, there are isomorphisms
\[
\big(\overline{B, N \otimes V}\big) \simeq \Hom_{\Bbbk}\big(\mathrm{Cotor}^{1}_{\Gamma}(B, \Tr N), V\big),
\]
natural in $B$ and~$V$. In particular, $\big(\overline{B, N}\big) \simeq D\,\mathrm{Cotor}^{1}_{\Gamma}(B, \Tr N)$.
\end{theorem}

\begin{proof}
By Proposition~\ref{P:cohom-sub-stab}, $N$ is quasi-finite, so that $h_{\Gamma}(N, \blank)$ is left adjoint to $N \otimes \blank : \Vect \to \rComod{\Gamma}$ (Remark~\ref{R:cohom-viewpoint}). As $\rComod{\Gamma}$ has enough injectives and every vector space is injective, Corollary~\ref{C:C consists of injectives} yields isomorphisms $\big(\overline{B, N \otimes V}\big) \simeq \Hom_{\Bbbk}\big(\overline{h_{\Gamma}(N, \blank)}(B), V\big)$, natural in $B$ and~$V$, and the assertion follows from Proposition~\ref{P:cohom-sub-stab} and Remark~\ref{R:Cotor}.
\end{proof}

No finiteness assumption on the transpose is needed in Theorem~\ref{T:AR-general-first}. When $\Tr N$ is finite-dimensional, the Cotor functor can be replaced by an Ext functor.

\begin{corollary}\label{C:AR-general-first-Ext}
Let $N$ be a quasi-finitely copresented comodule with $\Tr N$ finite-dimensional. Then for every comodule~$B$ and every vector space~$V$, there are isomorphisms
\[
\big(\overline{B, N \otimes V}\big) \simeq \Hom_{\Bbbk}\big(\Ext^{1}_{\Gamma}(D\Tr N, B), V\big),
\]
natural in $B$ and~$V$. In particular, $\big(\overline{B, N}\big) \simeq D\Ext^{1}_{\Gamma}(D\Tr N, B)$.
\end{corollary}

\begin{proof}
This follows from Theorem~\ref{T:AR-general-first} and the last assertion of Proposition~\ref{P:cohom-sub-stab}.
\end{proof}

\begin{remark}\label{R:general-first-recovers}
Let $\Gamma$ be right semiperfect, and let $M$ be an indecomposable non-projective finite-dimensional comodule. Then $N := \tau M$ satisfies $D\Tr N \simeq M$, by Corollaries \ref{C:tau-bijection} and~\ref{C:FY-form}, so that Corollary~\ref{C:AR-general-first-Ext} recovers Theorem~\ref{T:AR-comodules} for such~$M$. In general, Theorem~\ref{T:AR-general-first} requires no projectives at all.
\end{remark}

\subsection{The second formula}\label{SS:second-formula-general}

\revised{In the rest of this section, the underline has the meaning fixed in Section~\ref{SS:HR}: for comodules $M$ and~$B$,
\[
\big(\underline{M, B}\big) = \underline{\Hom}_{\Gamma}(M, B) := \Hom_{\Gamma}(M, B)/\mathcal{P}(M, B),
\]
where $\mathcal{P}(M, B)$ consists of the projectively trivial homomorphisms, that is, of the homomorphisms~$f$ with $\Ext^{1}_{\Gamma}(f, \blank) = 0$ (Lemma~\ref{L:proj-trivial}(2)). As $\rComod{\Gamma}$ may have no nonzero projectives, these homomorphisms need not factor through projective comodules, and $\big(\underline{M, B}\big)$ need not be the classical stable quotient, as the following example shows.}

\begin{example}\label{E:proj-trivial-comod}
\revised{Let $\Gamma$ have basis $g, c_{1}, c_{2}, \ldots$, with $\Delta(g) = g \otimes g$, $\Delta(c_{i}) = c_{i} \otimes g + g \otimes c_{i}$, $\varepsilon(g) = 1$, and $\varepsilon(c_{i}) = 0$. By the counit and coassociativity, a right comodule is a vector space~$V$ with linear maps $d_{i} : V \to V$ such that $\rho(v) = v \otimes g + \sum_{i} d_{i}(v) \otimes c_{i}$, the sum being finite for each~$v$, and $d_{i}d_{j} = 0$ for all $i$ and~$j$; homomorphisms are the linear maps commuting with all~$d_{i}$. Let $S = \Bbbk$ with all $d_{i} = 0$, and let $E_{m}$ have basis $a, b$ with $d_{m}(a) = b$ as its only nonzero value. The inclusion $S \to E_{1}$, $1 \mapsto b$, is projectively trivial: if $q : Z \to E_{1}$ is an epimorphism and $q(z) = a$, then $1 \mapsto d_{1}z$ is a homomorphism $S \to Z$, as $d_{i}d_{1} = 0$, and $q(d_{1}z) = d_{1}a = b$. On the other hand, $\rComod{\Gamma}$ has no nonzero projectives. Indeed, if $P \neq 0$, then $\sum_{i} d_{i}P$ is a proper subcomodule, being killed by all~$d_{j}$, so that there is an epimorphism $q : P \to S$. Choose $v$ with $q(v) = 1$ and $m$ with $d_{m}v = 0$. A lift of~$q$ against the epimorphism $E_{m} \to S$, $a \mapsto 1$, $b \mapsto 0$, would send $v$ to $a + \lambda b$ for some $\lambda \in \Bbbk$, whereas $d_{m}(a + \lambda b) = b \neq 0$. Thus $\big(\underline{S, E_{1}}\big)$ is a proper quotient of $\Hom_{\Gamma}(S, E_{1})$, while no nonzero homomorphism factors through a projective comodule.}
\end{example}

In comodule categories, the inverse limit in Theorem~\ref{T:HR} is attained as soon as the source of the morphisms is finite-dimensional; this is a special case of Proposition~\ref{P:smallest-element}.

\begin{lemma}\label{L:proj-trivial-epi}
Let $M$ be a finite-dimensional comodule and $B$ an arbitrary comodule. Then there is an epimorphism $p : E \to B$ with $I_{p}(M, B) = \mathcal{P}(M, B)$. In particular, $\mathcal{P}(M, B)$ is the smallest element of $\mathcal{I}(M, B)$.
\end{lemma}

\begin{proof}
The finite-dimensional comodules form, up to isomorphism, a set of generators of $\rComod{\Gamma}$ (see the proof of Proposition~\ref{P:Comod-Grothendieck}). As $M$ is finite-dimensional, the functor $\Hom_{\Gamma}(M, \blank)$ commutes with direct sums, as in the proof of Lemma~\ref{L:nu}, and the space $\Hom_{\Gamma}(M, S)$ is finite-dimensional for every finite-dimensional comodule~$S$. Hence the assertion is a special case of Proposition~\ref{P:smallest-element}.
\end{proof}

\revised{We write $\underline{\End}_{\Gamma}(M) := \big(\underline{M, M}\big)$; for right semiperfect~$\Gamma$, the groups $\big(\underline{M, B}\big)$ defined at the beginning of this subsection are the usual groups of homomorphisms modulo projectives (Lemma~\ref{L:proj-trivial}\textup{(4)}).}

\begin{corollary}\label{C:HR-comodules}
Let $M$ be a finite-dimensional comodule and $B$ an arbitrary comodule. Then $f \mapsto \Ext^{1}_{\Gamma}(f, \blank)$ induces an isomorphism
\[
\big(\underline{M, B}\big) \cong \mathrm{Nat}\big(\Ext^{1}_{\Gamma}(B, \blank), \Ext^{1}_{\Gamma}(M, \blank)\big).
\]
\end{corollary}

\begin{proof}
This is Corollary~\ref{C:HR-general}, whose hypotheses hold by the proof of Lemma~\ref{L:proj-trivial-epi}.
\end{proof}

\begin{theorem}\label{T:AR-general-second}
Let $N$ be a quasi-finitely copresented comodule with $\Tr N$ finite-dimensional, and put $M := D\Tr N$. Then for every comodule~$B$, there are isomorphisms
\[
\Ext^{1}_{\Gamma}(B, N) \simeq D\big(\underline{M, B}\big) \cong D\,\mathrm{Nat}\big(\Ext^{1}_{\Gamma}(B, \blank), \Ext^{1}_{\Gamma}(M, \blank)\big),
\]
natural in~$B$.
\end{theorem}

\begin{proof}
Let $0 \to N \to I^{0} \overset{e}{\lra} I^{1}$ be a minimal injective copresentation with quasi-finite $I^{0}$ and~$I^{1}$. By the proof of Proposition~\ref{P:cohom-sub-stab}, the functors $h_{\Gamma}(I^{j}, \blank)$ are exact, and there is an exact sequence of functors
\[
0 \lra \blank \Box_{\Gamma} \Tr N \lra h_{\Gamma}(I^{1}, \blank) \overset{d}{\lra} h_{\Gamma}(I^{0}, \blank),
\]
where $d$ is induced by~$e$. As $\Tr N$ is finite-dimensional, $\blank \Box_{\Gamma} \Tr N \cong \Hom_{\Gamma}(M, \blank)$ by Lemma~\ref{L:cohom}(4). The functors $h_{\Gamma}(I^{j}, \blank)$ are left adjoints, with right adjoints $I^{j} \otimes \blank$, and, by the naturality of the cohom adjunction in the quasi-finite comodule~\cite{T}, the natural transformation corresponding to~$d$ as in Lemma~\ref{L:adjoint-cokernel} is $e \otimes \blank$. Thus the object $\tau_{H}M$ of Theorem~\ref{T:AR-copresentation} for this copresentation of $\Hom_{\Gamma}(M, \blank)$ is $\Ker e = N$. By Lemma~\ref{L:proj-trivial-epi}, $\mathcal{I}(M, B)$ has a smallest element for every comodule~$B$, so that Theorem~\ref{T:AR-copresentation}(2) yields the first isomorphism. The second one follows from Corollary~\ref{C:HR-comodules}.
\end{proof}

\begin{remark}\label{R:general-second-recovers}
If $\Gamma$ is right semiperfect, then every comodule is an epimorphic image of a projective comodule (see the proof of Theorem~\ref{T:AR-comodules-dual}), and $\mathcal{P}(M, B)$ consists of the homomorphisms factoring through projective comodules. Hence, for $M$ and $N := \tau M$ as in Remark~\ref{R:general-first-recovers}, Theorem~\ref{T:AR-general-second} recovers Theorem~\ref{T:AR-comodules-dual}, and Corollary~\ref{C:HR-comodules} reduces to the Hilton--Rees theorem. In an arbitrary abelian category, the inverse limit of Theorem~\ref{T:HR} need not be attained (Remark~\ref{R:HR-profinite}); Lemma~\ref{L:proj-trivial-epi} shows that it is attained in comodule categories whenever the first argument is finite-dimensional, even if there are no nonzero projective comodules.
\end{remark}

\begin{remark}\label{R:Krause}
The category $\rComod{\Gamma}$ is a locally finitely presented Grothendieck category whose finitely presented objects are the finite-dimensional comodules, so that Krause's Auslander--Reiten duality for Grothendieck abelian categories~\cite{Kr} applies to it. For a finite-dimensional comodule~$C$, his Corollary~2.13 yields an object $\tau(C, \Bbbk)$, constructed by means of flat covers, and an isomorphism $D\Ext^{1}_{\Gamma}(C, \blank) \simeq \big(\overline{\blank, \tau(C, \Bbbk)}\big)$. By the Yoneda lemma in the stable category modulo injectives, Theorem~\ref{T:AR-comodules} shows that $\tau M \simeq \tau(M, \Bbbk)$ in that category whenever $M$ has a finite-dimensional projective presentation, and Corollary~\ref{C:AR-general-first-Ext} shows that $N \simeq \tau(D\Tr N, \Bbbk)$ there whenever $N$ is quasi-finitely copresented with $\Tr N$ finite-dimensional. Moreover, Theorem~\ref{T:AR-cofree} below shows that $\tau_{\mathrm{cf}}C \simeq \tau(C, \Bbbk)$ in that category for every finite-dimensional comodule~$C$. Thus, for comodules, our constructions give, for every finitely presented object, an explicit representative of Krause's translate in the stable category modulo injectives, without flat covers, as asked for in~\cite[Question~(1)]{Kr}; Corollary~\ref{C:cofree-coefficients} extends this to arbitrary injective coefficient modules. Furthermore, Krause showed that his second Auslander--Reiten formula, in which morphisms are taken modulo projectively trivial ones, holds for~$C$ and all injective coefficient modules if and only if every object~$X$ admits an epimorphism \revised{against which} a homomorphism $C \to X$ \revised{lifts} exactly when it is projectively trivial~\cite[Theorem~2.15]{Kr}. By Lemma~\ref{L:proj-trivial-epi}, every comodule category satisfies this condition for every finite-dimensional comodule~$C$; in particular, comodule categories provide no examples for~\cite[Question~(2)]{Kr} (see also Remark~\ref{R:Krause-criterion}).
\end{remark}

\subsection{An explicit translate for every finite-dimensional comodule}\label{SS:cofree}

Theorem~\ref{T:AR-copresentation} applies to every finite-dimensional comodule over an arbitrary coalgebra, by means of cofree comodules. Let $U : \rComod{\Gamma} \to \Vect$ be the forgetful functor. It is exact, preserves colimits, and is left adjoint to the functor $V \mapsto V \otimes \Gamma$, where $V \otimes \Gamma$ carries the coaction $\mathrm{id}_{V} \otimes \Delta$~\cite{dnr}. Comodules of the form $V \otimes \Gamma$ are called cofree; they are injective, as $\Hom_{\Gamma}(\blank, V \otimes \Gamma) \cong \Hom_{\Bbbk}\big(U(\blank), V\big)$ is exact.

Let $M$ be a finite-dimensional comodule with coaction~$\rho_{M}$. A linear map $f : M \to B$ to a comodule~$B$ is a comodule homomorphism if and only if $\rho_{B}f = (f \otimes \mathrm{id}_{\Gamma})\rho_{M}$. Hence there is an exact sequence of functors
\[
0 \lra \Hom_{\Gamma}(M, \blank) \lra H_{0} \overset{d}{\lra} H_{1},
\]
where $H_{0}(B) := \Hom_{\Bbbk}(M, B)$, $H_{1}(B) := \Hom_{\Bbbk}(M, B \otimes \Gamma)$, and $d_{B}(f) := \rho_{B}f - (f \otimes \mathrm{id}_{\Gamma})\rho_{M}$. As $M$ is finite-dimensional, $H_{0} \cong U(\blank) \otimes DM$ and $H_{1} \cong U(\blank) \otimes \Gamma \otimes DM$, so that $H_{0}$ and~$H_{1}$ are exact and preserve colimits. By the tensor--hom adjunction and the adjunction between $U$ and the cofree functor, their right adjoints are given by $R_{0}(V) = \Hom_{\Bbbk}(DM, V) \otimes \Gamma$ and $R_{1}(V) = \Hom_{\Bbbk}(\Gamma \otimes DM, V) \otimes \Gamma$. In particular, $R_{0}(\Bbbk) \cong M \otimes \Gamma$ and $R_{1}(\Bbbk) \cong \Hom_{\Bbbk}(\Gamma, M) \otimes \Gamma$, and we put
\[
\tau_{\mathrm{cf}}M := \Ker\big(d^{\sharp}_{\Bbbk} : \Hom_{\Bbbk}(\Gamma, M) \otimes \Gamma \lra M \otimes \Gamma\big),
\]
where $d^{\sharp}$ corresponds to~$d$ as in Lemma~\ref{L:adjoint-cokernel}. This homomorphism can be written down explicitly. Let $m_{1}, \ldots, m_{n}$ be a basis of~$M$ with dual basis $m_{1}^{*}, \ldots, m_{n}^{*}$, and for $a \in \Hom_{\Bbbk}(\Gamma, M)$ put
\[
\mu_{M}(a) := \sum_{j=1}^{n} \sum (m_{j})_{0}\, m_{j}^{*}\big(a((m_{j})_{1})\big) \in M,
\]
an expression that does not depend on the choice of basis. Then, with the identifications above, which come from the canonical isomorphism $\Hom_{\Bbbk}(B, M) \cong D\Hom_{\Bbbk}(M, B)$, $g \mapsto \big(f \mapsto \operatorname{tr}(gf)\big)$,
\[
d^{\sharp}_{\Bbbk}(a \otimes c) = \sum a(c_{1}) \otimes c_{2} - \mu_{M}(a) \otimes c.
\]
Indeed, a comodule homomorphism into the cofree comodule $M \otimes \Gamma$ is determined by its composite~$\delta$ with $\mathrm{id}_{M} \otimes \varepsilon$. Take $B = R_{1}(\Bbbk)$ and, for $\mu \in DM$ and $x = a \otimes c \in B$, the map $f := \mu(\blank)x : M \to B$ of rank at most one. The defining property of~$d^{\sharp}$ says that $\operatorname{tr}(\delta f) = \mu\big(\delta(x)\big)$ equals the trace of the composite of $d_{B}(f) = \rho_{B}f - (f \otimes \mathrm{id}_{\Gamma})\rho_{M}$ with the map $B \otimes \Gamma \to M$, $a' \otimes c' \otimes c'' \mapsto \varepsilon(c')a'(c'')$, induced by the identity of~$B$. The first summand contributes $\mu\big(a(c)\big)$, and the second contributes $\varepsilon(c)\,\mu\big(\mu_{M}(a)\big)$, the trace of $m \mapsto \sum \mu(m_{0})a(m_{1})$. Hence $\delta(a \otimes c) = a(c) - \varepsilon(c)\mu_{M}(a)$; the first term comes from the summand $\rho_{B}f$ of $d_{B}(f)$, and the second from the summand $(f \otimes \mathrm{id}_{\Gamma})\rho_{M}$. Thus $\tau_{\mathrm{cf}}M$ consists of the elements $\sum_{i} a_{i} \otimes c_{i}$ with $\sum_{i} \sum a_{i}(c_{i,1}) \otimes c_{i,2} = \sum_{i} \mu_{M}(a_{i}) \otimes c_{i}$.

\begin{theorem}[\revised{Cofree translate theorem}]\label{T:AR-cofree}
Let $\Gamma$ be an arbitrary coalgebra, and let $M$ be a finite-dimensional comodule. Then for every comodule~$B$, there are isomorphisms
\[
\revised{\overline{\Hom}_{\Gamma}(B, \tau_{\mathrm{cf}}M)} \simeq D\Ext^{1}_{\Gamma}(M, B) \quad\text{and}\quad \Ext^{1}_{\Gamma}(B, \tau_{\mathrm{cf}}M) \simeq D\revised{\underline{\Hom}_{\Gamma}(M, B)},
\]
natural in~$B$.
\end{theorem}

\begin{proof}
Apply Theorem~\ref{T:AR-copresentation} to the copresentation above; by Lemma~\ref{L:proj-trivial-epi}, the last assertion of its part~(2) applies.
\end{proof}

\begin{remark}\label{R:cofree}
The comodule $\tau_{\mathrm{cf}}M$ is the kernel of a homomorphism between cofree comodules determined by $M$ and~$\Gamma$ alone; its construction uses neither projective comodules, nor the transpose, nor cohom functors, nor flat covers. It need not be minimal and may have injective direct summands. By Remark~\ref{R:copresentation-independence}, it is isomorphic, in the stable category modulo injectives, to the comodule $\tau M$ of Theorem~\ref{T:AR-comodules} whenever $M$ has a finite-dimensional projective presentation, to~$N$ whenever $M \cong D\Tr N$ as in Corollary~\ref{C:AR-general-first-Ext}, and to Krause's translate $\tau(M, \Bbbk)$ (Remark~\ref{R:Krause}). After injective direct summands have been split off, it is the left end term of an almost split sequence ending at~$M$ whenever $M$ is indecomposable and not projective, and it is then isomorphic to $\tau M$ if $\Gamma$ is right semiperfect (Corollary~\ref{C:AR-cofree}).
By Proposition~\ref{P:stable-iso-reduced}, these stable isomorphisms become isomorphisms once injective direct summands are split off on both sides (Lemma~\ref{L:inj-decomp}); for instance, the reduced part of $\tau_{\mathrm{cf}}(D\Tr N)$ is isomorphic to~$N$ whenever $N$ has no nonzero injective direct summands.
\end{remark}

\begin{example}\label{E:cofree-trivial}
\revised{Let $\Gamma = \Bbbk$, so that comodules are vector spaces, all of which are injective and projective. For a finite-dimensional comodule~$M$, we have $\Hom_{\Bbbk}(\Gamma, M) \otimes \Gamma \cong M \cong M \otimes \Gamma$, and, as $\mu_{M}(a) = a(1)$, the formula above gives $d^{\sharp}_{\Bbbk}(a \otimes 1) = a(1) \otimes 1 - \mu_{M}(a) \otimes 1 = 0$. Hence $\tau_{\mathrm{cf}}M \cong M$. Thus the cofree translate of a nonzero comodule can be nonzero even though its reduced part is zero, in accordance with the absence of almost split sequences ending at the projective comodule~$M$.}
\end{example}

\begin{corollary}\label{C:cofree-coefficients}
Let $\Gamma$ be an arbitrary coalgebra, let $M$ be a finite-dimensional comodule, put $\Lambda := \End_{\Gamma}(M)$, and let $J$ be an injective right $\Lambda$-module. Then the cofree copresentation of $\Hom_{\Gamma}(M, \blank)$ is $\Lambda$-linear, $\Lambda$ acting on $H_{0}$ and~$H_{1}$ by precomposition, and the corresponding right adjoints are given by $R_{0}(J) = \Hom_{\Lambda}(DM, J) \otimes \Gamma$ and $R_{1}(J) = \Hom_{\Lambda}(\Gamma \otimes DM, J) \otimes \Gamma$, where $\Lambda$ acts on $DM$ by $(\varphi\lambda)(m) = \varphi(\lambda m)$. The comodule $\tau_{\mathrm{cf}}(M, J) := \Ker d^{\sharp}_{J}$ satisfies
\begin{align*}
\big(\overline{B, \tau_{\mathrm{cf}}(M, J)}\big) &\simeq \Hom_{\Lambda}\big(\Ext^{1}_{\Gamma}(M, B), J\big),\\
\Ext^{1}_{\Gamma}\big(B, \tau_{\mathrm{cf}}(M, J)\big) &\simeq \Hom_{\Lambda}\big(\big(\underline{M, B}\big), J\big),
\end{align*}
naturally in~$B$. If $\End_{\Lambda}(J)$ is local, then the reduced part of $\tau_{\mathrm{cf}}(M, J)$, if nonzero, has a local endomorphism ring.
\end{corollary}

\begin{proof}
The map~$d$ is $\Lambda$-linear, as $d_{B}(f\lambda) = d_{B}(f)\lambda$ for every comodule endomorphism~$\lambda$ of~$M$, and the right adjoints are computed as in the case $J = \Bbbk$, by the tensor--hom adjunction and the adjunction between~$U$ and the cofree functor. The isomorphisms follow from Theorem~\ref{T:AR-coefficients} and Lemma~\ref{L:proj-trivial-epi}. As direct sums of injective comodules are injective, injective comodules being direct summands of cofree ones, the last assertion follows from Theorem~\ref{T:loc-coefficients}.
\end{proof}

Thus, for comodule categories, we obtain an explicit representative of Krause's translate in the stable category modulo injectives, without flat covers, for every finitely presented object and every injective module over its endomorphism ring; this answers~\cite[Question~(1)]{Kr} for comodule categories. By Proposition~\ref{P:stable-iso-reduced}, the reduced part of any object that represents the functor $\Hom_{\Lambda}\big(\Ext^{1}_{\Gamma}(M, \blank), J\big)$ in the stable category modulo injectives is isomorphic to that of $\tau_{\mathrm{cf}}(M, J)$; it therefore has a local endomorphism ring whenever $\End_{\Lambda}(J)$ is local and it is nonzero.

\begin{corollary}\label{C:fully-faithful-comod}
Let $\Gamma$ be an arbitrary coalgebra. Then $M \mapsto \tau_{\mathrm{cf}}M$ extends to a fully faithful functor from the category of finite-dimensional comodules modulo projectively trivial homomorphisms to the stable category of comodules modulo injectives. If $\Gamma$ is right semiperfect, this functor is isomorphic to the functor of Corollary~\ref{C:stable-equivalence}.
\end{corollary}

\begin{proof}
Apply Theorem~\ref{T:fully-faithful} to the class of finite-dimensional comodules, with the cofree copresentations; the spaces of homomorphisms between finite-dimensional comodules are finite-dimensional. If $\Gamma$ is right semiperfect, both functors are constructed, in the proof of Theorem~\ref{T:fully-faithful}, from the same functors $Q_{M}$, and $\tau_{\mathrm{cf}}M \simeq \tau M$ in the stable category by Remark~\ref{R:copresentation-independence}.
\end{proof}

It would be interesting to determine the essential image of this functor, and in particular to decide when the reduced cofree translate of a finite-dimensional comodule is finite-dimensional, i.e., by Lemma~\ref{L:fd-dichotomy} below, when the almost split sequences of Corollary~\ref{C:AR-cofree}, which end at finite-dimensional indecomposable non-projective comodules, belong to the category of finite-dimensional comodules.

The cofree construction uses the large comodule $\Hom_{\Bbbk}(\Gamma, M) \otimes \Gamma$. For many coalgebras, a smaller copresentation is available.

\begin{proposition}\label{P:cofree-small}
Suppose that the dual algebra~$\Gamma^{*}$, with the finite topology, is topologically generated, as a unital algebra, by finitely many elements $a_{1}, \ldots, a_{r}$, i.e., that the subalgebra they generate is dense. Regard comodules as rational left $\Gamma^{*}$-modules, and let $M$ be a finite-dimensional comodule. Then
\[
0 \lra \Hom_{\Gamma}(M, \blank) \lra H_{0} \overset{d}{\lra} H_{0}^{\oplus r}, \qquad d_{B}(f) := (a_{j}f - fa_{j})_{j},
\]
is a copresentation as in Theorem~\ref{T:AR-copresentation}, and the corresponding translate is
\[
\tau_{a}M := \Ker\big((M \otimes \Gamma)^{\oplus r} \lra M \otimes \Gamma\big),
\]
where the $j$-th component of the homomorphism sends $m \otimes c$ to $\sum a_{j}(c_{1})m \otimes c_{2} - a_{j}m \otimes c$. It satisfies both Auslander--Reiten formulas, and its reduced part is isomorphic to that of $\tau_{\mathrm{cf}}M$. If, moreover, the coradical~$\Gamma_{0}$ of~$\Gamma$ is finite-dimensional, then the reduced part of $\tau_{a}M$ has a minimal injective copresentation by injectives with finite-dimensional socles.
\end{proposition}

\begin{proof}
The comodule homomorphisms are precisely the $\Gamma^{*}$-linear maps between the corresponding rational modules~\cite[Section~2.2]{dnr}. If a linear map $f : M \to B$ commutes with $a_{1}, \ldots, a_{r}$, then it commutes with the subalgebra they generate. For $m \in M$, both $a \mapsto af(m)$ and $a \mapsto f(am)$ depend only on the restriction of~$a$ to a finite-dimensional subspace of~$\Gamma$, as $m$ and $f(m)$ lie in finite-dimensional subcomodules; hence the set of $a \in \Gamma^{*}$ commuting with~$f$ is closed in the finite topology, and $f$ is $\Gamma^{*}$-linear. Thus the sequence is exact; its last two terms are exact and preserve colimits, with right adjoints as in this subsection, so that $R_{0}(\Bbbk) = M \otimes \Gamma$ and $R_{1}(\Bbbk) = (M \otimes \Gamma)^{\oplus r}$. The formula for~$d^{\sharp}_{\Bbbk}$ is obtained as for the cofree construction: testing against linear maps of rank at most one shows that the composite of the $j$-th component with $\mathrm{id}_{M} \otimes \varepsilon$ sends $m \otimes c$ to $a_{j}(c)m - \varepsilon(c)a_{j}m$. The two formulas follow from Theorem~\ref{T:AR-copresentation} and Lemma~\ref{L:proj-trivial-epi}, and the comparison with $\tau_{\mathrm{cf}}M$ from Remark~\ref{R:copresentation-independence} and Proposition~\ref{P:stable-iso-reduced}. Finally, the socle of a cofree comodule $V \otimes \Gamma$ is $V \otimes \Gamma_{0}$, as $\Gamma_{0}$ is the socle of~$\Gamma$~\cite{dnr}; hence $M \otimes \Gamma$ has a finite-dimensional socle if $\Gamma_{0}$ does. By the proof of Theorem~\ref{T:AR-seq-copres}, the reduced part~$N$ of $\tau_{a}M$ has an injective copresentation $0 \to N \to I \to M \otimes \Gamma$ with $I$ a direct summand of $(M \otimes \Gamma)^{\oplus r}$, and a minimal injective copresentation of~$N$ is a direct summand of it.
\end{proof}

The hypothesis on the coradical is not implied by the hypothesis on~$\Gamma^{*}$: if $\Bbbk$ is infinite and $\Gamma$ is the coalgebra with a basis of grouplike elements $g_{1}, g_{2}, \ldots$, then $\Gamma^{*} \cong \Bbbk^{\mathbb{N}}$ is topologically generated by one element with pairwise distinct coordinates, whereas $\Gamma_{0} = \Gamma$. In this example, however, $\Gamma$ is cosemisimple and all reduced translates vanish. The hypothesis on the coradical is nevertheless needed for the last assertion, as the following example shows.

\begin{example}\label{E:infinite-star}
Let $\Bbbk$ be infinite, and let $\Gamma$ be the path coalgebra of the quiver with one arrow $x_{i} : s \to t_{i}$ for each $i \geq 1$, with $\Delta(x_{i}) = e_{t_{i}} \otimes x_{i} + x_{i} \otimes e_{s}$, as in Subsection~\ref{SS:Kronecker}; thus a right comodule is a family of linear maps $\beta_{i} : M_{s} \to M_{t_{i}}$ such that, for each $m \in M_{s}$, only finitely many $\beta_{i}(m)$ are nonzero. Its coradical is spanned by the vertices and is infinite-dimensional. The dual algebra is topologically generated by the linear form that takes pairwise distinct values at the vertices and vanishes on the arrows, together with the linear form that takes the value~$1$ on every arrow and vanishes on the vertices: on every finite subquiver, polynomials in the first yield the vertex idempotents, and their products with the second isolate the arrows.

Let $S_{s}$ be the simple comodule at~$s$. The maps~$\beta_{i}$ give a copresentation
\[
0 \lra \Hom_{\Gamma}(S_{s}, \blank) \lra (\blank)_{s} \overset{(\beta_{i})_{i}}{\lra} \bigoplus_{i \geq 1} (\blank)_{t_{i}}
\]
as in Theorem~\ref{T:AR-copresentation}. Let $E$ be the comodule with $E_{s} = \Bbbk^{(\mathbb{N})}$ and $E_{t_{i}} = \Bbbk$, the map~$\beta_{i}$ being the $i$-th coordinate projection. A family of linear maps $\psi_{i} : X_{t_{i}} \to \Bbbk$ induces a unique homomorphism $X \to E$, which sends $x \in X_{s}$ to $\big(\psi_{i}(\beta_{i}x)\big)_{i}$, a vector with finite support; hence the right adjoints of the last two functors of the copresentation, evaluated at~$\Bbbk$, are $S_{s}$ and~$E$, respectively, and, as in the proof of Proposition~\ref{P:Kronecker}(2), the translate is the kernel~$N$ of the homomorphism $E \to S_{s}$ summing the coordinates. An endomorphism of~$N$ acts at~$t_{i}$ by a scalar~$\lambda_{i}$, and preserving the hyperplane $N_{s}$ of sums zero forces $\lambda_{i} = \lambda_{j}$, as one sees by testing the difference $e_{i} - e_{j}$ of two coordinate vectors of~$E_{s}$; hence $\End_{\Gamma}(N) = \Bbbk$. As the coordinate projections have no common kernel, $E \to S_{s}$ does not split, so that $N$ is not injective; hence $N$ has no nonzero injective direct summands, and it is isomorphic to the reduced part of $\tau_{a}S_{s}$ by Remark~\ref{R:copresentation-independence} and Proposition~\ref{P:stable-iso-reduced}. As the socle of~$N$ contains a copy of every~$S_{t_{i}}$, the comodule~$N$ has no copresentation by injectives with finite-dimensional socles.
\end{example}

Proposition~\ref{P:cofree-small} applies, for instance, to the path coalgebra of any finite quiver, possibly with oriented cycles, the vertex and arrow functionals generating a dense subalgebra of the dual algebra.

\begin{example}\label{E:divided-power}
Let $\Gamma$ be the divided power coalgebra, with basis $c_{0}, c_{1}, \ldots$, comultiplication $\Delta(c_{n}) = \sum_{i + j = n} c_{i} \otimes c_{j}$, and counit $\varepsilon(c_{n}) = \delta_{n0}$; it is the path coalgebra of the quiver with one vertex and one loop. It is also the homology coalgebra $H_{*}(\mathbb{CP}^{\infty}; \Bbbk)$, with the grading forgotten, $c_{n}$ corresponding to the class dual to the $n$-th power of a generator of $H^{2}(\mathbb{CP}^{\infty}; \Bbbk)$; and, if $\operatorname{char} \Bbbk = 0$, it is the coalgebra $\Bbbk[\partial]$ of differential operators with constant coefficients, with $\partial$ primitive, i.e., $\Delta(\partial) = \partial \otimes 1 + 1 \otimes \partial$, which encodes the Leibniz rule, $c_{n}$ corresponding to $\partial^{n}/n!$. Its dual algebra is $\Bbbk[[t]]$, with $t(c_{n}) = \delta_{n1}$, and comodules are $\Bbbk[t]$-modules on which~$t$ acts locally nilpotently. The coalgebra~$\Gamma$ is not right semiperfect, as the injective envelope of its unique simple comodule is $\Gamma$ itself~\cite[Theorem~3.2.3]{dnr}. As $t$ topologically generates $\Bbbk[[t]]$ and $\Gamma_{0} = \Bbbk c_{0}$, Proposition~\ref{P:cofree-small} applies with $r = 1$. Let $M$ be a finite-dimensional comodule, on which~$t$ acts by a nilpotent endomorphism~$T$. Then $d^{\sharp}_{\Bbbk} = \mathrm{id}_{M} \otimes L - T \otimes \mathrm{id}_{\Gamma}$, where $L(c_{0}) = 0$ and $L(c_{n}) = c_{n-1}$ for $n \geq 1$. Its kernel consists of the elements $\sum_{n} m_{n} \otimes c_{n}$ with $m_{n+1} = Tm_{n}$ for all~$n$, i.e., it is the image of the coaction $m \mapsto \sum_{j} T^{j}m \otimes c_{j}$ of~$M$, which is an embedding of comodules. Thus $\tau_{t}M \cong M$. As the injective comodules are direct sums of copies of the infinite-dimensional comodule~$\Gamma$, the comodule~$M$ has no nonzero injective direct summands. For $M_{n} := \Bbbk[t]/(t^{n})$, $n \geq 1$, which is indecomposable and not projective, as the epimorphism $M_{n+1} \to M_{n}$ does not split, Corollary~\ref{C:AR-cofree} below yields an almost split sequence $0 \to M_{n} \to E \to M_{n} \to 0$ in $\rComod{\Gamma}$. As its terms are finite-dimensional, it is also almost split in the category of finite-dimensional comodules, and hence $E \cong M_{n-1} \oplus M_{n+1}$, with $M_{0} = 0$, by the well-known almost split sequences of modules of finite length over $\Bbbk[[t]]$. Thus the explicit construction is effective even over a coalgebra that is not right semiperfect.
\end{example}

\subsection{Almost split sequences}\label{SS:AR-sequences-general}

We begin with almost split sequences ending at finite-dimensional comodules, which exist over every coalgebra.

\begin{corollary}[\revised{Almost split sequences for arbitrary coalgebras}]\label{C:AR-cofree}
Let $\Gamma$ be an arbitrary coalgebra, and let $M$ be a finite-dimensional comodule that is indecomposable and not projective. Write $\tau_{\mathrm{cf}}M = N \oplus J$, where $J$ is injective and $N$ has no nonzero injective direct summands. Then $\End_{\Gamma}(N)$ is local, and there is an almost split sequence
\[
0 \lra N \lra E \lra M \lra 0
\]
in $\rComod{\Gamma}$. If $\Gamma$ is right semiperfect, then $N \cong \tau M$.
\end{corollary}

\begin{proof}
Direct sums of injective comodules are injective, as injective comodules are direct summands of cofree comodules and direct sums of cofree comodules are cofree; hence the decomposition exists by Lemma~\ref{L:inj-decomp}. The ring $\End_{\Gamma}(M)$ is local and finite-dimensional, as $M$ is indecomposable and finite-dimensional. Hence Theorem~\ref{T:AR-seq-copres} applies to the copresentation of Subsection~\ref{SS:cofree}. If $\Gamma$ is right semiperfect, then $N \cong \tau M$ by Theorems~\ref{T:AR-seq-copres} and~\ref{T:AR-sequences}.
\end{proof}

\revised{Subsection~\ref{SS:Kronecker} gives an example in which the left end term of such a sequence is uncountable-dimensional and not quasi-finite, and in which the sequence has no counterpart in $\rcomod{\Gamma}$.} \revised{The existence of such a sequence also follows from Krause's theorem on morphisms determined by objects~\cite[Theorem~1.1]{Kr2}, which relies on flat covers (Remark~\ref{R:Krause-determined-existence}); the point of Corollary~\ref{C:AR-cofree} is the explicit description of the left end term.}

By Lemma~\ref{L:AR-end-terms}, the almost split sequences of Corollary~\ref{C:AR-cofree} account for all almost split sequences in $\rComod{\Gamma}$.

\begin{corollary}\label{C:all-AR-comod}
Let $\Gamma$ be an arbitrary coalgebra, and let $0 \to N \to E \to M \to 0$ be an almost split sequence in $\rComod{\Gamma}$. Then $M$ is an indecomposable non-projective finite-dimensional comodule, and $N$ is pure-injective and isomorphic to the reduced part of $\tau_{\mathrm{cf}}M$. Consequently, the left end terms of almost split sequences in $\rComod{\Gamma}$ are precisely the reduced parts of the comodules $\tau_{\mathrm{cf}}M$ with $M$ indecomposable, non-projective, and finite-dimensional.
\end{corollary}

\begin{proof}
By Lemma~\ref{L:AR-end-terms}, the comodule~$M$ is finite-dimensional, indecomposable, and not projective, and $N$ is pure-injective. By Corollary~\ref{C:AR-cofree}, there is an almost split sequence ending at~$M$ whose left end term is the reduced part of $\tau_{\mathrm{cf}}M$. As the left end term of an almost split sequence is determined by its right end term up to isomorphism~\cite[\revised{Propositions~3.2 and~3.3}]{LN}, $N$ is isomorphic to it. The last assertion follows from this and Corollary~\ref{C:AR-cofree}.
\end{proof}

The comodules $N$ and~$E$ need not be finite-dimensional; almost split sequences need not exist in the category of finite-dimensional comodules~\cite[\revised{Theorem~8.20}]{S}. Chin and Simson, using the method of~\cite{CKQ}, obtain almost split sequences ending at a finite-dimensional comodule under two hypotheses: the Gabriel quiver of the coalgebra is left locally bounded, and the comodule has a minimal top-finite projective presentation over the pseudocompact dual algebra~\cite[Theorem~1.20(c)]{ChS} (they work with left comodules). Our Corollary~\ref{C:AR-cofree} requires neither hypothesis. In Subsection~\ref{SS:Kronecker}, we compute such an almost split sequence explicitly for a coalgebra that is not right semiperfect: its left end term has uncountable dimension, and no almost split sequence ends at the same comodule in the category of finite-dimensional comodules.

We now turn to almost split sequences with a prescribed left end term. We first show that the relevant endomorphism rings are local and that $D\Tr N$ is indecomposable. The following lemma is a version of Fitting's lemma for quasi-finite comodules (compare~\cite[Corollary~2.2(a)]{CKQ}).

\begin{lemma}\label{L:Fitting}
Let $N$ be an indecomposable quasi-finite comodule. Then every endomorphism of~$N$ is either an automorphism or locally nilpotent, i.e., some power of it vanishes on any given finite-dimensional subcomodule. In particular, $\End_{\Gamma}(N)$ is a local ring.
\end{lemma}

\begin{proof}
Let $\alpha \in \End_{\Gamma}(N)$. For a finite-dimensional subcomodule $F$ of~$N$, the space $H_{F} := \Hom_{\Gamma}(F, N)$ is finite-dimensional, as $N$ is quasi-finite, and $\alpha$ acts on it by $\alpha_{*} : \psi \mapsto \alpha\psi$. By Fitting's lemma, $H_{F} = K_{F} \oplus I_{F}$, where $\alpha_{*}$ is nilpotent on~$K_{F}$ and bijective on~$I_{F}$; let $p_{F}$ be the projection onto~$I_{F}$ along~$K_{F}$. If $g : F \to G$ is a homomorphism between finite-dimensional subcomodules of~$N$, then $g^{*} : H_{G} \to H_{F}$, $\psi \mapsto \psi g$, commutes with~$\alpha_{*}$ and hence with the projections, i.e., $p_{F}g^{*} = g^{*}p_{G}$. Applying this to inclusions, we see that the homomorphisms $p_{F}(\iota_{F})$, where $\iota_{F} : F \to N$ is the inclusion, are compatible. As $N$ is the union of its finite-dimensional subcomodules, there is a unique $e \in \End_{\Gamma}(N)$ with $e\iota_{F} = p_{F}(\iota_{F})$ for all~$F$. For $\psi \in H_{F}$, put $G := \psi(F)$ and let $g : F \to G$ be the corestriction of~$\psi$; then $\psi = g^{*}(\iota_{G})$, and therefore $p_{F}(\psi) = g^{*}p_{G}(\iota_{G}) = e\iota_{G}g = e\psi$. Thus $p_{F}$ is the postcomposition with~$e$. As $p_{F}$ is idempotent and commutes with~$\alpha_{*}$, taking $\psi = \iota_{F}$ gives $e^{2}\iota_{F} = e\iota_{F}$ and $e\alpha\iota_{F} = \alpha e\iota_{F}$ for all~$F$, so that $e$ is an idempotent commuting with~$\alpha$. Since $N$ is indecomposable, $e = 0$ or $e = 1$.

If $e = 1$, then $\alpha_{*}$ is bijective on every~$H_{F}$. If $\alpha(x) = 0$ and $F$ is the subcomodule generated by~$x$, then $F \subseteq \Ker \alpha$, so that $\alpha_{*}(\iota_{F}) = 0$, whence $\iota_{F} = 0$ and $x = 0$. If $x \in N$ is arbitrary and $F$ is again the subcomodule generated by~$x$, then $\iota_{F} = \alpha\psi$ for some $\psi \in H_{F}$, so that $x \in \Imr \alpha$. Thus $\alpha$ is a bijective homomorphism of comodules, i.e., an automorphism. If $e = 0$, then $\alpha_{*}$ is nilpotent on every~$H_{F}$, so that $\alpha^{n}\iota_{F} = 0$ for $n \geq \dim H_{F}$. Thus $\alpha$ is locally nilpotent, and $1 - \alpha$ is an automorphism, with inverse $\sum_{n \geq 0} \alpha^{n}$, a finite sum on every finite-dimensional subcomodule. Thus every endomorphism of~$N$ is an automorphism or locally nilpotent, and in the latter case $1 - \alpha$ is invertible. Hence, for every $\alpha \in \End_{\Gamma}(N)$, either $\alpha$ or $1 - \alpha$ is invertible, and as $N \neq 0$, the ring $\End_{\Gamma}(N)$ is local.
\end{proof}

\begin{lemma}\label{L:DTr-indec}
Let $N$ be an indecomposable non-injective quasi-finitely copresented comodule with $\Tr N$ finite-dimensional. Then $\End_{\Gamma}(N)$ is local, and $D\Tr N$ is indecomposable and not projective.
\end{lemma}

\begin{proof}
Put $M := D\Tr N$, and let $0 \to N \to I^{0} \overset{e}{\lra} I^{1}$ be a minimal injective copresentation with quasi-finite $I^{0}$ and~$I^{1}$. By Proposition~\ref{P:cohom-sub-stab}, $N$ is quasi-finite, so $\End_{\Gamma}(N)$ is local by Lemma~\ref{L:Fitting}. The ideal of endomorphisms of~$N$ factoring through injective comodules is proper, as $N$ is indecomposable and not injective; hence $\big(\overline{N, N}\big)$ is a nonzero local ring. By Corollary~\ref{C:AR-general-first-Ext}, $D\Ext^{1}_{\Gamma}(M, N) \simeq \big(\overline{N, N}\big) \neq 0$, so that $M$ is not projective.

Suppose that $M = M_{1} \oplus M_{2}$. Corollary~\ref{C:AR-general-first-Ext} yields an isomorphism $\big(\overline{\blank, N}\big) \simeq D\Ext^{1}_{\Gamma}(M_{1}, \blank) \oplus D\Ext^{1}_{\Gamma}(M_{2}, \blank)$ of contravariant functors on $\rComod{\Gamma}$. Both summands vanish on injective comodules and therefore factor through the quotient of $\rComod{\Gamma}$ modulo injectives, on which $\big(\overline{\blank, N}\big)$ is representable. By the Yoneda lemma, the projection onto the first summand corresponds to an idempotent of the local ring $\big(\overline{N, N}\big)$, which is $0$ or~$1$. Hence one of the summands, say $D\Ext^{1}_{\Gamma}(M_{2}, \blank)$, is zero, i.e., $\Ext^{1}_{\Gamma}(M_{2}, \blank) = 0$, so that $M_{2}$ is projective, as every epimorphism onto~$M_{2}$ splits.

It remains to show that $M$ has no nonzero projective direct summand~$Q$. If $Q$ were such a summand, then $DQ$ would be a direct summand of $DM \cong \Tr N$, and $DQ$ is injective and quasi-finite by Proposition~\ref{P:nu-dual}. As $\Tr N$ is the kernel of $e^{*} : (I^{1})^{*} \to (I^{0})^{*}$, the comodule $DQ$ would be a direct summand of $(I^{1})^{*}$ annihilated by~$e^{*}$, so that $e^{*}$ would have a nonzero direct summand of the form $DQ \to 0$. By~\cite[Proposition~3.1]{CKQ}, which rests on Takeuchi's Morita theory~\cite[Propositions~3.1 and~3.2 and Theorem~2.5]{T}, the functor $X \mapsto X^{*}$ is a duality between quasi-finite injective right and left comodules, with $X^{**} \cong X$ naturally. Hence $e \cong e^{**}$ would have a nonzero direct summand of the form $0 \to (DQ)^{*}$, contradicting the minimality of the copresentation. Thus $M$ is indecomposable.
\end{proof}

\begin{corollary}\label{C:AR-sequences-general}
Let $N$ be an indecomposable non-injective quasi-finitely copresented comodule with $\Tr N$ finite-dimensional. Then there is an almost split sequence
\[
0 \lra N \lra E \lra D\Tr N \lra 0
\]
in $\rComod{\Gamma}$.
\end{corollary}

\begin{proof}
Put $M := D\Tr N$. By Lemma~\ref{L:DTr-indec}, the ring $\End_{\Gamma}(N)$ is local, and $M$ is indecomposable and not projective. In particular, $\Ext^{1}_{\Gamma}(M, \blank) \neq 0$, i.e., $\mathrm{id}_{M}$ is not projectively trivial, so that $\mathcal{P}(M, M)$ is a proper ideal of the finite-dimensional local ring $\End_{\Gamma}(M)$, and $\Lambda' := \underline{\End}_{\Gamma}(M)$ is a nonzero finite-dimensional local algebra. By Theorem~\ref{T:AR-general-second}, $\Ext^{1}_{\Gamma}(M, N) \simeq D\Lambda'$.

Choose a linear form $\varphi$ on~$\Lambda'$ that vanishes on its radical and satisfies $\varphi(1) \neq 0$, and let $\xi \in \Ext^{1}_{\Gamma}(M, N)$ correspond to~$\varphi$. Then $\xi$ is represented by a non-split exact sequence $0 \to N \overset{f}{\lra} E \overset{g}{\lra} M \to 0$. If $h : B \to M$ is not a split epimorphism, then, by the naturality in~$B$ of the isomorphism of Theorem~\ref{T:AR-general-second}, the pullback $h^{*}\xi$ corresponds to the linear form $x \mapsto \varphi([hx])$ on $\Hom_{\Gamma}(M, B)$, where $[hx]$ denotes the residue class of $hx$ in~$\Lambda'$. For every $x : M \to B$, the endomorphism $hx$ of~$M$ is not an automorphism and hence lies in the radical of $\End_{\Gamma}(M)$, so that its image in~$\Lambda'$ lies in the radical of~$\Lambda'$ and $\varphi([hx]) = 0$. Therefore $h^{*}\xi = 0$, i.e., $h$ \revised{lifts against}~$g$, and $g$ is right almost split. As $\End_{\Gamma}(N)$ is local, the last paragraph of the proof of Theorem~\ref{T:AR-seq-Groth} shows that $f$ is left almost split.
\end{proof}

\begin{remark}\label{R:CKQ-general}
Corollary~\ref{C:AR-sequences-general} is~\cite[Corollary~4.3(a)]{CKQ}. Our proof uses from~\cite{CKQ} only the duality between quasi-finite injective right and left comodules~\cite[Proposition~3.1]{CKQ}, a consequence of Takeuchi's Morita theory~\cite{T}: the locality of $\End_{\Gamma}(N)$ and the indecomposability of $D\Tr N$ are established in Lemmas \ref{L:Fitting} and~\ref{L:DTr-indec}, and the six-term exact sequence of~\cite[Theorem~4.1]{CKQ} is not needed. If $N$ is an indecomposable non-projective finite-dimensional comodule such that the left comodule $DN$ is quasi-finitely copresented, then, as in the proof of~\cite[Corollary~4.3(b)]{CKQ}, the comodule $\Tr DN$ is indecomposable, quasi-finitely copresented, and not injective, and $\Tr\Tr DN \cong DN$. Applying Corollary~\ref{C:AR-sequences-general} to $\Tr DN$, we obtain an almost split sequence $0 \to \Tr DN \to E \to N \to 0$, which is~\cite[Corollary~4.3(b)]{CKQ}. These results apply to coalgebras without nonzero projective comodules\revised{, such as the coalgebra of Example~\ref{E:proj-trivial-comod}, and to coalgebras with no nonzero finite-dimensional projective comodules,} such as the path coalgebra of a quiver of type ${}_{\infty}A_{\infty}$~\cite[Example~4.2]{ChS}.
\end{remark}

\begin{remark}\label{R:Donkin}
The second formula also controls the left end terms of almost split sequences. Let $N$ be as in Corollary~\ref{C:AR-sequences-general}, and put $M := D\Tr N$. For every comodule~$X$, Theorem~\ref{T:AR-general-second} yields an isomorphism
\[
\Ext^{1}_{\Gamma}(X, N) \simeq D\big(\underline{M, X}\big);
\]
in particular, $\Ext^{1}_{\Gamma}(X, N)$ is finite-dimensional if $X$ is. For right semiperfect~$\Gamma$ and $N = \tau M$ as in Theorem~\ref{T:AR-sequences}, this is the isomorphism $\Ext^{1}_{\Gamma}(X, \tau M) \simeq D\big(\underline{M, X}\big)$ of Theorem~\ref{T:AR-comodules-dual}. Donkin showed that the finite-dimensionality of $\Ext^{1}_{\Gamma}(X, A)$ for all finite-dimensional comodules~$X$ is a necessary condition for a comodule~$A$ to be the left end term of an almost split sequence of finite-dimensional comodules~\cite[1.2, Proposition~1(iv)]{D1}; the formulas above make this condition explicit for the almost split sequences constructed in this paper, whose left end terms need not be finite-dimensional. The same applies to the reduced cofree translates of Corollary~\ref{C:AR-cofree}: by Theorem~\ref{T:AR-cofree}, $\Ext^{1}_{\Gamma}(X, N) \simeq D\big(\underline{M, X}\big)$ is finite-dimensional for every finite-dimensional comodule~$X$.
\end{remark}

\subsection{Partial tilting comodules}\label{SS:partial-tilting-general}

Working with the cotensor product instead of Hom functors allows us to replace, in the sufficient condition of Corollary~\ref{C:partial-tilting} for a comodule to be partial tilting, right semiperfect coalgebras by arbitrary ones and copresentations by injectives with finite-dimensional socles by quasi-finite copresentations, without any finiteness assumption on the transpose.

\begin{theorem}\label{T:partial-tilting-general}
Let $\Gamma$ be an arbitrary coalgebra, and let $T$ be a quasi-finitely copresented comodule with $\idim T \leq 1$. Then for every comodule~$B$, there is an isomorphism
\[
\Ext^{1}_{\Gamma}(B, T) \simeq D(B \Box_{\Gamma} \Tr T),
\]
natural in~$B$. Consequently, ${}^{\perp}T = \{B \in \rComod{\Gamma} : B \Box_{\Gamma} \Tr T = 0\}$ is closed under subcomodules, extensions, direct products, and direct limits; in particular, it is a definable subcategory of $\rComod{\Gamma}$, i.e., it is closed under direct products, direct limits, and pure subobjects. If $\Ext^{1}_{\Gamma}(T, T) = 0$, then $T$ is partial tilting.
\end{theorem}

\begin{proof}
Let $0 \to T \to I^{0} \overset{e}{\lra} I^{1}$ be a minimal injective copresentation with quasi-finite $I^{0}$ and~$I^{1}$. As in the proof of Proposition~\ref{P:inj-dim-one}, the condition $\idim T \leq 1$ implies that $e$ is an epimorphism, so that $\Ext^{1}_{\Gamma}(B, T)$ is the cokernel of $\Hom_{\Gamma}(B, e)$. By the proof of Proposition~\ref{P:cohom-sub-stab}, there are isomorphisms $\Hom_{\Gamma}(B, I^{j}) \cong Dh_{\Gamma}(I^{j}, B)$, natural in $B$ and~$I^{j}$, and the kernel of $h_{\Gamma}(I^{1}, B) \to h_{\Gamma}(I^{0}, B)$ is $B \Box_{\Gamma} \Tr T$. As $D$ is exact, the cokernel of $\Hom_{\Gamma}(B, e)$ is isomorphic to $D(B \Box_{\Gamma} \Tr T)$, naturally in~$B$.

Write $Z := \Tr T$ as the directed union of its finite-dimensional subcomodules~$Z_{i}$. As the cotensor product is the kernel of a homomorphism between tensor products, it commutes with direct limits, so that $B \Box_{\Gamma} Z \cong \varinjlim_{i} B \Box_{\Gamma} Z_{i}$; as it is left-exact, the transition maps are injective. Hence $B \Box_{\Gamma} Z = 0$ if and only if $B \Box_{\Gamma} Z_{i} = 0$ for all~$i$. By Lemma~\ref{L:cohom}(4), applied to the finite-dimensional right comodule $DZ_{i}$, we have $B \Box_{\Gamma} Z_{i} \cong \Hom_{\Gamma}(DZ_{i}, B)$. Therefore
\[
{}^{\perp}T = \bigcap_{i} \{B \in \rComod{\Gamma} : \Hom_{\Gamma}(DZ_{i}, B) = 0\}.
\]
Each functor $\Hom_{\Gamma}(DZ_{i}, \blank)$ is left-exact and commutes with direct products, and, as $DZ_{i}$ is finite-dimensional, also with direct limits. The closure properties follow.

Finally, if $\Ext^{1}_{\Gamma}(T, T) = 0$, then $T \in {}^{\perp}T$; by the closure properties, every subcomodule of a direct product of copies of~$T$ lies in ${}^{\perp}T$, i.e., $\mathrm{Cogen}(T) \subseteq {}^{\perp}T$, and $T$ is partial tilting.
\end{proof}

\begin{remark}\label{R:partial-tilting-general}
Theorem~\ref{T:partial-tilting-general} strengthens~\cite[Theorem~2.15]{FY} in three respects, and it shows, in addition, that ${}^{\perp}T$ is definable: the coalgebra need not be right semiperfect; the comodule~$T$ need only be quasi-finitely copresented, which every finitely copresented comodule is, as socle-finite comodules are quasi-finite; and the condition $\Ext^{1}_{\Gamma}(T^{\Lambda}, T) = 0$ need only be verified for a single copy of~$T$. If $\Gamma$ is right semiperfect and $T$ is as in Corollary~\ref{C:partial-tilting}, then $\Tr T$ is finite-dimensional and $B \Box_{\Gamma} \Tr T \cong \Hom_{\Gamma}(\tau^{-1}T, B)$ by Corollary~\revised{\ref{C:FY-form}} and Lemma~\ref{L:cohom}(4), in accordance with Corollary~\ref{C:partial-tilting}. We do not know whether, in the absence of enough projectives, every partial tilting comodule has injective dimension at most one.
If $\Tr T$ is finite-dimensional, the proof of Theorem~\ref{T:partial-tilting-general} gives ${}^{\perp}T = \{B : \Hom_{\Gamma}(D\Tr T, B) = 0\}$, over an arbitrary coalgebra, so that ${}^{\perp}T$ is determined by the vanishing of a single representable functor.
\end{remark}

\subsection{An almost split sequence with an uncountable-dimensional end term}\label{SS:Kronecker}

We compute an almost split sequence of Corollary~\ref{C:AR-cofree} explicitly, for a coalgebra that is not right semiperfect. Let $W$ be a vector space with a countable basis $w_{1}, w_{2}, \ldots$, and let $\Gamma$ be the coalgebra with basis $e_{s}, e_{t}, x_{1}, x_{2}, \ldots$, comultiplication
\[
\Delta(e_{s}) = e_{s} \otimes e_{s}, \qquad \Delta(e_{t}) = e_{t} \otimes e_{t}, \qquad \Delta(x_{i}) = e_{t} \otimes x_{i} + x_{i} \otimes e_{s},
\]
and counit $\varepsilon(e_{s}) = \varepsilon(e_{t}) = 1$ and $\varepsilon(x_{i}) = 0$; it is the path coalgebra of the quiver with two vertices and countably many arrows between them\revised{,
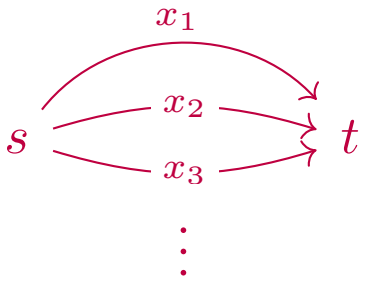
\[
\begin{tikzcd}[ampersand replacement=\&, column sep=5em]
s \arrow[r, bend left=50, "x_{1}"] \arrow[r, bend left=17, "x_{2}" description] \arrow[r, bend right=17, "x_{3}" description] \arrow[r, bend right=50, draw=none, "\vdots" description] \& t
\end{tikzcd}
\]}. Write the coaction of a right comodule~$M$ as $m \mapsto \pi_{s}(m) \otimes e_{s} + \pi_{t}(m) \otimes e_{t} + \sum_{i} \beta_{i}(m) \otimes x_{i}$. Comparing coefficients in the coassociativity condition, one finds that $\pi_{s}$ and~$\pi_{t}$ are complementary idempotents, and that each~$\beta_{i}$ maps $M_{s} := \pi_{s}M$ into $M_{t} := \pi_{t}M$ and vanishes on~$M_{t}$; as the coaction takes values in $M \otimes \Gamma$, only finitely many $\beta_{i}(m)$ are nonzero for each~$m$. Thus a right $\Gamma$-comodule amounts to a pair of vector spaces $M_{s}$ and~$M_{t}$ together with a linear map
\[
\beta_{M} : M_{s} \lra W \otimes M_{t}, \qquad m \longmapsto \sum_{i} w_{i} \otimes \beta_{i}(m),
\]
and a homomorphism $f : M \to M'$ amounts to a pair of linear maps $f_{s}$ and~$f_{t}$ with $\beta_{M'}f_{s} = (\mathrm{id}_{W} \otimes f_{t})\beta_{M}$. Kernels, cokernels, and colimits are computed componentwise. We write $S_{s} := (\Bbbk \to 0)$ and $S_{t} := (0 \to W \otimes \Bbbk)$ for the simple comodules, $I_{t}(V) := \big(\mathrm{id} : W \otimes V \to W \otimes V\big)$ for a vector space~$V$, and $Z_{m} := \big(\Bbbk \to W \otimes \Bbbk,\ 1 \mapsto w_{m} \otimes 1\big)$ for $m \geq 1$. For every comodule~$X$, we have
\[
\Hom_{\Gamma}(X, S_{s}) \cong D(X_{s}), \qquad \Hom_{\Gamma}(S_{s}, X) \cong \Ker \beta_{X},
\]
and $\Hom_{\Gamma}\big(X, I_{t}(V)\big) \cong \Hom_{\Bbbk}(X_{t}, V)$,
the last isomorphism sending~$f$ to~$f_{t}$, with inverse $\psi \mapsto \big((\mathrm{id}_{W} \otimes \psi)\beta_{X}, \psi\big)$, as $\beta_{I_{t}(V)} = \mathrm{id}$. In particular, $S_{s}$ and $I_{t}(V)$ are injective.

\begin{proposition}\label{P:Kronecker}
Let $E := I_{t}(DW)$, let $g : E \to S_{s}$ be given by the evaluation map $g_{s} : W \otimes DW \to \Bbbk$, $w \otimes \varphi \mapsto \varphi(w)$, and let $N := \Ker g$; thus $N_{t} = DW$, $N_{s} = \Ker g_{s}$, and $\beta_{N}$ is the inclusion of $\Ker g_{s}$ into $W \otimes DW$.
\begin{enumerate}
\item[\textup{(1)}] Every projective comodule~$P$ satisfies $P_{s} = 0$. In particular, $S_{s}$ is not projective, and $\Gamma$ is not right semiperfect.
\item[\textup{(2)}] $N$ is the translate of Theorem~\ref{T:AR-copresentation} for the copresentation
\[
0 \lra \Hom_{\Gamma}(S_{s}, \blank) \lra (\blank)_{s} \overset{\beta}{\lra} W \otimes (\blank)_{t}.
\]
Consequently, $\big(\overline{B, N}\big) \simeq D\Ext^{1}_{\Gamma}(S_{s}, B)$ and $\Ext^{1}_{\Gamma}(B, N) \simeq D\big(\underline{S_{s}, B}\big)$, naturally in~$B$.
\item[\textup{(3)}] $\End_{\Gamma}(N) = \Bbbk$, and
\[
0 \lra N \lra E \overset{g}{\lra} S_{s} \lra 0
\]
is an almost split sequence in $\rComod{\Gamma}$. Moreover, $N$ is isomorphic to the reduced cofree translate of~$S_{s}$ (Corollary~\ref{C:AR-cofree}).
\item[\textup{(4)}] $N$ has uncountable dimension, its socle is the subcomodule $(0 \to W \otimes N_{t})$, and $N$ is not quasi-finite.
\item[\textup{(5)}] There is no almost split sequence ending at~$S_{s}$ in the category $\rcomod{\Gamma}$ of finite-dimensional comodules.
\end{enumerate}
\end{proposition}

\revised{In the description of comodules given above, the sequence of~(3) is the commutative diagram with exact rows
\[
\begin{tikzcd}[ampersand replacement=\&, column sep=2.6em, row sep=2.6em]
0 \arrow[r] \& \Ker g_{s} \arrow[r] \arrow[d, "\beta_{N}"'] \& W \otimes DW \arrow[r, "g_{s}"] \arrow[d, equal, "\beta_{E}"] \& \Bbbk \arrow[r] \arrow[d] \& 0 \\
0 \arrow[r] \& W \otimes DW \arrow[r, equal] \& W \otimes DW \arrow[r] \& 0 \arrow[r] \& 0
\end{tikzcd}
\]
whose columns are the comodules $N$, $E$, and~$S_{s}$: the top row consists of the components at~$s$, the bottom row of $W$ tensored with the components at~$t$, and the vertical maps are $\beta_{N}$, $\beta_{E} = \mathrm{id}$, and $\beta_{S_{s}} = 0$.}

\begin{proof}
(1) Let $P$ be projective, and suppose that $x \in P_{s}$ is nonzero. Choose $f : P \to S_{s}$ with $f_{s}(x) = 1$. For each~$m$, the homomorphism $q_{m} : Z_{m} \to S_{s}$ with $(q_{m})_{s} = \mathrm{id}$ is an epimorphism, so that $f = q_{m}f'$ for some $f' : P \to Z_{m}$. Then $f'_{s}(x) = 1$, and $w_{m} \otimes 1 = \beta_{Z_{m}}f'_{s}(x) = (\mathrm{id}_{W} \otimes f'_{t})\beta_{P}(x)$, so that the $w_{m}$-component of $\beta_{P}(x)$ is nonzero. As $m$ is arbitrary, this is impossible. Hence $P_{s} = 0$. Consequently, $\Hom_{\Gamma}(P, S_{s}) \cong D(P_{s}) = 0$ for every projective~$P$, so that $S_{s}$ is not a quotient of a projective comodule, and $\Gamma$ is not right semiperfect~\cite[Theorem~3.2.3]{dnr}.

(2) As $\Hom_{\Gamma}(S_{s}, X) \cong \Ker \beta_{X}$, the sequence is exact, and its last two terms are exact functors preserving colimits. Their right adjoints at~$\Bbbk$ are $S_{s}$ and~$E$, as $D(W \otimes X_{t}) \cong \Hom_{\Bbbk}(X_{t}, DW)$. If $\psi : X_{t} \to DW$ corresponds to $f : X \to E$ and to $\lambda \in D(W \otimes X_{t})$, so that $\lambda(w \otimes y) = \psi(y)(w)$, then
\[
g_{s}f_{s}(x) = g_{s}\big((\mathrm{id}_{W} \otimes \psi)\beta_{X}(x)\big) = \lambda\big(\beta_{X}(x)\big).
\]
Thus composition with~$g$ corresponds to $D(\beta_{X})$, i.e., $d^{\sharp}_{\Bbbk} = g$, and the translate is $\Ker g = N$. As $S_{s}$ is finite-dimensional, the two formulas follow from Theorem~\ref{T:AR-copresentation} and Lemma~\ref{L:proj-trivial-epi}.

(3) Every element of~$N_{s}$ is a finite sum $n = \sum_{i} w_{i} \otimes \varphi_{i}$ with $\sum_{i} \varphi_{i}(w_{i}) = 0$. An endomorphism~$f$ of~$N$ is determined by $A := f_{t}$, as $f_{s}(n) = (\mathrm{id}_{W} \otimes A)(n) = \sum_{i} w_{i} \otimes A\varphi_{i}$, and an endomorphism~$A$ of~$DW$ arises in this way if and only if $\sum_{i} (A\varphi_{i})(w_{i}) = 0$ whenever $\sum_{i} \varphi_{i}(w_{i}) = 0$. The linear forms $(\varphi_{i})_{i} \mapsto \sum_{i} \varphi_{i}(w_{i})$ and $(\varphi_{i})_{i} \mapsto \sum_{i} (A\varphi_{i})(w_{i})$ on the space of finitely supported families in~$DW$ then have nested kernels, and the first is nonzero, so that the second is a scalar multiple~$c$ of the first: if $\ell$ and~$\ell'$ are linear forms with $\ell \neq 0$ and $\Ker \ell \subseteq \Ker \ell'$, and $\ell(u) = 1$, then $v - \ell(v)u \in \Ker \ell'$ for every~$v$, so that $\ell' = \ell'(u)\,\ell$. Taking families with a single nonzero term, we obtain $(A\varphi)(w_{i}) = c\varphi(w_{i})$ for all $\varphi$ and~$i$; as the~$w_{i}$ form a basis of~$W$, this means that $A\varphi = c\varphi$ for all~$\varphi$, i.e., $A = c$. Hence $\End_{\Gamma}(N) = \Bbbk$. In other words, the only endomorphisms~$A$ of~$DW$ for which $\mathrm{id}_{W} \otimes A$ preserves the kernel of the evaluation pairing $W \otimes DW \to \Bbbk$ are the scalar multiples of the identity.

Next, let $h : X \to S_{s}$ be a homomorphism that is not a split epimorphism. Then $h_{s}$ vanishes on $\Ker \beta_{X}$: an element $x \in \Ker \beta_{X}$ with $h_{s}(x) = 1$ would span a subcomodule isomorphic to~$S_{s}$ and provide a section of~$h$. Hence $h_{s} = \lambda\beta_{X}$ for some $\lambda \in D(W \otimes X_{t})$, and, by the computation in the proof of~(2), the homomorphism $f : X \to E$ corresponding to~$\lambda$ satisfies $gf = h$. Thus $g$ is right almost split. It is not a split epimorphism, as a section would map $1 \in \Bbbk$ into $\Ker \beta_{E} = 0$. The last paragraph of the proof of Theorem~\ref{T:AR-seq-Groth} uses only these facts and the locality of the endomorphism ring of the left end term; hence the sequence is almost split.

Finally, $N$ is not injective: otherwise $\big(\overline{B, N}\big) = 0$ for all~$B$, so that $\Ext^{1}_{\Gamma}(S_{s}, \blank) = 0$ by~(2), and $S_{s}$ would be projective, contradicting~(1). As $\End_{\Gamma}(N)$ is local, $N$ has no nonzero injective direct summands. By Remark~\ref{R:copresentation-independence}, $N$ is isomorphic to the cofree translate of~$S_{s}$ in the stable category modulo injectives, and Proposition~\ref{P:stable-iso-reduced} shows that $N$ is isomorphic to its reduced part.

(4) The space $N_{t} = DW$ is the dual of a space of countably infinite dimension and therefore has uncountable dimension\revised{: index the basis of~$W$ by the rationals, and for each real number~$r$ choose a sequence of distinct rationals converging to~$r$; any two of these sets meet in a finite set, so that, in any finite subfamily, each set contains a basis vector lying in none of the others, and the corresponding characteristic functions in~$DW$ are linearly independent}. Every $y \in N_{t}$ spans a subcomodule $(0 \to W \otimes \Bbbk y)$ isomorphic to~$S_{t}$, while no nonzero element of~$N_{s}$ spans a subcomodule isomorphic to~$S_{s}$, as $\beta_{N}$ is injective. Hence the socle of~$N$ is $(0 \to W \otimes N_{t})$, and $\Hom_{\Gamma}(S_{t}, N) \cong N_{t}$ is infinite-dimensional, so that $N$ is not quasi-finite.

(5) Suppose that $\xi : 0 \to X \overset{f}{\to} Y \to S_{s} \to 0$ is almost split in $\rcomod{\Gamma}$. Then $X_{t} \neq 0$: otherwise $Y_{t} = X_{t} = 0$, so that $\beta_{Y} = 0$, $Y$ is semisimple, and $\xi$ splits. Let $Z$ be a finite-dimensional comodule, and let $\eta \in \Ext^{1}_{\Gamma}(Z, X)$ be represented by a nonsplit sequence $0 \to X \overset{u}{\to} U \to Z \to 0$. As $u$ is not a split monomorphism, $u = vf$ for some $v : Y \to U$, and $v$ induces a homomorphism $h : S_{s} \to Z$ with $\xi = h^{*}\eta$\revised{ by~(E2)}; as $\xi \neq 0$, we have $h \neq 0$. Now take $Z = Z_{m}$. As $\Hom_{\Gamma}(S_{s}, Z_{m}) \cong \Ker \beta_{Z_{m}} = 0$, we conclude that $\Ext^{1}_{\Gamma}(Z_{m}, X) = 0$ for every~$m$. On the other hand, as $X_{s}$ is finite-dimensional, there is $j \neq m$ such that the $w_{j}$-component of~$\beta_{X}$ vanishes. Choose a nonzero $y \in X_{t}$, and let $U$ be the comodule with $U_{s} = X_{s} \oplus \Bbbk z$, $U_{t} = X_{t} \oplus \Bbbk y'$, $\beta_{U}$ extending~$\beta_{X}$, and $\beta_{U}(z) = w_{m} \otimes y' + w_{j} \otimes y$. Then $X$ is a subcomodule of~$U$ with quotient isomorphic to~$Z_{m}$, and the extension does not split: a section~$\sigma$ would satisfy $\beta_{U}\sigma_{s}(1) = w_{m} \otimes \sigma_{t}(1)$, whereas $\sigma_{s}(1) = z + x$ with $x \in X_{s}$, and the $w_{j}$-component of $\beta_{U}(z + x)$ is $y \neq 0$. Hence $\Ext^{1}_{\Gamma}(Z_{m}, X) \neq 0$, a contradiction.
\end{proof}

\begin{remark}\label{R:Kronecker}
Part~(5) of Proposition~\ref{P:Kronecker} also follows from parts (3) and~(4) by Lemma~\ref{L:fd-dichotomy}(2) below; the direct proof given above exhibits a concrete obstruction. As $\Gamma$ is not right semiperfect, neither Section~\ref{S:comod-AR} nor the existence theorem of Lin and Liu for almost split sequences ending at a given object~\cite[Theorem~2.5.1(1)]{LL}, which requires enough projectives, applies to it. The left end terms of the almost split sequences of~\cite[Corollary~4.3]{CKQ} and~\cite[Theorem~1.20]{ChS} are quasi-finitely copresented and hence quasi-finite. As the left end term of an almost split sequence is determined by its right end term up to isomorphism~\cite[\revised{Propositions~3.2 and~3.3}]{LN}, Proposition~\ref{P:Kronecker}(4) shows that the sequence of Proposition~\ref{P:Kronecker}(3) lies outside the scope of these results. By Lemma~\ref{L:AR-end-terms}(2), the comodule~$N$ is nevertheless pure-injective. Part~(5) illustrates Simson's observation that almost split sequences need not exist in the category of finite-dimensional comodules~\cite[\revised{Theorem~8.20}]{S}, and it shows the mechanism behind it: the left end term exists, but only in the category of all comodules, and it has uncountable dimension. If $W$ is replaced by a space of finite dimension~$n$, the same computation yields the almost split sequence ending at the simple injective representation of the Kronecker quiver with $n$ arrows; its left end term has dimension vector $(n^{2} - 1, n)$, for instance $(3, 2)$ if $n = 2$.
\end{remark}

For comparison, we treat cyclic quivers, where the answer is classical; the computation shows how directly the translate is obtained from a copresentation.

\begin{example}\label{E:cyclic}
Let $n \geq 1$, and let $\Gamma_{n}$ be the coalgebra with basis $p_{i, \ell}$, $i \in \mathbb{Z}/n$, $\ell \geq 0$, comultiplication $\Delta(p_{i, \ell}) = \sum_{a + b = \ell} p_{i + a, b} \otimes p_{i, a}$, and counit $\varepsilon(p_{i, \ell}) = \delta_{\ell 0}$; it is the path coalgebra of the cyclic quiver with vertices $\mathbb{Z}/n$ and arrows $i \to i + 1$, the element $p_{i, \ell}$ being the path of length~$\ell$ starting at~$i$, and $\Gamma_{1}$ is the divided power coalgebra of Example~\ref{E:divided-power}. Comparing coefficients in the coassociativity condition, as above, shows that a right $\Gamma_{n}$-comodule amounts to a $\mathbb{Z}/n$-graded vector space $M = \bigoplus_{i} M_{i}$ together with a locally nilpotent linear map $\alpha : M \to M$ of degree~$1$, homomorphisms being the graded maps commuting with~$\alpha$.

For $j \in \mathbb{Z}/n$, let $E(j)$ be the comodule with basis $e_{0}, e_{1}, \ldots$, where $e_{m}$ has degree $j - m$, $\alpha(e_{0}) = 0$, and $\alpha(e_{m}) = e_{m - 1}$ for $m \geq 1$. For every comodule~$X$, the map $\Hom_{\Gamma_{n}}\big(X, E(j)\big) \to D(X_{j})$ sending~$f$ to the composite of $f|_{X_{j}}$ with the coefficient of~$e_{0}$ is bijective; its inverse sends~$\varphi$ to the homomorphism mapping $x \in X_{j - m}$, where $0 \leq m < n$, to $\sum_{k \geq 0} \varphi(\alpha^{m + kn}x)\,e_{m + kn}$, a finite sum, as $\alpha$ is locally nilpotent. Hence $E(j)$ is injective; it is an injective envelope of the simple comodule~$S_{j}$. For $\ell \geq 1$, let $M(i, \ell)$ be the uniserial comodule with basis $u_{0}, \ldots, u_{\ell - 1}$, where $u_{m}$ has degree $i + m$, $\alpha(u_{m}) = u_{m + 1}$ for $m < \ell - 1$, and $\alpha(u_{\ell - 1}) = 0$; its top is~$S_{i}$, and its length is~$\ell$.

The comodule category has no nonzero projective objects. Indeed, let $P$ be projective, and let $x \in P_{i}$ be nonzero. Choose $f : P \to E(i)$ such that the coefficient of~$e_{0}$ in $f(x)$ is~$1$. For $\ell \geq 1$, the homomorphism $\pi_{\ell} : E(i + \ell) \to E(i)$, $e_{m} \mapsto e_{m - \ell}$ for $m \geq \ell$ and $e_{m} \mapsto 0$ for $m < \ell$, is an epimorphism, so that $f = \pi_{\ell}f'$ for some $f' : P \to E(i + \ell)$. Then the coefficient of~$e_{\ell}$ in $f'(x)$ is~$1$, so that $f'(\alpha^{\ell}x) = \alpha^{\ell}f'(x) \neq 0$ and $\alpha^{\ell}x \neq 0$. As $\ell$ is arbitrary, this contradicts the local nilpotency of~$\alpha$. In particular, $\Gamma_{n}$ is not right semiperfect.

As $\Hom_{\Gamma_{n}}\big(M(i, \ell), X\big) \cong \{x \in X_{i} : \alpha^{\ell}x = 0\}$, the image of~$u_{0}$ determining a homomorphism, there is a copresentation
\[
0 \lra \Hom_{\Gamma_{n}}\big(M(i, \ell), \blank\big) \lra (\blank)_{i} \overset{\alpha^{\ell}}{\lra} (\blank)_{i + \ell}
\]
as in Theorem~\ref{T:AR-copresentation}. By the above, the right adjoints of its last two terms at~$\Bbbk$ are $E(i)$ and $E(i + \ell)$. If $f : X \to E(i + \ell)$ corresponds to $\varphi \in D(X_{i + \ell})$, then, for $x \in X_{i}$, the coefficient of~$e_{0}$ in $\pi_{\ell}f(x)$ is the coefficient of~$e_{\ell}$ in $f(x)$, which is $\varphi(\alpha^{\ell}x)$. Thus composition with~$\pi_{\ell}$ corresponds to $D(\alpha^{\ell})$, i.e., $d^{\sharp}_{\Bbbk} = \pi_{\ell}$, and the translate is
\[
\Ker \pi_{\ell} = \langle e_{0}, \ldots, e_{\ell - 1} \rangle \subseteq E(i + \ell), \quad\text{which is isomorphic to } M(i + 1, \ell),
\]
via $u_{m} \mapsto e_{\ell - 1 - m}$. This comodule is finite-dimensional, while nonzero injective comodules, being direct sums of comodules~$E(j)$, are infinite-dimensional; hence it has no nonzero injective direct summands. As $M(i, \ell)$ is uniserial, its endomorphism ring is local, and $M(i, \ell)$ is not projective. Theorem~\ref{T:AR-seq-copres} therefore yields an almost split sequence
\[
0 \lra M(i + 1, \ell) \lra F \lra M(i, \ell) \lra 0
\]
in $\rComod{\Gamma_{n}}$. As its terms are finite-dimensional, it is also almost split in the category of finite-dimensional comodules, and it is the familiar sequence with $F \cong M(i, \ell + 1) \oplus M(i + 1, \ell - 1)$, where $M(i + 1, 0) = 0$. Thus the translate rotates the tube of rank~$n$ formed by the comodules $M(i, \ell)$, and for $n = 1$ we recover $\tau M \cong M$ from Example~\ref{E:divided-power}. In contrast with Proposition~\ref{P:Kronecker}, almost split sequences exist here in the category of finite-dimensional comodules, although $\Gamma_{n}$ is not right semiperfect either.
\end{example}

The phenomenon of Proposition~\ref{P:Kronecker} is not specific to path coalgebras. Our last example is cocommutative and comes from commutative algebra.

\begin{example}\label{E:two-variables}
Let $\Gamma_{1}$ be the divided power coalgebra of Example~\ref{E:divided-power}, and let $\Gamma := \Gamma_{1} \otimes \Gamma_{1}$, with basis $c_{a, b} := c_{a} \otimes c_{b}$, comultiplication $\Delta(c_{m, n}) = \sum c_{a, b} \otimes c_{m - a, n - b}$, the sum over $0 \leq a \leq m$ and $0 \leq b \leq n$, and counit $\varepsilon(c_{a, b}) = \delta_{a 0}\delta_{b 0}$; if $\operatorname{char} \Bbbk = 0$, it is the coordinate coalgebra of the additive group~$\mathbb{G}_{a}^{2}$, as well as the coalgebra $\Bbbk[\partial_{1}, \partial_{2}]$ of differential operators with constant coefficients in two variables, with comultiplication given by the Leibniz rule. In any characteristic, it is the homology coalgebra $H_{*}(\mathbb{CP}^{\infty} \times \mathbb{CP}^{\infty}; \Bbbk)$, with the grading forgotten. Writing the coaction of a right comodule as $m \mapsto \sum_{a, b} \varphi_{a, b}(m) \otimes c_{a, b}$, the coassociativity condition becomes $\varphi_{a, b}\varphi_{a', b'} = \varphi_{a + a', b + b'}$, and the counit condition $\varphi_{0, 0} = \mathrm{id}$. Thus a right $\Gamma$-comodule amounts to a vector space~$M$ with two commuting endomorphisms $t_{1} := \varphi_{1, 0}$ and $t_{2} := \varphi_{0, 1}$ such that every element is annihilated by all monomials of sufficiently high degree, i.e., to a module over $\Bbbk[t_{1}, t_{2}]$ on which $\mathfrak{m} := (t_{1}, t_{2})$ acts locally nilpotently; homomorphisms are the linear maps commuting with $t_{1}$ and~$t_{2}$. The only simple comodule is $\Bbbk$, with $t_{1} = t_{2} = 0$.

Let $E$ be the comodule with basis $c_{a, b}$, $a, b \geq 0$, on which $t_{1}c_{a, b} = c_{a - 1, b}$ and $t_{2}c_{a, b} = c_{a, b - 1}$, where $c_{a, b} = 0$ if $a < 0$ or $b < 0$; it is~$\Gamma$, viewed as a right comodule, i.e., Macaulay's inverse system. For every comodule~$X$, the map $\Hom_{\Gamma}(X, E) \to D(X)$ sending~$f$ to the composite of~$f$ with the coefficient of~$c_{0, 0}$ is bijective, with inverse $\varphi \mapsto \big(x \mapsto \sum_{a, b} \varphi(t_{1}^{a}t_{2}^{b}x)\,c_{a, b}\big)$. Hence $E$ is injective; it is an injective envelope of~$\Bbbk$, with socle $\Bbbk c_{0, 0}$, and every injective comodule is a direct sum of copies of~$E$. As in Example~\ref{E:cyclic}, using the epimorphisms $t_{1}^{\ell} : E \to E$, one sees that the comodule category has no nonzero projective objects; in particular, $\Gamma$ is not right semiperfect, and $\Bbbk$ is not projective.

As $\Hom_{\Gamma}(\Bbbk, X)$ is the socle of~$X$, there is a copresentation
\[
0 \lra \Hom_{\Gamma}(\Bbbk, \blank) \lra (\blank) \overset{d}{\lra} (\blank)^{2}, \qquad d_{X}(x) = (t_{1}x, t_{2}x),
\]
as in Theorem~\ref{T:AR-copresentation}, and the right adjoints of its last two terms at~$\Bbbk$ are $E$ and~$E^{2}$. If $f = (f_{1}, f_{2}) : X \to E^{2}$ corresponds to $(\varphi_{1}, \varphi_{2}) \in D(X)^{2}$, then the coefficient of~$c_{0, 0}$ in $t_{1}f_{1}(x) + t_{2}f_{2}(x) = f_{1}(t_{1}x) + f_{2}(t_{2}x)$ is $\varphi_{1}(t_{1}x) + \varphi_{2}(t_{2}x)$. Thus $d^{\sharp}_{\Bbbk} : E^{2} \to E$ is given by $(a, b) \mapsto t_{1}a + t_{2}b$; it is surjective, as $t_{1}$ is. Its kernel~$N$ is the image of
\[
\iota : E \lra E^{2}, \qquad c \longmapsto (t_{2}c, -t_{1}c),
\]
whose kernel is $\soc  E = \Bbbk c_{0, 0}$. Indeed, $\iota(E) \subseteq N$, and if $a = \sum \alpha_{m, n}c_{m, n}$ and $b = \sum \beta_{m, n}c_{m, n}$ satisfy $t_{1}a + t_{2}b = 0$, i.e., $\alpha_{p + 1, q} + \beta_{p, q + 1} = 0$ for all $p, q \geq 0$, then $c = \sum \gamma_{m, n}c_{m, n}$ with $\gamma_{p, q + 1} = \alpha_{p, q}$, $\gamma_{p + 1, 0} = -\beta_{p, 0}$, and $\gamma_{0, 0} = 0$ satisfies $\iota(c) = (a, b)$. Thus
\[
0 \lra \Bbbk \lra E \overset{\iota}{\lra} E^{2} \overset{d^{\sharp}_{\Bbbk}}{\lra} E \lra 0
\]
is exact; it is the minimal injective resolution of~$\Bbbk$, a dual Koszul complex, and the translate $N \cong E/\soc  E$ is the first cosyzygy of~$\Bbbk$. It is infinite-dimensional, of countable dimension. It has no nonzero injective subcomodules, and in particular no nonzero injective direct summands. Indeed, a homomorphism $E \to N \subseteq E^{2}$ is a pair $(a, b)$ of endomorphisms of~$E$ commuting with $t_{1}$ and~$t_{2}$ such that $t_{1}a + t_{2}b = 0$; evaluating this relation at $c_{1, 0}$ and at~$c_{0, 1}$ gives $a(c_{0, 0}) = 0$ and $b(c_{0, 0}) = 0$, so that no such homomorphism is a monomorphism. As every nonzero injective comodule contains a copy of~$E$, the claim follows. By Theorem~\ref{T:AR-seq-copres}, applied to~$\Bbbk$, whose endomorphism ring is~$\Bbbk$, the ring $\End_{\Gamma}(N)$ is local, and there is an almost split sequence ending at~$\Bbbk$ with left end term~$N$. As $\Ext^{1}_{\Gamma}(\Bbbk, N) \simeq D\big(\underline{\Bbbk, \Bbbk}\big) \cong \Bbbk$ by Theorem~\ref{T:AR-copresentation}(2) and Lemma~\ref{L:proj-trivial-epi}, all nonsplit extensions of~$\Bbbk$ by~$N$ yield isomorphic almost split sequences. One such extension is the pullback of $0 \to N \to E^{2} \to E \to 0$ along the inclusion of $\soc  E$; it does not split, as $t_{1}$ and~$t_{2}$ annihilate the socle of~$E^{2}$. Hence the almost split sequence is
\[
0 \lra N \lra F \lra \Bbbk \lra 0, \qquad F = \{(a, b) \in E^{2} : t_{1}a + t_{2}b \in \Bbbk c_{0, 0}\},
\]
the map $F \to \Bbbk$ sending $(a, b)$ to the coefficient of $c_{0, 0}$ in $t_{1}a + t_{2}b$.

As $N$ is infinite-dimensional, there is no almost split sequence ending at~$\Bbbk$ in the category of finite-dimensional comodules, by Lemma~\ref{L:fd-dichotomy} below.

For one variable, the same computation gives $\tau\Bbbk = \Bbbk$, as in Example~\ref{E:divided-power}; with two variables, the translate of the simple comodule is the infinite-dimensional first cosyzygy, and finite-dimensional comodules no longer have an almost split sequence ending at~$\Bbbk$.
\end{example}

We conclude with two general results suggested by these examples.

\begin{lemma}\label{L:fd-dichotomy}
Let $\Gamma$ be a coalgebra, let $M$ be a finite-dimensional comodule that is indecomposable and not projective, and let $\xi : 0 \to N \to F \to M \to 0$ be the almost split sequence in $\rComod{\Gamma}$ of Corollary~\ref{C:AR-cofree}.
\begin{enumerate}
\item[\textup{(1)}] If $N$ is finite-dimensional, then $\xi$ is an almost split sequence in $\rcomod{\Gamma}$.
\item[\textup{(2)}] If $N$ is infinite-dimensional, then there is no almost split sequence ending at~$M$ in $\rcomod{\Gamma}$.
\end{enumerate}
\end{lemma}

\begin{proof}
(1) The comodule~$F$ is finite-dimensional, and the defining properties of an almost split sequence are inherited by the full subcategory $\rcomod{\Gamma}$. (2) Suppose that $\xi' : 0 \to X \overset{f}{\to} Y \overset{g'}{\to} M \to 0$ is almost split in $\rcomod{\Gamma}$. As $g'$ is not a split epimorphism, it \revised{lifts against} the right almost split map $F \to M$, which yields a homomorphism $u : X \to N$ with $\xi = u_{*}\xi'$. Let $L$ be a finite-dimensional subcomodule of~$N$ containing $u(X)$. The corestriction $u_{L} : X \to L$ of~$u$ is a split monomorphism: otherwise $u_{L} = vf$ for some $v : Y \to L$, as $f$ is left almost split in $\rcomod{\Gamma}$, and then $\xi = u_{*}\xi'$ would be a pushout of $f_{*}\xi' = 0$, a contradiction. Fix bases of $N$ and~$X$. The conditions that a linear map $r : N \to X$ be a homomorphism and satisfy $ru = 1_{X}$ form a system of linear equations in the coordinates of the values of~$r$ on the basis vectors of~$N$, each equation involving finitely many unknowns. Every finite subsystem involves finitely many basis vectors, which lie in a finite-dimensional subcomodule~$L$ containing $u(X)$, and any linear extension to~$N$ of a retraction of~$u_{L}$ solves it, as $\rho_{N}(L) \subseteq L \otimes \Gamma$. A system of linear equations over a field all of whose finite subsystems are solvable is solvable: its right-hand sides define a linear form on the span of its rows, which are finitely supported vectors in the free vector space on the unknowns, and any extension of this form to that space gives a solution. Hence $u$ has a retraction. As $\End_{\Gamma}(N)$ is local by Corollary~\ref{C:AR-cofree} and $X \neq 0$, it follows that $u$ is an isomorphism, which is impossible, as $N$ is infinite-dimensional. Alternatively, once each~$u_{L}$ is known to split, one can argue that $u$, being a filtered colimit of the split monomorphisms~$u_{L}$, is a pure monomorphism, and that $X$, being finite-dimensional and hence quasi-finite, is pure-injective by Remark~\ref{R:Sigma-pure}, so that $u$ splits. For almost split sequences in the category of finitely presented modules over a locally semiprimary algebra, a corresponding criterion is due to Lin and Liu~\cite[Theorem~4.7.4]{LL}.
\end{proof}

The second result computes the translate of the trivial comodule over an arbitrary connected coalgebra. Recall that a coalgebra~$C$ is connected if its coradical is one-dimensional, spanned by a grouplike element, which we denote by~$1$; an element $p \in C$ is primitive if $\Delta(p) = p \otimes 1 + 1 \otimes p$. The divided power coalgebras of Examples~\ref{E:divided-power} and~\ref{E:two-variables} are connected, and connected coalgebras arise in many fields, with gradings that we forget: in the theory of algebraic groups, as coordinate coalgebras of unipotent groups; in algebraic topology, as homology coalgebras of connected spaces and as the dual Steenrod algebra; in analysis, as coalgebras of differential operators with constant coefficients, in characteristic~$0$; in control theory, as the coalgebras underlying the shuffle Hopf algebra of Chen--Fliess series and the Fa\`{a} di Bruno Hopf algebra; in quantum field theory, as the coalgebra underlying the Connes--Kreimer Hopf algebra of renormalization; in number theory, as the coalgebra underlying the motivic Hopf algebra of multiple zeta values; and in combinatorics, as the coalgebras underlying the Hopf algebras of symmetric and quasisymmetric functions. The following result applies to all of them.

\begin{proposition}\label{P:connected}
Let $C$ be a connected coalgebra with space of primitive elements~$P$. Then $C_{1} = \Bbbk 1 \oplus P$. Choose a complement~$Q$ of~$C_{1}$ in~$C$, so that $C = \Bbbk 1 \oplus P \oplus Q$, and let $\pi : C \to P$ be the projection vanishing on $\Bbbk 1 \oplus Q$.
\begin{enumerate}
\item[\textup{(1)}] For every right comodule~$X$, the socle of~$X$ is the kernel of $\delta_{X} := (\mathrm{id}_{X} \otimes \pi)\rho_{X} : X \to X \otimes P$. Hence
\[
0 \lra \Hom_{C}(\Bbbk, \blank) \lra (\blank) \overset{\delta}{\lra} (\blank) \otimes P
\]
is a copresentation as in Theorem~\ref{T:AR-copresentation}.
\item[\textup{(2)}] The corresponding translate of~$\Bbbk$ is the kernel~$N_{C}$ of the homomorphism of right comodules
\[
d : DP \otimes C \lra C, \qquad \varphi \otimes c \longmapsto \sum \varphi\big(\pi(c_{1})\big)\,c_{2},
\]
where $DP \otimes C$ is the cofree comodule on~$DP$.
\item[\textup{(3)}] If $P \neq 0$, then $\Bbbk$ is not projective, and there is an almost split sequence ending at~$\Bbbk$ in $\rComod{C}$ whose left end term is the reduced part of~$N_{C}$. Moreover, an almost split sequence ending at~$\Bbbk$ exists in $\rcomod{C}$ if and only if this reduced part is finite-dimensional.
\item[\textup{(4)}] \revised{The comodule $N_{C}$ has no nonzero injective direct summands, so that it is its own reduced part. Consequently, if $P \neq 0$, an almost split sequence ending at~$\Bbbk$ exists in $\rcomod{C}$ if and only if $C$ is finite-dimensional or $\dim_{\Bbbk} P = 1$.}
\end{enumerate}
\end{proposition}

\begin{proof}
As $C_{0} = \Bbbk 1$, an element $x \in C_{1}$ satisfies $\Delta(x) = a \otimes 1 + 1 \otimes b$ for some $a, b \in C$. Applying $\varepsilon \otimes \mathrm{id}$ and $\mathrm{id} \otimes \varepsilon$, we obtain $x = \varepsilon(a)1 + b = a + \varepsilon(b)1$, hence $\Delta(x) = x \otimes 1 + 1 \otimes x - \big(\varepsilon(a) + \varepsilon(b)\big)1 \otimes 1$, and applying $\varepsilon \otimes \varepsilon$ gives $\varepsilon(a) + \varepsilon(b) = \varepsilon(x)$. Thus $x - \varepsilon(x)1$ is primitive, and $C_{1} = \Bbbk 1 \oplus P$, as primitive elements lie in~$C_{1}$ and are annihilated by~$\varepsilon$.

(1) Homomorphisms $\Bbbk \to X$ correspond to the elements $x$ with $\rho_{X}(x) = x \otimes 1$, which form the socle of~$X$; for such~$x$, we have $\delta_{X}(x) = x \otimes \pi(1) = 0$. Conversely, let $(p_{i})_{i}$ be a basis of~$P$, and let $f_{i} \in C^{*}$ be the linear forms with $f_{i}(p_{j}) = \delta_{ij}$ that vanish on $\Bbbk 1 \oplus Q$. Letting $C^{*}$ act on~$X$ by $fx := \sum x_{0}f(x_{1})$, we have $\delta_{X}(x) = \sum_{i} f_{i}x \otimes p_{i}$, and $x$ lies in the socle if and only if $\mathfrak{m}x = 0$, where $\mathfrak{m} := \{f \in C^{*} : f(1) = 0\}$. The annihilator of~$x$ is a left ideal of~$C^{*}$ that is closed in the finite topology, as $fx$ depends only on the restriction of~$f$ to a finite-dimensional subspace of~$C$. Let $L$ be the closed left ideal generated by the~$f_{i}$, and let $V \subseteq C$ be the subspace annihilated by~$L$, so that $L = V^{\perp}$. As $L$ is a left ideal, $\Delta(V) \subseteq C \otimes V$, i.e., $V$ is a subcomodule of the left comodule~$C$; and $\Bbbk 1 \subseteq V \subseteq \Bbbk 1 \oplus Q$: the first inclusion holds as $L \subseteq \mathfrak{m}$, and the second as $V$ is annihilated by the~$f_{i}$, whose common kernel is $\Bbbk 1 \oplus Q$. The coradical filtration of~$C$ induces the socle filtration of~$V$: the subspaces $C_{0}$ and~$C_{1}$ are the first two terms of the socle series of the left comodule~$C$~\cite{dnr}, and the socle series of a subcomodule is obtained by intersecting with that of~$C$. Hence $V \neq \Bbbk 1$ would imply $V \cap C_{1} \neq V \cap C_{0} = \Bbbk 1$; but $V \cap C_{1} \subseteq (\Bbbk 1 \oplus Q) \cap C_{1} = \Bbbk 1$. Hence $V = \Bbbk 1$ and $L = \mathfrak{m}$. Thus, if $\delta_{X}(x) = 0$, i.e., $f_{i}x = 0$ for all~$i$, then $\mathfrak{m}x = 0$, and $x$ lies in the socle. The functors $(\blank)$ and $(\blank) \otimes P$ are exact and preserve colimits.

(2) A homomorphism $f$ from~$X$ to a cofree comodule $V \otimes C$ corresponds to $(\mathrm{id}_{V} \otimes \varepsilon)f$, with inverse $\psi \mapsto (\psi \otimes \mathrm{id}_{C})\rho_{X}$. As $D(X \otimes P) \cong \Hom_{\Bbbk}(X, DP)$, the right adjoints of $(\blank)$ and $(\blank) \otimes P$ at~$\Bbbk$ are $C$ and $DP \otimes C$. The map~$d$ is a homomorphism, as $\Delta d = (d \otimes \mathrm{id}_{C})(\mathrm{id}_{DP} \otimes \Delta)$. If $\psi : X \to DP$ corresponds to $f : X \to DP \otimes C$ and to $\lambda \in D(X \otimes P)$, so that $\lambda(x \otimes p) = \psi(x)(p)$, then
\[
\varepsilon\big(df(x)\big) = \sum \psi(x_{0})\big(\pi(x_{1})\big) = \lambda\big(\delta_{X}(x)\big).
\]
Thus composition with~$d$ corresponds to $D(\delta_{X})$, i.e., $d^{\sharp}_{\Bbbk} = d$, and the translate is $N_{C}$.

(3) If $0 \neq p \in P$, then $\Bbbk 1 \oplus \Bbbk p$ is a subcomodule of~$C$ that is a nonsplit extension of~$\Bbbk$ by~$\Bbbk$, as $p$ does not lie in the socle; hence $\Bbbk$ is not projective. As $\End_{C}(\Bbbk) = \Bbbk$, Theorem~\ref{T:AR-seq-copres} yields the almost split sequence, and the last assertion follows from Lemma~\ref{L:fd-dichotomy}.

\revised{(4) Let $f : C \to N_{C} \subseteq DP \otimes C$ be a homomorphism of right comodules. By the adjunction for the cofree comodule, $f(c) = \sum \psi(c_{1}) \otimes c_{2}$ for a linear map $\psi : C \to DP$. In particular, $f(1) = \psi(1) \otimes 1$, and $f(p) = \psi(p) \otimes 1 + \psi(1) \otimes p$ for $p \in P$. As $\pi(1) = 0$ and $\pi(p) = p$, we get $0 = df(p) = \psi(1)(p)\,1$ for all $p \in P$, so that $\psi(1) = 0$ and $f(1) = 0$. Thus no homomorphism $C \to N_{C}$ is a monomorphism. As $C$ is connected, it is the injective envelope of its simple socle~$\Bbbk$, and every nonzero injective comodule contains a copy of~$C$; hence $N_{C}$ has no nonzero injective subcomodules. By~(3), it remains to decide when $N_{C}$ is finite-dimensional. If $C$ is finite-dimensional, so is $N_{C} \subseteq DP \otimes C$. If $\dim_{\Bbbk} P = 1$, identify $DP \otimes C$ with~$C$ by means of a basis~$\varphi$ of~$DP$; then $d$ becomes $c \mapsto \sum \varphi(\pi(c_{1}))\,c_{2}$, whose kernel is, by~(1) applied to the opposite coalgebra, the socle of~$C$ as a left comodule, namely $\Bbbk 1$, so that $N_{C} \cong \Bbbk$. Finally, let $C$ be infinite-dimensional with $\dim_{\Bbbk} P \geq 2$, and let $U \subseteq DP$ be a two-dimensional subspace. For every finite-dimensional subcoalgebra $F \subseteq C$, we have $d(U \otimes F) \subseteq F$, so that $\dim\big(N_{C} \cap (U \otimes F)\big) \geq \dim F$. As $C$ is the union of its finite-dimensional subcoalgebras, these have unbounded dimensions, and $N_{C}$ is infinite-dimensional.}
\end{proof}

\begin{remark}\label{R:connected}
For the divided power coalgebra, $P = \Bbbk c_{1}$, and $d(\varphi \otimes c_{n}) = \varphi(c_{1})c_{n - 1}$, so that $N_{C} = DP \otimes \Bbbk c_{0} \cong \Bbbk$, as in Example~\ref{E:divided-power}. For $\Gamma_{1} \otimes \Gamma_{1}$, the map~$d$ is the map $(a, b) \mapsto t_{1}a + t_{2}b$ of Example~\ref{E:two-variables}, which invokes Lemma~\ref{L:fd-dichotomy}(2). For the tensor coalgebra $T^{c}(V)$ with deconcatenation, which is the path coalgebra of the quiver with one vertex and $\dim V$ loops and the coalgebra underlying the shuffle Hopf algebra of Chen--Fliess series, \revised{with the graded complement $Q = \bigoplus_{n \geq 2} V^{\otimes n}$ in Proposition~\ref{P:connected},} one finds $d(\varphi \otimes vw) = \varphi(v)w$ for \revised{$\varphi \in DV$,} $v \in V$\revised{,} and words~$w$. \revised{If $\dim V \geq 2$, choose $0 \neq v \in V$ and $0 \neq \varphi \in DV$ with $\varphi(v) = 0$; then the elements $\varphi \otimes v^{\otimes n}$ with $n \geq 1$ lie in~$N_{C}$ and are linearly independent, so that $N_{C}$ is infinite-dimensional.} \revised{By Proposition~\ref{P:connected}(4), $N_{C}$ is its own reduced part, so that, for $\dim V \geq 2$, including infinite $\dim V$, there is no almost split sequence ending at~$\Bbbk$ in $\rcomod{T^{c}(V)}$. Extending Proposition~\ref{P:connected} to pointed coalgebras by means of skew-primitive elements is left for future work.}
\end{remark}

\section{Bicomodules}\label{S:bicomodules}

In this section, we apply Sections~\ref{S:cov-left} and~\ref{S:cov-right} to the cohom functors of bicomodules~\cite{T}. This yields, in particular, a comodule application of Section~\ref{S:cov-right}, in which the quot-stabilization of the cotensor product plays the role of~$\underline{G}$.

Throughout this section, $\Gamma$ and~$\Xi$ are coalgebras over~$\Bbbk$, and $X$ is a $(\Gamma, \Xi)$-bicomodule, i.e., a left $\Gamma$-comodule and a right $\Xi$-comodule whose coactions commute. For a right $\Gamma$-comodule~$C$, the cotensor product $C \Box_{\Gamma} X$ is a right $\Xi$-comodule via the right coaction of~$X$, and $\blank \Box_{\Gamma} X : \rComod{\Gamma} \to \rComod{\Xi}$ is a left-exact functor. By a theorem of Takeuchi~\cite[Proposition~1.10]{T}, the functor $\blank \Box_{\Gamma} X$ has a left adjoint if and only if $X$ is quasi-finite as a right $\Xi$-comodule. We assume this throughout. The left adjoint is
\[
h_{\Xi}(X, \blank) : \rComod{\Xi} \lra \rComod{\Gamma},
\]
the cohom functor, so that $\Hom_{\Gamma}\big(h_{\Xi}(X, Y), C\big) \cong \Hom_{\Xi}(Y, C \Box_{\Gamma} X)$, naturally in $Y \in \rComod{\Xi}$ and $C \in \rComod{\Gamma}$. For $\Gamma = \Bbbk$, this is the adjunction of Remark~\ref{R:cohom-viewpoint}, up to the symmetry of the tensor product. In general, let $U : \rComod{\Gamma} \to \Vect$ be the forgetful functor. It is left adjoint to $V \mapsto V \otimes \Gamma$ (Section~\ref{S:comodules}), and $(V \otimes \Gamma) \Box_{\Gamma} X \cong V \otimes X$. Hence $U \circ h_{\Xi}(X, \blank)$ is left adjoint to $V \mapsto V \otimes X$, so that $U \circ h_{\Xi}(X, \blank)$ is isomorphic to the cohom functor of~$X$ regarded as a right $\Xi$-comodule.

\begin{proposition}\label{P:bicomod-sub}
For every right $\Xi$-comodule~$B$, there is a natural transformation
\[
\rho_{B} : \big(\overline{B, \blank \Box_{\Gamma} X}\big) \lra \Hom_{\Gamma}\big(\overline{h_{\Xi}(X, \blank)}(B), \blank\big)
\]
of functors $\rComod{\Gamma} \to \Vect$ that evaluates to an isomorphism on every injective right $\Gamma$-comodule and is the canonical natural transformation to the zeroth right-derived functor of $\big(\overline{B, \blank \Box_{\Gamma} X}\big)$. Moreover, $U\big(\overline{h_{\Xi}(X, \blank)}(B)\big)$ is the value at~$B$ of the sub-stabilization of the cohom functor of~$X$ regarded as a right $\Xi$-comodule. In particular, if $X$ is quasi-finitely copresented as a right $\Xi$-comodule and $\Tr X$ is finite-dimensional, then
\[
U\big(\overline{h_{\Xi}(X, \blank)}(B)\big) \cong \Ext^{1}_{\Xi}(D\Tr X, B).
\]
\end{proposition}

\begin{proof}
The categories $\rComod{\Xi}$ and $\rComod{\Gamma}$ have enough injectives (Section~\ref{S:comodules}), so the first assertion is Theorem~\ref{T:rho}, applied to the adjunction $h_{\Xi}(X, \blank) \dashv \blank \Box_{\Gamma} X$ and $\mathcal{F} = \Ext^{1}_{\Xi}(\blank, \blank)$. As $U$ is exact, \eqref{D:comp-inj-stab} shows that $U$ commutes with sub-stabilizations, and the second assertion follows, as $U \circ h_{\Xi}(X, \blank)$ is isomorphic to the cohom functor of~$X$ regarded as a right $\Xi$-comodule. The last assertion is then Proposition~\ref{P:cohom-sub-stab}, applied to the coalgebra~$\Xi$.
\end{proof}

\begin{remark}\label{R:bicomod-sub}
For a vector space~$V$, the right $\Gamma$-comodule $V \otimes \Gamma$ is injective, $(V \otimes \Gamma) \Box_{\Gamma} X \cong V \otimes X$, and $\Hom_{\Gamma}(Z, V \otimes \Gamma) \cong \Hom_{\Bbbk}(UZ, V)$ for every right $\Gamma$-comodule~$Z$. Thus, evaluating~$\rho_{B}$ at $V \otimes \Gamma$, we recover the isomorphisms of Theorem~\ref{T:AR-general-first}, with $\Xi$ in place of~$\Gamma$ and $X$ in place of~$N$. As every injective right $\Gamma$-comodule is a direct summand of a comodule of the form $V \otimes \Gamma$, Proposition~\ref{P:bicomod-sub} adds to Theorem~\ref{T:AR-general-first} the $\Gamma$-comodule structure of $\overline{h_{\Xi}(X, \blank)}(B)$ and the description of $\rho_{B}$ on non-injective comodules.
\end{remark}

We now turn to the right adjoint $\blank \Box_{\Gamma} X$. Assume that $\Gamma$ is right semiperfect, so that $\rComod{\Gamma}$ has enough projectives~\cite[Theorem~3.2.3]{dnr}. For a right $\Gamma$-comodule~$C$, choose an epimorphism $\sigma : P \to C$ with $P$ projective, and put
\[
C \,\underline{\Box}_{\Gamma}\, X := \Cok\big(\sigma \Box_{\Gamma} X : P \Box_{\Gamma} X \lra C \Box_{\Gamma} X\big).
\]
By~\eqref{D:comp-proj-stab}, this is the value at~$C$ of the quot-stabilization of the functor $\blank \Box_{\Gamma} X$. In particular, it does not depend, up to canonical isomorphism, on the choice of~$\sigma$, and it is a right $\Xi$-comodule, functorial in~$C$.

\begin{proposition}\label{P:bicomod-quot}
Let $\Gamma$ be right semiperfect. For every right $\Gamma$-comodule~$C$, there is a natural transformation
\[
\rho_{C} : \big(\underline{h_{\Xi}(X, \blank), C}\big) \lra \Hom_{\Xi}(\blank, C \,\underline{\Box}_{\Gamma}\, X)
\]
of contravariant functors $\rComod{\Xi} \to \Vect$ that evaluates to an isomorphism on every projective right $\Xi$-comodule. The functor $\big(\underline{h_{\Xi}(X, \blank), C}\big)$ is finitely presented, and its defect~$v$ is $C \,\underline{\Box}_{\Gamma}\, X$. If $\Xi$ is right semiperfect as well, then $\rho_{C}$ is the canonical natural transformation to the zeroth right-derived functor; in that case,
\[
R^{0}\big(\underline{h_{\Xi}(X, \blank), C}\big) \simeq \Hom_{\Xi}(\blank, C \,\underline{\Box}_{\Gamma}\, X),
\]
and $\Ker \rho_{C}$ is the sub-stabilization of $\big(\underline{h_{\Xi}(X, \blank), C}\big)$.
\end{proposition}

\begin{proof}
This is Theorem~\ref{T:lambda} and Remark~\ref{R:defect-v}, applied to the adjunction $h_{\Xi}(X, \blank) \dashv \blank \Box_{\Gamma} X$ and $\mathcal{F} = \Ext^{1}_{\Gamma}(\blank, \blank)$; the category $\rComod{\Xi}$ has enough projectives if $\Xi$ is right semiperfect~\cite[Theorem~3.2.3]{dnr}.
\end{proof}

\begin{remark}\label{R:bicomod-quot}
The quot-stabilization of the cotensor product generalizes the stable Hom modulo projectives. If $X$ is finite-dimensional as a left $\Gamma$-comodule, then Lemma~\ref{L:cohom}(4), applied to the finite-dimensional right comodule $DX$, gives $C \Box_{\Gamma} X \cong \Hom_{\Gamma}(DX, C)$, naturally in~$C$. As every homomorphism from a projective comodule to~$C$ \revised{lifts against}~$\sigma$, it follows that $C \,\underline{\Box}_{\Gamma}\, X \cong \big(\underline{DX, C}\big)$ as vector spaces, and Proposition~\ref{P:bicomod-quot} relates $\big(\underline{h_{\Xi}(X, \blank), C}\big)$ to $\Hom_{\Xi}\big(\blank, (\underline{DX, C})\big)$, where $(\underline{DX, C})$ carries the right $\Xi$-comodule structure induced by that of~$X$. For $\Xi = \Bbbk$, every object of $\rComod{\Xi} = \Vect$ is projective, $h_{\Bbbk}(X, \blank) \simeq \blank \otimes DX$, and Proposition~\ref{P:bicomod-quot} reduces to the tautology $\big(\underline{DX, C}\big) \simeq \big(\underline{DX, C}\big)$, as in the footnote to Remark~\ref{R:defect-v}. At the other extreme, if $X$ is coflat as a left $\Gamma$-comodule, i.e., $\blank \Box_{\Gamma} X$ is exact, then $\sigma \Box_{\Gamma} X$ is an epimorphism and $C \,\underline{\Box}_{\Gamma}\, X = 0$.
\end{remark}

\begin{remark}\label{R:quot-cotensor-Cotor}
In general, the quot-stabilization of the cotensor product is described by Cotor functors (Remark~\ref{R:Cotor}). Let $\Gamma$ be right semiperfect, and let $0 \to \Omega C \to P \overset{\sigma}{\lra} C \to 0$ be exact with $P$ projective. The long exact sequence of the right-derived functors of $\blank \Box_{\Gamma} X$ yields an isomorphism
\[
C \,\underline{\Box}_{\Gamma}\, X \cong \Ker\big(\mathrm{Cotor}^{1}_{\Gamma}(\Omega C, X) \lra \mathrm{Cotor}^{1}_{\Gamma}(P, X)\big).
\]
In particular, if projective right $\Gamma$-comodules are injective, then $\mathrm{Cotor}^{1}_{\Gamma}(P, X) = 0$ and $C \,\underline{\Box}_{\Gamma}\, X \cong \mathrm{Cotor}^{1}_{\Gamma}(\Omega C, X)$. If, moreover, $X$ is finite-dimensional as a left $\Gamma$-comodule, then Remarks~\ref{R:Cotor} and~\ref{R:bicomod-quot} turn this into the familiar isomorphism $\big(\underline{DX, C}\big) \cong \Ext^{1}_{\Gamma}(DX, \Omega C)$.
\end{remark}

\begin{example}\label{E:subcoalgebra}
Let $\Gamma'$ be a subcoalgebra of~$\Gamma$, regarded as a $(\Gamma, \Gamma')$-bicomodule via its comultiplication. It is quasi-finite as a right $\Gamma'$-comodule, as $\Hom_{\Gamma'}(Y, \Gamma') \cong DY$ for every right $\Gamma'$-comodule~$Y$. For a right $\Gamma$-comodule~$C$, the isomorphism $C \cong C \Box_{\Gamma} \Gamma$ induced by the coaction of~$C$ identifies $C \Box_{\Gamma} \Gamma'$ with the subcomodule
\[
C_{\Gamma'} := \Big\{c \in C : \sum c_{0} \otimes c_{1} \in C \otimes \Gamma'\Big\},
\]
the largest subcomodule of~$C$ whose coefficients lie in~$\Gamma'$. Every homomorphism from a $\Gamma'$-comodule to~$C$ takes values in~$C_{\Gamma'}$, so the left adjoint $h_{\Gamma'}(\Gamma', \blank)$ is the inclusion functor $\iota : \rComod{\Gamma'} \to \rComod{\Gamma}$. Being exact, $\iota$ has zero sub-stabilization, and Proposition~\ref{P:bicomod-sub} gives nothing new. On the other hand, if $\Gamma$ is right semiperfect and $\sigma : P \to C$ is an epimorphism with $P$ projective, then $C \,\underline{\Box}_{\Gamma}\, \Gamma' \cong C_{\Gamma'}/\sigma(P_{\Gamma'})$, and Proposition~\ref{P:bicomod-quot} yields isomorphisms
\[
\big(\underline{\iota Y, C}\big) \simeq \Hom_{\Gamma'}\big(Y, C_{\Gamma'}/\sigma(P_{\Gamma'})\big),
\]
natural in~$C$, for every projective right $\Gamma'$-comodule~$Y$. Here $\iota Y$ need not be projective in $\rComod{\Gamma}$, and $C_{\Gamma'}/\sigma(P_{\Gamma'})$ is not, in general, a stable Hom.
\end{example}

The case of the coradical yields a particularly simple stabilized right adjoint. Let $\Gamma_{0}$ denote the coradical of~$\Gamma$, and recall that a comodule is semisimple if and only if its coefficients lie in~$\Gamma_{0}$.

\begin{proposition}\label{P:stable-socle}
Let $\Gamma$ be right semiperfect. For a right $\Gamma$-comodule~$C$, choose an epimorphism $\sigma : P \to C$ with $P$ projective, and put
\[
\underline{\soc }\, C := \soc  C/\sigma(\soc  P).
\]
Up to isomorphism, $\underline{\soc }\, C$ does not depend on~$\sigma$, and $C \mapsto \underline{\soc }\, C$ is a functor from the quotient of $\rComod{\Gamma}$ modulo projectives to the category of semisimple comodules. It is right adjoint to the composite of the inclusion of semisimple comodules into $\rComod{\Gamma}$ with the quotient functor; that is, for every semisimple comodule~$Y$, there are isomorphisms
\[
\big(\underline{Y, C}\big) \simeq \Hom_{\Gamma}(Y, \underline{\soc }\, C),
\]
natural in $Y$ and~$C$.
\end{proposition}

\begin{proof}
Apply Example~\ref{E:subcoalgebra} with $\Gamma' = \Gamma_{0}$. The category $\rComod{\Gamma_{0}}$ is the category of semisimple comodules, $C_{\Gamma_{0}} = \soc  C$, and $C \,\underline{\Box}_{\Gamma}\, \Gamma_{0} \cong \underline{\soc }\, C$; in particular, $\underline{\soc }$ is the quot-stabilization of the functor $\soc  : \rComod{\Gamma} \to \rComod{\Gamma_{0}}$, so that it does not depend on~$\sigma$ and factors through the quotient modulo projectives. As every $\Gamma_{0}$-comodule is semisimple and hence projective in $\rComod{\Gamma_{0}}$, Corollary~\ref{C:B consists of projectives} yields the asserted adjunction.
\end{proof}

\begin{example}\label{E:stable-socle-path}
Let $Q$ be the quiver with vertices $0, 1, 2, \ldots$ and arrows $i \to i - 1$ for $i \geq 1$, and let $\Gamma$ be its path coalgebra. Right $\Gamma$-comodules are the locally nilpotent representations of~$Q$~\cite[Proposition~6.1]{CKQ}, and as only finitely many paths start at each vertex, $\Gamma$ is right semiperfect~\cite[Corollary~6.3]{CKQ}. For $0 \leq a \leq b$, let $[a, b]$ be the representation with $\Bbbk$ at the vertices $a, \ldots, b$, identity maps along the arrows between them, and zero elsewhere; these are the indecomposable finite-dimensional comodules. The simple comodules are $S(a) := [a, a]$, the socle of $[a, b]$ is $S(a)$, and the projective cover of $[a, b]$ is $[0, b] \to [a, b]$, with kernel $[0, a - 1]$ if $a \geq 1$. The image of $\soc [0, b] = S(0)$ in $[a, b]$ is zero if $a \geq 1$. Hence
\[
\underline{\soc }\,[a, b] \cong
\begin{cases}
S(a) & \text{if } a \geq 1,\\
0 & \text{if } a = 0,
\end{cases}
\]
in accordance with the fact that $[0, b]$ is projective, while $\big(\underline{S(a), [a, b]}\big) \cong \Bbbk$ for $a \geq 1$. Similarly, the injective envelope $E(a)$ of~$S(a)$, the representation with $\Bbbk$ at all vertices $j \geq a$ and identity maps, is the image of the homomorphism $\bigoplus_{b \geq a} [0, b] \to E(a)$ induced by the epimorphisms $[0, b] \to [a, b]$ and the inclusions $[a, b] \subseteq E(a)$, and $\underline{\soc }\, E(a) \cong S(a)$ for $a \geq 1$. Thus the stable socle detects the non-projective comodules among those considered here, including infinite-dimensional injective ones. In general, however, it does not detect projectivity. For instance, for the finite-dimensional path coalgebra of the Kronecker quiver with two arrows from a vertex~$1$ to a vertex~$2$, let $R$ be a representation of dimension vector $(1, 1)$ with nonzero arrows. It is not projective, but the projective cover $P \to R$, with $P$ the projective cover of the simple representation at~$1$, maps the socle of~$P$ onto the socle of~$R$, the simple projective representation at~$2$; hence $\underline{\soc }\, R = 0$.
\end{example}

\appendix

\section{On the arguments of Fu and Yao for the Auslander--Reiten formula}\label{S:appendix-FY}

The arguments in Section~2 of~\cite{FY} leading to~\cite[Theorem~2.11]{FY} contain the errors listed below, which we describe in our notation. Items (i), (ii), and~(v) concern constructions that are not defined, item~(iii) concerns a derivation that passes through an expression that is not defined, although the isomorphisms it is meant to establish do hold, and item~(iv) concerns the domain on which the theorem is stated. Our proofs are independent of~\cite{FY}, and we obtain the Auslander--Reiten formulas stated in~\cite{FY} on the domains where they are meaningful (Corollary~\ref{C:FY-form}). \revised{Thus none of the items below exhibits a failure of a formula of~\cite{FY} on a domain where it is defined; they concern the definitions, the derivations, and the stated domain.} For each item, we first recall the relevant prescription of~\cite{FY}, so that the objection can be checked against it; we write $\Gamma$ for the coalgebra denoted by~$C$ in~\cite{FY}, $D$ for the duality\revised{, which is denoted there by both~$D$ and~$(\blank)^{\circ}$}, and $h_{\Gamma}$ for the cohom functor, and we quote the decisive phrases verbatim.

We read ``finitely copresented'' in~\cite{FY} in the standard sense recalled in Remark~\ref{R:tau-fc}. This needs saying because \cite[p.~220]{FY} treats two different conditions as equivalent. A comodule~$N$ is \emph{socle-finite} if its socle is finite-dimensional, and \emph{quasi-finite} if $\Hom_{\Gamma}(S, N)$ is finite-dimensional for every simple comodule~$S$. Every socle-finite comodule is quasi-finite, but not conversely: if $\Gamma$ is cosemisimple and infinite-dimensional, then $\Gamma$ is quasi-finite but not socle-finite.
\begingroup\emergencystretch=2em
\begin{enumerate}
\item[\textup{(i)}] \emph{The stable cohom spaces.} For comodules $M$ and~$N$, \cite[Definition~2.7(3)]{FY} lets $\widetilde{\mathcal{P}}(M, N)$ be ``the set of all morphisms $\widetilde{f} \in h_{C}(M, N)$ factoring through a projective $C$-comodule'' and puts $\underline{h}_{\Gamma}(M, N) := h_{\Gamma}(M, N)/\widetilde{\mathcal{P}}(M, N)$; \cite[Definition~2.7(4)]{FY} defines $\widetilde{\mathcal{I}}(M, N)$ and $\overline{h}_{\Gamma}(M, N)$ in the same way, with injective comodules. Accordingly, in the proof of~\cite[Lemma~2.9(ii)]{FY}, an element of $D\widetilde{\mathcal{I}}(L, N)$ is written as a composite $g_{2}^{\circ}g_{1}^{\circ}$ of elements $g_{1}^{\circ}$ ``$: [L \to E']^{\circ}$'' and $g_{2}^{\circ}$ ``$: [E' \to N]^{\circ}$'' with $E'$ injective. However, $h_{\Gamma}(M, N)$ is not a space of homomorphisms from $M$ to~$N$: it is the direct limit of the spaces $D\Hom_{\Gamma}(N_{i}, M)$, with $N_{i}$ ranging over the finite-dimensional subcomodules of~$N$~\cite{T}, and no composition of the kind used is defined on cohom spaces. Thus $\widetilde{\mathcal{P}}(M, N)$, $\widetilde{\mathcal{I}}(M, N)$, and the two quotients are not defined. They enter the statements of~\cite[Lemma~2.9(ii)]{FY}, which reads $\Cok \varphi^{L}_{N} = \overline{Dh_{C}}(L, N)$, and of~\cite[Lemma~2.10(ii)]{FY}, which reads $\Ker \omega^{L}_{N} = D\,\overline{\Hom_{C}}(N, L)$ and is derived from the former; the latter is the key ingredient of the proof of~\cite[Theorem~2.11]{FY}.
\item[\textup{(ii)}] \emph{The map $\varphi^{L}_{N}$.} For finitely copresented comodules $L$ and~$N$, \cite[Lemma~2.9]{FY} defines
\[
\varphi^{L}_{N} : D\big(h_{\Gamma}(L, \Gamma) \Box_{\Gamma} N\big) \lra Dh_{\Gamma}(L, N)
\]
by $\varphi^{L}_{N}\big[(f \otimes n)^{\circ}\big] = [l \mapsto f(l) \cdot n]^{\circ}$.
Here, for an element~$m$ of a comodule~$M$, \cite[Remark~2.8]{FY} writes the coaction as $\rho(m) = \sum_{i = 1}^{n} m_{i} \otimes c_{i}$, ``where $m_{1}, \ldots, m_{n}$ can be assumed to be linearly independent and can be extended to a basis of~$M$ \revised{as a vector space},'' and defines $m^{\circ} \in DM$ by $m^{\circ}(m_{i}) = \delta_{i1}$. This prescription does not define a map. First, the assignment $m \mapsto m^{\circ}$ depends on choices and is not linear: for $\Gamma = \Bbbk = \mathbb{Q}$ and the comodule~$\Bbbk$, it gives $1^{\circ}(1) = 1$, whereas $2^{\circ}(1)$ equals $1/2$ or~$1$, depending on whether the coaction of~$2$ is written as $2 \otimes 1$ or as $1 \otimes 2$, rather than~$2$. Second, the expression $f(l)$ evaluates an element $f \in h_{\Gamma}(L, \Gamma)$ at an element $l \in L$, which has no meaning, as elements of $h_{\Gamma}(L, \Gamma)$ are not functions on~$L$. Third, the rule prescribes values only on the symbols $(f \otimes n)^{\circ}$, and a linear map on the whole dual $D\big(h_{\Gamma}(L, \Gamma) \Box_{\Gamma} N\big)$ is not determined in this way: it is neither shown that these symbols span the dual nor that the prescribed values respect the linear relations among them. Hence $\varphi^{L}_{N}$ is not well-defined.
\item[\textup{(iii)}] \emph{The isomorphisms in the proof of~\cite[Lemma~2.10]{FY}.} This proof constructs $\omega^{L}_{N} : D\Hom_{\Gamma}(N, L) \to \Hom_{\Gamma}(\nu L, N)$, where $\nu = Dh_{\Gamma}(\blank, \Gamma)$, as a composite of the dual of the map in~(ii), regarded as a map $h_{\Gamma}(L, N) \to h_{\Gamma}(L, \Gamma) \Box_{\Gamma} N$, with isomorphisms obtained from the chains
\begin{align*}
h_{\Gamma}(L, \Gamma) \Box_{\Gamma} N &\cong DD\big(h_{\Gamma}(L, \Gamma) \Box_{\Gamma} N\big) \cong \Hom_{\Bbbk}\big(D(h_{\Gamma}(L, \Gamma) \Box_{\Gamma} N), \Bbbk\big) \\
&\cong \Hom_{\Bbbk}\big(\Bbbk, h_{\Gamma}(L, \Gamma) \Box_{\Gamma} N\big) \cong \Hom_{\Gamma^{\mathrm{op}}}\big(DN, h_{\Gamma}(L, \Gamma)\big) \\
&\cong \Hom_{\Gamma^{\mathrm{op}}}\big(DN, DDh_{\Gamma}(L, \Gamma)\big) \cong \Hom_{\Gamma}\big(Dh_{\Gamma}(L, \Gamma), N\big) \\
&= \Hom_{\Gamma}(\nu L, N)
\end{align*}
and $Dh_{\Gamma}(L, N) \cong DD\Hom_{\Gamma}(N, L) \cong \Hom_{\Gamma}(N, L)$. Under the hypotheses of~\cite[Lemma~2.10]{FY}, the two resulting isomorphisms hold, and the spaces involved are finite-dimensional. Indeed, let $0 \to L \to I^{0} \to I^{1}$ be a minimal injective copresentation with socle-finite $I^{0}$ and~$I^{1}$. As $\Gamma$ is right semiperfect, $I^{0} \cong \nu P$ for a finite-dimensional projective comodule~$P$ (Corollary~\ref{C:nu-equivalence}), so that $\Hom_{\Gamma}(N, L)$ embeds in $\Hom_{\Gamma}(N, \nu P) \cong D\Hom_{\Gamma}(P, N)$, which is finite-dimensional, as $N$ is quasi-finite; and $Dh_{\Gamma}(L, N) \cong \Hom_{\Gamma}(N, L)$ for every comodule~$N$ by the cohom adjunction (see~\cite[1.12]{T} and the proof of Proposition~\ref{P:cohom-sub-stab}). Similarly, by the right exactness of the cohom functor used in the proof of Proposition~\ref{P:cohom-sub-stab}, $h_{\Gamma}(L, \Gamma)$ is a quotient of $h_{\Gamma}(I^{0}, \Gamma)$, which is isomorphic to $DP$ by Proposition~\ref{P:nu-star}; hence $h_{\Gamma}(L, \Gamma)$ is finite-dimensional, and its cotensor product with~$N$ is isomorphic to $\Hom_{\Gamma}\big(Dh_{\Gamma}(L, \Gamma), N\big) = \Hom_{\Gamma}(\nu L, N)$ by Lemma~\ref{L:cohom}(4), which is finite-dimensional, as $\nu L$ is finite-dimensional and $N$ is quasi-finite. The displayed derivation, however, passes through $\Hom_{\Gamma^{\mathrm{op}}}\big(DN, h_{\Gamma}(L, \Gamma)\big)$, although the algebraic dual~$DN$ of an infinite-dimensional comodule~$N$ need not be a comodule. For instance, for the right semiperfect coalgebra of item~(iv) below and the finitely copresented comodule $N = E$, the injective envelope of the simple comodule at~$0$, the submodule of~$DN$ over the dual algebra generated by the coordinate functional at the vertex~$0$ contains, by the action of the arrow functionals, the coordinate functionals at all vertices $i \geq 1$; it is therefore infinite-dimensional, and $DN$ is not rational.

Moreover, \cite[Lemma~2.10(i)]{FY}, which asserts that $\omega^{E}_{N}$ is an isomorphism if the upper-index argument~$E$ is injective, is derived there from~\cite[Lemma~2.9(i)]{FY}, which assumes that the lower-index argument~$N$ is injective; the proof of~\cite[Theorem~2.11]{FY} then uses the inverses of $\omega^{I_{0}}_{N}$ and~$\omega^{I_{1}}_{N}$. Thus the objection to~\cite[Lemma~2.10]{FY} concerns not the isomorphisms established above, but the map $D\varphi^{L}_{N}$, the description of $\Ker \omega^{L}_{N}$, and the derivation of~\cite[Lemma~2.10(i)]{FY}, which rest on items (ii) and~(i) and on this mismatch.
\item[\textup{(iv)}] \emph{The domain of the theorem.} \cite[Theorem~2.11]{FY} asserts that $\Ext^{1}_{\Gamma}(M, N) \cong D\big(\overline{N, \tau M}\big) \cong D\big(\underline{\tau^{-1}N, M}\big)$ for finitely copresented comodules $M$ and~$N$. \revised{After restricting to the first isomorphism, its proof continues:} ``Without loss of generality, we assume that $M$ has no projective summands and set $M = \tau^{-1}L$ for some $C$-comodule~$L$,'' with $0 \to L \to I_{0} \to I_{1}$ a minimal injective copresentation of ``$L = \tau M$.'' However, $\tau$ is defined in~\cite[Definition~2.2]{FY} only on finite-dimensional comodules, and $\tau^{-1}$ takes values in finite-dimensional comodules, so that the argument applies only to finite-dimensional~$M$. Finitely copresented comodules need not be finite-dimensional, even over right semiperfect coalgebras. For instance, let $\Gamma$ be the path coalgebra of the quiver with vertices $0, 1, 2, \ldots$ and arrows $i \to 0$ for $i \geq 1$, which is right semiperfect by~\cite[Corollary~6.3]{CKQ}. The injective envelope~$E$ of the simple comodule at~$0$ is infinite-dimensional with simple socle, the simple comodule at~$1$ is injective, and the kernel of an epimorphism from~$E$ onto it is an indecomposable, infinite-dimensional, finitely copresented comodule that is neither injective nor projective. To see that it is not projective, regard comodules as representations of the quiver~\cite[Section~6]{CKQ}. The projective cover~$P$ of the simple comodule at~$2$ is supported at the vertices $2$ and~$0$, so every homomorphism from the kernel to~$P$ vanishes at the vertex~$3$ and hence on the socle, which is the image of the arrow $3 \to 0$. On the other hand, a homomorphism to~$P$ lifting the epimorphism from the kernel onto the simple comodule at~$2$ is nonzero at the vertex~$2$, and hence on the socle. Thus the reduction to comodules without projective summands does not resolve the difficulty.
\item[\textup{(v)}] \emph{The functor $h_{\Gamma}(D\Gamma, \blank)$.} After~\cite[Definition~2.4]{FY}, the quasi-inverse of the restriction of~$\nu$ to socle-finite injective comodules is given as ``$\nu^{-1} = h_{C}(DC, \blank)$,'' with $\nu(\Gamma e) \cong (D\Gamma)e$ and $\nu^{-1}\big((D\Gamma)e\big) \cong \Gamma e$ for primitive idempotents $e \in \Gamma^{*}$; the proof of~\cite[Lemma~2.5(ii)]{FY} uses an isomorphism $(DN)^{*} \cong h_{\Gamma}(D\Gamma, N)$, and the proof of~\cite[Lemma~2.6(i)]{FY} uses $h_{\Gamma}(D\Gamma, X) \cong D\Hom_{\Gamma}(X, D\Gamma)$, citing~\cite[1.12]{T}. All of these presuppose that $D\Gamma$ is a $\Gamma$-comodule, which is the case only if $\Gamma$ is finite-dimensional: if the regular module~$\Gamma^{*}$ were rational, then, rational modules being locally finite, $\Gamma^{*} = \Gamma^{*}\varepsilon$ would be finite-dimensional.
\end{enumerate}
\endgroup

\section*{Acknowledgments}

The authors began this work in 2019 and continued it over the following seven years, during the first author's numerous visits to Almer\'{\i}a. The first author is grateful to the University of Almer\'{\i}a for its hospitality and support.

The authors used AI assistants in the preparation of this paper. ChatGPT (OpenAI) provided referee-style reports on several versions and suggested a number of results, including Proposition~\ref{P:rho-iso-criterion} and several results in Sections~\ref{S:general}--\ref{S:AR-sequences} and~\ref{S:no-projectives}. Claude (Anthropic) assisted with drafting, editing, checking proofs, and literature searches. All mathematical content was verified by the authors.

\end{document}